\ifdefined\pdfoutput
  \pdfoutput=1
\fi

\documentclass[10pt,a4paper,leqno]{article}
\usepackage[T1]{fontenc}
\usepackage{lmodern}
\usepackage{amsmath,amssymb,amsthm,mathtools}
\usepackage[margin=3cm]{geometry}
\usepackage{titlesec,fancyhdr}
\usepackage{xcolor}
\usepackage[hidelinks]{hyperref}
\titleformat{\subsection}{\normalfont\itshape}{\thesubsection.\enspace}{1pt}{}
\numberwithin{equation}{section}
\newtheorem{theorem}{Theorem}[section]
\newtheorem{lemma}[theorem]{Lemma}
\newtheorem{proposition}[theorem]{Proposition}
\newtheorem{corollary}[theorem]{Corollary}
\theoremstyle{definition}
\newtheorem{definition}[theorem]{Definition}
\theoremstyle{remark}
\newtheorem{remark}[theorem]{Remark}
\newtheorem*{remark*}{Remark}
\newcommand{\R}{\mathbb R}
\newcommand{\dd}{\,\mathrm d}
\newcommand{\curl}{\operatorname{curl}}
\newcommand{\Div}{\operatorname{div}}
\newcommand{\proofstep}[1]{\par\smallskip\noindent\textbf{#1}\par\nobreak}
\allowdisplaybreaks[2]
\hypersetup{
  pdftitle={Finite-Time Blow-Up of Smooth Solutions to the Two-Dimensional Inhomogeneous Incompressible Euler Equations},
  pdfauthor={Wenjie Deng, Zhaonan Luo, Kerun Shao, Zhaoyang Yin},
  pdfkeywords={inhomogeneous incompressible Euler equations, finite-time blow-up, vorticity amplification, Lagrangian flow}
}
\title{Finite-Time Blow-Up of Smooth Solutions\\
to the Two-Dimensional Inhomogeneous\\
Incompressible Euler Equations}
\author{Wenjie Deng$^{1}$\,\thanks{Email: \texttt{detective2028@qq.com}.},\hspace{0.7em}
Zhaonan Luo$^{2}$\,\thanks{Email: \texttt{luozhn7@mail.sysu.edu.cn}.},\hspace{0.7em}
Kerun Shao$^{1}$\,\thanks{Email: \texttt{shaokr@163.com}.}\hspace{0.7em}and
Zhaoyang Yin$^{2}$\,\thanks{Email: \texttt{mcsyzy@mail.sysu.edu.cn}.}\\[0.7em]
{\small $^{1}$\,Department of Mathematical Sciences, Tsinghua University,}\\[-0.2em]
{\small Beijing 100084, China}\\[0.2em]
{\small $^{2}$\,School of Science, Shenzhen Campus of Sun Yat-sen University,}\\[-0.2em]
{\small Shenzhen 518107, China}}
\date{}
\begin{document}
\maketitle
\hrule

\begin{abstract}
We study the Cauchy problem for the two-dimensional inhomogeneous
incompressible Euler equations on \(\R^2\). In the constant-density
case, smooth solutions exist globally without any smallness assumption
on the initial data. In his 1996 monograph \emph{Mathematical Topics in
Fluid Mechanics}, P.-L. Lions raised the question of whether smooth
solutions persist for all time when the density varies.

In this paper, we construct a smooth, strictly positive radial initial
density equal to one outside an annulus and a smooth divergence-free
initial velocity for which the corresponding smooth finite-energy
solution blows up in finite time. More precisely, the maximal lifespan
\(T_*\) and the vorticity \(\omega\) satisfy
\[
0<T_*<\infty,\qquad
\limsup_{t\uparrow T_*}\|\omega(t)\|_{L^\infty(\R^2)}=\infty.
\]
The kinetic energy is conserved throughout the lifespan of the solution.
This resolves the longstanding question raised by P.-L. Lions.
\end{abstract}

vorticity amplification; Lagrangian flow.

\setcounter{tocdepth}{2}
\makeatletter\renewcommand{\@pnumwidth}{1.85em}\makeatother
\begingroup
\linespread{1.12}\selectfont
\tableofcontents
\endgroup

\section[The inhomogeneous incompressible Euler equations and the main result]{The inhomogeneous incompressible Euler equations\\and the main result}\label{sec:chapter1}

\subsection{The equations and the vorticity source}

We consider the Cauchy problem for the two-dimensional inhomogeneous incompressible Euler equations on \(\R^2\):
\begin{equation}\label{eq:euler}
\left\{
\begin{aligned}
&\partial_t\rho+(u\cdot\nabla_x)\rho=0,\\
&\rho\bigl(\partial_tu+(u\cdot\nabla_x)u\bigr)+\nabla_xp=0,\\
&\Div_xu=0,\\
&(\rho,u)|_{t=0}=(\rho_0,u_0).
\end{aligned}
\right.
\end{equation}
Here \(\rho=\rho(t,x)>0\) is the density, \(u=(u_1,u_2)=u(t,x)\in\R^2\) is the velocity, and \(p=p(t,x)\in\R\) is the pressure.

Set
\begin{equation}\label{eq:basic-symbols}
D_t=\partial_t+u\cdot\nabla_x,\qquad
a=\rho^{-1},\qquad
\omega=\curl u=\partial_1u_2-\partial_2u_1.
\end{equation}
Then \eqref{eq:euler} is equivalent to
\begin{equation}\label{eq:euler-material}
\left\{
\begin{aligned}
&D_ta=0,\\
&D_tu=-a\nabla_xp,\\
&\Div_xu=0,\\
&(a,u)|_{t=0}=(a_0,u_0),
\end{aligned}
\right.
\qquad a_0=\rho_0^{-1}.
\end{equation}
The vorticity satisfies
\begin{equation}\label{eq:vorticity}
\left\{
\begin{aligned}
&D_t\omega=-\det(\nabla_xa,\nabla_xp),\\
&\omega|_{t=0}=\omega_0,
\end{aligned}
\right.
\qquad \omega_0=\curl u_0.
\end{equation}
Dividing the momentum equation by \(\rho\), taking the divergence and using \(\Div_xu=0\), we obtain the pressure equation
\begin{equation}\label{eq:pressure-div}
\Div_x(a\nabla_xp)=-\Div_x\bigl((u\cdot\nabla_x)u\bigr).
\end{equation}

\subsection{Regularity and blow-up for the homogeneous incompressible Euler equations}

The local theory for the homogeneous incompressible Euler equations
goes back to Lichtenstein~\cite{Lichtenstein} and G\"unther~\cite{Gunther}.
For divergence-free \(u_0\in H^s(\R^d;\R^d)\), \(s>1+d/2\), the
Cauchy problem is locally well posed in dimensions \(d=2,3\);
see Majda and Bertozzi~\cite{MB}.

In 1933, Wolibner~\cite{Wolibner} proved global regularity in two
dimensions. In the Sobolev setting, every divergence-free
\(u_0\in H^s(\R^2;\R^2)\), \(s>2\), generates a global solution,
regardless of the size of the data~\cite{MB}.
Indeed, \(\|\omega(t)\|_{L^\infty}=\|\omega_0\|_{L^\infty}\)
throughout the lifespan of a smooth solution.
In 1963, Yudovich~\cite{Yudovich} proved global existence and uniqueness
of weak solutions with bounded vorticity on smooth bounded planar domains.

Let \(\omega\) denote the scalar vorticity in \eqref{eq:basic-symbols}
for \(d=2\) and \(\nabla_x\times u\) for \(d=3\).
By the Beale--Kato--Majda criterion~\cite{BKM} of 1984, an \(H^s\)
solution extends beyond a finite time \(T\) if and only if
\[
\int_0^T\|\omega(t)\|_{L^\infty}\dd t<\infty.
\]

In two dimensions, the vorticity bound does not control its gradient.
In 2014, Kiselev and \v{S}ver\'ak~\cite{KS} constructed smooth solutions
on the disk whose vorticity gradient grows doubly exponentially in time.
At the critical Sobolev index, Bourgain and Li~\cite{BL} proved strong
ill-posedness in \(H^2(\R^2)\).
For the Cauchy problem in the critical Besov space \(B^1_{\infty,1}\),
Guo, Li and Yin~\cite{GLY} established local well-posedness and the
inviscid limit in the same topology.

For weak solutions on \(\mathbb T^3\), Onsager's conjecture concerns
the regularity threshold for energy conservation. Constantin, E and
Titi~\cite{CET} proved energy conservation above the H\"older exponent
\(1/3\). For every \(0<\alpha<1/3\), Isett~\cite{Isett} constructed
nonzero \(C_tC_x^\alpha\) solutions with compact support in time, and
Buckmaster, De Lellis, Sz\'ekelyhidi and Vicol~\cite{BDLSV} realized
arbitrary smooth positive energy profiles.

For classical solutions in three dimensions, the issue is whether
the vorticity can become unbounded in finite time.
In August 2023, C\'ordoba, Mart\'inez-Zoroa and Zheng~\cite{CMZ} constructed
finite-time blow-up on \(\R^3\) without using self-similar coordinates.
Their initial velocities have finite energy, belong to \(C^{1,\alpha}\)
for some \(\alpha>0\) and are smooth away from the origin.
In September, C\'ordoba and Mart\'inez-Zoroa~\cite{CM}
obtained blow-up with a force uniformly bounded in
\(C^{1,1/2-\varepsilon}\cap L^2\), \(0<\varepsilon<1/2\).

In September 2026, OpenAI~\cite[Theorem~1.1]{OpenAI} constructed
divergence-free \(u_0\in C_c^\infty(\R^3;\R^3)\) for which the smooth
solution of the unforced equations has finite maximal lifespan \(T\) and
\[
\limsup_{t\uparrow T}\|\nabla_xu(t)\|_{L^\infty}=\infty,\qquad
\int_0^T\|\omega(t)\|_{L^\infty}\dd t=\infty.
\]
In November 2026, Alp\"oge, Buckmaster and Coiculescu~\cite{ABC}
constructed smooth periodic data on \(\mathbb T^3\) for which the
velocity remains bounded while the vorticity magnitude at the origin
tends to infinity in finite time.

\subsection{Singularity formation in axisymmetric flows}

For axisymmetric flows without swirl, Ukhovskii and Yudovich~\cite{UY}
proved in 1968 that smooth, sufficiently decaying data give rise to
global smooth solutions. The regularity of the data is essential.
In 2019, Elgindi~\cite{Elgindi} constructed self-similar blow-up on
\(\R^3\) without swirl for velocities in \(C^{1,\alpha}\) with
\(\alpha>0\) sufficiently small.

Later that year, Chen and Hou~\cite{CHboundary} obtained finite-time
blow-up at the wall of an axially periodic cylinder for axisymmetric
flows with swirl and H\"older continuous initial azimuthal vorticity.
In the whole space, Elgindi, Ghoul and Masmoudi~\cite{EGM} proved
stability of Elgindi's blow-up and constructed finite-energy examples.

In 2022--2023, Chen and Hou~\cite{CH1,CH2} established blow-up at the
cylinder wall for smooth initial data by combining a stability analysis
with rigorous numerical estimates.

Later in 2023, Elgindi and Pasqualotto~\cite{EP} obtained blow-up on \(\R^3\) for
finite-energy axisymmetric \(C^{1,\alpha}\) data with swirl that are
smooth away from a circle.

In 2025, Deng, Jiang, Li and Luo~\cite[Corollary~1.3]{DJLL} constructed
axisymmetric solutions without swirl whose initial vorticity is
H\"older continuous and for which, at a finite time \(T\),
\[
\int_0^T\|\omega(t)\|_{L^\infty(\R^3)}\dd t=\infty,\qquad
u\in L^q(0,T;L^\infty_{\mathrm{loc}}(\R^3))
\quad(1\leq q<\infty).
\]
Under an additional restriction on the scaling exponents, the local
velocity bound also holds for \(q=\infty\).

In 2026, Shkoller~\cite{Shkoller} obtained finite-time blow-up without
swirl for every \(0<\alpha<1/3\), with initial velocity in
\(C^{1,\alpha}\cap L^2\). At the endpoint, Shao, Wei and
Z.~Zhang~\cite[Remark~1.4]{SWZglobal} proved global regularity for
finite-energy axisymmetric flows without swirl and compactly supported
\(C^{1/3}\) initial vorticity.

For each \(0<\alpha<1/3\), Chen~\cite{Chen} constructed asymptotically
self-similar blow-up without swirl from compactly supported initial
vorticity in \(C^\alpha\). In dimension \(d\geq3\), Shao, Wei, P.~Zhang
and Z.~Zhang~\cite[Theorems~1.1 and~1.3]{SWZZ} constructed exactly
self-similar solutions without swirl for initial velocities in
\(C^{1,\alpha}_{\mathrm{loc}}\), \(0<\alpha<1-2/d\). By localization
and a stability argument, they obtained finite-energy solutions
exhibiting asymptotically self-similar blow-up.

For the forced equations, Alp\"oge and Buckmaster~\cite{AB} constructed
axisymmetric flows with swirl that blow up from smooth finite-energy
initial data under a force smooth up to the singular time.
For the unforced equations without swirl, Bang and Cheskidov~\cite{BC}
obtained blow-up for a single compactly supported initial vorticity
belonging to \(C^\alpha\) for every \(0<\alpha<1/3\).

In the whole space, Shao, Wei and Z.~Zhang~\cite[Theorem~1.1]{SWZ}
showed that any divergence-free axisymmetric initial velocity without
swirl belonging to every \(H^m(\R^3)\), \(m\geq0\), admits a smooth
swirl perturbation producing blow-up in arbitrarily short time.
The azimuthal velocity can be made arbitrarily small in \(L^\infty\)
throughout the lifespan of the solution.
In the axially periodic region between two coaxial cylinders, Bang,
Cheskidov and Hou~\cite{BCH} obtained interior blow-up from smooth
pure-swirl data: the axial vorticity tends to \(-\infty\) along a
trajectory separated from both walls.

\subsection{Lions' question and the main theorem}

We now turn to the two-dimensional inhomogeneous incompressible Euler
equations. When the density varies, the vorticity equation
\eqref{eq:vorticity} contains a source term of indefinite sign.

Chae and Lee~\cite{ChaeLee} proved local well-posedness and a blow-up
criterion in critical Besov spaces. Danchin~\cite{Danchin,DanchinLP}
established local well-posedness in Sobolev and Besov spaces for
densities bounded above and away from zero.
For fixed divergence-free \(u_0\in H^1\cap B^1_{\infty,1}\),
Danchin and Fanelli~\cite[\S\,5.2, Theorem~5]{DF} obtained a doubly
logarithmic lower bound on the lifespan as
\(\|a_0-1\|_{B^1_{\infty,1}}\to0\).

Global solutions are known for special classes of data.
On \(\R^2\), a smooth radial density admits steady flows with compactly
supported tangential velocity; see Fanelli and Feireisl~\cite{FF}.
On \(\mathbb T\times\R\), Q.~Chen, Wei, P.~Zhang and Z.~Zhang~\cite{CWZZ}
proved global well-posedness and inviscid damping when the initial
velocity is close to Couette flow and the initial density is close to
a positive constant in the Gevrey-2 class. In a finite channel,
W.~Zhao~\cite{Zhao} proved nonlinear inviscid damping near a class of
monotone shear flows with nonconstant density for small Gevrey
perturbations supported away from the walls.

Fanelli~\cite[Theorem~1.7]{Fanelli} gave a geometric continuation
criterion. Let \(\nabla_x^\perp\rho=(-\partial_2\rho,\partial_1\rho)\).
For densities bounded above and away from zero, a solution in the class
\((u,\nabla_x\rho)\in C([0,T);H^s\times H^{s-1})\), \(s>2\), extends
beyond a finite time \(T\) provided
\[
\int_0^T\|(\nabla_x^\perp\rho(t)\cdot\nabla_x)u(t)\|_{L^\infty}\dd t<\infty.
\]
For any prescribed \(T>0\), Bae, Lopes Filho, Mazzucato and
Nussenzveig Lopes~\cite[Theorem~1.2]{BLMN} proved existence on \([0,T]\)
for divergence-free \(u_0\in H^3(\R^2)\) and
\(\rho_0=1+\varepsilon\varphi_0\), where \(0\leq\varphi_0\in H^3(\R^2)\).
Only \(\varepsilon>0\) must be sufficiently small, depending on \(T\)
and the data.

In May 2026, C\'ordoba, La\'in-Sanclemente and
Mart\'inez-Zoroa~\cite[Theorem~1]{CLM} considered the system with a
mass source in the density equation and an external acceleration in the
velocity equation.
They constructed a smooth solution on \([0,1)\times\R^2\) satisfying
\[
\int_0^1\|\omega(t)\|_{L^\infty(\R^2)}\dd t=\infty.
\]
In October, Suleiman~\cite{Suleiman} constructed global time-dependent
solutions with density and vorticity homogeneous of degree zero under
additional symmetry and structural assumptions.

The global results above apply to special classes of initial data,
whereas the blow-up construction of~\cite{CLM} uses both a mass source
and an external acceleration. These results leave open whether
smooth solutions of \eqref{eq:euler} on \(\R^2\) can break down in
finite time in the absence of both sources.

For smooth initial data with \(\Div_xu_0=0\),
\(u_0\in H^s(\R^2)\), \(\nabla_x\rho_0\in H^{s-1}(\R^2)\), \(s>2\),
and \(0<\rho_-\leq\rho_0\leq\rho_+<\infty\), the Cauchy problem is locally
well posed~\cite[Theorem~1]{DanchinLP}. The density retains its initial
bounds and the kinetic energy is conserved.

In 1996, P.-L. Lions~\cite[Vol.~1, \S\,4.5, p.~159]{Lions} described
the open problem in these terms (here \(N\) is the space dimension):

\begin{quote}\bfseries\boldmath
``Even when \(N=2\), it is not known whether smooth
solutions persist for all \(t>0\) or break down in finite time.''
\end{quote}

We answer Lions' question by constructing smooth initial data on
\(\R^2\) for which the vorticity becomes unbounded in finite time.

Since only \(\nabla_xp\) enters \eqref{eq:euler}, we introduce the closed space of gradients
\begin{equation}\label{eq:gradient-space}
G=\overline{\left\{\nabla_x\varphi:\varphi\in C_c^\infty(\R^2)\right\}}^{\,L^2(\R^2;\R^2)}.
\end{equation}

\begin{definition}[Standard pressure]\label{def:standard-pressure}
Let \(0<T\leq\infty\). We call \(p\) a standard pressure for \eqref{eq:euler} if, for each \(t\in[0,T)\), we have \(\nabla_xp(t)\in G\) and, for every \(\varphi\in C_c^\infty(\R^2)\),
\begin{equation}\label{eq:pressure-closed}
\int_{\R^2}a\nabla_xp\cdot\nabla_x\varphi\dd x
=-\int_{\R^2}(u\cdot\nabla_x)u\cdot\nabla_x\varphi\dd x.
\end{equation}
\end{definition}

We write \(H^\infty(\R^2)=\bigcap_{m\geq0}H^m(\R^2)\).

\begin{definition}[Smooth finite-energy solution]\label{def:solution}
Let \(0<T\leq\infty\). A triple \((\rho,u,p)\) is a smooth finite-energy solution of \eqref{eq:euler} on \([0,T)\) if it solves \eqref{eq:euler} in the classical sense,
\[
\rho,u,p\in C^\infty([0,T)\times\R^2),
\qquad u\in C([0,T);H^\infty),
\]
\[
0<\rho_-\leq\rho(t,x)\leq\rho_+<\infty,
\]
\(p\) is a standard pressure in the sense of Definition~\ref{def:standard-pressure}, and
\begin{equation}\label{eq:energy-definition}
E(t):=\frac12\int_{\R^2}\rho(t,x)|u(t,x)|^2\dd x<\infty,\qquad 0\leq t<T.
\end{equation}
\end{definition}

Let \(T_*=T_*(\rho_0,u_0)\) be the maximal lifespan in Definition~\ref{def:solution}.
Our main result is the following.

\begin{theorem}[Finite-time blow-up of smooth solutions]\label{thm:main}
There exist initial data \((\rho_0,u_0)\) satisfying
\begin{equation}\label{eq:main-data}
\begin{aligned}
&\rho_0-1\in C_c^\infty(\R^2),
\qquad 0<\rho_-\leq\rho_0\leq\rho_+<\infty,\\
&u_0\in H^\infty(\R^2;\R^2),
\qquad \Div_xu_0=0,
\end{aligned}
\end{equation}
such that the corresponding smooth finite-energy solution of \eqref{eq:euler} blows up in finite time \(0<T_*<\infty\), with
\begin{equation}\label{eq:main-blowup}
\limsup_{t\uparrow T_*}\|\omega(t)\|_{L^\infty}=\infty.
\end{equation}
Moreover, the density, velocity and pressure gradient are uniquely determined, and
\begin{equation}\label{eq:main-conservation}
\rho_-\leq\rho(t,x)\leq\rho_+,\qquad E(t)=E(0),\qquad 0\leq t<T_*.
\end{equation}
\end{theorem}

\subsection{Motivation and strategy}\label{subsec:motivation}

To address Lions' question, we ask how the density, which is constant
along each particle trajectory, can generate unbounded vorticity.
Since \(a=\rho^{-1}\), equation \eqref{eq:vorticity} gives
\[
D_t\omega=\frac{1}{\rho^2}\,\nabla_x^\perp\rho\cdot\nabla_xp.
\]
The vector \(\nabla_x^\perp\rho\) is tangent to the regular level curves
of the density. Thus it is the variation of pressure along these curves
that produces vorticity. Starting from an annular steady flow, we keep
the initial density fixed and vary only the initial velocity.

To follow a density level curve, let \(X(t,y)\) be the trajectory
starting at \(y\), so that
\[
\partial_tX(t,y)=u(t,X(t,y)),\qquad X(0,y)=y.
\]
Write \((p\circ X)(t,y)=p(t,X(t,y))\), and similarly for \(a\) and
\(\omega\). Transport and incompressibility in \eqref{eq:euler-material}
give \(a\circ X=a_0\) and \(\det\nabla_yX=1\). Reversing the columns in
\eqref{eq:vorticity} and multiplying both by \((\nabla_yX)^T\), we get
\begin{equation}\label{eq:intro-production}
\partial_t(\omega\circ X)
=\det\bigl((\nabla_xp)\circ X,(\nabla_xa)\circ X\bigr)
=\det\bigl(\nabla_y(p\circ X),\nabla_ya_0\bigr).
\end{equation}

Fix a large \(L>0\). We choose a radial reciprocal density \(a_0\)
equal to one outside an annulus, with \(a_0(y)=1+L(|y|^2-1)\) near
the unit circle. For
\(y(\theta)=(\sin\theta,-\cos\theta)\), we have
\(\nabla_ya_0(y(\theta))=2L y(\theta)\). Since
\(y'(\theta)=(-y_2(\theta),y_1(\theta))\), \eqref{eq:intro-production}
reduces to
\begin{equation}\label{eq:intro-circle}
\frac{\mathrm d}{\mathrm dt}\omega(t,X(t,y(\theta)))
=-2L\,\partial_\theta\bigl[p(t,X(t,y(\theta)))\bigr].
\end{equation}

For the annular steady flow, each particle stays on its initial circle
and the pressure is radial. Hence the right-hand side of
\eqref{eq:intro-circle} vanishes, however large \(L\) is.
For any flow with the same initial density, integration in \(\theta\)
gives
\[
\int_0^{2\pi}\omega(t,X(t,y(\theta)))\dd\theta
=\int_0^{2\pi}\omega_0(y(\theta))\dd\theta.
\]

\begin{remark}[Lions' conservation law]\label{rem:lions-circles}
Write \(a_0(r)\) and \(\rho_0(r)\) for the radial profiles.
For \(r>0\), we have \(\nabla_ya_0(r y(\theta))=a_0'(r)y(\theta)\).
Thus the same calculation as in \eqref{eq:intro-circle} gives
\[
\partial_t(\omega\circ X)(t,r y(\theta))
=-\frac{a_0'(r)}{r}\,\partial_\theta
  \bigl[p(t,X(t,r y(\theta)))\bigr].
\]
By periodicity, the mean with respect to the initial angle is conserved
on the image of each initial circle. For smooth \(\beta\) with
\(\beta(1)=0\), the weight \(\beta(\rho_0)\) is compactly supported.
Since \(\rho\circ X=\rho_0\) and \(\det\nabla_yX=1\), we obtain
\[
\begin{aligned}
\int_{\R^2}\omega(t,x)\beta(\rho(t,x))\dd x
&=\int_0^\infty r\beta(\rho_0(r))
  \int_0^{2\pi}\omega(t,X(t,r y(\theta)))\dd\theta\dd r\\
&=\int_{\R^2}\omega_0(y)\beta(\rho_0(y))\dd y.
\end{aligned}
\]
This recovers the conservation law of Lions~\cite[Vol.~1, \S\,4.5,
p.~160, Eq.~(4.75)]{Lions} for radial initial density.
\end{remark}

Conservation of the angular mean does not bound the vorticity along
a single trajectory. We seek to amplify it there while satisfying
the pressure equation \eqref{eq:pressure-div}.

\smallskip
\noindent\textbf{Three shears.}
At the initial position \(y_*=y(0)=(0,-1)\), the pressure derivative
in \eqref{eq:intro-circle} is
\[
\left.\partial_\theta\bigl[p(t,X(t,y(\theta)))\bigr]\right|_{\theta=0}
=\nabla_xp(t,X(t,y_*))\cdot \nabla_yX(t,y_*)\,y'(0).
\]
In our model, we retain the pressure gradient of the current flow
along this trajectory and change the tangent vector by applying three
area-preserving shears to \(\nabla_yX(t,y_*)\).
For a smooth matrix path \(P(t)\) with \(\det P=1\), define the
reference vorticity \(\xi\) and impose the vorticity equation
\[
\xi=(P_tP^{-1})_{21}-(P_tP^{-1})_{12},\qquad
\xi'=\det\bigl(\nabla_xp(t,X(t,y_*)),P^{-T}\nabla_ya_0(y_*)\bigr).
\]
Here \(P^{-T}=(P^{-1})^T\). For \(P=\nabla_yX(t,y_*)\) the flow
equation gives \(P_tP^{-1}=\nabla_xu(t,X(t,y_*))\), so \(\xi\) is
the actual vorticity and the second identity follows from
\eqref{eq:intro-production}.

Write \(\xi_0,\xi_3\) for the reference vorticity before and after the
three shears, and \(V_1,-V_2,\alpha V_3\) for the successive increments,
with \(0<\alpha<1\) close to one. For a prescribed contact time \(t_c\) we obtain
\[
\xi_3=\xi_0+V_1-V_2+\alpha V_3,\qquad
V_2(t_c)=V_3(t_c),\qquad V_2'(t_c)=0<V_3'(t_c).
\]
The first shear sets the direction of the second, which increases the
coefficient driving the third. The last two increments nearly cancel at
\(t_c\), but their derivatives do not. Estimating their sum just after
\(t_c\) gives a large positive lower bound for \(\xi_3\).

\smallskip
\noindent\textbf{Correction to an exact flow.}
In the three-dimensional homogeneous problem, OpenAI~\cite{OpenAI}
and Alp\"oge, Buckmaster and Coiculescu~\cite{ABC} use fixed-endpoint
estimates to correct localized oscillatory perturbations to exact flows.
Here we realize each shear by a localized oscillation and amplify
vorticity through the tangential pressure derivative in \eqref{eq:intro-circle}. The gain is needed on one
trajectory, but the correction must work at every phase. For variations
vanishing at both endpoints in time, we prove a lower bound for the
constrained action uniform in the phase.

We first restore area preservation. The action bound gives an inverse
estimate for the linearized equation with fixed endpoints. A contraction
argument then removes the error in the momentum equation while retaining
a fixed fraction of the vorticity gain.

\smallskip
\noindent\textbf{Passage to a single solution.}
Let \(u^{(j)}\) denote the velocity after \(j\) steps and set
\(\omega^{(j)}=\curl u^{(j)}\). The initial density is fixed throughout.
We choose observation times \(T_j^-\uparrow T_\infty<\infty\) so that,
for each integer \(m\geq0\),
\[
\sum_{j=0}^{\infty}\sup_{0\leq t\leq T_j^-}
\|u^{(j+1)}(t)-u^{(j)}(t)\|_{H^m}<\infty,
\qquad
\lim_{j\to\infty}\inf_{k\geq j+1}
\|\omega^{(k)}(T_{j+1}^-)\|_{L^\infty}=\infty.
\]
The first estimate gives convergence in every spatial Sobolev norm on
compact time intervals before \(T_\infty\). In the second, we first let \(k\to\infty\)
at each fixed observation time. Letting \(j\to\infty\) then gives
\eqref{eq:main-blowup} for the limiting solution.

\medskip
\noindent The rest of the paper is organized as follows.

\noindent\textbf{Section~\ref{sec:identity-basics}.}
We recall the local theory and derive the basic Lagrangian and energy identities.

\noindent\textbf{Section~\ref{sec:annular}.}
We construct an annular steady flow and establish the initial estimates.

\noindent\textbf{Section~\ref{sec:stage-shears}.}
We introduce the three shears and prove amplification of the reference vorticity.

\noindent\textbf{Section~\ref{sec:phase-action}.}
We bound the constrained action from below uniformly in the phases.

\noindent\textbf{Section~\ref{sec:exact-step}.}
We construct approximate flows and correct them to exact solutions of \eqref{eq:euler}.

\noindent\textbf{Section~\ref{sec:renewal}.}
We prove vorticity amplification for the exact flow and close the iteration.

\noindent\textbf{Section~\ref{sec:limit}.}
We construct the limiting solution and complete the proof of Theorem~\ref{thm:main}.

\section{Local well-posedness and basic identities}\label{sec:identity-basics}
\subsection{Local well-posedness and the flow map}\label{subsec:flow-identities}

\begin{lemma}[Local well-posedness in \(H^s\)]\label{lem:local-smooth}
Suppose that \(s>2\), \(u_0\in H^s(\R^2;\R^2)\), \(\Div_xu_0=0\), and
\begin{equation*}
0<\rho_-\leq\rho_0\leq\rho_+<\infty,
\qquad
\nabla_x\rho_0\in H^{s-1}(\R^2).
\end{equation*}
Then there exists \(T>0\) such that \eqref{eq:euler} has a solution on \([0,T]\times\R^2\).
The triple \((\rho,u,\nabla_xp)\) is unique and satisfies
\begin{equation*}
\begin{gathered}
\rho_-\leq\rho(t,x)\leq\rho_+,\qquad
\rho^{\pm1}\in C_b([0,T]\times\R^2),\\
u\in C([0,T];H^s)\cap C^1([0,T];H^{s-1}),\\
\nabla_x\rho,\ \nabla_xp\in C([0,T];H^{s-1}).
\end{gathered}
\end{equation*}
\end{lemma}

This is the case \(p=r=2\) of Danchin~\cite[Theorem~1]{DanchinLP}
and Fanelli~\cite[Theorem~1.1]{Fanelli}, since \(B^\sigma_{2,2}=H^\sigma\).
The asserted time regularity of \(u\) follows from \eqref{eq:euler-material}
and the Sobolev product estimates for \(s>2\).

For initial data satisfying \eqref{eq:main-data}, persistence of higher regularity~\cite[Remark~1]{DanchinLP}
gives, for every integer \(m>s\), on the same interval \([0,T]\),
\[
u\in C([0,T];H^m),\qquad
\nabla_x\rho,\ \nabla_xp\in C([0,T];H^{m-1}).
\]

For \(s>2\), the Sobolev embedding \(H^s(\R^2)\hookrightarrow W^{1,\infty}(\R^2)\) gives
\[
\|\omega(t)\|_{L^\infty}\leq C_s\|u(t)\|_{H^s}.
\]
Thus, if a smooth finite-energy solution exists on \([0,T)\) with \(0<T<\infty\) and
\begin{equation}\label{eq:nonextension}
\limsup_{t\uparrow T}\|\omega(t)\|_{L^\infty}=\infty,
\end{equation}
it cannot be extended smoothly beyond \(T\).

Fix \(0<T<T_*\). To study \eqref{eq:vorticity} along particle trajectories,
let \(X(t,y)\) be the flow map with initial position \(y\in\R^2\), defined by
\begin{equation}\label{eq:flow-map}
\left\{\begin{aligned}
&X_t(t,y)=u(t,X(t,y)),\\
&X(0,y)=y.
\end{aligned}\right.
\end{equation}
Since \(u\in C([0,T];H^\infty)\), we have
\[
\int_0^T\|u(t)\|_{W^{1,\infty}}\dd t<\infty.
\]
Hence both the forward and backward flows exist. Smooth dependence on the initial position implies that \(X(t,\cdot)\) is a smooth diffeomorphism of \(\R^2\).

When differentiating along trajectories, we always \textbf{hold the initial position \(y\) fixed}. We write
\[
(h\circ X)(t,y)=h(t,X(t,y)),\qquad F=\nabla_yX,\qquad F_{ij}=\partial_{y_j}X_i,
\]
and denote the gradients of the velocity, pressure and reciprocal density along the flow by
\begin{equation}\label{eq:frame-fields}
\begin{aligned}
A(t,y)&=(\nabla_xu)(t,X(t,y)),\\
f(t,y)&=(\nabla_xp)(t,X(t,y)),\\
g(t,y)&=(\nabla_xa)(t,X(t,y)).
\end{aligned}
\end{equation}
Here \(I_2\) is the identity matrix of order two and \(F^{-T}=(F^{-1})^T\). For matrices, \(|\cdot|\) denotes the Euclidean operator norm.

\begin{lemma}[Basic identities for the flow map]\label{lem:flow-identities}
Let \((\rho,u,p)\) be a smooth finite-energy solution of \eqref{eq:euler}. Then
\begin{equation}\label{eq:Ft-matrix}
\begin{aligned}
&F_t=AF,\qquad A=F_tF^{-1},\\
&F(0,y)=I_2,\qquad \det F(t,y)=1.
\end{aligned}
\end{equation}
Along the flow map \(X\), we have
\begin{equation}\label{eq:material-identities}
\begin{aligned}
a(t,X(t,y))&=a_0(y),\\
X_{tt}(t,y)&=-a_0(y)f(t,y),\\
g(t,y)&=F(t,y)^{-T}\nabla_ya_0(y).
\end{aligned}
\end{equation}
Moreover,
\begin{equation}\label{eq:g-omega}
g_t=-A^Tg,\qquad \omega\circ X=A_{21}-A_{12}.
\end{equation}
\end{lemma}

\begin{proof}
Differentiating \eqref{eq:flow-map} with respect to \(y_j\) and applying the chain rule, we obtain
\begin{equation*}
\begin{aligned}
\partial_tF_{ij}(t,y)
&=\partial_{y_j}X_{i,t}(t,y)\\
&=\sum_{k=1}^2
(\partial_{x_k}u_i)(t,X(t,y))
\partial_{y_j}X_k(t,y)\\
&=\sum_{k=1}^2
(\partial_{x_k}u_i)(t,X(t,y))F_{kj}(t,y).
\end{aligned}
\end{equation*}
By \eqref{eq:frame-fields}, this reads
\[
F_t=AF,\qquad F(0,y)=\nabla_yX(0,y)=I_2.
\]
Since \(X(t,\cdot)\) is a diffeomorphism, \(F\) is invertible and \(A=F_tF^{-1}\).
By Jacobi's formula and incompressibility,
\[
\begin{aligned}
\partial_t\det F
&=(\det F)\operatorname{tr}(F^{-1}F_t)\\
&=(\det F)\operatorname{tr}(F_tF^{-1})\\
&=(\det F)(\Div_xu)\circ X=0.
\end{aligned}
\]
Thus \(\det F(t,y)=\det F(0,y)=1\). The identities
\[
F_t=AF,\qquad (F^{-1})_t=-F^{-1}F_t F^{-1}=-F^{-1}A,
\]
and Gronwall's inequality applied to each equation give
\[
\max\{\|F(t)\|_{L^\infty},\|F^{-1}(t)\|_{L^\infty}\}
\leq \exp\!\left(\int_0^t\|\nabla_xu(\tau)\|_{L^\infty}\dd\tau\right).
\]

For any smooth scalar function \(h\), \eqref{eq:flow-map} and the chain rule yield
\begin{equation}\label{eq:pullback-chain}
\begin{aligned}
\partial_t(h\circ X)
&=(\partial_t h)\circ X+((\nabla_x h)\circ X)\cdot X_t\\
&=(\partial_t h+u\cdot\nabla_xh)\circ X=(D_th)\circ X,\\
\nabla_y(h\circ X)&=F^T((\nabla_x h)\circ X).
\end{aligned}
\end{equation}
Taking \(h=a\) and using \eqref{eq:euler-material}, we find
\[
\frac{\mathrm d}{\mathrm dt}a(t,X(t,y))=(D_ta)(t,X(t,y))=0.
\]
Since \(X(0,y)=y\), it follows that \(a(t,X(t,y))=a_0(y)\).

Differentiating \(X_t=u\circ X\) in time and using \eqref{eq:euler-material} and \eqref{eq:frame-fields}, we obtain
\[
\begin{aligned}
X_{tt}(t,y)
&=(D_tu)(t,X(t,y))\\
&=-a(t,X(t,y))(\nabla_xp)(t,X(t,y))\\
&=-a_0(y)f(t,y).
\end{aligned}
\]
Taking the gradient of \(a(t,X(t,y))=a_0(y)\) with respect to \(y\) and using \eqref{eq:pullback-chain} and \eqref{eq:frame-fields}, we have
\[
\nabla_ya_0(y)=F(t,y)^T(\nabla_xa)(t,X(t,y))=F(t,y)^Tg(t,y).
\]
Multiplying on the left by \(F(t,y)^{-T}\) gives
\[
g(t,y)=F(t,y)^{-T}\nabla_ya_0(y).
\]
This proves \eqref{eq:material-identities}.

Finally, transposing \((F^{-1})_t=-F^{-1}A\) gives
\begin{equation}\label{eq:inverse-transpose}
\partial_t F^{-T}=-A^TF^{-T}.
\end{equation}
By \eqref{eq:material-identities}, \eqref{eq:inverse-transpose} and \eqref{eq:frame-fields},
\[
\begin{aligned}
g_t&=-A^TF^{-T}\nabla_ya_0=-A^Tg,\\
\omega\circ X&=(\partial_1u_2-\partial_2u_1)\circ X=A_{21}-A_{12}.
\end{aligned}
\]
\end{proof}

In particular, \(\rho\circ X=\rho_0\). Since \(X(t,\cdot)\) is onto,
\(\rho_-\leq\rho(t,x)\leq\rho_+\).

\begin{lemma}[Vorticity production]\label{lem:vorticity-production}
Along the flow map \(X\),
\begin{equation}\label{eq:vorticity-production}
\partial_t(\omega\circ X)=\det(f,g),
\end{equation}
and hence
\begin{equation}\label{eq:vorticity-integral}
\omega(t,X(t,y))=\omega_0(y)+\int_0^t\det(f(\tau,y),g(\tau,y))\dd\tau.
\end{equation}
\end{lemma}

\begin{proof}
By \eqref{eq:vorticity}, \eqref{eq:frame-fields} and \eqref{eq:pullback-chain},
\[
\partial_t(\omega\circ X)=(D_t\omega)\circ X
=-\det(g,f)=\det(f,g).
\]
Integrating in time and using \(X(0,y)=y\) gives \eqref{eq:vorticity-integral}.
\end{proof}

\subsection{The pressure equation and the energy identity}\label{subsec:pressure-lagrangian}

We first determine the standard pressure from an area-preserving flow map and the initial density, without assuming the momentum equation.
Let \(X\) be smooth, with \(X(t,\cdot)\) a diffeomorphism of \(\R^2\), and suppose that
\[
X(0,y)=y,\qquad F=\nabla_yX,\qquad \det F(t,y)=1.
\]
For every \(t\in[0,T]\), assume \(F,F^{-1}\in L^\infty\) and \(X_t\in H^1\cap L^\infty\).
By \eqref{eq:pressure-closed}, the pressure equation depends only on \(u,a\). Set
\[
u(t,X(t,y))=X_t(t,y),\qquad a(t,X(t,y))=a_0(y),
\]
where \(\rho_+^{-1}\leq a_0\leq\rho_-^{-1}\).
With the notation of \eqref{eq:frame-fields}, differentiating \(u\circ X=X_t\) with respect to \(y\) gives \(F_t=AF\). Thus
\[
(\Div_xu)\circ X=\operatorname{tr}(F_tF^{-1})=\partial_t\log\det F=0.
\]

Define the Lagrangian pressure \(\pi_X\) and the coefficient matrix \(C_X\) by
\begin{equation}\label{eq:C-pressure}
\pi_X=p\circ X,\qquad C_X=a_0F^{-1}F^{-T}.
\end{equation}
By the chain rule and \eqref{eq:frame-fields},
\begin{equation}\label{eq:f-Q-gradient}
\begin{aligned}
\nabla_y\pi_X(t,y)&=F(t,y)^T(\nabla_xp)(t,X(t,y))=F(t,y)^Tf(t,y),\\
f(t,y)&=F(t,y)^{-T}\nabla_y\pi_X(t,y).
\end{aligned}
\end{equation}
We use \(G\) for the closed subspace of gradients defined in \eqref{eq:gradient-space} in either spatial variable.

\begin{lemma}[The Lagrangian pressure equation]\label{lem:pressure-lagrangian}
The standard pressure condition is equivalent to \(\nabla_y\pi_X\in G\) together with
\begin{equation}\label{eq:C-pressure-trace}
\begin{aligned}
\Div_y(C_X\nabla_y\pi_X)&=-\operatorname{tr}(A^2)=2\det(\nabla_yX_t)\\
&=2\Div_y\!\left(X_{1,t}\partial_{y_2}X_{2,t},
-X_{1,t}\partial_{y_1}X_{2,t}\right).
\end{aligned}
\end{equation}
This equation uniquely determines \(\nabla_y\pi_X\) in \(G\), and
\begin{equation}\label{eq:pressure-label-bound}
\frac{\|\nabla_y\pi_X\|_{L^2}}{\rho_+\|F\|_{L^\infty}^2}
\leq 2\|X_{1,t}\|_{L^\infty}\|\nabla_yX_{2,t}\|_{L^2}.
\end{equation}
\end{lemma}

\begin{proof}
We first transform the divergence. Since \(\det F=1\) and mixed derivatives commute,
\begin{equation}\label{eq:cofactor}
F^{-1}=
\begin{pmatrix}
\partial_{y_2}X_2&-\partial_{y_2}X_1\\
-\partial_{y_1}X_2&\partial_{y_1}X_1
\end{pmatrix},
\qquad \sum_{j=1}^2\partial_{y_j}(F^{-1})_{ji}=0,\quad i=1,2.
\end{equation}
Hence, for any smooth vector field \(Z\),
\begin{equation}\label{eq:Piola}
\begin{aligned}
\Div_y(F^{-1}(Z\circ X))
&=\sum_{i,j,k=1}^2(F^{-1})_{ji}
((\partial_{x_k}Z_i)\circ X)F_{kj}\\
&=(\Div_x Z)\circ X.
\end{aligned}
\end{equation}
This identity also holds for locally integrable \(Z\). Indeed, take \(\varphi\in C_c^\infty(\R^2)\) and set
\(\psi=\varphi\circ X\). Since \(F^{-T}\nabla_y\psi=(\nabla_x\varphi)\circ X\), we have
\[
\begin{aligned}
\int_{\R^2} F^{-1}(Z\circ X)\cdot\nabla_y\psi\dd y
&=\int_{\R^2}(Z\circ X)\cdot F^{-T}\nabla_y\psi\dd y\\
&=\int_{\R^2}(Z\circ X)\cdot((\nabla_x\varphi)\circ X)\dd y\\
&=\int_{\R^2}Z\cdot\nabla_x\varphi\dd x.
\end{aligned}
\]
Here the last equality follows from \(\det F=1\). This proves \eqref{eq:Piola} in the sense of distributions.

Now take \(Z=a\nabla_xp\). By \eqref{eq:C-pressure} and \eqref{eq:f-Q-gradient},
\[
F^{-1}(Z\circ X)=F^{-1}a_0f=a_0F^{-1}F^{-T}\nabla_y\pi_X=C_X\nabla_y\pi_X.
\]
Applying \eqref{eq:Piola} to \eqref{eq:pressure-div} yields
\begin{equation}\label{eq:pressure-piola}
\begin{aligned}
\Div_y(C_X\nabla_y\pi_X)
&=\bigl[\Div_x(a\nabla_xp)\bigr]\circ X\\
&=-\bigl[\Div_x((u\cdot\nabla_x)u)\bigr]\circ X.
\end{aligned}
\end{equation}

Using \(\Div_xu=0\), we compute the right-hand side componentwise:
\begin{equation*}
\begin{aligned}
\operatorname{div}_x\bigl((u\cdot\nabla_x)u\bigr)
&=
\sum_{i=1}^2
\partial_i
\left(
\sum_{j=1}^2u_j\partial_ju_i
\right)\\
&=
\sum_{i,j=1}^2
(\partial_iu_j)(\partial_ju_i)
+u\cdot\nabla_x(\operatorname{div}_xu)\\
&=
\operatorname{tr}\bigl((\nabla_xu)^2\bigr).
\end{aligned}
\end{equation*}

Since \(A=(\nabla_xu)\circ X\), we have
\[
\Div_y(C_X\nabla_y\pi_X)=-\operatorname{tr}(A^2),\qquad \operatorname{tr}A=0.
\]
Taking the trace of the Cayley--Hamilton identity for the two-by-two matrix \(A\),
\[
A^2-(\operatorname{tr}A)A+(\det A)I_2=0
\]
and using \(F_t=AF\) and \(\det F=1\), we obtain
\[
-\operatorname{tr}(A^2)=2\det A=2\det F_t=2\det(\nabla_yX_t).
\]
Combining this with
\[
\begin{aligned}
\det(\nabla_yX_t)
&=\partial_{y_1}X_{1,t}\,\partial_{y_2}X_{2,t}
-\partial_{y_2}X_{1,t}\,\partial_{y_1}X_{2,t}\\
&=\partial_{y_1}(X_{1,t}\partial_{y_2}X_{2,t})
-\partial_{y_2}(X_{1,t}\partial_{y_1}X_{2,t}),
\end{aligned}
\]
gives \eqref{eq:C-pressure-trace}.

We next verify the gradient condition. Suppose \(\nabla_x\varphi_k\to\nabla_xp\) in \(L^2\), where
\(\varphi_k\in C_c^\infty(\R^2)\). Then \(\varphi_k\circ X\in C_c^\infty(\R^2)\) and
\[
\|\nabla_y(\varphi_k\circ X)-\nabla_y\pi_X\|_{L^2}
\leq\|F\|_{L^\infty}\|\nabla_x\varphi_k-\nabla_xp\|_{L^2}\longrightarrow0.
\]
Conversely, if \(\psi_k\in C_c^\infty(\R^2)\) and \(\nabla_y\psi_k\to\nabla_y\pi_X\) in \(L^2\), then
\(\psi_k\circ X^{-1}\in C_c^\infty(\R^2)\). By \eqref{eq:f-Q-gradient} and \(\det F=1\),
\[
\begin{aligned}
\|\nabla_x(\psi_k\circ X^{-1})-\nabla_xp\|_{L^2}
&=\|F^{-T}(\nabla_y\psi_k-\nabla_y\pi_X)\|_{L^2}\\
&\leq\|F^{-1}\|_{L^\infty}\|\nabla_y\psi_k-\nabla_y\pi_X\|_{L^2}\longrightarrow0.
\end{aligned}
\]
Thus \(\nabla_xp\in G\) if and only if \(\nabla_y\pi_X\in G\). The change of variables gives a bijection between the test functions, so the two weak formulations are equivalent.

Finally, the weak formulation of \eqref{eq:C-pressure-trace} reads, for every \(Z\in G\),
\[
\int_{\R^2} C_X\nabla_y\pi_X\cdot Z\dd y
=2\int_{\R^2} X_{1,t}
(\partial_{y_2}X_{2,t},-\partial_{y_1}X_{2,t})\cdot Z\dd y.
\]
The right-hand side is a bounded linear functional on \(G\), and for every \(\xi\in\R^2\),
\[
\frac{|\xi|^2}{\rho_+\|F\|_{L^\infty}^2}
\leq \xi^TC_X\xi=a_0|F^{-T}\xi|^2
\leq \frac{\|F^{-1}\|_{L^\infty}^2}{\rho_-}|\xi|^2.
\]
By the Lax--Milgram theorem, there is a unique solution in \(G\). By \eqref{eq:gradient-space}, its distributional curl vanishes.
By the distributional Poincar\'e lemma, the solution is of the form \(\nabla_y\pi_X\) for some \(\pi_X\in H^1_{\mathrm{loc}}(\R^2)\).

Taking \(Z=\nabla_y\pi_X\) in the weak formulation yields
\[
\begin{aligned}
\frac{\|\nabla_y \pi_X\|_{L^2}^2}{\rho_+\|F\|_{L^\infty}^2}
&\leq \int_{\R^2}C_X\nabla_y \pi_X\cdot\nabla_y \pi_X\dd y\\
&\leq 2\|X_{1,t}\|_{L^\infty}\|\nabla_y X_{2,t}\|_{L^2}\|\nabla_y \pi_X\|_{L^2}.
\end{aligned}
\]
This proves \eqref{eq:pressure-label-bound}.
\end{proof}

\begin{lemma}[Uniqueness and an estimate for the standard pressure gradient]\label{lem:pressure-bound}
If \(u\in H^1\cap L^\infty\) and \(0<\rho_-\leq\rho\leq\rho_+\), then \((\rho,u)\) uniquely determines the standard pressure gradient, which satisfies
\begin{equation}\label{eq:pressure-bound}
\|\nabla_xp\|_{L^2}\leq\rho_+\|(u\cdot\nabla_x)u\|_{L^2}
\leq\rho_+\|u\|_{L^\infty}\|\nabla_xu\|_{L^2}.
\end{equation}
\end{lemma}

\begin{proof}
By \eqref{eq:gradient-space}, \eqref{eq:pressure-closed} and density, for every \(Z\in G\),
\begin{equation}\label{eq:pressure-weak-G}
\int_{\R^2}a\nabla_xp\cdot Z\dd x
=-\int_{\R^2}(u\cdot\nabla_x)u\cdot Z\dd x.
\end{equation}
Taking \(Z=\nabla_xp\) gives
\[
\rho_+^{-1}\|\nabla_xp\|_{L^2}^2
\leq\int_{\R^2}a|\nabla_xp|^2\dd x
\leq\|(u\cdot\nabla_x)u\|_{L^2}\|\nabla_xp\|_{L^2}.
\]
This yields \eqref{eq:pressure-bound}.

If \(p_1,p_2\) correspond to the same pair \((\rho,u)\), subtracting the two identities \eqref{eq:pressure-weak-G} and taking \(Z=\nabla_xp_1-\nabla_xp_2\in G\) gives
\[
\rho_+^{-1}\|\nabla_xp_1-\nabla_xp_2\|_{L^2}^2
\leq\int_{\R^2}a|\nabla_xp_1-\nabla_xp_2|^2\dd x=0.
\]
Hence \(\nabla_xp_1=\nabla_xp_2\).
\end{proof}

If the momentum equation \(X_{tt}=-a_0 f\) also holds, the orthogonality of the pressure gradient to the divergence-free velocity gives conservation of kinetic energy.

\begin{lemma}[Energy identity]\label{lem:energy}
Every smooth finite-energy solution satisfies the following identity throughout its interval of existence:
\begin{equation}\label{eq:energy-pullback}
E(t)=\frac12\int_{\R^2}\rho_0(y)|X_t(t,y)|^2\dd y=E(0).
\end{equation}
\end{lemma}

\begin{proof}
By \eqref{eq:Ft-matrix}, \eqref{eq:material-identities} and the change of variables \(x=X(t,y)\),
\begin{equation*}
\begin{aligned}
E(t)
&=
\frac12\int_{\R^2}\rho(t,x)|u(t,x)|^2\dd x\\
&=
\frac12\int_{\R^2}
a(t,X(t,y))^{-1}
|u(t,X(t,y))|^2\dd y\\
&=
\frac12\int_{\R^2}
a_0(y)^{-1}|X_t(t,y)|^2\dd y.
\end{aligned}
\end{equation*}

To justify differentiation in time, first note that \eqref{eq:flow-map} and \eqref{eq:material-identities} give
\[
\begin{aligned}
\|X_t(t)\|_{L^2}&=\|u(t)\|_{L^2},\\
\|X_{tt}(t)\|_{L^2}&=\|a_0 f(t)\|_{L^2}\leq \rho_-^{-1}\|\nabla_xp(t)\|_{L^2}.
\end{aligned}
\]
By \eqref{eq:pressure-bound} and \(u\in C([0,T];H^s)\) with \(s>2\), the right-hand sides are uniformly bounded on \([0,T]\). Hence
\[
X_t(t)-X_t(t_1)=\int_{t_1}^t X_{tt}(\tau)\dd\tau
\quad\text{in }L^2(\R^2),\qquad 0\leq t_1\leq t\leq T.
\]
Thus \(X_t\in W^{1,\infty}(0,T;L^2)\). Since \(\rho_0\in L^\infty\), the energy \(E\) is absolutely continuous.
For almost every \(t\in(0,T)\), we use \(\rho_0a_0=1\) and \eqref{eq:material-identities} to obtain
\[
\begin{aligned}
E'(t)
&=\int_{\R^2}\rho_0(y)X_t(t,y)\cdot X_{tt}(t,y)\dd y\\
&=-\int_{\R^2}X_t(t,y)\cdot f(t,y)\dd y\\
&=-\int_{\R^2}u(t,x)\cdot\nabla_xp(t,x)\dd x.
\end{aligned}
\]
For any \(\varphi\in C_c^\infty(\R^2)\), integration by parts and \(\Div_xu=0\) give
\[
\int_{\R^2}u\cdot\nabla_x\varphi\dd x
=-\int_{\R^2}(\Div_xu)\varphi\dd x=0.
\]
By \eqref{eq:gradient-space} and density, for every \(Z\in G\) we have
\(\int_{\R^2}u\cdot Z\dd x=0\). In particular, by Definition~\ref{def:standard-pressure},
\[
\nabla_xp\in G,\qquad \int_{\R^2}u\cdot\nabla_xp\dd x=0.
\]
Thus \(E'(t)=0\) almost everywhere. Absolute continuity gives \(E(t)=E(0)\).
\end{proof}

\subsection{Basic identities for the constrained action}\label{subsec:action}

Let \(J(x_1,x_2)=(-x_2,x_1)\). Fix the initial position \(y\). If \(\nabla_ya_0(y)\ne0\), take
\[
e=\frac{\nabla_ya_0(y)}{|\nabla_ya_0(y)|},
\]
and otherwise choose any fixed unit vector \(e\).

Set
\begin{equation}\label{eq:action-frame}
\ell=|FJe|,\qquad n=\frac{F^{-T}e}{\ell},\qquad w=\ell^{-2}.
\end{equation}
For \(0\leq t_1<t_2\leq T\) and \(v\in H_0^1(t_1,t_2)\), define the potential \(D\) and the constrained action \(\mathcal I_X\) by
\begin{equation}\label{eq:action-definition}
\begin{aligned}
D&=f\cdot g+2(\omega\circ X)\,n\cdot AJn,\\
\mathcal I_X(v)&=\int_{t_1}^{t_2}w\bigl(|v_t|^2+D|v|^2\bigr)\dd t.
\end{aligned}
\end{equation}

\begin{lemma}[Basic identities for the constrained action]\label{lem:action-basic}
For every fixed initial position \(y\),
\begin{equation}\label{eq:action-columns}
\begin{gathered}
\ell=|F^{-T}e|>0,\qquad |n|=1,\qquad FJe=\ell Jn,\\
g=|\nabla_ya_0|\ell n.
\end{gathered}
\end{equation}
The pressure term in the action and the vorticity production term are given, respectively, by
\begin{equation}\label{eq:action-pressure}
\begin{aligned}
w(f\cdot g)&=\frac{|\nabla_ya_0|}{\ell}\,f\cdot n,\\
\det(f,g)&=-|\nabla_ya_0|\ell\,f\cdot Jn.
\end{aligned}
\end{equation}
\end{lemma}

\begin{proof}
Since \(\det F=1\),
\[
F^{-T}=\begin{pmatrix}F_{22}&-F_{21}\\-F_{12}&F_{11}\end{pmatrix},
\qquad FJ=\begin{pmatrix}F_{12}&-F_{11}\\F_{22}&-F_{21}\end{pmatrix}=JF^{-T}.
\]
As \(J\) is orthogonal,
\[
\ell=|FJe|=|JF^{-T}e|=|F^{-T}e|>0.
\]
By \eqref{eq:action-frame}, \(|n|=1\) and \(FJe=\ell Jn\).
The identity \(\nabla_ya_0=|\nabla_ya_0|e\) also holds when \(\nabla_ya_0=0\). Thus \eqref{eq:material-identities} gives
\[
g=F^{-T}\nabla_ya_0=|\nabla_ya_0|F^{-T}e=|\nabla_ya_0|\ell n.
\]
Using \(w=\ell^{-2}\) and \(\det(f,g)=-f\cdot Jg\), we obtain
\[
\begin{aligned}
w(f\cdot g)&=\ell^{-2}|\nabla_ya_0|\ell\,f\cdot n
=\frac{|\nabla_ya_0|}{\ell}\,f\cdot n,\\
\det(f,g)&=-f\cdot J\bigl(|\nabla_ya_0|\ell n\bigr)
=-|\nabla_ya_0|\ell\,f\cdot Jn.
\end{aligned}
\]
\end{proof}

When \(\nabla_ya_0(y)\ne0\), \eqref{eq:vorticity-production} and \eqref{eq:action-pressure} show that the normal component \(f\cdot n\) of the pressure gradient determines the term \(w(f\cdot g)\) in the action, whereas the tangential component \(f\cdot Jn\) determines the rate of vorticity production.

\section{An annular steady solution and initial estimates}\label{sec:annular}
\subsection{Construction of an annular steady solution}\label{subsec:annular}

By \eqref{eq:vorticity-production} and \eqref{eq:action-definition}, the vorticity production term and the potential in the constrained action are given, respectively, by
\[
\partial_t(\omega\circ X)=\det(f,g),
\qquad
D=f\cdot g+2(\omega\circ X)n\cdot AJn.
\]
To make \(f\cdot g\) large near the unit circle while keeping the velocity gradient uniformly bounded, we choose a radial density and a tangential velocity.
Write \(s=|x|^2\). Let \(b_a,\Omega\in C^\infty(\R)\) with \(b_a>0\), and set
\begin{equation}\label{eq:radial-swirl}
a(x)=b_a(s),\qquad \rho(x)=\frac{1}{b_a(s)},\qquad u(x)=\Omega(s)Jx.
\end{equation}

For \(v,w,z\in\R^2\), we use the convention \((v\otimes w)z=(w\cdot z)v\).

\begin{lemma}[Radial density and tangential velocity]\label{lem:radial-swirl}
Suppose that \(b_a-1,\Omega\in C_c^\infty(\R)\) and \(b_a>0\). Define
\begin{equation}\label{eq:radial-pressure}
p(x)=\frac12\int_5^{|x|^2}\frac{\Omega(\tau)^2}{b_a(\tau)}\dd\tau.
\end{equation}
Then \eqref{eq:radial-swirl} and \eqref{eq:radial-pressure} define a smooth steady solution \((\rho,u,p)\) of \eqref{eq:euler} with finite energy, and
\begin{equation}\label{eq:radial-gradients}
\nabla_xp=\frac{\Omega(s)^2}{b_a(s)}x,\qquad \nabla_xa=2b_a'(s)x.
\end{equation}
Moreover,
\begin{equation}\label{eq:swirl-gradient}
\nabla_xu=\Omega(s)J+2\Omega'(s)Jx\otimes x,
\end{equation}
\begin{equation}\label{eq:swirl-curl}
\omega=2\Omega(s)+2s\Omega'(s).
\end{equation}
\end{lemma}

\begin{proof}
Since \(s=|x|^2\), we have \(\nabla_xs=2x\). Also, \(x\cdot Jx=0\). Thus
\[
\begin{aligned}
\Div_xu&=\nabla_x\Omega(s)\cdot Jx+\Omega(s)\Div_x(Jx)\\
&=2\Omega'(s)x\cdot Jx=0.
\end{aligned}
\]
On the other hand, \(\nabla_xa=2b_a'(s)x\), so
\[
(u\cdot\nabla_x)a=2b_a'(s)\Omega(s)Jx\cdot x=0.
\]
Since \(a\) is independent of time, this gives \(D_ta=0\).

To compute the convective term, we use
\[
(u\cdot\nabla_x)\Omega(s)=2\Omega'(s)u\cdot x=0
\]
and \(J^2=-I_2\) to obtain
\begin{equation}\label{eq:swirl-advection}
\begin{aligned}
(u\cdot\nabla_x)u
&=\bigl((u\cdot\nabla_x)\Omega(s)\bigr)Jx+\Omega(s)Ju\\
&=\Omega(s)^2J^2x=-\Omega(s)^2x.
\end{aligned}
\end{equation}
By \eqref{eq:radial-pressure} and the fundamental theorem of calculus,
\[
\nabla_xp=\frac12\frac{\Omega(s)^2}{b_a(s)}\nabla_xs
=\frac{\Omega(s)^2}{b_a(s)}x.
\]
Combining this with \eqref{eq:swirl-advection} gives
\[
(u\cdot\nabla_x)u+a\nabla_xp=-\Omega(s)^2x+\Omega(s)^2x=0.
\]
Thus \((\rho,u,p)\) satisfies \eqref{eq:euler-material}.

Since \(\Omega\) is compactly supported, \(p\) is constant outside a sufficiently large ball. Hence there is a constant \(c\) such that
\[
p-c\in C_c^\infty(\R^2),\qquad \nabla_xp\in G.
\]
Taking the divergence of the momentum equation gives \eqref{eq:pressure-div}, so \(p\) is the standard pressure in the sense of Definition~\ref{def:standard-pressure}.

Since \(b_a-1,\Omega\in C_c^\infty(\R)\) and \(b_a>0\), we have
\[
\rho-1\in C_c^\infty(\R^2),\qquad u\in C_c^\infty(\R^2;\R^2),
\]
and the density is uniformly bounded above and bounded away from zero. Hence
\[
E(t)=\frac12\int_{\R^2}\rho(x)|u(x)|^2\dd x=E(0)<\infty.
\]

Finally, \(u_i=\Omega(s)(Jx)_i\) gives
\[
\partial_{x_j}u_i=\Omega(s)J_{ij}+2\Omega'(s)(Jx)_ix_j.
\]
In matrix form, this is \eqref{eq:swirl-gradient}. In particular,
\[
\begin{aligned}
\omega&=\partial_1u_2-\partial_2u_1\\
&=\Omega(s)+2x_1^2\Omega'(s)+\Omega(s)+2x_2^2\Omega'(s)\\
&=2\Omega(s)+2s\Omega'(s).
\end{aligned}
\]
\end{proof}

We now specify \(b_a\) and \(\Omega\). Let
\[
\varphi(r)=
\begin{cases}
\displaystyle\exp\left(-\frac{2}{1-r^2}\right),& |r|<1,\\[2mm]
0,& |r|\geq1,
\end{cases}
\]
and define
\begin{equation}\label{eq:ann-transition}
\eta(r)=\frac{\displaystyle\int_{-1}^r\varphi(\tau)\dd\tau}
{\displaystyle\int_{-1}^1\varphi(\tau)\dd\tau}.
\end{equation}
Then \(0\leq\eta\leq1\) and
\[
\eta(r)=\begin{cases}0,&r\leq-1,\\1,&r\geq1.\end{cases}
\]
Define the cutoff and its primitive by
\begin{equation}\label{eq:ann-cutoff}
\chi(r)=\eta(4r+3)\eta(3-4r),\qquad
\Phi(r)=\int_0^r\chi(\tau)\dd\tau.
\end{equation}
By \eqref{eq:ann-transition}, we have \(0\leq\chi\leq1\) and
\begin{equation}\label{eq:ann-plateau}
\chi(r)=
\begin{cases}
1,&|r|\leq\dfrac12,\\[1mm]
0,&|r|\geq1.
\end{cases}
\end{equation}
Consequently,
\begin{equation}\label{eq:ann-primitive}
|\Phi(r)|\leq1,\qquad
\Phi(r)=r\quad\text{for } |r|\leq\frac12.
\end{equation}

Fix \(L\geq8\) and set
\begin{equation}\label{eq:ann-speed}
\Omega(s)=\chi\bigl(8(s-1)\bigr),
\end{equation}
\begin{equation}\label{eq:ann-inverse}
b_L(s)=1+\frac14\chi\bigl(2(s-1)\bigr)\Phi\bigl(4L(s-1)\bigr).
\end{equation}

\begin{proposition}[Annular steady solution]\label{prop:annular}
Let \(\Omega,b_L\) be given by \eqref{eq:ann-speed} and \eqref{eq:ann-inverse}, respectively. Set
\begin{equation}\label{eq:ann-solution}
\begin{aligned}
a(x)&=b_L(|x|^2),\qquad \rho(x)=\frac1{b_L(|x|^2)},\\
u(x)&=\Omega(|x|^2)Jx,\\
p(x)&=\frac12\int_5^{|x|^2}\frac{\Omega(\tau)^2}{b_L(\tau)}\dd\tau.
\end{aligned}
\end{equation}
Then \((\rho,u,p)\) is a smooth steady solution of \eqref{eq:euler} with finite energy and satisfies
\begin{equation}\label{eq:ann-bounds}
\frac34\leq a(x)\leq\frac54,\qquad
\frac45\leq\rho(x)\leq\frac43.
\end{equation}
Moreover,
\begin{equation}\label{eq:ann-support}
\begin{aligned}
\operatorname{supp}(a-1)
&\subset\left\{x:\bigl||x|^2-1\bigr|\leq\frac12\right\},\\
\operatorname{supp}u
&\subset\left\{x:\bigl||x|^2-1\bigr|\leq\frac18\right\}.
\end{aligned}
\end{equation}
The following estimates hold uniformly in \(L\), with a constant \(C>0\):
\begin{equation}\label{eq:ann-uniform}
\|u\|_{W^{1,\infty}}+\|\nabla_xp\|_{L^\infty}\leq C,
\end{equation}
\begin{equation}\label{eq:ann-slope-bound}
-C\leq b_L'(s)\leq L+C.
\end{equation}
In particular, for \(|s-1|\leq 1/(8L)\) we have
\begin{equation}\label{eq:ann-speed-crest}
\Omega(s)=1,\qquad\Omega'(s)=0,
\end{equation}
\begin{equation}\label{eq:ann-slope-crest}
b_L(s)=1+L(s-1),\qquad b_L'(s)=L.
\end{equation}
\end{proposition}

\begin{proof}
By \eqref{eq:ann-plateau}, \eqref{eq:ann-primitive}, and \eqref{eq:ann-inverse},
\[
|b_L(s)-1|\leq\frac14|\chi(2(s-1))|\,|\Phi(4L(s-1))|\leq\frac14.
\]
Thus \(3/4\leq b_L(s)\leq5/4\), and taking reciprocals gives \eqref{eq:ann-bounds}.

By \eqref{eq:ann-plateau}, \eqref{eq:ann-speed}, and \eqref{eq:ann-inverse},
\[
\begin{aligned}
|s-1|\geq\tfrac12&\ \Longrightarrow\ \chi(2(s-1))=0
                  \ \Longrightarrow\ b_L(s)-1=0,\\
|s-1|\geq\tfrac18&\ \Longrightarrow\ \chi(8(s-1))=0
                  \ \Longrightarrow\ \Omega(s)=0.
\end{aligned}
\]
Taking \(s=|x|^2\) in \eqref{eq:ann-solution} gives the support bounds \eqref{eq:ann-support}.

To verify smoothness, write
\[
q(r)=\begin{cases}e^{-1/r},&r>0,\\0,&r\leq0.\end{cases}
\qquad
\varphi(r)=q(1+r)q(1-r).
\]
For \(r>0\), set \(\tau=1/r\). Since \(\mathrm d/\mathrm dr=-\tau^2\mathrm d/\mathrm d\tau\), for each \(j\geq0\) there is a polynomial \(P_j\) such that
\[
q^{(j)}(r)=P_j(\tau)e^{-\tau},\qquad
\lim_{r\downarrow0}\frac{q^{(j)}(r)}r
=\lim_{\tau\to\infty}\tau P_j(\tau)e^{-\tau}=0.
\]
Applying the definition of the derivative inductively gives \(q^{(j)}(0)=0\), so \(q,\varphi\in C^\infty(\R)\). By \eqref{eq:ann-transition}, \eqref{eq:ann-cutoff}, and the support bounds above,
\[
\eta,\chi,\Phi\in C^\infty(\R),\qquad b_L-1,\Omega\in C_c^\infty(\R).
\]
In view of \eqref{eq:ann-bounds}, Lemma~\ref{lem:radial-swirl} with \(b_a=b_L\) shows that \eqref{eq:ann-solution} defines a smooth steady solution with finite energy.

We next prove \eqref{eq:ann-uniform}. By \eqref{eq:ann-speed},
\[
|\Omega(s)|\leq1,\qquad |\Omega'(s)|\leq8\|\chi'\|_{L^\infty}.
\]
On the supports of both \(\Omega\) and \(\Omega'\) we have \(\frac78\leq s\leq\frac98\).
Combining this with \eqref{eq:radial-gradients}, \eqref{eq:swirl-gradient}, and \eqref{eq:ann-bounds} gives
\[
\begin{aligned}
|u(x)|&\leq|\Omega(s)|\,|x|\leq C,\\
|\nabla_xu(x)|&\leq|\Omega(s)|+2s|\Omega'(s)|\leq C,\\
|\nabla_xp(x)|&\leq\frac43\Omega(s)^2|x|\leq C.
\end{aligned}
\]
This proves \eqref{eq:ann-uniform}.

Differentiating \eqref{eq:ann-inverse} with respect to \(s\) and using \(\Phi'=\chi\), we obtain
\begin{equation}\label{eq:ann-slope}
\begin{aligned}
b_L'(s)
={}&\frac12\chi'\bigl(2(s-1)\bigr)\Phi\bigl(4L(s-1)\bigr)\\
&+L\chi\bigl(2(s-1)\bigr)\chi\bigl(4L(s-1)\bigr).
\end{aligned}
\end{equation}
Since
\[
\left|\frac12\chi'\bigl(2(s-1)\bigr)\Phi\bigl(4L(s-1)\bigr)\right|
\leq\frac12\|\chi'\|_{L^\infty},
\]
and
\[
0\leq L\chi\bigl(2(s-1)\bigr)\chi\bigl(4L(s-1)\bigr)\leq L,
\]
we obtain \eqref{eq:ann-slope-bound}.

Finally, if \(|s-1|\leq1/(8L)\), then \(L\geq8\) gives
\[
|8(s-1)|\leq\frac1L<\frac12,\qquad
|2(s-1)|\leq\frac1{4L}<\frac12,\qquad
|4L(s-1)|\leq\frac12.
\]
Hence, by \eqref{eq:ann-plateau} and \eqref{eq:ann-primitive},
\[
\Omega(s)=1,\qquad \Omega'(s)=0,
\]
and
\[
b_L(s)=1+\frac14\Phi(4L(s-1))=1+L(s-1).
\]
Now \eqref{eq:ann-slope} gives \(b_L'(s)=L\).
\end{proof}

\subsection{The flow map and exact identities along trajectories}\label{subsec:annular-flow}

Consider the annular steady solution of Proposition~\ref{prop:annular}. By \eqref{eq:flow-map} and \eqref{eq:ann-solution}, its flow map satisfies
\begin{equation}\label{eq:ann-flow-ode}
\left\{\begin{aligned}
&X_t(t,y)=\Omega(|X(t,y)|^2)JX(t,y),\\
&X(0,y)=y.
\end{aligned}\right.
\end{equation}
Denote the rotation matrix by
\begin{equation}\label{eq:ann-rotation}
R_\theta=
\begin{pmatrix}
\cos\theta&-\sin\theta\\
\sin\theta&\cos\theta
\end{pmatrix}.
\end{equation}
Then
\[
\partial_\theta R_\theta=JR_\theta=R_\theta J,\qquad R_\theta^{-1}=R_{-\theta}.
\]
In what follows, fix the initial position \(y\) and write \(s=|y|^2\).

\begin{lemma}[Flow map and deformation gradient]\label{lem:ann-flow}
The solution of \eqref{eq:ann-flow-ode} is
\begin{equation}\label{eq:ann-flow}
X(t,y)=R_{t\Omega(s)}y.
\end{equation}
The corresponding deformation gradient and its inverse transpose satisfy
\begin{equation}\label{eq:ann-frame}
F(t,y)=R_{t\Omega(s)}\bigl(I_2+2t\Omega'(s)Jy\otimes y\bigr),
\end{equation}
\begin{equation}\label{eq:ann-cotangent}
F(t,y)^{-T}=R_{t\Omega(s)}\bigl(I_2-2t\Omega'(s)y\otimes Jy\bigr).
\end{equation}
Moreover, the following bound holds uniformly in \(L\), with a constant \(C>0\) valid for all \(t\geq0\):
\begin{equation}\label{eq:ann-frame-bound}
\max\bigl\{\|F(t)\|_{L^\infty},\|F(t)^{-1}\|_{L^\infty}\bigr\}\leq1+Ct.
\end{equation}
\end{lemma}

\begin{proof}
By \eqref{eq:ann-flow-ode},
\[
\begin{aligned}
\frac{\mathrm d}{\mathrm dt}|X(t,y)|^2
&=2X(t,y)\cdot X_t(t,y)\\
&=2\Omega(|X(t,y)|^2)X(t,y)\cdot JX(t,y)=0.
\end{aligned}
\]
Hence
\begin{equation}\label{eq:ann-radius}
|X(t,y)|^2=|X(0,y)|^2=|y|^2=s.
\end{equation}
Substituting \eqref{eq:ann-radius} into \eqref{eq:ann-flow-ode} gives
\[
X_t=\Omega(s)JX,\qquad X(0,y)=y.
\]
Since \(\Omega(s)\) is independent of time, \eqref{eq:ann-rotation} gives
\[
\partial_t\bigl(R_{-t\Omega(s)}X\bigr)
=R_{-t\Omega(s)}\bigl(X_t-\Omega(s)JX\bigr)=0.
\]
Thus \(R_{-t\Omega(s)}X(t,y)=X(0,y)=y\), proving \eqref{eq:ann-flow}.

We next compute \(F=\nabla_yX\). For \(j=1,2\), \eqref{eq:ann-flow} gives
\[
\begin{aligned}
\partial_{y_j}X(t,y)
&=\partial_{y_j}\bigl(R_{t\Omega(s)}y\bigr)\\
&=R_{t\Omega(s)}\partial_{y_j}y+2ty_j\Omega'(s)JR_{t\Omega(s)}y\\
&=R_{t\Omega(s)}\bigl(\partial_{y_j}y+2t\Omega'(s)y_jJy\bigr).
\end{aligned}
\]
In matrix form, this is \eqref{eq:ann-frame}.

Observe that
\[
(Jy\otimes y)^2=(y\cdot Jy)Jy\otimes y=0.
\]
Hence
\[
\bigl(I_2+2t\Omega'(s)Jy\otimes y\bigr)^{-1}
=I_2-2t\Omega'(s)Jy\otimes y.
\]
Combining this with \eqref{eq:ann-frame} gives
\begin{equation}\label{eq:ann-frame-inverse}
F^{-1}=\bigl(I_2-2t\Omega'(s)Jy\otimes y\bigr)R_{-t\Omega(s)}.
\end{equation}
Taking the transpose of \eqref{eq:ann-frame-inverse} yields \eqref{eq:ann-cotangent}.

Finally, by orthogonality of the rotation matrix,
\[
\begin{aligned}
|F(t,y)|&\leq1+2t|\Omega'(s)|\,|Jy|\,|y|\\
&=1+2ts|\Omega'(s)|.
\end{aligned}
\]
Similarly, by \eqref{eq:ann-frame-inverse},
\[
|F(t,y)^{-1}|\leq1+2ts|\Omega'(s)|.
\]
By \eqref{eq:ann-speed}, \(\Omega'\) is compactly supported and independent of \(L\). Thus
\(\sup_{s\geq0}s|\Omega'(s)|<\infty\), which gives \eqref{eq:ann-frame-bound}.
\end{proof}

\begin{lemma}[Velocity and pressure gradients along trajectories]\label{lem:ann-fields}
Along the flow map \eqref{eq:ann-flow}, we have
\begin{equation}\label{eq:ann-A}
A(t,y)=\Omega(s)J+2\Omega'(s)JX(t,y)\otimes X(t,y),
\end{equation}
\begin{equation}\label{eq:ann-vorticity}
\omega(t,X(t,y))=2\Omega(s)+2s\Omega'(s),
\end{equation}
and
\begin{equation}\label{eq:ann-fg}
\begin{aligned}
f(t,y)&=\frac{\Omega(s)^2}{b_L(s)}X(t,y),\\
g(t,y)&=2b_L'(s)X(t,y).
\end{aligned}
\end{equation}
In particular,
\begin{equation}\label{eq:ann-products}
\det(f,g)=0,\qquad f\cdot g=\frac{2s\Omega(s)^2b_L'(s)}{b_L(s)}.
\end{equation}
\end{lemma}

\begin{proof}
By \eqref{eq:frame-fields}, \eqref{eq:swirl-gradient}, and \eqref{eq:ann-radius},
\[
\begin{aligned}
A(t,y)&=(\nabla_xu)(t,X(t,y))\\
&=\Omega(s)J+2\Omega'(s)JX(t,y)\otimes X(t,y).
\end{aligned}
\]
Similarly, \eqref{eq:swirl-curl} gives \eqref{eq:ann-vorticity}.

By \eqref{eq:frame-fields}, \eqref{eq:radial-gradients}, and \eqref{eq:ann-radius},
\[
f(t,y)=(\nabla_xp)(t,X(t,y))=\frac{\Omega(s)^2}{b_L(s)}X(t,y).
\]
On the other hand, \(a_0(y)=b_L(s)\) gives \(\nabla_ya_0(y)=2b_L'(s)y\).
Using \eqref{eq:material-identities} and \eqref{eq:ann-cotangent}, we obtain
\[
\begin{aligned}
g(t,y)&=F(t,y)^{-T}\nabla_ya_0(y)\\
&=2b_L'(s)R_{t\Omega(s)}\bigl(I_2-2t\Omega'(s)y\otimes Jy\bigr)y.
\end{aligned}
\]
Since \((y\otimes Jy)y=(Jy\cdot y)y=0\), it follows that
\[
g(t,y)=2b_L'(s)R_{t\Omega(s)}y=2b_L'(s)X(t,y).
\]
Thus \(f,g\) are both parallel to \(X\), so \(\det(f,g)=0\). By \eqref{eq:ann-radius},
\[
f\cdot g=\frac{2\Omega(s)^2b_L'(s)}{b_L(s)}|X(t,y)|^2
=\frac{2s\Omega(s)^2b_L'(s)}{b_L(s)}.
\]
\end{proof}

By \eqref{eq:vorticity-production} and \eqref{eq:ann-products},
\[
\frac{\mathrm d}{\mathrm dt}\omega(t,X(t,y))=0.
\]
Thus the vorticity of this steady solution is constant along each particle trajectory.

We now evaluate these quantities on the unit circle. Fix the initial position
\begin{equation}\label{eq:ann-crest}
y_*=(0,-1).
\end{equation}

\begin{proposition}[Exact identities on the unit circle]\label{prop:ann-crest}
For all \(t\geq0\),
\begin{equation}\label{eq:ann-crest-flow}
X(t,y_*)=R_ty_*=(\sin t,-\cos t),
\end{equation}
\begin{equation}\label{eq:ann-crest-frame}
F(t,y_*)=R_t,\qquad A(t,y_*)=J,\qquad \omega(t,X(t,y_*))=2.
\end{equation}
Moreover,
\begin{equation}\label{eq:ann-crest-fg}
f(t,y_*)=R_ty_*,\qquad g(t,y_*)=2LR_ty_*,
\end{equation}
so that
\begin{equation}\label{eq:ann-crest-products}
|f(t,y_*)|=1,\qquad |g(t,y_*)|=2L,\qquad f(t,y_*)\cdot g(t,y_*)=2L.
\end{equation}
The coefficients of the constrained action satisfy
\begin{equation}\label{eq:ann-crest-coeff}
\ell=1,\qquad n=R_ty_*,\qquad w=1,\qquad D=2L-4.
\end{equation}
\end{proposition}

\begin{proof}
Since \(|y_*|^2=1\), it follows from \eqref{eq:ann-speed-crest} and \eqref{eq:ann-slope-crest} that
\[
\Omega(1)=1,\qquad \Omega'(1)=0,\qquad b_L(1)=1,\qquad b_L'(1)=L.
\]
Substituting into \eqref{eq:ann-flow} and \eqref{eq:ann-frame} gives
\[
X(t,y_*)=R_ty_*,\qquad F(t,y_*)=R_t.
\]
By \eqref{eq:ann-A} and \eqref{eq:ann-vorticity},
\[
A(t,y_*)=J,\qquad \omega(t,X(t,y_*))=2.
\]
Also, by \eqref{eq:ann-fg},
\[
\begin{aligned}
f(t,y_*)&=\frac{\Omega(1)^2}{b_L(1)}R_ty_*=R_ty_*,\\
g(t,y_*)&=2b_L'(1)R_ty_*=2LR_ty_*.
\end{aligned}
\]
Since \(|R_ty_*|=1\), this proves \eqref{eq:ann-crest-products}.

We next compute the coefficients of the constrained action. Since \(\nabla_ya_0(y_*)=2Ly_*\), we have
\[
e=\frac{\nabla_ya_0(y_*)}{|\nabla_ya_0(y_*)|}=y_*.
\]
Using \eqref{eq:action-frame} and \eqref{eq:ann-crest-frame}, we obtain
\[
\ell=|FJe|=|R_tJy_*|=1,
\qquad n=\frac{F^{-T}e}{\ell}=R_ty_*,
\qquad w=\ell^{-2}=1.
\]
Since \(A=J\) and \(J^2=-I_2\),
\[
n\cdot AJn=n\cdot J^2n=-|n|^2=-1.
\]
Hence
\[
\begin{aligned}
D&=f\cdot g+2(\omega\circ X)n\cdot AJn\\
&=2L+2\cdot2\cdot(-1)=2L-4.
\end{aligned}
\]
\end{proof}

\begin{corollary}\label{cor:ann-crest}
At the initial position \(y_*\), for any \(0\leq t_1<t_2\) and \(v\in H_0^1(t_1,t_2)\), we have
\begin{equation}\label{eq:ann-crest-action}
\mathcal I_X(v)=\int_{t_1}^{t_2}\left(|v_t|^2+(2L-4)|v|^2\right)\dd t.
\end{equation}
In particular, since \(L\geq8\),
\begin{equation}\label{eq:ann-crest-action-bound}
\mathcal I_X(v)\geq\int_{t_1}^{t_2}|v_t|^2\dd t
+L\int_{t_1}^{t_2}|v|^2\dd t.
\end{equation}
\end{corollary}

\begin{proof}
Substitute \eqref{eq:ann-crest-coeff} into \eqref{eq:action-definition} and use \(2L-4\geq L\).
\end{proof}

\subsection{Lower bounds for the constrained action}\label{subsec:ann-action}

We extend the estimate of Corollary~\ref{cor:ann-crest} to a neighborhood of \(y_*\) and derive a lower bound uniform in the initial position.
As before, write \(s=|y|^2\). For the profile in \eqref{eq:ann-speed}, denoted by \(\Omega\), set
\begin{equation}\label{eq:ann-MK}
M_\Omega=\sup_{s\geq0}s|\Omega'(s)|,\qquad M_D=4(1+M_\Omega)(1+2M_\Omega).
\end{equation}
Since \(\Omega\) is smooth and compactly supported, \(M_\Omega,M_D\) are constants independent of \(L\).

\begin{lemma}[Exact formula for the potential in the action]\label{lem:ann-potential}
Let \(X\) be the flow map in \eqref{eq:ann-flow}. Then for all \(t\geq0\) and \(y\in\R^2\),
\begin{equation}\label{eq:ann-potential}
\begin{aligned}
D={}&\frac{2s\Omega(s)^2b_L'(s)}{b_L(s)}\\
&-4\bigl(\Omega(s)+s\Omega'(s)\bigr)
\bigl(\Omega(s)+2\Omega'(s)(n\cdot JX)^2\bigr).
\end{aligned}
\end{equation}
\end{lemma}

\begin{proof}
By \eqref{eq:ann-A},
\[
A=\Omega(s)J+2\Omega'(s)JX\otimes X,
\]
whence
\[
\begin{aligned}
AJn&=\Omega(s)J^2n+2\Omega'(s)(JX\otimes X)Jn\\
&=-\Omega(s)n+2\Omega'(s)(X\cdot Jn)JX.
\end{aligned}
\]
Since \(J^T=-J\), we have \(X\cdot Jn=-JX\cdot n\). By \eqref{eq:action-columns}, \(|n|=1\), so
\begin{equation}\label{eq:ann-nAJn}
\begin{aligned}
n\cdot AJn&=-\Omega(s)|n|^2+2\Omega'(s)(X\cdot Jn)(n\cdot JX)\\
&=-\Omega(s)-2\Omega'(s)(n\cdot JX)^2.
\end{aligned}
\end{equation}
By \eqref{eq:ann-vorticity}, \(\omega\circ X=2(\Omega(s)+s\Omega'(s))\), so
\[
2(\omega\circ X)n\cdot AJn
=-4\bigl(\Omega(s)+s\Omega'(s)\bigr)
\bigl(\Omega(s)+2\Omega'(s)(n\cdot JX)^2\bigr).
\]
Also, by \eqref{eq:ann-products}, \(f\cdot g=2s\Omega(s)^2b_L'(s)/b_L(s)\).
Substituting these two identities into \eqref{eq:action-definition} for \(D\) gives \eqref{eq:ann-potential}.
\end{proof}

\begin{lemma}[Uniform lower bound for the potential]\label{lem:ann-potential-global}
For all \(L\geq8\), \(t\geq0\), and \(y\in\R^2\),
\begin{equation}\label{eq:ann-fg-positive}
f(t,y)\cdot g(t,y)\geq0,
\end{equation}
\begin{equation}\label{eq:ann-potential-global}
D(t,y)\geq-M_D.
\end{equation}
\end{lemma}

\begin{proof}
If \(\Omega(s)=0\), then \eqref{eq:ann-products} gives \(f\cdot g=0\).
If \(\Omega(s)\ne0\), then by \eqref{eq:ann-plateau} and \eqref{eq:ann-speed},
\[
|s-1|<\frac18,\qquad |2(s-1)|<\frac14<\frac12.
\]
Thus \(\chi(2(s-1))=1\) and \(\chi'(2(s-1))=0\). Substituting into \eqref{eq:ann-slope} gives
\begin{equation}\label{eq:ann-slope-positive}
b_L'(s)=L\chi\bigl(4L(s-1)\bigr)\geq0.
\end{equation}
Combining this with \eqref{eq:ann-bounds} and \eqref{eq:ann-products}, we obtain
\[
f\cdot g=\frac{2s\Omega(s)^2b_L'(s)}{b_L(s)}\geq0.
\]

We next estimate the second term in \eqref{eq:ann-potential}. By \eqref{eq:action-columns} and \eqref{eq:ann-radius},
\[
|n\cdot JX|^2\leq |n|^2|JX|^2=|X|^2=s.
\]
Since \(0\leq\Omega\leq1\), we have by \eqref{eq:ann-MK}
\[
\begin{aligned}
|\Omega(s)+s\Omega'(s)|&\leq1+s|\Omega'(s)|\leq1+M_\Omega,\\
|\Omega(s)+2\Omega'(s)(n\cdot JX)^2|
&\leq1+2|\Omega'(s)|\,|n\cdot JX|^2\\
&\leq1+2s|\Omega'(s)|\leq1+2M_\Omega.
\end{aligned}
\]
Hence, by \eqref{eq:ann-potential} and \eqref{eq:ann-fg-positive},
\[
D\geq f\cdot g-4(1+M_\Omega)(1+2M_\Omega)\geq-M_D.
\]
\end{proof}

We now estimate the potential near \(y_*\). Set
\begin{equation}\label{eq:ann-reserve-radius}
r_L=\frac1{24(1+L)}.
\end{equation}

\begin{lemma}[Lower bound for the potential near the unit circle]\label{lem:ann-potential-local}
Let \(L\geq8\). If
\begin{equation}\label{eq:ann-reserve-ball}
|y-y_*|\leq r_L,
\end{equation}
then for all \(t\geq0\),
\begin{equation}\label{eq:ann-reserve-frame}
F(t,y)=R_t,\qquad A(t,y)=J,\qquad \omega(t,X(t,y))=2,
\end{equation}
\begin{equation}\label{eq:ann-reserve-weight}
\ell(t,y)=1,\qquad w(t,y)=1.
\end{equation}
Moreover,
\begin{equation}\label{eq:ann-reserve-potential}
D(t,y)=\frac{2sL}{b_L(s)}-4\geq\frac L2.
\end{equation}
\end{lemma}

\begin{proof}
We first translate \eqref{eq:ann-reserve-ball} into a bound on \(s\). Since
\[
s-1=|y|^2-|y_*|^2=|y-y_*|^2+2y_*\cdot(y-y_*),
\]
and since \(|y_*|=1\) and \(r_L\leq1\), it follows from \eqref{eq:ann-reserve-radius} that
\begin{equation}\label{eq:ann-reserve-s}
\begin{aligned}
|s-1|&\leq |y-y_*|^2+2|y_*|\,|y-y_*|\\
&\leq r_L^2+2r_L\leq3r_L=\frac1{8(1+L)}<\frac1{8L}.
\end{aligned}
\end{equation}
Hence, by \eqref{eq:ann-speed-crest} and \eqref{eq:ann-slope-crest},
\[
\Omega(s)=1,\qquad \Omega'(s)=0,\qquad b_L(s)=1+L(s-1),\qquad b_L'(s)=L.
\]
Substituting into \eqref{eq:ann-frame}, \eqref{eq:ann-A}, and \eqref{eq:ann-vorticity} gives \eqref{eq:ann-reserve-frame}.
By \eqref{eq:action-frame} and the orthogonality of \(R_t\),
\[
\ell=|FJe|=|R_tJe|=1,\qquad w=\ell^{-2}=1.
\]
Also, by \eqref{eq:ann-potential},
\[
D=\frac{2s\Omega(s)^2b_L'(s)}{b_L(s)}-4\Omega(s)^2
=\frac{2sL}{b_L(s)}-4.
\]
By \eqref{eq:ann-reserve-s} and \eqref{eq:ann-bounds}, we have \(s\geq3/4\) and \(b_L(s)\leq5/4\), so
\[
\frac{2sL}{b_L(s)}\geq\frac{2(3/4)L}{5/4}=\frac65L.
\]
Since \(L\geq8\), we obtain \(D\geq6L/5-4\geq L/2\).
\end{proof}

We now establish a uniform lower bound for the constrained action.

\begin{lemma}[Uniform bounds for the weight]\label{lem:ann-weight}
For all \(t\geq0\) and \(y\in\R^2\),
\begin{equation}\label{eq:ann-ell-bounds}
\frac1{1+2M_\Omega t}\leq\ell(t,y)\leq1+2M_\Omega t,
\end{equation}
\begin{equation}\label{eq:ann-weight-bounds}
(1+2M_\Omega t)^{-2}\leq w(t,y)\leq(1+2M_\Omega t)^2.
\end{equation}
\end{lemma}

\begin{proof}
By \eqref{eq:ann-frame}, \eqref{eq:ann-frame-inverse}, and \eqref{eq:ann-MK},
\[
|F|,\ |F^{-1}|\leq1+2ts|\Omega'(s)|\leq1+2M_\Omega t.
\]
Since \(|e|=1\), it follows from \eqref{eq:action-frame} that
\[
\ell=|FJe|\leq|F|\,|Je|\leq1+2M_\Omega t.
\]
Conversely,
\[
1=|Je|=|F^{-1}FJe|\leq|F^{-1}|\ell\leq(1+2M_\Omega t)\ell.
\]
Together these inequalities give \eqref{eq:ann-ell-bounds}. Since \(w=\ell^{-2}\), we obtain \eqref{eq:ann-weight-bounds}.
\end{proof}

To ensure that the negative part of the potential absorbs at most half of the kinetic term, set
\begin{equation}\label{eq:ann-initial-time}
T_0=\frac1{2(1+M_D)(1+2M_\Omega)^4}.
\end{equation}
By \eqref{eq:ann-MK}, \(0<T_0\leq1\) and \(T_0\) is independent of \(L\).

\begin{proposition}[Uniform lower bound for the constrained action]\label{prop:ann-action}
Let \(L\geq8\) and let \(T_0\) be given by \eqref{eq:ann-initial-time}. For every initial position \(y\in\R^2\) and every \(v\in H_0^1(0,T_0)\),
\begin{equation}\label{eq:ann-action-global}
\mathcal I_X(v)\geq\frac12\int_0^{T_0}w|v_t|^2\dd t.
\end{equation}
If in addition \(|y-y_*|\leq r_L\), then
\begin{equation}\label{eq:ann-action-local}
\mathcal I_X(v)\geq\frac12\int_0^{T_0}w|v_t|^2\dd t
+\frac L2\int_{T_0/2}^{T_0}w|v|^2\dd t.
\end{equation}
\end{proposition}

\begin{proof}
By \eqref{eq:action-definition} and \eqref{eq:ann-potential-global},
\begin{equation}\label{eq:ann-action-split}
\begin{aligned}
\mathcal I_X(v)&=\int_0^{T_0}w\bigl(|v_t|^2+D|v|^2\bigr)\dd t\\
&\geq\int_0^{T_0}w|v_t|^2\dd t-M_D\int_0^{T_0}w|v|^2\dd t.
\end{aligned}
\end{equation}
Since \(v(0)=0\), we have \(v(t)=\int_0^t v_t(\tau)\dd\tau\). By the Cauchy--Schwarz inequality,
\[
|v(t)|^2\leq t\int_0^t|v_t(\tau)|^2\dd\tau
\leq T_0\int_0^{T_0}|v_t(\tau)|^2\dd\tau.
\]
Integrating in \(t\) gives
\begin{equation}\label{eq:ann-poincare}
\int_0^{T_0}|v|^2\dd t\leq T_0^2\int_0^{T_0}|v_t|^2\dd t.
\end{equation}
By \eqref{eq:ann-weight-bounds} and \eqref{eq:ann-poincare},
\begin{equation}\label{eq:ann-weighted-poincare}
\begin{aligned}
\int_0^{T_0}w|v|^2\dd t
&\leq(1+2M_\Omega T_0)^2\int_0^{T_0}|v|^2\dd t\\
&\leq T_0^2(1+2M_\Omega T_0)^2\int_0^{T_0}|v_t|^2\dd t\\
&\leq T_0^2(1+2M_\Omega T_0)^4\int_0^{T_0}w|v_t|^2\dd t.
\end{aligned}
\end{equation}
Substituting into \eqref{eq:ann-action-split} gives
\begin{equation}\label{eq:ann-action-absorb}
\mathcal I_X(v)\geq\bigl[1-M_DT_0^2(1+2M_\Omega T_0)^4\bigr]\int_0^{T_0}w|v_t|^2\dd t.
\end{equation}
Since \(T_0\leq1\), we have by \eqref{eq:ann-initial-time}
\[
M_DT_0^2(1+2M_\Omega T_0)^4\leq M_DT_0(1+2M_\Omega)^4=\frac{M_D}{2(1+M_D)}\leq\frac12.
\]
Together with \eqref{eq:ann-action-absorb}, this proves \eqref{eq:ann-action-global}.

If \(|y-y_*|\leq r_L\), then by Lemma~\ref{lem:ann-potential-local}, throughout \([0,T_0]\) we have \(D\geq L/2\).
It follows directly from \eqref{eq:action-definition} that
\[
\begin{aligned}
\mathcal I_X(v)
&\geq\int_0^{T_0}w|v_t|^2\dd t+\frac L2\int_0^{T_0}w|v|^2\dd t\\
&\geq\frac12\int_0^{T_0}w|v_t|^2\dd t+\frac L2\int_{T_0/2}^{T_0}w|v|^2\dd t.
\end{aligned}
\]
This proves \eqref{eq:ann-action-local}.
\end{proof}

\subsection{Gevrey estimates for the annular steady solution}\label{subsec:ann-gevrey}

In \eqref{eq:ann-action-local}, the positive term on \([T_0/2,T_0]\) has coefficient \(L/2\).
We now estimate how the spatial derivatives of \(a_0-1\), \(X_t\), and \(F-I_2\) depend on \(L\).

\begin{definition}[Gevrey norm of order two]\label{def:ann-gevrey}
Let \(\mathbb N_0=\{0,1,2,\ldots\}\). For a multi-index \(\alpha=(\alpha_1,\alpha_2)\in\mathbb N_0^2\), write
\[
|\alpha|=\alpha_1+\alpha_2,\qquad
\alpha!=\alpha_1!\alpha_2!,\qquad
\partial_y^\alpha=\partial_{y_1}^{\alpha_1}\partial_{y_2}^{\alpha_2}.
\]
Let \(\delta>0\) and let \(\mathcal B\) be a Banach space of functions of \(y\) or \((t,y)\).
If \(\partial_y^\alpha h\in\mathcal B\) for every \(\alpha\), define
\begin{equation}\label{eq:ann-gevrey-norm}
\|h\|_{G^2_\delta(\mathcal B)}
=\sum_{\alpha\in\mathbb N_0^2}
\frac{\delta^{|\alpha|}}{(\alpha!)^2}\|\partial_y^\alpha h\|_{\mathcal B}.
\end{equation}
The space \(G^2_\delta(\mathcal B)\) consists of the functions for which this sum is finite. Spatial derivatives of vectors and matrices are taken componentwise.
\end{definition}

For \(r\in\{2,\infty\}\), write \(C_tW^{m,r}=C([0,T_0];W^{m,r}(\R^2))\), with \(C_tW^{m,2}=C_tH^m\). When \(\mathcal B=C_tW^{m,r}\),
\[
\|\partial_y^\alpha h\|_{C_tW^{m,r}}
=\sup_{0\leq t\leq T_0}\|\partial_y^\alpha h(t)\|_{W^{m,r}}.
\]

\begin{lemma}[Derivative bounds for the cutoff]\label{lem:ann-cutoff-gevrey}
Uniformly in \(L\), there is a constant \(C\geq1\) such that for every integer \(n\geq0\),
\begin{equation}\label{eq:ann-cutoff-jets}
\|\chi^{(n)}\|_{L^\infty}+\|\Phi^{(n)}\|_{L^\infty}
\leq C^{n+1}(n!)^2.
\end{equation}
The corresponding bounds for the profiles are
\begin{equation}\label{eq:ann-profile-jets}
\begin{aligned}
\|\Omega^{(n)}\|_{L^\infty}&\leq C^{n+1}(n!)^2,\\
\|(b_L-1)^{(n)}\|_{L^\infty}&\leq C^{n+1}L^n(n!)^2.
\end{aligned}
\end{equation}
\end{lemma}

\begin{proof}
As in the proof of Proposition~\ref{prop:annular}, consider the function \(q\). For \(r>0\) and \(z\in\mathbb C\) with \(|z-r|\leq r/2\), we have
\[
\operatorname{Re}z\geq\frac r2,\qquad |z|\leq2r,\qquad
\operatorname{Re}\frac1z=\frac{\operatorname{Re}z}{|z|^2}\geq\frac1{8r}.
\]
Applying Cauchy's derivative estimate to \(e^{-1/z}\) gives
\begin{equation}\label{eq:ann-flat-cauchy}
|q^{(n)}(r)|\leq n!\left(\frac2r\right)^n e^{-1/(8r)}.
\end{equation}
Set \(\tau=1/(8r)\). Since \(e^\tau\geq\tau^n/n!\), we obtain
\begin{equation}\label{eq:ann-flat-jets}
|q^{(n)}(r)|\leq16^n n!\,\tau^n e^{-\tau}\leq16^n(n!)^2.
\end{equation}

Let \(C_i,B_i>0\). If
\[
\|h_i^{(j)}\|_{L^\infty}\leq C_i B_i^j(j!)^2,\qquad i=1,2,\quad j\geq0,
\]
then the Leibniz rule gives
\begin{equation}\label{eq:ann-product-jets}
\begin{aligned}
\|(h_1h_2)^{(n)}\|_{L^\infty}
&\leq\sum_{j=0}^n\binom nj\|h_1^{(j)}\|_{L^\infty}\|h_2^{(n-j)}\|_{L^\infty}\\
&\leq C_1C_2(n!)^2\sum_{j=0}^n\frac{B_1^jB_2^{n-j}}{\binom nj}\\
&\leq C_1C_2(B_1+B_2)^n(n!)^2.
\end{aligned}
\end{equation}
Since \(q^{(n)}(r)=0\) for \(r\leq0\), applying \eqref{eq:ann-flat-jets} and \eqref{eq:ann-product-jets} to \(\varphi(r)=q(1+r)q(1-r)\) yields
\[
\|\varphi^{(n)}\|_{L^\infty}\leq(16+16)^n(n!)^2=32^n(n!)^2.
\]
By \eqref{eq:ann-transition} and \eqref{eq:ann-cutoff}, for \(n\geq1\),
\[
\eta^{(n)}(r)=\frac{\varphi^{(n-1)}(r)}{\int_{-1}^1\varphi(\tau)\dd\tau},
\qquad
\Phi^{(n)}(r)=\chi^{(n-1)}(r).
\]
The denominator is a fixed positive constant. Since \(0\leq\eta\leq1\), the chain rule gives, for \(j\geq0\),
\[
\left\|\frac{\mathrm d^j}{\mathrm dr^j}\eta(3\pm4r)\right\|_{L^\infty}
=4^j\|\eta^{(j)}\|_{L^\infty}\leq C\,128^j(j!)^2.
\]
For \(\chi(r)=\eta(4r+3)\eta(3-4r)\), the product estimate \eqref{eq:ann-product-jets} gives
\[
\|\chi^{(n)}\|_{L^\infty}\leq C^2\,256^n(n!)^2.
\]
Now \(\Phi'=\chi\) and \eqref{eq:ann-primitive} give \eqref{eq:ann-cutoff-jets}.

Finally, by \eqref{eq:ann-speed} and \eqref{eq:ann-inverse},
\[
\begin{aligned}
\Omega^{(n)}(s)&=8^n\chi^{(n)}(8(s-1)),\\
(b_L-1)^{(n)}(s)
&=\frac14\sum_{j=0}^n\binom nj 2^j(4L)^{n-j}\\
&\qquad{}\cdot\chi^{(j)}(2(s-1))\Phi^{(n-j)}(4L(s-1)).
\end{aligned}
\]
Using \eqref{eq:ann-cutoff-jets} and \eqref{eq:ann-product-jets}, we obtain
\[
\begin{aligned}
\|\Omega^{(n)}\|_{L^\infty}&\leq C(8C)^n(n!)^2,\\
\|(b_L-1)^{(n)}\|_{L^\infty}&\leq\frac14 C^2(2C+4CL)^n(n!)^2.
\end{aligned}
\]
Since \(L\geq8\), increasing \(C\) gives \eqref{eq:ann-profile-jets}.
\end{proof}

We now pass from one-dimensional estimates to bounds on spatial derivatives. Write \(\nabla^n h\) for the total derivative of \(h\) of order \(n\), equipped with the multilinear operator norm, and set \(\nabla^0h=h\).

\begin{lemma}[Derivative bounds for compositions]\label{lem:ann-comp-gevrey}
Let \(h\) be a smooth real-valued function and \(H\) a smooth function of one variable with scalar, vector, or matrix values. Suppose that on the domain in question and its image, respectively,
\[
|\nabla^j h|\leq A_1 B_1^j(j!)^2,\qquad
|H^{(j)}|\leq A_2 B_2^j(j!)^2,\qquad j\geq1,
\]
where \(A_i,B_i>0\). Then for every \(n\geq1\),
\begin{equation}\label{eq:ann-comp-jets}
|\nabla^n(H\circ h)|\leq A_2\bigl[B_1(1+A_1B_2)\bigr]^n(n!)^2.
\end{equation}
\end{lemma}

\begin{proof}
For any two directions \(v,w\), the chain rule gives
\[
\begin{aligned}
\nabla(H\circ h)[v]&=H'(h)(\nabla h\cdot v),\\
\nabla^2(H\circ h)[v,w]
&=H''(h)(\nabla h\cdot v)(\nabla h\cdot w)+H'(h)\nabla^2h[v,w].
\end{aligned}
\]
Each differentiation either introduces a factor \(\nabla h\) or replaces a factor \(\nabla^j h\) by \(\nabla^{j+1}h\).
Thus the terms containing \(H^{(k)}(h)\) correspond to partitions of the \(n\) differentiation directions into \(k\) nonempty blocks.
Let the block sizes be \(j_1,\ldots,j_k\), with \(j_i\geq1\) and \(\sum_{i=1}^k j_i=n\). The number of ways to choose the blocks in order is
\[
\binom n{j_1}\binom{n-j_1}{j_2}\cdots\binom{j_k}{j_k}
=\frac{n!}{j_1!\cdots j_k!}.
\]
Summing over all ordered tuples \((j_1,\ldots,j_k)\) counts each unordered partition \(k!\) times. Hence
\[
|\nabla^n(H\circ h)|
\leq\sum_{k=1}^n\frac{n!}{k!}|H^{(k)}(h)|
\sum_{\substack{j_1+\cdots+j_k=n\\j_i\geq1}}
\prod_{i=1}^k\frac{|\nabla^{j_i}h|}{j_i!}.
\]
Substituting the assumed bounds gives
\[
|\nabla^n(H\circ h)|
\leq A_2 B_1^n n!\sum_{k=1}^n(A_1B_2)^k
\sum_{\substack{j_1+\cdots+j_k=n\\j_i\geq1}} k!\,j_1!\cdots j_k!.
\]
For a fixed partition into \(k\) nonempty blocks, permuting the blocks and the elements within each block produces distinct permutations. Thus
\[
k!\,j_1!\cdots j_k!\leq n!.
\]
Of the \(n-1\) gaps, choose \(k-1\) as separators. This gives \(\binom{n-1}{k-1}\) possible ordered lists of block sizes. Hence
\[
\begin{aligned}
|\nabla^n(H\circ h)|
&\leq A_2 B_1^n(n!)^2\sum_{k=1}^n\binom{n-1}{k-1}(A_1B_2)^k\\
&=A_2 B_1^n(n!)^2 A_1B_2(1+A_1B_2)^{n-1}\\
&\leq A_2\bigl[B_1(1+A_1B_2)\bigr]^n(n!)^2.
\end{aligned}
\]
This proves \eqref{eq:ann-comp-jets}.
\end{proof}

\begin{proposition}[Gevrey estimates for the steady solution]\label{prop:ann-gevrey}
The following estimates hold with a radius parameter independent of \(L\) and \(m\): there is a constant \(c>0\) such that for every \(L\geq8\) and every integer \(m\geq0\),
\begin{equation}\label{eq:ann-density-mass}
\|a_0-1\|_{G^2_{c/L}(H^m)}\leq C_m L^m,
\end{equation}
\begin{equation}\label{eq:ann-flow-mass}
\|X_t\|_{G^2_c(C_tH^m)}
+\|F-I_2\|_{G^2_c(C_tH^m)}\leq C_m,
\end{equation}
where \(C_m\) is independent of \(L\).
\end{proposition}

\begin{proof}
By \eqref{eq:ann-support}, \eqref{eq:ann-flow}, and \eqref{eq:ann-frame},
the supports of \(a_0-1\), \(X_t\), and \(F-I_2\) lie in the fixed disk \(\{|y|\leq2\}\).
On this disk, \(s=|y|^2\) satisfies
\[
|\nabla_y s|\leq4,\qquad \nabla_y^2s=2I_2,\qquad \nabla_y^js=0\quad(j\geq3).
\]
Using \eqref{eq:ann-profile-jets} in Lemma~\ref{lem:ann-comp-gevrey} with \(H=b_L-1\) and \(H=\Omega\), respectively, we obtain
\begin{equation}\label{eq:ann-spatial-jets}
\begin{aligned}
\|\nabla_y^n(a_0-1)\|_{L^\infty}&\leq C(CL)^n(n!)^2,\\
\|\nabla_y^n[\Omega(|y|^2)]\|_{L^\infty}&\leq C^{n+1}(n!)^2.
\end{aligned}
\end{equation}
The case \(n=0\) follows directly from \eqref{eq:ann-bounds} and \(0\leq\Omega\leq1\).

By \eqref{eq:ann-rotation}, for \(0\leq t\leq T_0\leq1\),
\[
\frac{\mathrm d^j}{\mathrm dr^j}R_{tr}=t^jJ^jR_{tr},\qquad
\left|\frac{\mathrm d^j}{\mathrm dr^j}R_{tr}\right|\leq1.
\]
For \(R_{t\Omega(s)}\), another application of Lemma~\ref{lem:ann-comp-gevrey} together with \eqref{eq:ann-spatial-jets} gives
\[
\sup_{0\leq t\leq T_0}\|\nabla_y^n[R_{t\Omega(s)}]\|_{L^\infty}\leq C^{n+1}(n!)^2.
\]
By \eqref{eq:ann-flow-ode}, \eqref{eq:ann-flow}, and \eqref{eq:ann-radius},
\[
X-y=(R_{t\Omega(s)}-I_2)y,\qquad X_t=\Omega(s)JR_{t\Omega(s)}y.
\]
For matrix- or vector-valued functions \(U,V\) whose product is defined, the number of ways to assign \(j\) differentiation directions to \(U\) is \(\binom nj\). Thus
\[
|\nabla_y^n(UV)|\leq\sum_{j=0}^n\binom nj|\nabla_y^jU|\,|\nabla_y^{n-j}V|.
\]
On \(|y|\leq2\), the map \(y\mapsto y\) and its first derivative are bounded, and all higher derivatives vanish. Arguing as in \eqref{eq:ann-product-jets}, we obtain
\[
\|\nabla_y^n(X-y)\|_{L^\infty}+\|\nabla_y^n X_t\|_{L^\infty}
\leq C^{n+1}(n!)^2.
\]
Using \(F-I_2=\nabla_y(X-y)\) and \((n+1)^2\leq4^n\), we have
\[
\|\nabla_y^n(F-I_2)\|_{L^\infty}
\leq C^{n+2}((n+1)!)^2\leq C^2(4C)^n(n!)^2.
\]
All spatial derivatives of \(X_t,F-I_2\) are continuous and have a common compact support. Thus by dominated convergence, for every \(n\geq0\),
\[
\nabla_y^n X_t,\quad \nabla_y^n(F-I_2)\in C([0,T_0];L^2).
\]

It remains to sum over the orders of differentiation. Let \(r\in\{2,\infty\}\). Suppose that all spatial derivatives of \(h\) depend continuously on time in \(L^r\) and that there are constants \(M>0\), \(C_0,\lambda\geq1\) such that
\begin{equation}\label{eq:ann-l2-jets}
\sup_{0\leq t\leq T_0}\|\nabla_y^n h(t)\|_{L^r}\leq M(C_0\lambda)^n(n!)^2,\qquad n\geq0.
\end{equation}
Fix \(\alpha\) and set \(n=|\alpha|\). By the binomial theorem,
\[
(n+j)!\leq2^{n+j}n!j!,\qquad n!\leq2^n\alpha!.
\]
Hence
\begin{equation}\label{eq:ann-sobolev-jets}
\begin{aligned}
\sup_{0\leq t\leq T_0}\sum_{j=0}^m\|\nabla_y^{n+j}h(t)\|_{L^r}
&\leq M\sum_{j=0}^m(C_0\lambda)^{n+j}((n+j)!)^2\\
&\leq M(16C_0\lambda)^n(\alpha!)^2
\sum_{j=0}^m(4C_0\lambda)^j(j!)^2\\
&\leq C_m M\lambda^m(16C_0\lambda)^n(\alpha!)^2.
\end{aligned}
\end{equation}
For \(\beta\in\mathbb N_0^2\) with \(|\beta|\leq m\), the derivative \(\partial_y^\beta\partial_y^\alpha h\) is a component of \(\nabla_y^{n+|\beta|}h\). Thus \eqref{eq:ann-sobolev-jets} gives
\[
\begin{aligned}
\|\partial_y^\alpha h\|_{C_tW^{m,r}}
&\leq C_m\sup_{0\leq t\leq T_0}\sum_{j=0}^m\|\nabla_y^{n+j}h(t)\|_{L^r}\\
&\leq C_m M\lambda^m(16C_0\lambda)^n(\alpha!)^2.
\end{aligned}
\]
Here \(C_m\) depends only on \(m,C_0\). Taking \(0<c\leq(64C_0)^{-1}\) in \eqref{eq:ann-gevrey-norm}, we obtain
\begin{equation}\label{eq:ann-gevrey-sum}
\|h\|_{G^2_{c/\lambda}(C_tW^{m,r})}
\leq C_m M\lambda^m\sum_{\alpha\in\mathbb N_0^2}4^{-|\alpha|}
=\frac{16}{9}C_m M\lambda^m.
\end{equation}
Take \(r=2\) and regard \(a_0-1\) as independent of time. By the derivative bounds above and the common support bound, all pairs
\[
(h,\lambda)\in\bigl\{(a_0-1,L),\ (X_t,1),\ (F-I_2,1)\bigr\}
\]
satisfy \eqref{eq:ann-l2-jets} with \(M,C_0\) independent of \(m,L\). Thus \eqref{eq:ann-gevrey-sum} gives \eqref{eq:ann-density-mass} and \eqref{eq:ann-flow-mass}.
\end{proof}

Since each term in \eqref{eq:ann-gevrey-norm} is nondecreasing in \(\delta\), we may take the common Gevrey radius \(\delta_0=c/L\) to obtain
\begin{equation}\label{eq:ann-common-mass}
\|a_0-1\|_{G^2_{\delta_0}(H^m)}
+\|X_t\|_{G^2_{\delta_0}(C_tH^m)}
+\|F-I_2\|_{G^2_{\delta_0}(C_tH^m)}\leq C_m L^m.
\end{equation}

\subsection{Initial scales and the frame along the central trajectory}\label{subsec:ann-scales}

In \eqref{eq:ann-action-local}, denote the length and midpoint of \([T_0/2,T_0]\) by \(\tau_0\) and \(t_0\), respectively. Thus
\begin{equation}\label{eq:ann-window}
\tau_0=\frac{T_0}{2},\qquad t_0=\frac{3T_0}{4},\qquad
\left[t_0-\frac{\tau_0}{2},t_0+\frac{\tau_0}{2}\right]
=\left[\frac{T_0}{2},T_0\right].
\end{equation}

Extend \(v\in H_0^1(T_0/2,T_0)\) by zero. Since the trace vanishes, the extension, still denoted by \(v\), satisfies \(v\in H_0^1(0,T_0)\).
If \(|y-y_*|\leq r_L\), then by \eqref{eq:ann-reserve-weight} and \eqref{eq:ann-action-local},
\[
\mathcal I_X(v)\geq\frac12\int_{T_0/2}^{T_0}|v_t|^2\dd t
+\frac L2\int_{T_0/2}^{T_0}|v|^2\dd t.
\]
Set
\[
t=\frac{T_0}{2}+\tau_0 s,\qquad
V(s)=v\left(\frac{T_0}{2}+\tau_0 s\right),\qquad 0\leq s\leq1.
\]
Since \(V_s(s)=\tau_0 v_t(t)\) and \(\mathrm dt=\tau_0\dd s\),
\[
\begin{aligned}
\int_{T_0/2}^{T_0}|v_t|^2\dd t&=\frac1{\tau_0}\int_0^1|V_s|^2\dd s,\\
L\int_{T_0/2}^{T_0}|v|^2\dd t&=L\tau_0\int_0^1|V|^2\dd s.
\end{aligned}
\]

Define the initial scales by
\begin{equation}\label{eq:ann-scales}
\lambda_0=\sqrt L,\qquad N_0=\lambda_0\tau_0.
\end{equation}
Since \(L\tau_0^2=N_0^2\), we obtain
\begin{equation}\label{eq:ann-scaled-action}
\mathcal I_X(v)\geq\frac1{2\tau_0}
\int_0^1\bigl(|V_s|^2+N_0^2|V|^2\bigr)\dd s.
\end{equation}
By \eqref{eq:ann-initial-time} and \eqref{eq:ann-window}, \(\tau_0>0\) is independent of \(L\). Hence
\[
N_0=\tau_0\sqrt L\longrightarrow\infty\qquad(L\to\infty).
\]

Fix the initial position \(y_*\) and temporarily suppress the second argument of \(F,A,f,g\).
By \eqref{eq:ann-crest-products}, \(|f(t)|=1\). Define the pressure frame by its columns:
\begin{equation}\label{eq:ann-pressure-frame}
U_0(t)=\left(\frac{Jf(t)}{|f(t)|},-\frac{f(t)}{|f(t)|}\right).
\end{equation}
Since \(f\cdot Jf=0\) and \(\det(Jf,-f)=|f|^2\), we have
\[
U_0^TU_0=I_2,\qquad \det U_0=1,\qquad
(\partial_tU_0)^TU_0=-U_0^T\partial_tU_0.
\]
Suppose \(v(t)\in\R^2\) satisfies \(v_t=Av\) and set \(\bar v=U_0^Tv\). Then
\[
\begin{aligned}
\bar v_t&=(\partial_tU_0)^Tv+U_0^TAv\\
&=\bigl((\partial_tU_0)^TU_0+U_0^TAU_0\bigr)\bar v\\
&=U_0^T(AU_0-\partial_tU_0)\bar v.
\end{aligned}
\]
We therefore define the velocity gradient in the pressure frame by
\begin{equation}\label{eq:ann-G}
G_0=U_0^T(AU_0-\partial_tU_0),\qquad \bar v_t=G_0\bar v.
\end{equation}

\begin{lemma}[Pressure frame along the central trajectory]\label{lem:ann-pressure-frame}
For every \(0\leq t\leq T_0\),
\begin{equation}\label{eq:ann-pressure-jet}
f_t=Jf,\qquad |f|=|f_t|=1,
\end{equation}
\begin{equation}\label{eq:ann-moving-frame}
U_0(t)=F(t)=R_t,\qquad G_0(t)=0,\qquad |A(t)|=1\leq\tau_0^{-1},
\end{equation}
\begin{equation}\label{eq:ann-framed-fg}
U_0^Tf=\begin{pmatrix}0\\-1\end{pmatrix},\qquad
U_0^Tg=\begin{pmatrix}0\\-2\lambda_0^2\end{pmatrix}.
\end{equation}
Moreover, for all \(0\leq t\leq s\leq T_0\),
\begin{equation}\label{eq:ann-transfer}
U_0(t)^TF(t)^{-T}F(s)^TU_0(s)=I_2.
\end{equation}
\end{lemma}

\begin{proof}
By \eqref{eq:ann-rotation} and \eqref{eq:ann-crest-fg},
\[
f_t(t)=(\partial_t R_t)y_*=JR_ty_*=Jf(t),
\qquad |f_t(t)|=|f(t)|=1.
\]
Also, by \eqref{eq:ann-crest-flow} and \eqref{eq:ann-crest-fg},
\[
f(t)=\begin{pmatrix}\sin t\\-\cos t\end{pmatrix},\qquad
Jf(t)=\begin{pmatrix}\cos t\\\sin t\end{pmatrix}.
\]
Substituting into \eqref{eq:ann-pressure-frame} and using \eqref{eq:ann-crest-frame}, we obtain
\[
U_0(t)=
\begin{pmatrix}\cos t&-\sin t\\\sin t&\cos t\end{pmatrix}
=R_t=F(t).
\]
Since \(A=J\) and \(\partial_t R_t=JR_t\), it follows from \eqref{eq:ann-G} that
\[
G_0=R_t^T(JR_t-\partial_t R_t)=0.
\]
Also, \(0<\tau_0=T_0/2\leq1/2\), so \(|A|=|J|=1\leq\tau_0^{-1}\).

By \eqref{eq:ann-crest-fg} and \eqref{eq:ann-scales},
\[
U_0^Tf=R_t^T R_t y_*=y_*,
\qquad U_0^Tg=2LR_t^T R_t y_*=2\lambda_0^2y_*,
\]
which proves \eqref{eq:ann-framed-fg}.

Finally, since \(F(t)^{-T}=R_t\),
\[
U_0(t)^TF(t)^{-T}F(s)^TU_0(s)
=R_t^TR_tR_s^TR_s=I_2.
\]
\end{proof}

By \eqref{eq:ann-pressure-jet},
\begin{equation}\label{eq:ann-pressure-margin}
\frac34+\frac18\leq |f|\leq\frac54-\frac18,\qquad
|f_t|\leq\frac74-\frac18.
\end{equation}
By \eqref{eq:material-identities}, \eqref{eq:ann-crest-products}, and \eqref{eq:ann-scales},
\begin{equation}\label{eq:ann-real-gradient}
|\nabla_ya_0(y_*)|=|g(0)|=|g(t)|=2\lambda_0^2,\qquad
\tau_0^2|\nabla_ya_0(y_*)|=2N_0^2.
\end{equation}

We now restore the spatial variable \(y\in\R^2\).

\begin{lemma}[Estimates for the density and time derivatives]\label{lem:ann-time}
In Proposition~\ref{prop:ann-gevrey}, decrease the constant \(c\) if necessary and again set \(\delta_0=c/L\).
For any fixed nonnegative integers \(m,k\),
\begin{equation}\label{eq:ann-coeff-mass}
\|a_0\|_{G^2_{\delta_0}(W^{m,\infty})}
+\|\rho_0\|_{G^2_{\delta_0}(W^{m,\infty})}
\leq C_m L^m,
\end{equation}
\begin{equation}\label{eq:ann-mixed-mass}
\begin{aligned}
&\|\partial_t^k X_t\|_{G^2_{\delta_0}(C_tH^m)}
+\|\partial_t^k(F-I_2)\|_{G^2_{\delta_0}(C_tH^m)}\leq C_{m,k},\\
&\|\partial_t^k f\|_{G^2_{\delta_0}(C_tH^m)}
+\|\partial_t^k f\|_{G^2_{\delta_0}(C_tW^{m,\infty})}\leq C_{m,k}L^m.
\end{aligned}
\end{equation}
Here \(c\) is independent of \(m,k,L\), and \(C_m,C_{m,k}\) are independent of \(L\).
\end{lemma}

\begin{proof}
For \(3/4\leq r\leq5/4\),
\[
\left|\frac{\mathrm d^j}{\mathrm dr^j}\frac1r\right|
=\frac{j!}{r^{j+1}}\leq\left(\frac43\right)^{j+1}j!.
\]
By \eqref{eq:ann-bounds}, \eqref{eq:ann-spatial-jets}, and Lemma~\ref{lem:ann-comp-gevrey}, we obtain for \(\rho_0=1/a_0\)
\begin{equation}\label{eq:ann-reciprocal-jets}
\|\nabla_y^n a_0\|_{L^\infty}
+\|\nabla_y^n\rho_0\|_{L^\infty}
\leq C(CL)^n(n!)^2,\qquad n\geq0.
\end{equation}

Fix \(y\) and write \(s=|y|^2\). By \eqref{eq:ann-flow},
\begin{equation}\label{eq:ann-time-jets}
\partial_t^j X(t,y)=\Omega(s)^jJ^j R_{t\Omega(s)}y,\qquad j\geq0.
\end{equation}
For fixed \(j,t\), set
\[
H_{j,t}(r)=r^jJ^jR_{tr}.
\]
For \(0\leq r,t\leq1\), \eqref{eq:ann-rotation} and the Leibniz rule give
\[
\begin{aligned}
|H_{j,t}^{(n)}(r)|
&\leq \sum_{i=0}^{\min\{n,j\}}\binom ni
\frac{j!}{(j-i)!}r^{j-i}t^{n-i}\\
&\leq j!\sum_{i=0}^n\binom ni=2^n j!.
\end{aligned}
\]
In Lemma~\ref{lem:ann-comp-gevrey}, take \(H=H_{j,t}\) and \(h(y)=\Omega(|y|^2)\). By \eqref{eq:ann-spatial-jets}, the following estimate holds uniformly in \(j,t,L\) with a constant \(C\geq1\):
\[
\|\nabla_y^n[H_{j,t}(\Omega(s))]\|_{L^\infty}\leq j!C^n(n!)^2.
\]
For \(j\geq1\), it follows from \eqref{eq:ann-plateau}, \eqref{eq:ann-speed}, and \eqref{eq:ann-time-jets} that
\[
\partial_t^jX=H_{j,t}(\Omega(s))y,\qquad
\partial_t^jX=0\quad\text{for }|y|\geq2.
\]
Since \(\nabla_y y=I_2\) and \(\nabla_y^2 y=0\), the Leibniz rule gives
\[
\begin{aligned}
\|\nabla_y^n\partial_t^jX\|_{L^\infty}
&\leq 2j!C^n(n!)^2+n\,j!C^{n-1}((n-1)!)^2\\
&\leq 3j!C^n(n!)^2,\qquad n\geq1.
\end{aligned}
\]
For \(j\geq1\) and \(n=0\), \eqref{eq:ann-time-jets} and the support bound above give \(|\partial_t^jX|\leq2\). For \(k\geq1\),
\[
\partial_t^k(F-I_2)=\nabla_y\partial_t^k X,\qquad
((n+1)!)^2\leq4^n(n!)^2.
\]
Combining this with the estimates in the proof of Proposition~\ref{prop:ann-gevrey} for the case \(k=0\), we obtain
\[
\|\nabla_y^n\partial_t^kX_t\|_{L^\infty}
+\|\nabla_y^n\partial_t^k(F-I_2)\|_{L^\infty}
\leq C_k C^n(n!)^2.
\]
By \eqref{eq:material-identities} and \(a_0\rho_0=1\),
\[
X_{tt}=-a_0f,\qquad \partial_t^kf=-\rho_0\partial_t^{k+2}X.
\]
Combining this with \eqref{eq:ann-reciprocal-jets} and the product estimate \eqref{eq:ann-product-jets} gives
\[
\|\nabla_y^n\partial_t^kf\|_{L^\infty}
\leq C_k(CL+C)^n(n!)^2\leq C_k(2CL)^n(n!)^2.
\]

For \(h\in\{\partial_t^k X_t,\partial_t^k(F-I_2),\partial_t^k f\}\), the common support bound gives
\[
\|\nabla_y^nh(t)\|_{L^2}\leq2\sqrt\pi\,\|\nabla_y^nh(t)\|_{L^\infty}.
\]
All spatial derivatives are uniformly continuous on \([0,T_0]\times\{|y|\leq2\}\), so they depend continuously on time in both \(L^2\) and \(L^\infty\).

By \eqref{eq:ann-reciprocal-jets} and the preceding estimates, we may make the following choices in \eqref{eq:ann-l2-jets}:
\[
\begin{aligned}
&h\in\{a_0,\rho_0\}, &&r=\infty,\quad\lambda=L,\quad M=C,\\
&h\in\{\partial_t^k X_t,\partial_t^k(F-I_2)\}, &&r=2,\quad\lambda=1,\quad M=C_k,\\
&h=\partial_t^k f, &&r\in\{2,\infty\},\quad\lambda=L,\quad M=C_k.
\end{aligned}
\]
The same \(C_0\) works in all three cases and is independent of \(m,k,L\). Taking \(0<c\leq(64C_0)^{-1}\) and using \(\delta_0=c/L\leq c/\lambda\) and \eqref{eq:ann-gevrey-sum}, we obtain \eqref{eq:ann-coeff-mass} and \eqref{eq:ann-mixed-mass}.
\end{proof}

\begin{proposition}[Choice of initial parameters]\label{prop:ann-scale}
Fix integers \(m\geq6\) and \(k\geq0\). Independently of \(L\), one can choose a constant \(C_{m,k}\geq1\) such that if we set
\begin{equation}\label{eq:ann-budget}
B_0=C_{m,k}L^m
\end{equation}
then each term on the left-hand sides of \eqref{eq:ann-common-mass}, \eqref{eq:ann-coeff-mass}, and \eqref{eq:ann-mixed-mass} is at most \(B_0\), and
\begin{equation}\label{eq:ann-scale-budget}
\max\left\{4,T_0^{-1},\tau_0^{-1},r_L^{-1},\delta_0^{-1},
\lambda_0,\lambda_0^{-1},N_0^2,|\nabla_ya_0(y_*)|\right\}\leq B_0.
\end{equation}
For any prescribed \(N_*\geq1\), we also have, for all sufficiently large \(L\),
\begin{equation}\label{eq:ann-log-small}
N_0\geq N_*,\qquad \log B_0<N_0^{1/12}.
\end{equation}
\end{proposition}

\begin{proof}
By \eqref{eq:ann-reserve-radius}, \eqref{eq:ann-window}, and \(\delta_0=c/L\),
\[
r_L^{-1}=24(1+L)\leq48L,\qquad
\delta_0^{-1}=\frac Lc,\qquad
T_0^{-1}\leq\tau_0^{-1}=\frac2{T_0}.
\]
By \eqref{eq:ann-scales} and \eqref{eq:ann-real-gradient},
\[
\lambda_0^{-1}\leq1\leq\lambda_0\leq L,\qquad
N_0^2=\tau_0^2L\leq L,\qquad
|\nabla_ya_0(y_*)|=2L.
\]
Since \(T_0,c\) are independent of \(L\) and \(L\leq L^m\), we may combine these estimates with \eqref{eq:ann-common-mass}, \eqref{eq:ann-coeff-mass}, and \eqref{eq:ann-mixed-mass}
and increase \(C_{m,k}\) to obtain \eqref{eq:ann-scale-budget}.

Finally, by \eqref{eq:ann-scales},
\[
L\geq\left(\frac{N_*}{\tau_0}\right)^2
\quad\Longrightarrow\quad N_0=\tau_0\sqrt L\geq N_*.
\]
By \eqref{eq:ann-budget},
\[
\begin{aligned}
\frac{\log B_0}{N_0^{1/12}}
&=\frac{\log(C_{m,k}L^m)}{(\tau_0\sqrt L)^{1/12}}\\
&=\frac{\log C_{m,k}+m\log L}{\tau_0^{1/12}L^{1/24}}
\longrightarrow0\qquad(L\to\infty),
\end{aligned}
\]
Thus for all sufficiently large \(L\), \eqref{eq:ann-log-small} holds.
\end{proof}

\section{The iteration scheme and the three shears}\label{sec:stage-shears}
\subsection{Objectives of the iteration and basic hypotheses}\label{subsec:stage-goals}

Fix \(L\) sufficiently large. At step zero we take the annular steady solution in \eqref{eq:ann-solution}, denoted by
\[
(\rho^{(0)},u^{(0)},p^{(0)}).
\]

We fix the initial reciprocal density and the initial position:
\[
a_0(y)=b_L(|y|^2),\qquad
\rho_0(y)=\frac1{a_0(y)},\qquad
y_*=(0,-1).
\]

Given \(T_j^+>0\), let the smooth finite-energy solution at step \(j\) be
\[
(\rho^{(j)},u^{(j)},p^{(j)}),
\qquad 0\leq t\leq T_j^+,
\]
satisfying
\begin{equation}\label{eq:stage-1}
\left\{
\begin{aligned}
&\partial_t\rho^{(j)}
 +(u^{(j)}\cdot\nabla_x)\rho^{(j)}=0,\\
&\rho^{(j)}\bigl(\partial_tu^{(j)}
 +(u^{(j)}\cdot\nabla_x)u^{(j)}\bigr)
 +\nabla_xp^{(j)}=0,\\
&\Div_xu^{(j)}=0,\\
&\rho^{(j)}(0,x)=\rho_0(x).
\end{aligned}
\right.
\end{equation}

The initial density is the same at every step, whereas the initial velocity may depend on \(j\).

As in \eqref{eq:flow-map} and \eqref{eq:frame-fields}, we denote the corresponding flow map and the quantities along particle trajectories by
\[
X^{(j)},\quad F^{(j)},\quad A^{(j)},\quad
f^{(j)},\quad g^{(j)}.
\]
By \eqref{eq:Ft-matrix} and \eqref{eq:material-identities},
\begin{equation}\label{eq:stage-2}
\begin{aligned}
&X^{(j)}(0,y)=y,\qquad \det F^{(j)}=1,\\
&\rho^{(j)}(t,X^{(j)}(t,y))=\rho_0(y),\\
&g^{(j)}(t,y)
 =F^{(j)}(t,y)^{-T}\nabla_ya_0(y).
\end{aligned}
\end{equation}

\begin{definition}[Time intervals and scales of the iteration]\label{def:stage-scales}
Let \(0<T_j^-<T_j^+\). We call \([T_j^-,T_j^+]\) the time interval of step \(j\). Given \(\lambda_j>0\), set
\begin{equation}\label{eq:stage-3}
\begin{aligned}
\tau_j&=T_j^+-T_j^-,
\qquad t_j=\frac{T_j^-+T_j^+}{2},\\
N_j&=\lambda_j\tau_j.
\end{aligned}
\end{equation}
We call \(t_j\) the contact time at step \(j\).
\end{definition}

By \eqref{eq:ann-window} and \eqref{eq:ann-scales}, the initial parameters are
\begin{equation}\label{eq:stage-4}
\begin{aligned}
&T_0^-=\frac{T_0}{2},\qquad
T_0^+=T_0,\qquad
t_0=\frac{3T_0}{4},\\
&\tau_0=\frac{T_0}{2},\qquad
\lambda_0=\sqrt L,\qquad
N_0=\tau_0\sqrt L.
\end{aligned}
\end{equation}

\noindent\textbf{Objectives of the iteration.} Given the solution at step \(j\), we seek a solution at step \(j+1\) with the following properties.

(i) The time interval shrinks and the scale increases:
\begin{equation}\label{eq:stage-5}
\left\{
\begin{aligned}
&T_{j+1}^-=t_j+\tau_{j+1},\\
&0<\tau_{j+1}<\frac14\tau_j,\\
&N_{j+1}\geq2N_j.
\end{aligned}
\right.
\end{equation}

(ii) Writing \(\omega^{(j)}=\curl u^{(j)}\), we have
\begin{equation}\label{eq:stage-6}
\omega^{(j+1)}
\bigl(T_{j+1}^-,X^{(j+1)}(T_{j+1}^-,y_*)\bigr)
\geq N_j.
\end{equation}

(iii) For each fixed integer \(m\geq3\) and all sufficiently large \(N_j\),
\begin{equation}\label{eq:stage-7}
\begin{aligned}
\sup_{0\leq t\leq T_j^-}\biggl(
&\|u^{(j+1)}-u^{(j)}\|_{H^m}
 +\|X^{(j+1)}-X^{(j)}\|_{H^m}\\
&+\|f^{(j+1)}-f^{(j)}\|_{H^m}\\
&+\sum_{k=0}^m
 \|\partial_t^k(X^{(j+1)}-X^{(j)})\|_{W^{m,\infty}}
\biggr)\\
&\hspace{25mm}\leq C_m e^{-\frac34N_j^{1/8}}.
\end{aligned}
\end{equation}
The velocity norm is taken in \(x\), and the norms of the flow map and the pressure gradient \(f^{(j)}\) are taken in \(y\). The constant \(C_m\) is independent of \(j\).

\begin{lemma}[Nested time intervals and growth of the scales]\label{lem:stage-nesting}
If \eqref{eq:stage-5} holds, then
\begin{equation}\label{eq:stage-8}
0<T_j^-<t_j<T_{j+1}^-
<T_{j+1}^+<T_j^+,
\end{equation}
and
\begin{equation}\label{eq:stage-9}
\tau_j\leq4^{-j}\tau_0,\qquad
N_j\geq2^jN_0,\qquad
\lambda_j\geq8^j\lambda_0.
\end{equation}
\end{lemma}

\begin{proof}
By \eqref{eq:stage-3} and \eqref{eq:stage-5},
\[
\begin{aligned}
T_{j+1}^+
&=T_{j+1}^-+\tau_{j+1}\\
&=t_j+2\tau_{j+1}\\
&<t_j+\frac{\tau_j}{2}=T_j^+.
\end{aligned}
\]
Also,
\[
T_j^-<t_j<t_j+\tau_{j+1}
=T_{j+1}^-<T_{j+1}^+,
\]
which proves \eqref{eq:stage-8}.

It follows directly from \eqref{eq:stage-5} that
\[
\tau_j\leq4^{-j}\tau_0,\qquad
N_j\geq2^jN_0.
\]
Thus, by \eqref{eq:stage-3},
\[
\lambda_j
=\frac{N_j}{\tau_j}
\geq\frac{2^jN_0}{4^{-j}\tau_0}
=8^j\lambda_0.
\]
\end{proof}

\begin{lemma}[Persistence of the vorticity lower bound]\label{lem:stage-persistence}
Suppose that \eqref{eq:stage-5}--\eqref{eq:stage-7} hold, with \(m=3\) in \eqref{eq:stage-7}. For \(N_0\) sufficiently large and every \(k\geq j+1\),
\begin{equation}\label{eq:stage-10}
\|\omega^{(k)}(T_{j+1}^-)\|_{L^\infty}
\geq N_j-Ce^{-\frac34N_{j+1}^{1/8}}.
\end{equation}
\end{lemma}

\begin{proof}
By \eqref{eq:stage-6},
\[
\|\omega^{(j+1)}(T_{j+1}^-)\|_{L^\infty}
\geq N_j.
\]

For every \(i\geq j+1\), \eqref{eq:stage-8} gives
\[
0<T_{j+1}^-\leq T_i^-.
\]
The Sobolev embedding \(H^3(\R^2)\hookrightarrow W^{1,\infty}(\R^2)\) and \eqref{eq:stage-7} yield
\[
\begin{aligned}
&\|\omega^{(i+1)}(T_{j+1}^-)
       -\omega^{(i)}(T_{j+1}^-)\|_{L^\infty}\\
&\quad\leq C\|u^{(i+1)}(T_{j+1}^-)
                 -u^{(i)}(T_{j+1}^-)\|_{H^3}\\
&\quad\leq Ce^{-\frac34N_i^{1/8}}.
\end{aligned}
\]

By \eqref{eq:stage-5} and \eqref{eq:stage-9}, for every \(i\geq0\),
\[
\begin{aligned}
\frac{e^{-\frac34N_{i+1}^{1/8}}}
     {e^{-\frac34N_i^{1/8}}}
&=e^{-\frac34(N_{i+1}^{1/8}-N_i^{1/8})}\\
&\leq e^{-\frac34(2^{1/8}-1)N_0^{1/8}}
\leq\frac12,
\end{aligned}
\]
where the last inequality holds for \(N_0\) sufficiently large. Hence, for every integer \(n\geq0\),
\[
\sum_{i=n}^{\infty}e^{-\frac34N_i^{1/8}}
\leq e^{-\frac34N_n^{1/8}}\sum_{i=0}^{\infty}2^{-i}
=2e^{-\frac34N_n^{1/8}}.
\]
Taking \(n=j+1\) and summing the bounds on the vorticity differences, we obtain
\[
\begin{aligned}
&\|\omega^{(k)}(T_{j+1}^-)
       -\omega^{(j+1)}(T_{j+1}^-)\|_{L^\infty}\\
&\quad\leq C\sum_{i=j+1}^{k-1}
                    e^{-\frac34N_i^{1/8}}
\leq 2Ce^{-\frac34N_{j+1}^{1/8}}.
\end{aligned}
\]
The triangle inequality now gives \eqref{eq:stage-10}.
\end{proof}

We henceforth fix the solution at step \(j\) and write
\[
\begin{gathered}
X=X^{(j)},\quad F=F^{(j)},\quad
A=A^{(j)},\quad \omega=\omega^{(j)},\\
f=f^{(j)},\qquad g=g^{(j)},\\
T^-=T_j^-,\quad T^+=T_j^+,\quad
t_c=t_j,\quad \tau=\tau_j,\quad
\lambda=\lambda_j,\quad N=N_j.
\end{gathered}
\]

We fix the initial position \(y_*\) and suppress the second argument of \(F,A,f,g\).

As in \eqref{eq:ann-pressure-frame} and \eqref{eq:ann-G}, whenever \(|f|>0\) we define the pressure frame and the velocity gradient in this frame by
\begin{equation}\label{eq:stage-11}
U_j=\left(\frac{Jf}{|f|},-\frac{f}{|f|}\right),
\qquad
G_j=U_j^T(AU_j-\partial_tU_j).
\end{equation}

For the standard basis vectors \(e_1=(1,0)^T\) and \(e_2=(0,1)^T\), define the fixed covectors
\begin{equation}\label{eq:stage-12}
H_i=F(t_c)^TU_j(t_c)e_i,\qquad i=1,2,
\end{equation}
and the transported covectors
\begin{equation}\label{eq:stage-13}
h_i(t)=U_j(t)^TF(t)^{-T}H_i,
\qquad i=1,2.
\end{equation}

\begin{definition}[Basic hypotheses along the central trajectory]\label{def:stage-center}
Let \(C_g\geq1\) be independent of the step of the iteration. Choose the parameters so that
\begin{equation}\label{eq:stage-14}
0<\tau\leq1,\qquad
N=\lambda\tau\geq2,\qquad
\sigma\geq N^2.
\end{equation}

We impose the following conditions along the central trajectory.

(i) There exists \(\theta\geq1/16\) such that, for all \(0\leq t\leq T^+\),
\begin{equation}\label{eq:stage-15}
\frac34+\theta\leq |f(t)|\leq\frac54-\theta,
\qquad
|f_t(t)|\leq\frac74-\theta.
\end{equation}

(ii) For all \(T^-\leq t\leq T^+\) and \(1\leq i,k\leq2\),
\begin{equation}\label{eq:stage-16}
|A_{ik}(t)|\leq\frac{C_g}{\tau},
\qquad
|(G_j)_{ik}(t)|\leq\frac{C_g}{\tau},
\end{equation}
and
\begin{equation}\label{eq:stage-17}
-\frac{C_g}{N^2\tau}
\leq(G_j)_{12}(t)\leq0,\qquad
0\leq(G_j)_{21}(t)\leq\frac{C_g}{\sigma\tau}.
\end{equation}

(iii) At the contact time \(t_c\),
\begin{equation}\label{eq:stage-18}
\begin{aligned}
&\lambda^2\leq
 -(U_j^Tg)_2(t_c)\leq12\lambda^2,\\
&0\leq(U_j^Tg)_1(t_c)
 \leq\frac{C_g\lambda^2}{\sigma}.
\end{aligned}
\end{equation}

(iv) There exists \(B\geq1\) such that
\begin{equation}\label{eq:stage-19}
\max\{\lambda,\lambda^{-1},t_c\}\leq B,
\qquad
\log B\leq N^{1/12},
\end{equation}
and, for all \(0\leq t\leq t_c\) and \(1\leq i,k\leq2\),
\begin{equation}\label{eq:stage-20}
(h_1)_1(t)\geq B^{-1},\qquad
(h_2)_1(t)\geq0,\qquad
|F_{ik}(t)|\leq B.
\end{equation}
\end{definition}

\begin{proposition}[The basic hypotheses for the annular steady solution]\label{prop:stage-initial}
For \(L\) sufficiently large, the annular steady solution constructed in Section~\ref{sec:annular} satisfies Definition~\ref{def:stage-center} with
\begin{equation}\label{eq:stage-21}
\lambda=\lambda_0,\quad
\tau=\tau_0,\quad
\sigma=N_0^2,\quad
\theta=\frac18,\quad B=B_0.
\end{equation}
\end{proposition}

\begin{proof}
By \eqref{eq:ann-initial-time}, \eqref{eq:ann-window}, and \eqref{eq:ann-scales},
\[
0<\tau_0=\frac{T_0}{2}\leq\frac12,
\qquad
N_0=\tau_0\sqrt L\longrightarrow\infty.
\]
Thus \eqref{eq:stage-14} holds for \(L\) sufficiently large. Taking \(\theta=1/8\) in \eqref{eq:ann-pressure-margin} gives \eqref{eq:stage-15}.

By \eqref{eq:ann-crest-frame} and \eqref{eq:ann-moving-frame},
\[
A=J,\qquad G_0=0.
\]
Hence
\[
|A_{ik}|\leq1\leq\frac{C_g}{\tau_0},
\qquad (G_0)_{ik}=0,
\]
which gives \eqref{eq:stage-16} and \eqref{eq:stage-17}.

By \eqref{eq:ann-framed-fg},
\[
U_0^Tg=
\begin{pmatrix}
0\\-2\lambda_0^2
\end{pmatrix}.
\]
Thus
\[
\begin{aligned}
\lambda_0^2
&\leq-(U_0^Tg)_2=2\lambda_0^2
\leq12\lambda_0^2,\\
0&=(U_0^Tg)_1
\leq\frac{C_g\lambda_0^2}{N_0^2},
\end{aligned}
\]
proving \eqref{eq:stage-18}.

By \eqref{eq:ann-transfer}, \eqref{eq:stage-12}, and \eqref{eq:stage-13},
\[
\begin{aligned}
h_i(t)
&=U_0(t)^TF(t)^{-T}
  F(t_c)^TU_0(t_c)e_i\\
&=e_i,\qquad i=1,2.
\end{aligned}
\]
It follows that
\[
(h_1)_1(t)=1,\qquad (h_2)_1(t)=0.
\]
Moreover, by \eqref{eq:ann-crest-frame},
\[
F(t)=R_t,\qquad |F_{ik}(t)|\leq1.
\]
Together with \eqref{eq:ann-scale-budget} and \eqref{eq:ann-log-small}, this proves \eqref{eq:stage-19} and \eqref{eq:stage-20}.
\end{proof}

\subsection{The pressure frame and transport of covectors}\label{subsec:frame-transport}

Suppose the central trajectory satisfies Definition~\ref{def:stage-center}. By \eqref{eq:stage-11},
\begin{equation}\label{eq:stage-22}
U_j^TU_j=I_2,\qquad
\det U_j=1,\qquad
U_j^Tf=\begin{pmatrix}0\\-|f|\end{pmatrix}.
\end{equation}

\begin{lemma}[Vorticity production in the pressure frame]\label{lem:stage-vorticity}
Along the central trajectory,
\begin{equation}\label{eq:stage-23}
\begin{aligned}
\frac{\mathrm d}{\mathrm dt}\omega(t,X(t,y_*))
&=|f|(U_j^Tg)_1,\\
f\cdot g&=-|f|(U_j^Tg)_2.
\end{aligned}
\end{equation}
\end{lemma}

\begin{proof}
By \eqref{eq:vorticity-production} and \eqref{eq:stage-22},
\[
\begin{aligned}
\frac{\mathrm d}{\mathrm dt}\omega(t,X(t,y_*))
&=\det(f,g)\\
&=\det(U_j^Tf,U_j^Tg)\\
&=\det\begin{pmatrix}
0&(U_j^Tg)_1\\
-|f|&(U_j^Tg)_2
\end{pmatrix}\\
&=|f|(U_j^Tg)_1.
\end{aligned}
\]
On the other hand,
\[
f\cdot g
=(U_j^Tf)\cdot(U_j^Tg)
=-|f|(U_j^Tg)_2.
\]
\end{proof}

In particular, by \eqref{eq:ann-pressure-jet} and \eqref{eq:ann-framed-fg}, the solution at step zero satisfies
\begin{equation}\label{eq:stage-24}
\begin{aligned}
\frac{\mathrm d}{\mathrm dt}
\omega^{(0)}(t,X^{(0)}(t,y_*))&=0,\\
f^{(0)}(t,y_*)\cdot g^{(0)}(t,y_*)&=2\lambda_0^2.
\end{aligned}
\end{equation}

\begin{lemma}[Transport equation for covectors]\label{lem:stage-covector}
For any fixed vector \(H\in\R^2\), let
\begin{equation}\label{eq:stage-25}
h(t)=U_j(t)^TF(t)^{-T}H.
\end{equation}
Then
\begin{equation}\label{eq:stage-26}
h_t=-G_j^Th.
\end{equation}
For all \(0\leq t,s\leq T^+\),
\begin{equation}\label{eq:stage-27}
h(t)=U_j(t)^TF(t)^{-T}F(s)^TU_j(s)h(s).
\end{equation}
\end{lemma}

\begin{proof}
By \eqref{eq:inverse-transpose},
\[
(F^{-T})_t=-A^TF^{-T}.
\]
Differentiating \eqref{eq:stage-25} with respect to \(t\), we obtain
\[
\begin{aligned}
h_t
&=(\partial_tU_j)^TF^{-T}H
  +U_j^T(F^{-T})_tH\\
&=(\partial_tU_j)^TF^{-T}H
  -U_j^TA^TF^{-T}H.
\end{aligned}
\]
By \eqref{eq:stage-22} and \eqref{eq:stage-25},
\[
F^{-T}H=U_jh.
\]
Thus
\[
\begin{aligned}
h_t
&=\bigl((\partial_tU_j)^TU_j
        -U_j^TA^TU_j\bigr)h\\
&=-\bigl(U_j^TAU_j
          -U_j^T\partial_tU_j\bigr)^Th\\
&=-G_j^Th,
\end{aligned}
\]
where the last equality follows from \eqref{eq:stage-11}.

Also, by \eqref{eq:stage-25},
\[
H=F(s)^TU_j(s)h(s).
\]
Substituting back into \eqref{eq:stage-25} gives \eqref{eq:stage-27}.
\end{proof}

\begin{corollary}\label{cor:stage-basis}
The covectors \(h_1,h_2\) defined by \eqref{eq:stage-12} and \eqref{eq:stage-13} satisfy
\begin{equation}\label{eq:stage-28}
\left\{
\begin{aligned}
&\partial_th_i=-G_j^Th_i,\\
&h_i(t_c)=e_i,
\end{aligned}
\right.
\qquad i=1,2,
\end{equation}
and
\begin{equation}\label{eq:stage-29}
\det(H_1,H_2)=1,\qquad
\det(h_1(t),h_2(t))=1.
\end{equation}
\end{corollary}

\begin{proof}
Taking \(H=H_1,H_2\) in Lemma~\ref{lem:stage-covector} gives the two transport equations. By \eqref{eq:stage-12} and \eqref{eq:stage-13},
\[
\begin{aligned}
h_i(t_c)
&=U_j(t_c)^TF(t_c)^{-T}
  F(t_c)^TU_j(t_c)e_i\\
&=U_j(t_c)^TU_j(t_c)e_i=e_i.
\end{aligned}
\]
Moreover, \eqref{eq:Ft-matrix} and \eqref{eq:stage-22} give
\[
\begin{aligned}
\det(H_1,H_2)
&=\det(F(t_c)^TU_j(t_c))=1,\\
\det(h_1(t),h_2(t))
&=\det(U_j(t)^TF(t)^{-T})
  \det(H_1,H_2)=1.
\end{aligned}
\]
\end{proof}

\begin{lemma}[Directional estimates near the contact time]\label{lem:stage-directions}
Let
\begin{equation}\label{eq:stage-30}
c_g=\frac1{16(1+C_g)}.
\end{equation}
For \(|t-t_c|\leq c_g\tau\) and \(i=1,2\),
\begin{equation}\label{eq:stage-31}
\frac12\leq|h_i(t)|^2\leq2,
\qquad
\frac78\leq(h_i)_i(t)\leq\frac98.
\end{equation}

For \(t_c-c_g\tau\leq t\leq t_c\),
\begin{equation}\label{eq:stage-32}
\begin{aligned}
0\leq-(h_1)_2(t)
&\leq\frac{2C_g(t_c-t)}{N^2\tau},\\
0\leq(h_2)_1(t)
&\leq\frac{2C_g(t_c-t)}{\sigma\tau}.
\end{aligned}
\end{equation}

For \(t_c\leq t\leq t_c+c_g\tau\),
\begin{equation}\label{eq:stage-33}
\begin{aligned}
0\leq(h_1)_2(t)
&\leq\frac{2C_g(t-t_c)}{N^2\tau},\\
0\leq-(h_2)_1(t)
&\leq\frac{2C_g(t-t_c)}{\sigma\tau}.
\end{aligned}
\end{equation}
\end{lemma}

\begin{proof}
By \eqref{eq:stage-3} and \eqref{eq:stage-30},
\[
[t_c-c_g\tau,t_c+c_g\tau]\subset[T^-,T^+].
\]

We first prove \eqref{eq:stage-31}. Fix \(i\in\{1,2\}\) and write \(v=h_i\). By \eqref{eq:stage-28},
\[
v_k(t)=v_k(t_c)
-\int_{t_c}^t\sum_{\ell=1}^2(G_j)_{\ell k}(s)
v_\ell(s)\,\mathrm ds.
\]
Set
\[
M_v=\sup_{|t-t_c|\leq c_g\tau}
\bigl(|v_1(t)|+|v_2(t)|\bigr).
\]
By \eqref{eq:stage-16}, \eqref{eq:stage-28}, and \eqref{eq:stage-30},
\[
\begin{aligned}
|v_1(t)|+|v_2(t)|
&\leq |v_1(t_c)|+|v_2(t_c)|
     +\frac{2C_g|t-t_c|}{\tau}M_v\\
&\leq1+2C_gc_gM_v
\leq1+\frac18M_v.
\end{aligned}
\]
Taking the supremum gives
\[
M_v\leq1+\frac18M_v,\qquad M_v\leq\frac87.
\]
Substituting this bound into the integral formula for each component yields
\[
\begin{aligned}
|v_k(t)-v_k(t_c)|
&\leq\frac{C_g|t-t_c|}{\tau}M_v\\
&\leq\frac87C_gc_g
=\frac{C_g}{14(1+C_g)}
\leq\frac18.
\end{aligned}
\]
Combining this with \eqref{eq:stage-28}, we obtain
\[
\begin{aligned}
&\frac78\leq(h_1)_1(t)\leq\frac98,
\qquad |(h_1)_2(t)|\leq\frac18,\\
&\frac78\leq(h_2)_2(t)\leq\frac98,
\qquad |(h_2)_1(t)|\leq\frac18.
\end{aligned}
\]
Thus
\[
\frac12<
\left(\frac78\right)^2
\leq |h_i(t)|^2
\leq\left(\frac98\right)^2+\left(\frac18\right)^2<2.
\]
This proves \eqref{eq:stage-31}.

We next estimate \((h_1)_2\) and \((h_2)_1\). By \eqref{eq:stage-28},
\begin{equation}\label{eq:stage-34}
\left\{
\begin{aligned}
&\partial_t(h_1)_2+(G_j)_{22}(h_1)_2
=-(G_j)_{12}(h_1)_1,\\
&(h_1)_2(t_c)=0,
\end{aligned}
\right.
\end{equation}
and
\begin{equation}\label{eq:stage-35}
\left\{
\begin{aligned}
&\partial_t(h_2)_1+(G_j)_{11}(h_2)_1
=-(G_j)_{21}(h_2)_2,\\
&(h_2)_1(t_c)=0.
\end{aligned}
\right.
\end{equation}

Multiplying \eqref{eq:stage-34} by the integrating factor
\[
\exp\left(\int_{t_c}^t(G_j)_{22}(s)\,\mathrm ds\right),
\]
gives
\[
\begin{aligned}
&\frac{\mathrm d}{\mathrm dt}
\left[
e^{\int_{t_c}^t(G_j)_{22}(s)\,\mathrm ds}(h_1)_2(t)
\right]\\
&\qquad=-e^{\int_{t_c}^t(G_j)_{22}(s)\,\mathrm ds}
(G_j)_{12}(t)(h_1)_1(t).
\end{aligned}
\]
Integrating from \(t\) to \(t_c\), we obtain
\begin{equation}\label{eq:stage-36}
(h_1)_2(t)
=\int_t^{t_c}
e^{\int_t^s(G_j)_{22}(r)\,\mathrm dr}
(G_j)_{12}(s)(h_1)_1(s)\,\mathrm ds.
\end{equation}
Similarly, \eqref{eq:stage-35} yields
\begin{equation}\label{eq:stage-37}
(h_2)_1(t)
=\int_t^{t_c}
e^{\int_t^s(G_j)_{11}(r)\,\mathrm dr}
(G_j)_{21}(s)(h_2)_2(s)\,\mathrm ds.
\end{equation}

For \(t_c-c_g\tau\leq t\leq s\leq t_c\), \eqref{eq:stage-16} gives
\[
\left|\int_t^s(G_j)_{ii}(r)\,\mathrm dr\right|
\leq\frac{C_g|s-t|}{\tau}
\leq C_gc_g\leq\frac1{16}.
\]
Combining this with \eqref{eq:stage-17}, \eqref{eq:stage-31}, and \eqref{eq:stage-36}, we obtain
\[
\begin{aligned}
0\leq-(h_1)_2(t)
&\leq e^{1/16}
\frac{C_g}{N^2\tau}
\int_t^{t_c}(h_1)_1(s)\,\mathrm ds\\
&\leq\frac98e^{1/16}
\frac{C_g(t_c-t)}{N^2\tau}\\
&\leq\frac{2C_g(t_c-t)}{N^2\tau}.
\end{aligned}
\]
Similarly, by \eqref{eq:stage-37},
\[
\begin{aligned}
0\leq(h_2)_1(t)
&\leq e^{1/16}\frac{C_g}{\sigma\tau}
\int_t^{t_c}(h_2)_2(s)\,\mathrm ds\\
&\leq\frac98e^{1/16}
\frac{C_g(t_c-t)}{\sigma\tau}\\
&\leq\frac{2C_g(t_c-t)}{\sigma\tau}.
\end{aligned}
\]
This proves \eqref{eq:stage-32}.

For \(t_c\leq t\leq t_c+c_g\tau\), we reverse the limits of integration in \eqref{eq:stage-36} and \eqref{eq:stage-37}:
\[
\int_t^{t_c}=-\int_{t_c}^t.
\]
By \eqref{eq:stage-16}, \eqref{eq:stage-17}, and \eqref{eq:stage-31},
\[
\begin{aligned}
0\leq(h_1)_2(t)
&\leq\frac98e^{1/16}
\frac{C_g(t-t_c)}{N^2\tau},\\
0\leq-(h_2)_1(t)
&\leq\frac98e^{1/16}
\frac{C_g(t-t_c)}{\sigma\tau}.
\end{aligned}
\]
Thus \eqref{eq:stage-33} holds.
\end{proof}

\begin{proposition}[The gradient of the reciprocal density and the shear directions]\label{prop:stage-directions}
For all \(0\leq t\leq T^+\),
\begin{equation}\label{eq:stage-38}
U_j(t)^Tg(t)
=(U_j^Tg)_1(t_c)h_1(t)
 +(U_j^Tg)_2(t_c)h_2(t).
\end{equation}
Moreover,
\begin{equation}\label{eq:stage-39}
\begin{aligned}
\det(\nabla_ya_0(y_*),H_1)
&=-(U_j^Tg)_2(t_c),\\
\det(\nabla_ya_0(y_*),H_2)
&=(U_j^Tg)_1(t_c).
\end{aligned}
\end{equation}
Hence
\begin{equation}\label{eq:stage-40}
\begin{aligned}
\lambda^2
&\leq\det(\nabla_ya_0(y_*),H_1)
\leq12\lambda^2,\\
0&\leq\det(\nabla_ya_0(y_*),H_2)
\leq\frac{C_g\lambda^2}{\sigma}.
\end{aligned}
\end{equation}
\end{proposition}

\begin{proof}
By \eqref{eq:material-identities},
\[
g(t_c)=F(t_c)^{-T}\nabla_ya_0(y_*).
\]
Thus, by \eqref{eq:stage-12} and \eqref{eq:stage-22},
\begin{equation}\label{eq:stage-41}
\begin{aligned}
\nabla_ya_0(y_*)
&=F(t_c)^Tg(t_c)\\
&=F(t_c)^TU_j(t_c)U_j(t_c)^Tg(t_c)\\
&=(U_j^Tg)_1(t_c)H_1
 +(U_j^Tg)_2(t_c)H_2.
\end{aligned}
\end{equation}

Multiplying \eqref{eq:stage-41} on the left by \(U_j(t)^TF(t)^{-T}\) and using \eqref{eq:material-identities} and \eqref{eq:stage-13} gives \eqref{eq:stage-38}.

By \eqref{eq:stage-29} and \eqref{eq:stage-41},
\[
\begin{aligned}
\det(\nabla_ya_0(y_*),H_1)
&=(U_j^Tg)_2(t_c)\det(H_2,H_1)\\
&=-(U_j^Tg)_2(t_c),\\
\det(\nabla_ya_0(y_*),H_2)
&=(U_j^Tg)_1(t_c)\det(H_1,H_2)\\
&=(U_j^Tg)_1(t_c).
\end{aligned}
\]
Combining this with \eqref{eq:stage-18} gives \eqref{eq:stage-40}.
\end{proof}

For any \(\varepsilon>0\), linearity of the determinant in its second column and \eqref{eq:stage-40} give
\begin{equation}\label{eq:stage-42}
\varepsilon\lambda^2
\leq\det(\nabla_ya_0(y_*),H_2+\varepsilon H_1)
\leq\left(12\varepsilon+\frac{C_g}{\sigma}\right)\lambda^2.
\end{equation}

\subsection{Area-preserving shears and the vorticity equation}\label{subsec:single-shear}

We keep the initial position \(y_*\) fixed. By \eqref{eq:Ft-matrix}, \eqref{eq:material-identities}, \eqref{eq:g-omega}, and \eqref{eq:vorticity-production},
\[
\begin{aligned}
\omega(t,X(t,y_*))
&=(F_tF^{-1})_{21}-(F_tF^{-1})_{12},\\
\frac{\mathrm d}{\mathrm dt}\omega(t,X(t,y_*))
&=\det\bigl(f,F^{-T}\nabla_ya_0(y_*)\bigr).
\end{aligned}
\]
Under the constraint \(\det P(t)=1\), we define the reference vorticity of a smooth two-by-two matrix function \(P\) by
\begin{equation}\label{eq:stage-43}
\xi=(P_tP^{-1})_{21}-(P_tP^{-1})_{12}.
\end{equation}
At step \(j\), we keep \(f\) and its pressure frame \(U_j\) fixed and consider the reference vorticity equation
\begin{equation}\label{eq:stage-44}
\xi'=\det\bigl(f,P^{-T}\nabla_ya_0(y_*)\bigr).
\end{equation}
When \(P=F\), we have \(\xi(t)=\omega(t,X(t,y_*))\), so \eqref{eq:stage-44} holds.

\begin{definition}[Area-preserving shear]\label{def:stage-shear}
Let \(K\in\R^2\setminus\{0\}\) be independent of time and let \(\mu\) be smooth with \(\mu(0)=0\). Set
\begin{equation}\label{eq:stage-45}
S(K,\mu)=I_2+\mu JK\otimes K,\qquad
\widetilde P=P S(K,\mu).
\end{equation}
Here \((v\otimes w)z=(w\cdot z)v\). Denote the reference vorticity of \(\widetilde P\) by \(\widetilde\xi\), and set
\begin{equation}\label{eq:stage-46}
\kappa=U_j^TP^{-T}K,\qquad
d=\det(\nabla_ya_0(y_*),K).
\end{equation}
\end{definition}

\begin{lemma}[Covectors after a shear]\label{lem:stage-shear-transport}
The shear defined by \eqref{eq:stage-45} satisfies
\begin{equation}\label{eq:stage-47}
\begin{aligned}
\det\widetilde P&=1,\qquad \widetilde P(0)=P(0),\\
S(K,\mu)^{-1}&=S(K,-\mu).
\end{aligned}
\end{equation}
For every \(H\in\R^2\),
\begin{equation}\label{eq:stage-48}
U_j^T\widetilde P^{-T}H
=U_j^TP^{-T}H+\mu\det(H,K)\kappa.
\end{equation}
In particular,
\begin{equation}\label{eq:stage-49}
\begin{aligned}
U_j^T\widetilde P^{-T}K&=\kappa,\\
\widetilde P^{-T}\nabla_ya_0(y_*)-P^{-T}\nabla_ya_0(y_*)
&=\mu d\,U_j\kappa.
\end{aligned}
\end{equation}
\end{lemma}

\begin{proof}
Write \(K=(k_1,k_2)^T\). Since \(J K=(-k_2,k_1)^T\),
\[
S(K,\mu)=
\begin{pmatrix}
1-\mu k_1k_2&-\mu k_2^2\\
\mu k_1^2&1+\mu k_1k_2
\end{pmatrix}.
\]
Thus
\[
\begin{aligned}
\det S(K,\mu)
&=(1-\mu k_1k_2)(1+\mu k_1k_2)+\mu^2k_1^2k_2^2\\
&=1-\mu^2k_1^2k_2^2+\mu^2k_1^2k_2^2=1.
\end{aligned}
\]
Since \(K\cdot JK=0\),
\[
(JK\otimes K)^2=(K\cdot JK)JK\otimes K=0.
\]
Hence
\[
S(K,\mu)S(K,-\mu)=I_2-\mu^2(JK\otimes K)^2=I_2.
\]
Together with \(\det P=1\) and \(\mu(0)=0\), this gives \eqref{eq:stage-47}.

Since \(JK\cdot H=-\det(H,K)\),
\[
\begin{aligned}
\widetilde P^{-T}H
&=P^{-T}S(K,\mu)^{-T}H\\
&=P^{-T}(I_2-\mu K\otimes JK)H\\
&=P^{-T}\bigl(H-\mu(JK\cdot H)K\bigr)\\
&=P^{-T}H+\mu\det(H,K)P^{-T}K.
\end{aligned}
\]
Multiplying on the left by \(U_j^T\) and using \eqref{eq:stage-46} gives \eqref{eq:stage-48}. Taking \(H=K\) and \(H=\nabla_ya_0(y_*)\) in turn and using \(\det(K,K)=0\) and \(U_jU_j^T=I_2\) gives \eqref{eq:stage-49}.
\end{proof}

For the original flow map \(X\), let
\[
\Phi(t,y)=y+\mu(t)\bigl(K\cdot(y-y_*)\bigr)JK,\qquad
\widetilde X(t,y)=X(t,\Phi(t,y)).
\]
Since \(\Phi(t,y_*)=y_*\) and \(\nabla_y\Phi=S(K,\mu)\),
\[
\begin{aligned}
\nabla_y\widetilde X(t,y)&=F(t,\Phi(t,y))S(K,\mu),\\
\det\nabla_y\widetilde X(t,y)&=1,\\
\nabla_y\widetilde X(t,y_*)&=F(t,y_*)S(K,\mu).
\end{aligned}
\]
Moreover, since \(\Phi(t,y_*)=y_*\) for all \(t\),
\[
\partial_t\Phi(t,y_*)=0,\qquad
\partial_t\widetilde X(t,y_*)=\partial_t X(t,y_*).
\]

\begin{lemma}[Increments in the velocity gradient and vorticity]\label{lem:stage-shear-curl}
The changes induced by the shear are given by
\begin{equation}\label{eq:stage-50}
\widetilde P_t\widetilde P^{-1}-P_tP^{-1}
=\mu' J(P^{-T}K)\otimes(P^{-T}K),
\end{equation}
\begin{equation}\label{eq:stage-51}
\widetilde\xi-\xi=\mu'|\kappa|^2.
\end{equation}
\end{lemma}

\begin{proof}
Write \(S=S(K,\mu)\). By \eqref{eq:stage-45} and \eqref{eq:stage-47},
\[
\begin{aligned}
\widetilde P_t\widetilde P^{-1}
&=(P_tS+PS_t)S^{-1}P^{-1}\\
&=P_tP^{-1}+PS_tS^{-1}P^{-1},\\
S_tS^{-1}
&=\mu'(JK\otimes K)(I_2-\mu JK\otimes K)\\
&=\mu'JK\otimes K-\mu\mu'(JK\otimes K)^2\\
&=\mu'JK\otimes K.
\end{aligned}
\]
Since \(\det P=1\),
\[
PJP^T
=\begin{pmatrix}0&-\det P\\ \det P&0\end{pmatrix}
=J,\qquad PJ=JP^{-T}.
\]
For any \(z\in\R^2\),
\[
\begin{aligned}
P(JK\otimes K)P^{-1}z
&=(K\cdot P^{-1}z)PJK\\
&=(P^{-T}K\cdot z)J(P^{-T}K)\\
&=\bigl(J(P^{-T}K)\otimes(P^{-T}K)\bigr)z.
\end{aligned}
\]
Substitution gives \eqref{eq:stage-50}.

Write \(w=P^{-T}K=(w_1,w_2)^T\). By \eqref{eq:stage-22} and \eqref{eq:stage-46},
\[
Jw\otimes w
=\begin{pmatrix}
-w_1w_2&-w_2^2\\ w_1^2&w_1w_2
\end{pmatrix},\qquad
|w|^2=|U_j^Tw|^2=|\kappa|^2.
\]
By \eqref{eq:stage-43} and \eqref{eq:stage-50},
\[
\widetilde\xi-\xi
=\mu'\bigl(w_1^2-(-w_2^2)\bigr)
=\mu'|w|^2=\mu'|\kappa|^2.
\]
\end{proof}

\begin{proposition}[Amplitude equation for a single shear]\label{prop:stage-pair}
Suppose \(P\) satisfies \eqref{eq:stage-44}. Define the shear flux by
\begin{equation}\label{eq:stage-52}
V=\widetilde\xi-\xi.
\end{equation}
Then \(\widetilde P\) satisfies \eqref{eq:stage-44} if and only if
\begin{equation}\label{eq:stage-53}
\left\{\begin{aligned}
\mu'&=\frac{V}{|\kappa|^2},\\
V'&=|f|\,d\,(\kappa)_1\mu,\\
\mu(0)&=0.
\end{aligned}\right.
\end{equation}
\end{proposition}

\begin{proof}
Since \(K\ne0\) and \(U_j,P\) are invertible, \(\kappa\ne0\). The first equation follows from \eqref{eq:stage-51} and \eqref{eq:stage-52}.

By \eqref{eq:stage-49} and \eqref{eq:stage-22},
\[
\begin{aligned}
&\det(f,\widetilde P^{-T}\nabla_ya_0(y_*))
 -\det(f,P^{-T}\nabla_ya_0(y_*))\\
&\qquad=\det\bigl(f,\widetilde P^{-T}\nabla_ya_0(y_*)-P^{-T}\nabla_ya_0(y_*)\bigr)\\
&\qquad=\mu d\det(f,U_j\kappa)
=\mu d\det(U_j^Tf,\kappa)\\
&\qquad=\mu d\det\begin{pmatrix}0&(\kappa)_1\\-|f|&(\kappa)_2\end{pmatrix}
=|f|\,d\,(\kappa)_1\mu.
\end{aligned}
\]
Thus, by \eqref{eq:stage-44} and \eqref{eq:stage-52},
\[
\begin{aligned}
&\widetilde\xi'-\det(f,\widetilde P^{-T}\nabla_ya_0(y_*))\\
&\qquad=\xi'+V'-\det(f,\widetilde P^{-T}\nabla_ya_0(y_*))\\
&\qquad=V'-|f|\,d\,(\kappa)_1\mu.
\end{aligned}
\]
The left-hand side vanishes if and only if the second equation in \eqref{eq:stage-53} holds.
\end{proof}

Eliminating \(V\) gives
\begin{equation}\label{eq:stage-54}
\frac{\mathrm d}{\mathrm dt}\bigl(|\kappa|^2\mu'\bigr)
=|f|\,d\,(\kappa)_1\mu.
\end{equation}
For fixed \(P,K\), the system \eqref{eq:stage-53} is linear and homogeneous. For any constant \(\alpha\), if \((\mu,V)\) is a solution, then so is \((\alpha\mu,\alpha V)\).

\subsection{The three shears and the contact conditions}\label{subsec:three-shears}

We retain the hypotheses of Definition~\ref{def:stage-center}. Independently of \(j\), fix a sufficiently large positive integer \(\nu\) and set
\begin{equation}\label{eq:stage-55}
\varepsilon=N^{-1/4},\qquad R=N^\nu,\qquad Q=\lambda R.
\end{equation}
For \(N\geq\max\{2,C_g^{4/7}\}\), \eqref{eq:stage-14} gives
\begin{equation}\label{eq:stage-56}
0<\varepsilon<1,\qquad
\frac{C_g}{\sigma}\leq\frac{C_g}{N^2}\leq N^{-1/4}=\varepsilon.
\end{equation}

\begin{lemma}[Normalization at the contact time]\label{lem:stage-normalization}
Suppose that \(\kappa\) is smooth on \([0,T^+]\), that \(d>0\), and that
\[
|\kappa(t)|>0\quad(0\leq t\leq T^+),\qquad
(\kappa)_1(t)\geq0\quad(0\leq t\leq t_c).
\]
Given \(q>0\), supplement \eqref{eq:stage-53} with either of the following conditions:
\begin{equation}\label{eq:stage-57}
\mu(t_c)=q\qquad\text{or}\qquad V(t_c)=q.
\end{equation}
Each condition determines a unique solution on \([0,T^+]\), and in either case
\begin{equation}\label{eq:stage-58}
V(t)>0,\qquad \mu'(t)>0,\qquad V'(t)\geq0
\quad(0\leq t\leq t_c).
\end{equation}
\end{lemma}

\begin{proof}
Take the initial data \(\mu(0)=0,\ V(0)=1\). By the existence and uniqueness theorem for linear ordinary differential equations, the initial value problem on \([0,T^+]\) has a unique solution \((\mu_*,V_*)\). By \eqref{eq:stage-53},
\[
\begin{aligned}
\mu_*(t)&=\int_0^t \frac{V_*(s)}{|\kappa(s)|^2}\,\mathrm ds,\\
V_*(t)&=1+\int_0^t |f(s)|\,d\,(\kappa)_1(s)\mu_*(s)\,\mathrm ds.
\end{aligned}
\]
If \(V_*\) has a zero in \((0,t_c]\), let \(t_*\) be its first zero. Then \(V_*(t)>0\) on \([0,t_*)\), so
\[
\mu_*(t)=\int_0^t\frac{V_*(s)}{|\kappa(s)|^2}\,\mathrm ds>0
\qquad(0<t\leq t_*).
\]
It follows that
\[
0=V_*(t_*)=1+\int_0^{t_*}|f(s)|\,d\,(\kappa)_1(s)\mu_*(s)\,\mathrm ds\geq1,
\]
a contradiction. Thus on \([0,t_c]\) we have \(V_*>0\), and hence
\[
\mu_*'=\frac{V_*}{|\kappa|^2}>0,\qquad
V_*'=|f|\,d\,(\kappa)_1\mu_*\geq0.
\]

By linearity and uniqueness for the initial value problem, every solution of \eqref{eq:stage-53} has the form
\[
(\mu,V)=V(0)(\mu_*,V_*).
\]
Since \(\mu_*(t_c)>0,\ V_*(t_c)\geq1\), the two contact conditions in \eqref{eq:stage-57} give, respectively,
\[
V(0)=\frac q{\mu_*(t_c)}>0
\quad\text{or}\quad
V(0)=\frac q{V_*(t_c)}>0.
\]
This proves existence, uniqueness, and \eqref{eq:stage-58}.
\end{proof}

We use subscripts to index the shears. Denote the vorticity before the first shear by
\[
\xi_0(t)=\omega(t,X(t,y_*)),
\]
and, after shear \(i\), denote the reference vorticity of \(P_i\) defined in \eqref{eq:stage-43} by \(\xi_i\). We first use Lemma~\ref{lem:stage-normalization} to determine \((\mu_i,V_i)\). If the shear amplitude is a constant multiple of \(\mu_i\), then by \eqref{eq:stage-51} the vorticity increment is the same multiple of \(V_i\).

\noindent\textbf{First shear.}
Set
\begin{equation}\label{eq:stage-59}
\begin{aligned}
K_1&=H_1,\\
\kappa_1&=U_j^TF^{-T}K_1=h_1,\qquad
d_1=\det(\nabla_ya_0(y_*),K_1).
\end{aligned}
\end{equation}
By \eqref{eq:stage-20} and \eqref{eq:stage-40},
\[
\lambda^2\leq d_1\leq12\lambda^2,\qquad
(\kappa_1)_1(t)\geq B^{-1}>0\quad(0\leq t\leq t_c).
\]
Let \((\mu_1,V_1)\) satisfy
\begin{equation}\label{eq:stage-60}
\left\{\begin{aligned}
\mu_1'&=\frac{V_1}{|\kappa_1|^2},\\
V_1'&=|f|\,d_1(\kappa_1)_1\mu_1,\\
\mu_1(0)&=0,\qquad \mu_1(t_c)=\varepsilon.
\end{aligned}\right.
\end{equation}
By \eqref{eq:stage-29}, \(\kappa_1\) never vanishes. In view of \eqref{eq:stage-15}, Lemma~\ref{lem:stage-normalization} gives a unique solution satisfying
\begin{equation}\label{eq:stage-61}
\begin{aligned}
&V_1(t)>0,\qquad \mu_1'(t)>0,\\
&0\leq\mu_1(t)\leq\varepsilon
\qquad(0\leq t\leq t_c).
\end{aligned}
\end{equation}
Define \(P_1=F S(K_1,\mu_1)\). By Proposition~\ref{prop:stage-pair}, \(P_1\) satisfies \eqref{eq:stage-44}, and
\begin{equation}\label{eq:stage-62}
\xi_1=\xi_0+V_1.
\end{equation}

\noindent\textbf{Second shear.}
By \eqref{eq:stage-29}, \eqref{eq:stage-48}, \eqref{eq:stage-49}, and \eqref{eq:stage-59},
\[
U_j^TP_1^{-T}H_1=h_1,\qquad
U_j^TP_1^{-T}H_2
=h_2+\mu_1\det(H_2,H_1)h_1=h_2-\mu_1h_1.
\]
By \eqref{eq:stage-28} and \eqref{eq:stage-60}, the two right-hand sides at \(t_c\) are \(e_1\) and \(e_2-\varepsilon e_1\), respectively. To ensure that at \(t_c\) the second direction is \(e_2\), set
\begin{equation}\label{eq:stage-63}
\begin{aligned}
K_2&=H_2+\varepsilon H_1,\\
\kappa_2&=U_j^TP_1^{-T}K_2,\qquad
d_2=\det(\nabla_ya_0(y_*),K_2).
\end{aligned}
\end{equation}
Taking the linear combination prescribed by \eqref{eq:stage-63} and using \eqref{eq:stage-29}, we obtain
\begin{equation}\label{eq:stage-64}
\begin{aligned}
\kappa_2(t)&=h_2(t)+\bigl(\varepsilon-\mu_1(t)\bigr)h_1(t),\\
\kappa_2(t_c)&=e_2,\qquad
\det(\kappa_1,\kappa_2)=\det(h_1,h_2)=1.
\end{aligned}
\end{equation}
By linearity of the determinant and \eqref{eq:stage-39}, \eqref{eq:stage-42}, and \eqref{eq:stage-56},
\begin{equation}\label{eq:stage-65}
\begin{aligned}
d_2&=(U_j^Tg)_1(t_c)+\varepsilon d_1,\\
\varepsilon\lambda^2&\leq d_2
\leq (12\varepsilon+C_g/\sigma)\lambda^2
\leq13\varepsilon\lambda^2 .
\end{aligned}
\end{equation}
For \(0\leq t\leq t_c\), by \eqref{eq:stage-20} and \eqref{eq:stage-61},
\[
\begin{aligned}
(\kappa_2)_1&=(h_2)_1+(\varepsilon-\mu_1)(h_1)_1\\
&\geq B^{-1}(\varepsilon-\mu_1)\geq0.
\end{aligned}
\]
By \eqref{eq:stage-64}, \(\kappa_2\ne0\). Thus, by Lemma~\ref{lem:stage-normalization}, the system
\begin{equation}\label{eq:stage-66}
\left\{\begin{aligned}
\mu_2'&=\frac{V_2}{|\kappa_2|^2},\\
V_2'&=|f|\,d_2(\kappa_2)_1\mu_2,\\
\mu_2(0)&=0,\qquad V_2(t_c)=Q
\end{aligned}\right.
\end{equation}
has a unique solution, which satisfies
\begin{equation}\label{eq:stage-67}
0<V_2(t)\leq Q,\quad \mu_2'(t)>0,\quad
0\leq\mu_2(t)\leq\mu_2(t_c)
\quad(0\leq t\leq t_c).
\end{equation}
We take the second shear with a negative sign. By \eqref{eq:stage-66}, \((-\mu_2,-V_2)\) still satisfies the differential equations in \eqref{eq:stage-53}. Proposition~\ref{prop:stage-pair} gives
\begin{equation}\label{eq:stage-68}
\begin{aligned}
P_2&=P_1 S(K_2,-\mu_2),\\
\xi_2&=\xi_1-V_2=\xi_0+V_1-V_2.
\end{aligned}
\end{equation}

\noindent\textbf{Third shear.}
By \eqref{eq:stage-29} and \eqref{eq:stage-63}, \(\det(H_1,K_2)=\det(H_1,H_2)=1\). Applying \eqref{eq:stage-48} and \eqref{eq:stage-49} to the second shear gives
\[
\begin{aligned}
U_j^TP_2^{-T}H_1&=h_1-\mu_2\det(H_1,K_2)\kappa_2
=h_1-\mu_2\kappa_2,\\
U_j^TP_2^{-T}K_2&=\kappa_2.
\end{aligned}
\]
By \eqref{eq:stage-28} and \eqref{eq:stage-64}, the two right-hand sides at \(t_c\) are \(e_1-\mu_2(t_c)e_2\) and \(e_2\), respectively. To ensure that at \(t_c\) the third direction is \(e_1\), set
\begin{equation}\label{eq:stage-69}
\begin{aligned}
K_3&=H_1+\mu_2(t_c)K_2,\\
\kappa_3&=U_j^TP_2^{-T}K_3,\qquad
d_3=\det(\nabla_ya_0(y_*),K_3).
\end{aligned}
\end{equation}
Taking the linear combination prescribed by \eqref{eq:stage-69} and using \eqref{eq:stage-64}, we obtain
\begin{equation}\label{eq:stage-70}
\begin{aligned}
\kappa_3(t)&=h_1(t)+\bigl(\mu_2(t_c)-\mu_2(t)\bigr)\kappa_2(t),\\
\kappa_3(t_c)&=e_1,\qquad
\det(\kappa_3,\kappa_2)=\det(h_1,\kappa_2)=1.
\end{aligned}
\end{equation}
By \eqref{eq:stage-59}, \eqref{eq:stage-63}, and \eqref{eq:stage-69}, we expand \(K_3\) in the basis \(H_1,K_2\). Using \eqref{eq:stage-40}, \eqref{eq:stage-65}, and \eqref{eq:stage-67}, we obtain
\begin{equation}\label{eq:stage-71}
d_3=d_1+\mu_2(t_c)d_2\geq
\lambda^2\bigl(1+\varepsilon\mu_2(t_c)\bigr)>0.
\end{equation}
For \(0\leq t\leq t_c\), by \eqref{eq:stage-20}, \eqref{eq:stage-64}, and \eqref{eq:stage-67},
\[
(\kappa_3)_1(t)=(h_1)_1(t)
+\bigl(\mu_2(t_c)-\mu_2(t)\bigr)(\kappa_2)_1(t)
\geq B^{-1}>0.
\]
By \eqref{eq:stage-70}, \(\kappa_3\ne0\). Thus, by Lemma~\ref{lem:stage-normalization}, the system
\begin{equation}\label{eq:stage-72}
\left\{\begin{aligned}
\mu_3'&=\frac{V_3}{|\kappa_3|^2},\\
V_3'&=|f|\,d_3(\kappa_3)_1\mu_3,\\
\mu_3(0)&=0,\qquad V_3(t_c)=Q
\end{aligned}\right.
\end{equation}
has a unique solution, which satisfies
\[
0<V_3(t)\leq Q,\qquad \mu_3'(t)>0,\qquad
\mu_3(t)\geq0\quad(0\leq t\leq t_c).
\]

To adjust the sum of the last two vorticity increments at \(t_c\), we take a time-independent real parameter \(\alpha\) and define
\begin{equation}\label{eq:stage-73}
\begin{aligned}
P_3&=P_2S(K_3,\alpha\mu_3)\\
&=F S(K_1,\mu_1)S(K_2,-\mu_2)S(K_3,\alpha\mu_3).
\end{aligned}
\end{equation}

\begin{proposition}[Vorticity after the three shears]\label{prop:stage-three-curl}
On \([0,T^+]\), the matrix satisfies \(P_3(0)=I_2\) and \(\det P_3(t)=1\), and its reference vorticity satisfies
\begin{equation}\label{eq:stage-74}
\begin{aligned}
\xi_3'&=\det(f,P_3^{-T}\nabla_ya_0(y_*)),\\
\xi_3&=\xi_2+\alpha V_3=\xi_0+V_1-V_2+\alpha V_3.
\end{aligned}
\end{equation}
At the contact time,
\begin{equation}\label{eq:stage-75}
\xi_3(t_c)=\xi_0(t_c)+V_1(t_c)-(1-\alpha)Q,
\end{equation}
\begin{equation}\label{eq:stage-76}
V_2'(t_c)=0,\qquad
V_3'(t_c)=|f(t_c)|\,d_3\mu_3(t_c)>0.
\end{equation}
\end{proposition}

\begin{proof}
By \eqref{eq:stage-60}, \eqref{eq:stage-66}, and \eqref{eq:stage-72}, all three amplitudes vanish at \(t=0\). By \eqref{eq:Ft-matrix}, \eqref{eq:stage-47}, and \eqref{eq:stage-73},
\[
P_3(0)=F(0)=I_2,\qquad \det P_3=\det P_2=\det P_1=\det F=1.
\]
By \eqref{eq:stage-72} and linearity, \((\alpha\mu_3,\alpha V_3)\) satisfies \eqref{eq:stage-53}. Applying Proposition~\ref{prop:stage-pair} to \(P_2\) shows that \(P_3\) satisfies \eqref{eq:stage-44}. Together with \eqref{eq:stage-62} and \eqref{eq:stage-68}, this gives the three vorticity increments:
\[
\xi_1-\xi_0=V_1,\qquad \xi_2-\xi_1=-V_2,\qquad \xi_3-\xi_2=\alpha V_3.
\]
Adding these identities gives \eqref{eq:stage-74}. By \eqref{eq:stage-66} and \eqref{eq:stage-72}, \(V_2(t_c)=V_3(t_c)=Q\). Substitution gives \eqref{eq:stage-75}.

By \eqref{eq:stage-64} and \eqref{eq:stage-70}, \((\kappa_2)_1(t_c)=0\) and \((\kappa_3)_1(t_c)=1\). Moreover, by \eqref{eq:stage-58} and \eqref{eq:stage-72},
\[
\mu_3(t_c)=\int_0^{t_c}\frac{V_3(s)}{|\kappa_3(s)|^2}\,\mathrm ds>0.
\]
Substituting the two components into the second equations of \eqref{eq:stage-66} and \eqref{eq:stage-72}, respectively, and using \eqref{eq:stage-15} and \eqref{eq:stage-71} gives \eqref{eq:stage-76}.
\end{proof}

By \eqref{eq:stage-75} and \eqref{eq:stage-76}, the flux difference satisfies
\begin{equation}\label{eq:stage-77}
\begin{aligned}
(V_3-V_2)(t_c)&=0,\\
(V_3-V_2)'(t_c)&=|f(t_c)|\,d_3\mu_3(t_c)>0.
\end{aligned}
\end{equation}
Thus, when \(\alpha=1\), the last two vorticity increments cancel at \(t_c\), and their sum is positive for a short time immediately after \(t_c\).

\subsection{Contact scales and early-time estimates for the shears}\label{subsec:stage-incoming}

We continue to assume the hypotheses of Definition~\ref{def:stage-center} and take \(N\) sufficiently large. In what follows, \(c,C>0\) are independent of \(j\) and may vary from line to line. For nonnegative quantities, \(\lesssim\) means that the left-hand side is bounded by \(C\) times the right-hand side, and \(\asymp\) denotes comparability in both directions.

With \(c_g\) as in \eqref{eq:stage-30}, we take
\[
I=[t_c-c_g\tau,t_c]
\]
as the interval on which to estimate the amplitudes and fluxes. By \eqref{eq:stage-14} and \eqref{eq:stage-55},
\begin{equation}\label{eq:stage-78}
\lambda\tau=N,\qquad \varepsilon\lambda\tau=N^{3/4},
\qquad \frac2\lambda\leq\frac2{\varepsilon\lambda}\leq c_g\tau.
\end{equation}

\begin{lemma}[Comparison of amplitude and flux]\label{lem:stage-ratio}
Fix \(k>0\) and \(t\). Suppose \(m,W\) are continuous and the nonnegative functions \(\mu,V\) satisfy the following system on \([t-2/k,t]\):
\begin{equation}\label{eq:stage-79}
\left\{\begin{aligned}
\mu'&=V/m,\qquad &&1/2\leq m\leq2,\\
V'&=W\mu,\qquad &&0\leq W\leq C_1 k^2.
\end{aligned}\right.
\end{equation}
If on \([t-2/k,t-1/k]\) we have \(W\geq c_1 k^2\) for some \(c_1>0\), then
\begin{equation}\label{eq:stage-80}
\frac{V(t)}{2+C_1/2}\leq k\mu(t)
\leq (4+c_1^{-1})V(t).
\end{equation}
\end{lemma}

\begin{proof}
Write \(t_-=t-2/k,\ t_+=t-1/k\). By \eqref{eq:stage-79}, both \(\mu,V\) are nondecreasing. For \(t_+\leq s\leq t\),
\[
V(t)=V(s)+\int_s^t W(u)\mu(u)\dd u
\leq V(s)+C_1k^2(t-s)\mu(t).
\]
Integrating with respect to \(s\) from \(t_+\) to \(t\) gives
\[
\begin{aligned}
\frac{V(t)}k
&\leq\int_{t_+}^t V(s)\dd s+\frac{C_1}2\mu(t)\\
&\leq2\bigl(\mu(t)-\mu(t_+)\bigr)+\frac{C_1}2\mu(t)
\leq(2+C_1/2)\mu(t).
\end{aligned}
\]
On the other hand,
\[
\begin{aligned}
V(t)&\geq V(t_+)-V(t_-)
=\int_{t_-}^{t_+}W(s)\mu(s)\dd s\geq c_1k\mu(t_-),\\
\mu(t)-\mu(t_-)&=\int_{t_-}^t\frac{V(s)}{m(s)}\dd s
\leq\frac4kV(t).
\end{aligned}
\]
Combining the two estimates proves \eqref{eq:stage-80}.
\end{proof}

\begin{proposition}[Contact estimates for the first shear]\label{prop:stage-first-contact}
We have
\begin{equation}\label{eq:stage-81}
V_1(t_c)\asymp\varepsilon\lambda,\qquad
0<V_1(t)\leq V_1(t_c)\quad(0\leq t\leq t_c).
\end{equation}
For every \(t\in I\),
\begin{equation}\label{eq:stage-82}
\varepsilon-\mu_1(t)
\asymp\varepsilon\min\{1,\lambda(t_c-t)\}.
\end{equation}
\end{proposition}

\begin{proof}
By \eqref{eq:stage-15}, \eqref{eq:stage-31}, \eqref{eq:stage-40}, and \eqref{eq:stage-59}, on \(I\) we have
\[
\frac12\leq|\kappa_1|^2\leq2,\qquad
|f|d_1(\kappa_1)_1\asymp\lambda^2.
\]
In view of \eqref{eq:stage-78}, the system \eqref{eq:stage-60} with \(k=\lambda,\ t=t_c\) meets the hypotheses of Lemma~\ref{lem:stage-ratio}, which gives
\[
V_1(t_c)\asymp\lambda\mu_1(t_c)=\varepsilon\lambda.
\]
Now \eqref{eq:stage-58} gives \eqref{eq:stage-81}. Together with \eqref{eq:stage-60} and \eqref{eq:stage-61}, this yields
\[
0\leq V_1'\leq C\varepsilon\lambda^2,\qquad
0<\mu_1'\leq 2V_1(t_c)\lesssim\varepsilon\lambda
\quad(t\in I).
\]
Fix a sufficiently small constant \(0<\delta<1\). For \(t_c-\delta/\lambda\leq t\leq t_c\),
\[
V_1(t)\geq V_1(t_c)-C\varepsilon\lambda^2(t_c-t)
\geq\tfrac12 V_1(t_c).
\]
Consequently,
\[
\varepsilon-\mu_1(t)=\int_t^{t_c}\frac{V_1(s)}{|\kappa_1(s)|^2}\dd s
\asymp\varepsilon\lambda(t_c-t).
\]
For \(t\in I\) with \(t\leq t_c-\delta/\lambda\), monotonicity gives
\[
c\delta\varepsilon
\leq\varepsilon-\mu_1(t_c-\delta/\lambda)
\leq\varepsilon-\mu_1(t)\leq\varepsilon.
\]
In this case \(\delta\leq\min\{1,\lambda(t_c-t)\}\leq1\), so \eqref{eq:stage-82} holds.
\end{proof}

\begin{lemma}[Estimates for the second direction before contact]\label{lem:stage-second-geometry}
For every \(t\in I\),
\begin{equation}\label{eq:stage-83}
(\kappa_2)_1(t)\asymp\varepsilon\min\{1,\lambda(t_c-t)\},
\end{equation}
\begin{equation}\label{eq:stage-84}
\frac12\leq|\kappa_2|^2\leq2,\qquad
0\leq\frac{h_1\cdot\kappa_2}{|\kappa_2|^2}\leq1.
\end{equation}
\end{lemma}

\begin{proof}
Write \(b_\mu=\varepsilon-\mu_1(t)\). Since \(0\leq t_c-t\leq\tau\) and \(\lambda\tau=N\geq1\),
\[
\frac{t_c-t}{\tau}\leq\min\{1,\lambda(t_c-t)\}.
\]
By \eqref{eq:stage-14}, \eqref{eq:stage-32}, and \eqref{eq:stage-82},
\[
|(h_1)_2|+|(h_2)_1|
\leq\frac{4C_g(t_c-t)}{N^2\tau}
\lesssim\frac{b_\mu}{N^2\varepsilon}=N^{-7/4}b_\mu.
\]
By \eqref{eq:stage-31} and \eqref{eq:stage-64},
\[
\frac78b_\mu\leq(\kappa_2)_1=(h_2)_1+b_\mu(h_1)_1
\leq\bigl(\tfrac98+CN^{-7/4}\bigr)b_\mu,
\]
which proves \eqref{eq:stage-83}. Since \(0\leq b_\mu\leq\varepsilon\), for \(N\) sufficiently large we have
\[
\begin{aligned}
0\leq(\kappa_2)_1&\leq 2\varepsilon\leq\tfrac14,\\
\tfrac34\leq(\kappa_2)_2&=(h_2)_2+b_\mu(h_1)_2\leq\tfrac98.
\end{aligned}
\]
Thus \(\tfrac12\leq|\kappa_2|^2\leq2\). Moreover, from
\[
|h_1\cdot h_2|
\leq\tfrac98\bigl(|(h_2)_1|+|(h_1)_2|\bigr)
\leq CN^{-7/4}b_\mu\leq\tfrac14 b_\mu,
\]
we obtain
\[
0\leq\tfrac14b_\mu\leq h_1\cdot\kappa_2
=h_1\cdot h_2+b_\mu|h_1|^2
\leq\tfrac94b_\mu\leq\tfrac12.
\]
This proves \eqref{eq:stage-84}.
\end{proof}

Denote the amplitude of the second shear at contact and its difference from the current amplitude by
\begin{equation}\label{eq:stage-85}
r_c=\mu_2(t_c),\qquad b(t)=r_c-\mu_2(t).
\end{equation}

\begin{proposition}[Contact estimates for the second shear]\label{prop:stage-second-contact}
For \(t_c-c_g\tau+2/(\varepsilon\lambda)\leq t\leq t_c\),
\begin{equation}\label{eq:stage-86}
V_2(t)\asymp\varepsilon\lambda\mu_2(t).
\end{equation}
In particular,
\begin{equation}\label{eq:stage-87}
r_c\asymp\frac R\varepsilon,\qquad
d_3\asymp\lambda Q.
\end{equation}
For \(t\in I\),
\begin{equation}\label{eq:stage-88}
0\leq1-\frac{V_2(t)}Q\leq C\frac{b(t)}{r_c}.
\end{equation}
There is a fixed constant \(0<c_0<1/2\) such that whenever \(t\in I\) and \(b(t)\leq c_0r_c\),
\begin{equation}\label{eq:stage-89}
\frac Q2\leq V_2(t)\leq Q,\qquad
\frac Q4(t_c-t)\leq b(t)\leq2Q(t_c-t).
\end{equation}
\end{proposition}

\begin{proof}
Set \(k=\varepsilon\lambda\). By \eqref{eq:stage-15}, \eqref{eq:stage-65}, and \eqref{eq:stage-83}, for \(s\in I\) we have
\begin{equation}\label{eq:stage-90}
|f(s)|d_2(\kappa_2)_1(s)
\asymp k^2\min\{1,\lambda(t_c-s)\}.
\end{equation}
If \(t_c-c_g\tau+2/k\leq t\leq t_c\), then
\[
t-2/k\leq s\leq t-1/k
\quad\Longrightarrow\quad
\lambda(t_c-s)\geq\lambda/k=\varepsilon^{-1}\geq1.
\]
By \eqref{eq:stage-84} and \eqref{eq:stage-90}, the system \eqref{eq:stage-66} satisfies the hypotheses of Lemma~\ref{lem:stage-ratio}, which gives \eqref{eq:stage-86}. Taking \(t=t_c\) and using \eqref{eq:stage-55} and \eqref{eq:stage-66}, we obtain
\[
r_c\asymp\frac{V_2(t_c)}{\varepsilon\lambda}
=\frac Q{\varepsilon\lambda}=\frac R\varepsilon.
\]
By \eqref{eq:stage-40}, \eqref{eq:stage-59}, \eqref{eq:stage-65}, and \eqref{eq:stage-71},
\[
d_3=d_1+r_cd_2
\asymp\lambda^2+\frac R\varepsilon\,\varepsilon\lambda^2
\asymp\lambda Q.
\]

By \eqref{eq:stage-66},
\[
\begin{aligned}
(V_2^2)'&=2|f|d_2(\kappa_2)_1\mu_2V_2\\
&=|f|d_2(\kappa_2)_1|\kappa_2|^2(\mu_2^2)'.
\end{aligned}
\]
Integrating from \(t\) to \(t_c\) and using \eqref{eq:stage-67}, \eqref{eq:stage-84}, and \eqref{eq:stage-90}, we obtain
\[
\begin{aligned}
0\leq Q^2-V_2(t)^2
&\leq C k^2\bigl(r_c^2-\mu_2(t)^2\bigr)\\
&\leq 2C k^2r_c b(t).
\end{aligned}
\]
Since \(Q\asymp kr_c\),
\[
0\leq1-\frac{V_2(t)}Q
\leq\frac{Q^2-V_2(t)^2}{Q^2}
\lesssim\frac{b(t)}{r_c}.
\]
Choose \(c_0\) so that \(Cc_0\leq1/2\) for the constant in \eqref{eq:stage-88}. By \eqref{eq:stage-66} and \eqref{eq:stage-85},
\begin{equation}\label{eq:stage-91}
b'(t)=-\frac{V_2(t)}{|\kappa_2(t)|^2}<0,\qquad
b(t)=\int_t^{t_c}\frac{V_2(s)}{|\kappa_2(s)|^2}\dd s
\quad(0\leq t\leq t_c).
\end{equation}
If \(b(t)\leq c_0r_c\), then for \(t\leq s\leq t_c\) we have \(b(s)\leq c_0r_c\), hence \(Q/2\leq V_2(s)\leq Q\). Substituting this into the integral and using \eqref{eq:stage-84} gives \eqref{eq:stage-89}.
\end{proof}

Fix \(0<\gamma\leq 1/[100(1+C_g)]\) and set
\begin{equation}\label{eq:stage-92}
t_p=t_c-\frac{3\gamma\tau}8,\qquad
I_g=[t_{g,1},t_{g,2}]=\left[t_c-\frac{\gamma\tau}4,\ t_c-\frac{\gamma\tau}8\right].
\end{equation}

\begin{proposition}[Exponential bounds for the three shears at early times]\label{prop:stage-prefix}
Uniformly in \(j\), the following bound holds for some \(c>0\):
\begin{equation}\label{eq:stage-93}
\sup_{0\leq t\leq t_p}
\sum_{i=1}^3\bigl(\mu_i(t)+V_i(t)+|\mu_i'(t)|+|V_i'(t)|\bigr)
\leq e^{-cN^{3/4}}.
\end{equation}
\end{proposition}

\begin{proof}
By \eqref{eq:stage-30} and \eqref{eq:stage-92}, \([t_p,t_c]\subset I\). Set \(k=\varepsilon\lambda\). On the interval
\[
t_p\leq t\leq t_c-\frac{\gamma\tau}{16}
\]
we have \(\lambda(t_c-t)\geq\gamma N/16\geq1\). By \eqref{eq:stage-60}, \eqref{eq:stage-66}, \eqref{eq:stage-84}, and \eqref{eq:stage-90}, together with \eqref{eq:stage-31}, \eqref{eq:stage-40}, and \eqref{eq:stage-59},
\[
\begin{aligned}
(V_1+\lambda\mu_1)'&\geq c\lambda^2\mu_1+\tfrac\lambda2 V_1
\geq c\lambda(V_1+\lambda\mu_1),\\
(V_2+k\mu_2)'&\geq ck^2\mu_2+\tfrac k2V_2
\geq ck(V_2+k\mu_2).
\end{aligned}
\]
If \(Y'\geq aY\), then \((e^{-at}Y)'\geq0\), so \(Y(t)\leq e^{-a(u-t)}Y(u)\) for \(t\leq u\). Taking \(u=t_c-\gamma\tau/16\), we have
\[
u-t\geq\gamma\tau/16\quad
\bigl(t_p\leq t\leq t_c-\gamma\tau/8\bigr).
\]
By \eqref{eq:stage-61}, \eqref{eq:stage-67}, \eqref{eq:stage-81}, and \eqref{eq:stage-87},
\begin{equation}\label{eq:stage-94}
\begin{aligned}
V_1(t)+\lambda\mu_1(t)&\leq C\varepsilon\lambda e^{-cN},\\
V_2(t)+k\mu_2(t)&\leq CQe^{-cN^{3/4}},
\end{aligned}
\qquad t_p\leq t\leq t_{g,2}.
\end{equation}
Since \(Q\asymp kr_c\), on \(I_g\) we have
\[
0\leq\mu_2(t)\leq C(Q/k)e^{-cN^{3/4}}\leq r_c/2.
\]
Thus, by \eqref{eq:stage-31}, \eqref{eq:stage-70}, \eqref{eq:stage-83}, and \eqref{eq:stage-84},
\begin{equation}\label{eq:stage-95}
\begin{aligned}
&r_c/2\leq b\leq r_c,\qquad |\kappa_3|=|h_1+b\kappa_2|\lesssim r_c,\\
&(\kappa_3)_1=(h_1)_1+b(\kappa_2)_1\geq c\varepsilon r_c.
\end{aligned}
\end{equation}
By \eqref{eq:stage-15}, \eqref{eq:stage-72}, and \eqref{eq:stage-87},
\[
\begin{aligned}
V_3'&\geq c\lambda Q\varepsilon r_c\mu_3
\geq ck^2r_c^2\mu_3,\\
kr_c^2\mu_3'&=\frac{kr_c^2}{|\kappa_3|^2}V_3\geq ckV_3.
\end{aligned}
\]
Adding these inequalities gives
\begin{equation}\label{eq:stage-96}
(V_3+kr_c^2\mu_3)'\geq ck(V_3+kr_c^2\mu_3)
\qquad(t\in I_g).
\end{equation}

To bound the amplitude at the right endpoint of \(I_g\), we first estimate the covectors on \([0,t_c]\). By \eqref{eq:Ft-matrix}, \eqref{eq:stage-12}, \eqref{eq:stage-13}, \eqref{eq:stage-20}, and \eqref{eq:stage-22},
\[
F^{-T}=-JFJ,\quad |F^{-T}|\leq2B,\quad
|H_i|\leq2B,\qquad |h_i(t)|\leq4B^2\quad(i=1,2).
\]
Using \eqref{eq:stage-61}, \eqref{eq:stage-64}, and \eqref{eq:stage-70}, we obtain
\[
|\kappa_2|\leq8B^2,\qquad
1=|\det(\kappa_3,\kappa_2)|\leq|\kappa_3||\kappa_2|.
\]
Thus, by \eqref{eq:stage-19}, \eqref{eq:stage-58}, and \eqref{eq:stage-72},
\[
0\leq\mu_3(t)=\int_0^t\frac{V_3(s)}{|\kappa_3(s)|^2}\dd s
\leq64B^4Qt_c\leq64B^5Q.
\]
Integrating \eqref{eq:stage-96} over \(I_g\) and using the monotonicity in \eqref{eq:stage-58}, we obtain
\[
\begin{aligned}
V_3(t_p)+kr_c^2\mu_3(t_p)
&\leq e^{-ck|I_g|}\bigl(Q+64kr_c^2B^5Q\bigr)\\
&\leq C(1+kr_c^2B^5)Qe^{-cN^{3/4}}.
\end{aligned}
\]
By \eqref{eq:stage-19}, \eqref{eq:stage-55}, and \eqref{eq:stage-87},
\[
\log\bigl((1+kr_c^2 B^5)Q\bigr)
\leq C(1+\log B+\log N)=o(N^{3/4}).
\]
Combining this with \eqref{eq:stage-94} and \(k\geq1\), and decreasing \(c\), we obtain
\[
\sup_{0\leq t\leq t_p}\sum_{i=1}^3(\mu_i+V_i)
\leq e^{-cN^{3/4}}.
\]
Finally, the formulas for the directions and determinants in \eqref{eq:stage-59}, \eqref{eq:stage-64}, and \eqref{eq:stage-70} give
\[
|\kappa_i|+|\kappa_i|^{-1}\leq CB^2(1+r_c)
\qquad(1\leq i\leq3).
\]
Substituting into \eqref{eq:stage-60}, \eqref{eq:stage-66}, and \eqref{eq:stage-72} and using \(d_i\lesssim\lambda Q\), we obtain
\[
|\mu_i'|+|V_i'|
\leq C(1+\lambda Q)B^4(1+r_c)^2(\mu_i+V_i).
\]
Absorbing the prefactor on the right into the exponential as above proves \eqref{eq:stage-93}.
\end{proof}

\subsection{Amplitude and flux of the third shear before contact}\label{subsec:stage-third-in}

By \eqref{eq:stage-29}, \eqref{eq:stage-63}, and \eqref{eq:stage-69},
\[
\det(K_3,K_2)=\det(H_1,K_2)=1.
\]
Using \eqref{eq:stage-63} and \eqref{eq:stage-69} to expand \(\nabla_ya_0(y_*)\) in the basis \(K_3,K_2\), we obtain
\[
\begin{aligned}
\nabla_ya_0(y_*)&=\det(\nabla_ya_0(y_*),K_2)K_3
-\det(\nabla_ya_0(y_*),K_3)K_2\\
&=d_2K_3-d_3K_2.
\end{aligned}
\]
By \eqref{eq:stage-48}, \eqref{eq:stage-49}, and \eqref{eq:stage-73},
\[
U_j^TP_3^{-T}K_3=\kappa_3,\qquad
U_j^TP_3^{-T}K_2=\kappa_2-\alpha\mu_3\kappa_3.
\]
Set
\begin{equation}\label{eq:stage-97}
\beta=\frac{d_2}{d_3},\qquad
\beta r_c=1-\frac{d_1}{d_3},\qquad
\beta\asymp\frac{\varepsilon}{R},\quad
\frac{d_1}{d_3}\asymp\frac1R,
\end{equation}
where the remaining relations follow from \eqref{eq:stage-40}, \eqref{eq:stage-59}, \eqref{eq:stage-65}, \eqref{eq:stage-71}, and \eqref{eq:stage-87}. Thus
\begin{equation}\label{eq:stage-98}
\begin{aligned}
U_j^TP_3^{-T}\nabla_ya_0(y_*)
&=d_2\kappa_3-d_3(\kappa_2-\alpha\mu_3\kappa_3)\\
&=d_3\bigl[(\beta+\alpha\mu_3)\kappa_3-\kappa_2\bigr].
\end{aligned}
\end{equation}

In view of \eqref{eq:stage-85}, \eqref{eq:stage-87}, and \eqref{eq:stage-93}, we have
\begin{equation}\label{eq:stage-99}
b_p=b(t_p)=r_c-\mu_2(t_p),\qquad
0\leq r_c-b_p\leq R^{-4},\qquad b_p\asymp R/\varepsilon.
\end{equation}
By \eqref{eq:stage-91}, on \([t_p,t_c]\) we may use \(b\) as the independent variable. Denoting the inverse function by \(t=t(b)\), we have
\begin{equation}\label{eq:stage-100}
t(0)=t_c,\quad t(b_p)=t_p,\qquad
\frac{\mathrm dt}{\mathrm db}=-\frac{|\kappa_2|^2}{V_2}.
\end{equation}
We write \(\partial_b\) for differentiation after composition with \(t(b)\), reserving primes for time derivatives. For brevity, set
\begin{equation}\label{eq:stage-101}
\begin{aligned}
h&=(h_1)_1,\qquad q=(\kappa_2)_1,\\
H&=\frac{|\kappa_3|^2}{|\kappa_2|^2},\qquad
W=\frac{|f|d_3|\kappa_2|^2}{V_2}.
\end{aligned}
\end{equation}
By \eqref{eq:stage-70} and \eqref{eq:stage-85}, \((\kappa_3)_1=h+bq\) and \(\mu_2=r_c-b\). By \eqref{eq:stage-66}, \eqref{eq:stage-72}, and \eqref{eq:stage-100},
\[
\begin{aligned}
\partial_b\mu_3
&=\mu_3'\frac{\mathrm dt}{\mathrm db}
=-\frac{V_3}{|\kappa_3|^2}\frac{|\kappa_2|^2}{V_2}
=-\frac{V_3}{V_2H},\\
\partial_b V_2
&=-|f|d_2q\mu_2\frac{|\kappa_2|^2}{V_2}
=-W\beta q(r_c-b),\\
\partial_b V_3
&=-|f|d_3(\kappa_3)_1\mu_3\frac{|\kappa_2|^2}{V_2}
=-W(h+bq)\mu_3.
\end{aligned}
\]
Hence
\begin{equation}\label{eq:stage-102}
\left\{\begin{aligned}
\partial_b\mu_3&=-\frac{V_3}{V_2H},\\
\partial_b V_2&=-W\beta q(r_c-b),\\
\partial_b V_3&=-W(h+bq)\mu_3.
\end{aligned}\right.
\end{equation}

\begin{lemma}[Coefficient estimates after the change of variables]\label{lem:stage-in-coeff}
Take \(c_0\) as in \eqref{eq:stage-89}. By \eqref{eq:stage-99}, \(b_*=c_0r_c<b_p\). For \(0\leq b\leq b_p\),
\begin{equation}\label{eq:stage-103}
\left|\frac{H}{1+b^2}-1\right|\leq\eta,\qquad
\eta=C_2\frac{\varepsilon}{R}<\frac12,
\end{equation}
where \(C_2\) is independent of \(j\). Moreover,
\begin{equation}\label{eq:stage-104}
\begin{aligned}
&V_2\geq Q/2,\quad W\lesssim\lambda
&& (0\leq b\leq b_*),\\
&q\asymp\varepsilon,\quad 0\leq\beta(r_c-b)\leq1-c_0
&& (b_*\leq b\leq b_p).
\end{aligned}
\end{equation}
\end{lemma}

\begin{proof}
By \eqref{eq:stage-70} and \eqref{eq:stage-85},
\begin{equation}\label{eq:stage-105}
\begin{aligned}
H&=\frac{|h_1+b\kappa_2|^2}{|\kappa_2|^2}\\
&=b^2+2b\frac{h_1\cdot\kappa_2}{|\kappa_2|^2}
+\frac{|h_1|^2}{|\kappa_2|^2}.
\end{aligned}
\end{equation}
First suppose \(0\leq b\leq b_*\). By \eqref{eq:stage-15}, \eqref{eq:stage-84}, \eqref{eq:stage-87}, and \eqref{eq:stage-89},
\[
V_2\geq Q/2,\qquad W\lesssim\frac{\lambda Q}Q=\lambda,\qquad
t_c-t\leq\frac{4b}Q.
\]
By \eqref{eq:stage-16}, \eqref{eq:stage-28}, and \eqref{eq:stage-31},
\begin{equation}\label{eq:stage-106}
|h_i(t)-e_i|
=\left|\int_{t_c}^{t}G_j(s)^Th_i(s)\dd s\right|
\lesssim\frac{|t-t_c|}{\tau}
\qquad(|t-t_c|\leq c_g\tau).
\end{equation}
Also, by \eqref{eq:stage-64}, \eqref{eq:stage-78}, and \eqref{eq:stage-82},
\[
\begin{aligned}
|h_1-e_1|+|\kappa_2-e_2|
&\leq |h_1-e_1|+|h_2-e_2|+(\varepsilon-\mu_1)|h_1|\\
&\lesssim (\tau^{-1}+\varepsilon\lambda)(t_c-t)\\
&\lesssim\varepsilon\lambda\, b/Q=\varepsilon b/R.
\end{aligned}
\]
Since \(e_1\cdot e_2=0\) and \(|e_1|=|e_2|=1\), it follows from \eqref{eq:stage-31} and \eqref{eq:stage-84} that
\[
\begin{aligned}
|h_1\cdot\kappa_2|
&\leq |h_1-e_1||\kappa_2|+|\kappa_2-e_2|
\lesssim\varepsilon b/R,\\
\bigl||h_1|^2-|\kappa_2|^2\bigr|
&\leq\bigl||h_1|^2-1\bigr|+\bigl||\kappa_2|^2-1\bigr|
\lesssim\varepsilon b/R.
\end{aligned}
\]
Substituting into \eqref{eq:stage-105} gives
\[
\frac{|H-(1+b^2)|}{1+b^2}
\lesssim\frac{\varepsilon}{R}\frac{b+b^2}{1+b^2}
\lesssim\frac{\varepsilon}{R}.
\]

Next suppose \(b_*\leq b\leq b_p\). By \eqref{eq:stage-31}, \eqref{eq:stage-84}, \eqref{eq:stage-87}, and \eqref{eq:stage-105},
\[
\frac{|H-(1+b^2)|}{1+b^2}
\lesssim\frac{1+b}{1+b^2}\lesssim\frac1{r_c}
\lesssim\frac{\varepsilon}{R}.
\]
By \eqref{eq:stage-67}, \eqref{eq:stage-84}, and \eqref{eq:stage-91},
\[
b\leq2Q(t_c-t),\qquad
\lambda(t_c-t)\geq\frac{c_0r_c}{2R}\geq\frac c\varepsilon\geq1.
\]
Thus \eqref{eq:stage-83} gives \(q\asymp\varepsilon\). Moreover, by \eqref{eq:stage-97},
\[
0\leq\beta(r_c-b)\leq (1-c_0)\beta r_c\leq1-c_0.
\]
\end{proof}

Substitute \(V_2\) for \(V_3\) in the first equation of \eqref{eq:stage-72}, retaining the zero initial value at \(t=0\). By \eqref{eq:stage-100} and \eqref{eq:stage-101}, the resulting reference amplitude is given by
\begin{equation}\label{eq:stage-107}
\begin{aligned}
\bar\mu_3(b)&=\int_0^{t(b)}\frac{V_2(u)}{|\kappa_3(u)|^2}\dd u
=\bar\mu_3(b_p)+\int_b^{b_p}\frac{\mathrm du}{H(u)},\\
\partial_b\bar\mu_3&=-\frac1H.
\end{aligned}
\end{equation}
By Proposition~\ref{prop:stage-prefix}, the bound \(|\kappa_3|^{-1}\leq|\kappa_2|\leq8B^2\) from its proof, and \eqref{eq:stage-19}, we have, after decreasing \(c\),
\[
0\leq\bar\mu_3(b_p)\leq64B^5\sup_{0\leq t\leq t_p}V_2(t)
\leq e^{-cN^{3/4}}.
\]
In view of \eqref{eq:stage-103}, we take as our comparison function
\begin{equation}\label{eq:stage-108}
\Theta(s)=\frac\pi2+\arctan s\quad(s\in\R),\qquad
\Theta(-b)=\int_b^\infty\frac{\mathrm du}{1+u^2}.
\end{equation}

\begin{lemma}[The reference amplitude and the remainder in the flux equation]\label{lem:stage-reference-amplitude}
For \(0\leq b\leq b_p\),
\begin{equation}\label{eq:stage-109}
0\leq\bar\mu_3(b)\leq\frac C{1+b},\qquad
|\beta+\bar\mu_3(b)-\Theta(-b)|\leq\frac{C}{R(1+b)}.
\end{equation}
Define
\begin{equation}\label{eq:stage-110}
R_\mu=(h+bq)\bar\mu_3-\beta q(r_c-b).
\end{equation}
Then
\begin{equation}\label{eq:stage-111}
|R_\mu(b)|\leq\frac C{1+b}.
\end{equation}
\end{lemma}

\begin{proof}
For \(b\geq1\), \eqref{eq:stage-108} gives
\[
\begin{aligned}
0\leq\frac1b-\Theta(-b)
&=\int_b^\infty\left(\frac1{u^2}-\frac1{1+u^2}\right)\dd u\\
&=\int_b^\infty\frac{\mathrm du}{u^2(1+u^2)}
\leq\int_b^\infty\frac{\mathrm du}{u^4}=\frac1{3b^3}.
\end{aligned}
\]
For \(0\leq b\leq1\), we have \(\pi/4\leq \Theta(-b)\leq\pi/2\). Hence
\begin{equation}\label{eq:stage-112}
\Theta(-b)\asymp\frac1{1+b},\qquad
|b\Theta(-b)-1|\leq\frac C{(1+b)^2}\qquad(b\geq0).
\end{equation}
By \eqref{eq:stage-103} and \eqref{eq:stage-107},
\[
\begin{aligned}
0\leq\bar\mu_3(b)&\leq\bar\mu_3(b_p)+2\Theta(-b)\lesssim\frac1{1+b},\\
\left|\frac1{H(u)}-\frac1{1+u^2}\right|
&=\frac{|1+u^2-H(u)|}{H(u)(1+u^2)}
\leq\frac{2\eta}{1+u^2}.
\end{aligned}
\]
To bound the error at the upper limit of integration, we use \eqref{eq:stage-97} and \eqref{eq:stage-99} to obtain
\[
\begin{aligned}
|\beta-\Theta(-b_p)|
&\leq\left|\beta-\frac1{r_c}\right|
+\left|\frac1{r_c}-\frac1{b_p}\right|
+\left|\frac1{b_p}-\Theta(-b_p)\right|\\
&\leq\frac{d_1}{d_3r_c}
+\frac{r_c-b_p}{r_cb_p}+\frac1{3b_p^3}
\lesssim\frac1{R(1+b_p)}.
\end{aligned}
\]
Thus
\[
\begin{aligned}
|\beta+\bar\mu_3(b)-\Theta(-b)|
&\leq\bar\mu_3(b_p)+|\beta-\Theta(-b_p)|\\
&\quad+
\int_b^{b_p}\left|\frac1{H(u)}-\frac1{1+u^2}\right|\dd u\\
&\leq\frac C{R(1+b_p)}+2\eta \Theta(-b)
\lesssim\frac1{R(1+b)}.
\end{aligned}
\]
Finally, using \(\beta r_c=1-d_1/d_3\), we rewrite \eqref{eq:stage-110} as
\[
\begin{aligned}
R_\mu&=h\bar\mu_3+q\bigl[b(\beta+\bar\mu_3)-\beta r_c\bigr]\\
&=h\bar\mu_3+q\left[b\Theta(-b)-1+\frac{d_1}{d_3}
+b(\beta+\bar\mu_3-\Theta(-b))\right].
\end{aligned}
\]
By \eqref{eq:stage-31}, \eqref{eq:stage-83}, \eqref{eq:stage-109}, and \eqref{eq:stage-112},
\[
|R_\mu|\lesssim\frac1{1+b}+\frac{\varepsilon}{(1+b)^2}
+\frac{\varepsilon}R\lesssim\frac1{1+b},
\]
where the last step uses \(b\leq b_p\lesssim R/\varepsilon\).
\end{proof}

Let \(w(b)=\mu_3(t(b))-\bar\mu_3(b)\). By \eqref{eq:stage-102} and \eqref{eq:stage-107},
\[
V_2H\partial_b w
=V_2H\left(-\frac{V_3}{V_2H}+\frac1H\right)
=V_2-V_3.
\]
Differentiating both sides and using \eqref{eq:stage-102} again, we obtain
\[
\partial_b(V_2H\partial_b w)
=W\bigl[(h+bq)\mu_3-\beta q(r_c-b)\bigr].
\]
For a twice differentiable function \(v\), set
\begin{equation}\label{eq:stage-113}
\mathcal Lv=-\partial_b(V_2H\partial_bv)+W(h+bq)v.
\end{equation}
Substituting \(\mu_3=\bar\mu_3+w\) and using \eqref{eq:stage-110} gives the equation for \(w\). Together with \eqref{eq:stage-77}, \eqref{eq:stage-93}, and the endpoint bound following \eqref{eq:stage-107}, this yields
\begin{equation}\label{eq:stage-114}
\left\{\begin{aligned}
\mathcal Lw&=-W R_\mu\qquad (0<b<b_p),\\
\partial_bw(0)&=0,\qquad |w(b_p)|\leq e^{-cN^{3/4}}\leq R^{-4}.
\end{aligned}\right.
\end{equation}

\begin{lemma}[Weighted estimate for the amplitude difference]\label{lem:stage-comparison}
For \(0\leq b\leq b_p\),
\begin{equation}\label{eq:stage-115}
|w(b)|\leq\frac C R\,\frac{1+\log(1+b)}{1+b}.
\end{equation}
\end{lemma}

\begin{proof}
In the expression \(V_2H\partial_b v\), we can cancel the factor \(H\) by choosing the following comparison functions:
\begin{equation}\label{eq:stage-116}
\begin{aligned}
\psi(b)&=\frac{1+\log(1+b)}{1+b},\\
\Psi(b)&=(1+\eta)\left(\psi(b_p)
+\int_b^{b_p}\frac{\log(1+u)}{H(u)}\dd u\right).
\end{aligned}
\end{equation}
By \eqref{eq:stage-103} and \(1+u^2\leq(1+u)^2\leq2(1+u^2)\),
\[
\frac1{(1+u)^2}\leq\frac{1+\eta}{H(u)}
\leq\frac6{(1+u)^2}.
\]
Since \(\partial_u\psi(u)=-\log(1+u)/(1+u)^2\), integration gives
\begin{equation}\label{eq:stage-117}
\psi(b)\leq\Psi(b)\leq6\psi(b),\qquad
b\Psi(b)\geq\log(1+b),
\end{equation}
where the second inequality follows from
\[
b\psi(b)-\log(1+b)=\frac{b-\log(1+b)}{1+b}\geq0.
\]
By \eqref{eq:stage-116},
\[
\partial_b\Psi(0)=0,\qquad
V_2H\partial_b\Psi=-(1+\eta)V_2\log(1+b).
\]
Differentiating the second identity and using \eqref{eq:stage-102} and \eqref{eq:stage-113} gives
\begin{equation}\label{eq:stage-118}
\begin{aligned}
\mathcal L\Psi
={}&\frac{(1+\eta)V_2}{1+b}\\
&+W\bigl[(h+bq)\Psi-(1+\eta)\beta(r_c-b)q\log(1+b)\bigr].
\end{aligned}
\end{equation}

If \(0\leq b\leq b_*\), then by \eqref{eq:stage-97} and \eqref{eq:stage-117},
\[
\begin{aligned}
&(h+bq)\Psi-(1+\eta)\beta(r_c-b)q\log(1+b)\\
&\qquad\geq(h+bq)\Psi-(1+\eta)bq\Psi
=(h-\eta bq)\Psi.
\end{aligned}
\]
By \eqref{eq:stage-31}, \eqref{eq:stage-83}, \eqref{eq:stage-99}, and \eqref{eq:stage-103},
\[
h\geq\tfrac78,\qquad
0\leq\eta bq\leq C\frac{\varepsilon}R\frac R\varepsilon\varepsilon
=C\varepsilon\leq\tfrac14.
\]
Thus, by \eqref{eq:stage-104}, \eqref{eq:stage-111}, and \eqref{eq:stage-118},
\[
\mathcal L\Psi\geq\frac Q{2(1+b)},\qquad
W|R_\mu|\lesssim\frac{\lambda}{1+b}
\lesssim\frac1R\mathcal L\Psi.
\]

If \(b_*\leq b\leq b_p\), then, taking \(\eta\leq c_0/2\), we deduce from \eqref{eq:stage-104} that
\[
(1+\eta)\beta(r_c-b)\leq(1+\eta)(1-c_0)\leq1-c_0/2.
\]
By \eqref{eq:stage-117}, \eqref{eq:stage-118}, and \(b\geq c_0r_c\geq1\),
\[
\begin{aligned}
\mathcal L\Psi
&\geq Wq\bigl[b\Psi-(1-c_0/2)\log(1+b)\bigr]\\
&\geq\tfrac{c_0}2 Wq\log(1+b)\geq c\varepsilon W.
\end{aligned}
\]
On the other hand, \eqref{eq:stage-87} and \eqref{eq:stage-111} give
\[
W|R_\mu|\lesssim\frac W{1+b}\lesssim\frac{\varepsilon W}{R}
\lesssim\frac1R\mathcal L\Psi.
\]

By \eqref{eq:stage-99} and \eqref{eq:stage-117},
\[
\frac{\Psi(b_p)}R\geq\frac1{R(1+b_p)}
\geq c\frac{\varepsilon}{R^2}\geq R^{-4}.
\]
Fix a sufficiently large constant \(C\) and set \(v=C\Psi/R\pm w\). By \eqref{eq:stage-114}, for either sign we have
\[
\mathcal Lv\geq0,\qquad \partial_bv(0)=0,\qquad v(b_p)\geq0.
\]
Let \(v_-=\max\{-v,0\}\). Since \(v_-(b_p)=0\) and \(\partial_bv(0)=0\), integration by parts gives
\[
\begin{aligned}
0\leq\int_0^{b_p}v_-\mathcal Lv\dd b
&=-\int_0^{b_p}\bigl(V_2H|\partial_bv_-|^2
 +W(h+bq)v_-^2\bigr)\dd b\leq0.
\end{aligned}
\]
Since \(V_2H>0\) and \(W(h+bq)>0\), we must have \(v_-=0\). Thus \(|w|\leq C\Psi/R\), and \eqref{eq:stage-117} gives \eqref{eq:stage-115}.
\end{proof}

\begin{proposition}[Amplitude and flux estimates before contact]\label{prop:stage-third-in}
For \(t_p\leq t\leq t_c\),
\begin{equation}\label{eq:stage-119}
\left|\beta+\mu_3(t)-\left(\frac\pi2-\arctan b(t)\right)\right|
\leq\frac{C\bigl(1+\log(1+b(t))\bigr)}{R(1+b(t))}.
\end{equation}
For \(0\leq t\leq t_c\),
\begin{equation}\label{eq:stage-120}
|V_3(t)-V_2(t)|\leq C\lambda\log(2+R).
\end{equation}
In particular,
\begin{equation}\label{eq:stage-121}
\left|\beta+\mu_3(t_c)-\frac\pi2\right|\leq\frac CR.
\end{equation}
\end{proposition}

\begin{proof}
Substituting \(\mu_3(t(b))=\bar\mu_3(b)+w(b)\) into \eqref{eq:stage-109} and using \eqref{eq:stage-115} gives \eqref{eq:stage-119}. Taking \(b=0\) gives \eqref{eq:stage-121}.

Substituting the flux difference identity preceding \eqref{eq:stage-113} into \eqref{eq:stage-114} and using \eqref{eq:stage-77}, we obtain
\begin{equation}\label{eq:stage-122}
\partial_b(V_2-V_3)=W\bigl[(h+bq)w+R_\mu\bigr],
\qquad (V_2-V_3)(t_c)=0.
\end{equation}
First suppose \(0\leq b\leq b_*\). By \eqref{eq:stage-31}, \eqref{eq:stage-83}, and \eqref{eq:stage-104}, we have \(h+bq\lesssim1+\varepsilon b\) and \(W\lesssim\lambda\). Using \eqref{eq:stage-111} and \eqref{eq:stage-115} to integrate \eqref{eq:stage-122} from \(0\) to \(b\), we obtain
\[
\begin{aligned}
|V_2-V_3|
&\leq C\lambda\int_0^b
\left[\frac1{1+u}+
\frac{(1+\varepsilon u)(1+\log(1+u))}{R(1+u)}\right]\dd u\\
&\leq C\lambda\left[\log(1+b)
+\frac{1+\log(1+b)}R\bigl(\log(1+b)+\varepsilon b\bigr)\right].
\end{aligned}
\]
By \eqref{eq:stage-55} and \eqref{eq:stage-99},
\[
\varepsilon b_p\leq CR,\qquad
\log(1+b_p)\leq\log(1+CR/\varepsilon)\lesssim\log(2+R).
\]
Thus \eqref{eq:stage-120} holds in this case.

Next suppose \(b_*\leq b\leq b_p\), or equivalently \(t_p\leq t\leq t(b_*)\). Since \(b_*=c_0r_c\), \eqref{eq:stage-87} and \eqref{eq:stage-99} give \(b\asymp R/\varepsilon\) throughout this interval. Combining this with \eqref{eq:stage-31}, \eqref{eq:stage-104}, \eqref{eq:stage-111}, and \eqref{eq:stage-115}, we obtain
\[
\begin{aligned}
|w|&\lesssim\frac{\varepsilon\log(2+R)}{R^2},\\
|(h+bq)w+R_\mu|
&\lesssim(1+b\varepsilon)\frac{\varepsilon\log(2+R)}{R^2}
+\frac1{1+b}\\
&\lesssim\frac{\varepsilon\log(2+R)}R.
\end{aligned}
\]
We compute the time derivative of the amplitude difference using \eqref{eq:stage-72}, \eqref{eq:stage-91}, and \eqref{eq:stage-107}, and recover that of the flux difference from \eqref{eq:stage-101} and \eqref{eq:stage-122}. Using \eqref{eq:stage-15} and \eqref{eq:stage-87}, we obtain
\begin{equation}\label{eq:stage-123}
\begin{aligned}
\frac{\mathrm d}{\mathrm dt}w(b(t))
&=\frac{V_3-V_2}{|\kappa_3|^2},\\
|(V_3-V_2)'|
&=|f|d_3\bigl|(h+bq)w+R_\mu\bigr|
\lesssim\varepsilon\lambda^2\log(2+R).
\end{aligned}
\end{equation}
If \(t+1/(\varepsilon\lambda)\leq t(b_*)\), apply the mean value theorem on \([t,t+1/(\varepsilon\lambda)]\) to \(w(b(\cdot))\). By \eqref{eq:stage-31}, \eqref{eq:stage-70}, \eqref{eq:stage-84}, and \eqref{eq:stage-99}, we have \(|\kappa_3|\leq C R/\varepsilon\). Hence there exists \(u\) in this interval such that
\[
\begin{aligned}
|(V_3-V_2)(u)|
&\leq 2|\kappa_3(u)|^2\varepsilon\lambda
\sup_{b_*\leq b\leq b_p}|w(b)|\\
&\lesssim\frac{R^2}{\varepsilon^2}\varepsilon\lambda
\frac{\varepsilon\log(2+R)}{R^2}
=\lambda\log(2+R).
\end{aligned}
\]
If \(t+1/(\varepsilon\lambda)>t(b_*)\), take \(u=t(b_*)\). The same bound then follows from the first case. Thus, by \eqref{eq:stage-123},
\[
\begin{aligned}
|(V_3-V_2)(t)|
&\leq |(V_3-V_2)(u)|+\int_t^u|(V_3-V_2)'(v)|\dd v\\
&\leq C\lambda\log(2+R)+\frac{C\varepsilon\lambda^2\log(2+R)}{\varepsilon\lambda}\\
&\lesssim\lambda\log(2+R).
\end{aligned}
\]
Finally, on \([0,t_p]\), \eqref{eq:stage-93} gives \eqref{eq:stage-120} directly.
\end{proof}

\begin{corollary}[An upper bound for the amplitude of the third shear]\label{cor:stage-upper}
For \(0\leq b\leq b_p\),
\begin{equation}\label{eq:stage-124}
\mu_3(t(b))\leq\bar\mu_3(b)+e^{-cN^{3/4}}.
\end{equation}
In particular, for \(0<b\leq b_p\),
\begin{equation}\label{eq:stage-125}
\mu_3(t(b))\leq\frac{r_c-b}{r_cb}+e^{-cN^{3/4}}.
\end{equation}
\end{corollary}

\begin{proof}
We first estimate the remainder in \eqref{eq:stage-110}. By \eqref{eq:stage-99}, \(b_p\geq2\). For \(0\leq b\leq1\), \eqref{eq:stage-103} and \eqref{eq:stage-107} give
\[
\bar\mu_3(b)\geq\int_1^2\frac{\mathrm du}{H(u)}\geq\frac2{15}.
\]
By \eqref{eq:stage-31}, \eqref{eq:stage-83}, and \eqref{eq:stage-97},
\[
R_\mu\geq h\bar\mu_3-q\geq\tfrac78\cdot\tfrac2{15}-C\varepsilon\geq0.
\]

If \(1\leq b\leq u\leq b_p\), then by \eqref{eq:stage-31}, \eqref{eq:stage-84}, and \eqref{eq:stage-105},
\[
u^2\leq H(u)\leq u^2+2u+4\leq u^2(1+6/b).
\]
Hence
\[
\bar\mu_3(b)\geq\frac1{1+6/b}\int_b^{b_p}\frac{\mathrm du}{u^2}
=\frac{1-b/b_p}{b+6}.
\]
Since \(h\geq7/8\) and \(q\lesssim\varepsilon\), we may take \(N\) sufficiently large that \(h\geq6q\). Thus
\[
(h+bq)\bar\mu_3\geq q(1-b/b_p)
\geq\beta q(b_p-b),
\]
where we used \(\beta b_p\leq\beta r_c\leq1\). By \eqref{eq:stage-93},
\[
R_\mu\geq-\beta q(r_c-b_p)=-\beta q\mu_2(t_p)
\geq-(h+bq)e^{-cN^{3/4}}.
\]
By \eqref{eq:stage-114}, after decreasing \(c\), the function \(v=e^{-cN^{3/4}}-w\) satisfies
\[
\mathcal Lv=W\bigl[(h+bq)e^{-cN^{3/4}}+R_\mu\bigr]\geq0,
\qquad \partial_bv(0)=0,\quad v(b_p)\geq0.
\]
Testing against the negative part as in Lemma~\ref{lem:stage-comparison} gives \(v\geq0\), which is \eqref{eq:stage-124}. Finally, for any \(u>0\) with \(u\leq b_p\), \eqref{eq:stage-84} and \eqref{eq:stage-105} still give \(H(u)\geq u^2\). Hence
\[
\bar\mu_3(b)\leq\bar\mu_3(b_p)+\int_b^{r_c}\frac{\mathrm du}{u^2}
=\bar\mu_3(b_p)+\frac{r_c-b}{r_cb}.
\]
Combining this with \(\bar\mu_3(b_p)\leq e^{-cN^{3/4}}\) and decreasing \(c\) if necessary gives \eqref{eq:stage-125}.
\end{proof}

\subsection{The three shears after contact and amplification of the reference vorticity}\label{subsec:stage-outgoing}

Set \(s_*=R^{2/5}\). By \eqref{eq:stage-14} and \eqref{eq:stage-55},
\begin{equation}\label{eq:stage-126}
\frac{2s_*}{Q\tau}=\frac2{NR^{3/5}}<c_g,\qquad
\frac{s_*^2}R=R^{-1/5}.
\end{equation}
Define a time variable on both sides of the contact time by
\begin{equation}\label{eq:stage-127}
s(t)=
\left\{\begin{aligned}
&-b(t),&&t_p\leq t\leq t_c,\\
&Q(t-t_c),&&t_c\leq t\leq t_c+2s_*/Q.
\end{aligned}\right.
\end{equation}
By \eqref{eq:stage-64}, \eqref{eq:stage-66}, and \eqref{eq:stage-91},
\[
s(t_c)=0,\qquad
s'(t_c-)=\frac{V_2(t_c)}{|\kappa_2(t_c)|^2}=Q=s'(t_c+).
\]
Thus \(s(t)\) is strictly increasing and of class \(C^1\). For \(0\leq s\leq2s_*\), quantities without an explicit time argument are evaluated at \(t=t_c+s/Q\), and we write
\[
\partial_s=Q^{-1}\partial_t.
\]

\begin{lemma}[Estimates for the first two shears after contact]\label{lem:stage-out-two}
For \(0\leq s\leq2s_*\),
\begin{equation}\label{eq:stage-128}
V_1\asymp\varepsilon\lambda,\qquad
\mu_1-\varepsilon\asymp\frac{\varepsilon s}R,
\end{equation}
\begin{equation}\label{eq:stage-129}
\begin{aligned}
-(\kappa_2)_1&\asymp\frac{\varepsilon s}R,\qquad
|(\kappa_2)_2-1|\lesssim\frac{s}{NR},\\
\bigl||\kappa_2|^2-1\bigr|
&\lesssim\frac{s}{NR}+\frac{\varepsilon^2s^2}{R^2},
\end{aligned}
\end{equation}
\begin{equation}\label{eq:stage-130}
\begin{aligned}
0\leq1-\frac{V_2}Q&\leq C\frac{\varepsilon s^2}{R^2},\\
|\mu_2-r_c-s|&\leq C\left(\frac{s^2}{NR}
+\frac{\varepsilon s^3}{R^2}\right).
\end{aligned}
\end{equation}
\end{lemma}

\begin{proof}
By \eqref{eq:stage-31}, \eqref{eq:stage-33}, \eqref{eq:stage-106}, and \eqref{eq:stage-126},
\begin{equation}\label{eq:stage-131}
\begin{aligned}
&|h_i-e_i|\lesssim\frac{s}{Q\tau}=\frac{s}{NR},\qquad i=1,2,\\
&0\leq(h_1)_2\leq\frac{2C_gs}{N^3R},\qquad
0\leq-(h_2)_1\leq\frac{2C_gs}{\sigma NR}.
\end{aligned}
\end{equation}
By \eqref{eq:stage-60} and \eqref{eq:stage-81}, at \(s=0\) we have
\[
\mu_1=\varepsilon,\qquad V_1\asymp\varepsilon\lambda.
\]
By \eqref{eq:stage-40}, \eqref{eq:stage-59}, \eqref{eq:stage-60}, and \((h_1)_1\geq7/8\), as long as both \(\mu_1,V_1\) are positive,
\[
\partial_s\mu_1=\frac{V_1}{Q|h_1|^2}>0,\qquad
\partial_s V_1=\frac{|f|d_1}Q(h_1)_1\mu_1>0.
\]
Thus both remain positive throughout the interval. By \eqref{eq:stage-15}, \eqref{eq:stage-31}, and \eqref{eq:stage-40},
\[
\begin{aligned}
\partial_s(V_1+\lambda\mu_1)
&=\frac{|f|d_1(h_1)_1}Q\mu_1
+\frac{\lambda V_1}{Q|h_1|^2}\\
&\leq\frac C R(V_1+\lambda\mu_1).
\end{aligned}
\]
Integrating from \(0\) to \(s\) and using \eqref{eq:stage-81}, we obtain
\[
\begin{aligned}
c\varepsilon\lambda&\leq V_1(t_c)\leq V_1
\leq V_1+\lambda\mu_1\\
&\leq\bigl(V_1(t_c)+\lambda\varepsilon\bigr)e^{Cs/R}
\lesssim\varepsilon\lambda.
\end{aligned}
\]
Hence
\[
\partial_s\mu_1=\frac{V_1}{Q|h_1|^2}\asymp\frac{\varepsilon}R.
\]
Integration gives \eqref{eq:stage-128}.

By \eqref{eq:stage-56} and \eqref{eq:stage-131},
\[
0\leq-(h_2)_1\leq\frac{2C_gs}{\sigma NR}
\leq\frac{2\varepsilon s}{NR}.
\]
By \eqref{eq:stage-64}, \eqref{eq:stage-128}, and \eqref{eq:stage-131},
\[
\begin{aligned}
-(\kappa_2)_1
&=-(h_2)_1+(\mu_1-\varepsilon)(h_1)_1\\
&\asymp\frac{\varepsilon s}R,
\end{aligned}
\]
\[
\begin{aligned}
|(\kappa_2)_2-1|
&\leq|(h_2)_2-1|+(\mu_1-\varepsilon)|(h_1)_2|\\
&\lesssim\frac{s}{NR}+\frac{\varepsilon s}R\frac{s}{N^3R}
\lesssim\frac{s}{NR}.
\end{aligned}
\]
Substitution into
\[
|\kappa_2|^2-1=(\kappa_2)_1^2
+\bigl((\kappa_2)_2-1\bigr)\bigl((\kappa_2)_2+1\bigr),
\]
gives \eqref{eq:stage-129}. By \eqref{eq:stage-126}, for \(N\) sufficiently large we have
\[
\frac12\leq|\kappa_2|^2\leq2.
\]

Starting from \(s=0\), we first consider \eqref{eq:stage-66} on the interval where \(V_2>0\). By \eqref{eq:stage-65}, \eqref{eq:stage-66}, \eqref{eq:stage-85}, and \eqref{eq:stage-87},
\[
d_2>0,\qquad \mu_2(t_c)=r_c>0,\qquad V_2(t_c)=Q.
\]
Since \(\mu_2\) is increasing and \((\kappa_2)_1\leq0\),
\[
\partial_s V_2=\frac{|f|d_2}Q(\kappa_2)_1\mu_2\leq0,
\]
and hence
\[
0<\partial_s\mu_2=\frac{V_2}{Q|\kappa_2|^2}\leq2.
\]
By \eqref{eq:stage-71}, \eqref{eq:stage-87}, and the estimate
\[
\frac{2s_*}{r_c}\lesssim\varepsilon R^{-3/5},
\]
we obtain
\[
r_c\leq\mu_2\leq r_c+2s\leq2r_c,\qquad
d_2\mu_2\leq2d_2r_c\leq2d_3.
\]
Thus, by \eqref{eq:stage-87} and \eqref{eq:stage-129},
\[
\begin{aligned}
0\leq-\partial_s\left(\frac{V_2}Q\right)
&=\frac{|f|d_2\mu_2}{Q^2}\bigl(-(\kappa_2)_1\bigr)\\
&\lesssim\frac{\lambda Q}{Q^2}\frac{\varepsilon s}R
=\frac{\varepsilon s}{R^2}.
\end{aligned}
\]
Integrating from \(0\) to \(s\) gives
\[
0\leq1-\frac{V_2}Q\leq C\frac{\varepsilon s^2}{R^2}
\leq 4C\varepsilon R^{-6/5}<\tfrac12.
\]
Thus \(V_2\) has no zero on \([0,2s_*]\). By \eqref{eq:stage-129},
\[
\begin{aligned}
|\partial_s\mu_2-1|
&=\frac{\bigl|V_2/Q-|\kappa_2|^2\bigr|}{|\kappa_2|^2}\\
&\leq2\left(\left|1-\frac{V_2}Q\right|
+\bigl||\kappa_2|^2-1\bigr|\right)\\
&\lesssim\frac{s}{NR}+\frac{\varepsilon s^2}{R^2}.
\end{aligned}
\]
Integrating and using \(\mu_2(t_c)=r_c\), we obtain
\[
\begin{aligned}
|\mu_2-r_c-s|
&\leq C\int_0^s\left(\frac{u}{NR}
+\frac{\varepsilon u^2}{R^2}\right)\dd u\\
&\lesssim\frac{s^2}{NR}+\frac{\varepsilon s^3}{R^2}.
\end{aligned}
\]
This proves \eqref{eq:stage-130}.
\end{proof}

\begin{lemma}[The third direction after contact]\label{lem:stage-out-three}
For \(0\leq s\leq2s_*\),
\begin{equation}\label{eq:stage-132}
\begin{aligned}
|(\kappa_3)_1-1|&\lesssim\frac{s}{NR}+\frac{\varepsilon s^2}R,\\
|(\kappa_3)_2+s|&\lesssim\frac{s}{N^3R}
+\frac{s^2}{NR}+\frac{\varepsilon s^3}{R^2}.
\end{aligned}
\end{equation}
Consequently,
\begin{equation}\label{eq:stage-133}
\frac12\leq(\kappa_3)_1\leq2,\qquad
\left|\frac{|\kappa_3|^2}{1+s^2}-1\right|\leq C\frac sR.
\end{equation}
\end{lemma}

\begin{proof}
By \eqref{eq:stage-70},
\[
\kappa_3=h_1-(\mu_2-r_c)\kappa_2.
\]
Using \eqref{eq:stage-129}--\eqref{eq:stage-131} and \(0\leq\mu_2-r_c\leq2s\), we obtain
\[
\begin{aligned}
|(\kappa_3)_1-1|
&\leq |(h_1)_1-1|+2s|(\kappa_2)_1|\\
&\lesssim\frac{s}{NR}+\frac{\varepsilon s^2}R,
\end{aligned}
\]
and
\[
\begin{aligned}
|(\kappa_3)_2+s|
&\leq |(h_1)_2|+|\mu_2-r_c-s|
+2s|(\kappa_2)_2-1|\\
&\lesssim\frac{s}{N^3R}+\frac{s^2}{NR}
+\frac{\varepsilon s^3}{R^2}.
\end{aligned}
\]
By \eqref{eq:stage-126}, throughout the interval we have
\[
|(\kappa_3)_1-1|\leq\tfrac12,\qquad
|(\kappa_3)_2+s|\leq s/2.
\]
Thus
\[
\begin{aligned}
\bigl||\kappa_3|^2-(1+s^2)\bigr|
&\leq |(\kappa_3)_1-1||(\kappa_3)_1+1|\\
&\quad+|(\kappa_3)_2+s||(\kappa_3)_2-s|\\
&\leq3|(\kappa_3)_1-1|+3s|(\kappa_3)_2+s|\\
&\lesssim\frac{s+s^2+s^3}R+\frac{s^4}{R^2}\\
&\lesssim\frac sR(1+s^2),
\end{aligned}
\]
where the last step uses \(s\leq2R^{2/5}\leq R\). Dividing by \(1+s^2\) gives \eqref{eq:stage-133}.
\end{proof}

\begin{proposition}[The third shear after contact]\label{prop:stage-out-profile}
Let \(\Theta\) be as in \eqref{eq:stage-108}. For \(0\leq s\leq2s_*\),
\begin{equation}\label{eq:stage-134}
\mu_3\asymp1,\qquad \frac{V_3}Q-1\asymp\frac sR,
\end{equation}
and
\begin{equation}\label{eq:stage-135}
|\beta+\mu_3-\Theta(s)|\leq C\frac{1+\log(1+s)}R.
\end{equation}
\end{proposition}

\begin{proof}
In terms of \(s\), \eqref{eq:stage-72} reads
\begin{equation}\label{eq:stage-136}
\left\{\begin{aligned}
\partial_s\mu_3&=\frac{V_3/Q}{|\kappa_3|^2},\\
\partial_s(V_3/Q)&=\frac{|f|d_3}{Q^2}(\kappa_3)_1\mu_3.
\end{aligned}\right.
\end{equation}
At \(s=0\) we have \(V_3=Q\). By \eqref{eq:stage-97} and \eqref{eq:stage-121},
\[
\left|\mu_3(t_c)-\frac\pi2\right|
\leq\frac CR+\beta\leq\frac{C'}R.
\]
Hence \(\mu_3(t_c)\geq1\). By \eqref{eq:stage-133} and \eqref{eq:stage-136}, both \(\mu_3,V_3\) remain positive and increasing.

By \eqref{eq:stage-15}, \eqref{eq:stage-87}, and \eqref{eq:stage-133},
\[
\frac{|f|d_3}{Q^2}(\kappa_3)_1\asymp\frac{\lambda Q}{Q^2}=\frac1R,\qquad
|\kappa_3|^2\asymp1+s^2.
\]
Adding the two equations in \eqref{eq:stage-136} gives
\[
\begin{aligned}
\partial_s\left(\mu_3+\frac{V_3}Q\right)
&\leq\frac C{1+s^2}\frac{V_3}Q+\frac CR\mu_3\\
&\leq C\left(\frac1{1+s^2}+\frac1R\right)
\left(\mu_3+\frac{V_3}Q\right).
\end{aligned}
\]
Integrating the resulting bound on the logarithmic derivative yields
\[
\begin{aligned}
\log\frac{\mu_3+V_3/Q}{\mu_3(t_c)+1}
&\leq C\int_0^s\left(\frac1{1+u^2}+\frac1R\right)\dd u\\
&=C\arctan s+\frac{Cs}R.
\end{aligned}
\]
Thus
\[
\begin{aligned}
\mu_3+\frac{V_3}Q&\leq
\bigl(\mu_3(t_c)+1\bigr)\exp\left(C\arctan s+\frac{Cs}R\right)\\
&\leq C'.
\end{aligned}
\]
It follows that \(1\leq\mu_3\leq C'\), and hence
\[
\partial_s(V_3/Q)\asymp\frac1R,\qquad
\frac{V_3}Q-1\asymp\frac sR.
\]
This proves \eqref{eq:stage-134}. By \eqref{eq:stage-133}, \eqref{eq:stage-134}, and \eqref{eq:stage-136},
\[
\begin{aligned}
\left|\partial_s\mu_3-\frac1{1+s^2}\right|
&=\frac1{|\kappa_3|^2}
\left|\frac{V_3}Q-\frac{|\kappa_3|^2}{1+s^2}\right|\\
&\leq\frac1{|\kappa_3|^2}
\left(\left|\frac{V_3}Q-1\right|
+\left|\frac{|\kappa_3|^2}{1+s^2}-1\right|\right)\\
&\lesssim\frac{s}{R(1+s^2)}.
\end{aligned}
\]
By \eqref{eq:stage-108},
\[
\Theta(0)=\frac\pi2,\qquad \Theta'(s)=\frac1{1+s^2}.
\]
Combining this with \eqref{eq:stage-121}, we obtain
\[
\begin{aligned}
|\beta+\mu_3-\Theta(s)|
&\leq\left|\beta+\mu_3(t_c)-\frac\pi2\right|
+\frac CR\int_0^s\frac{u}{1+u^2}\dd u\\
&\leq\frac CR+\frac C{2R}\log(1+s^2)\\
&\lesssim\frac{1+\log(1+s)}R.
\end{aligned}
\]
This proves \eqref{eq:stage-135}.
\end{proof}

In particular, for \(0\leq\alpha\leq1\), \eqref{eq:stage-119}, \eqref{eq:stage-127}, and \eqref{eq:stage-135} give
\begin{equation}\label{eq:stage-137}
\begin{aligned}
&\left|\beta+\alpha\mu_3-\bigl(\alpha \Theta(s)+(1-\alpha)\beta\bigr)\right|\\
&\qquad=\alpha|\beta+\mu_3-\Theta(s)|\\
&\qquad\leq\frac{C(1+\log(1+|s|))}R
\begin{cases}
(1+|s|)^{-1},&-b_p\leq s\leq0,\\
1,&0\leq s\leq2s_*.
\end{cases}
\end{aligned}
\end{equation}

\begin{proposition}[Amplification of the reference vorticity and scales for the next step]\label{prop:stage-nominal-gain}
Set
\begin{equation}\label{eq:stage-138}
\alpha=1-2R^{-3/4}.
\end{equation}
For \(s_*\leq Q(t-t_c)\leq2s_*\),
\begin{equation}\label{eq:stage-139}
\xi_3(t)\geq c\lambda s_*\geq2N.
\end{equation}
Choose the time interval and scales for the next step as follows:
\begin{equation}\label{eq:stage-140}
\begin{aligned}
T_{j+1}^-&=t_c+\frac{s_*}Q,\qquad T_{j+1}^+=t_c+\frac{2s_*}Q,\\
\tau_{j+1}&=\frac{s_*}Q,\qquad
\lambda_{j+1}=\sqrt{d_3s_*},\qquad \sigma_{j+1}=s_*.
\end{aligned}
\end{equation}
Here \(\sigma_{j+1}\) is the parameter in \eqref{eq:stage-14} at the next step. If \(\nu>10\), then for \(N\) sufficiently large,
\begin{equation}\label{eq:stage-141}
0<\tau_{j+1}<\frac{\tau_j}4,\qquad
2N_j\leq N_{j+1}\leq\sqrt{\sigma_{j+1}}.
\end{equation}
\end{proposition}

\begin{proof}
By \eqref{eq:g-omega}, \eqref{eq:stage-16}, and \eqref{eq:stage-126},
\[
|\xi_0(t)|=|A_{21}(t)-A_{12}(t)|\leq\frac{2C_g}{\tau}.
\]
By \eqref{eq:stage-74},
\[
\begin{aligned}
\xi_3&=\xi_0+V_1-V_2+\alpha V_3\\
&=\xi_0+V_1+(Q-V_2)+\alpha(V_3-Q)-(1-\alpha)Q.
\end{aligned}
\]
For \(s_*\leq s\leq2s_*\), \eqref{eq:stage-128} and \eqref{eq:stage-130} give
\[
V_1>0,\qquad Q-V_2\geq0.
\]
By \eqref{eq:stage-134} and \eqref{eq:stage-138}, taking \(N\) sufficiently large that \(\alpha\geq1/2\), we obtain
\[
\alpha(V_3-Q)\geq cQ\frac{s_*}R=c\lambda s_*,
\]
and
\[
(1-\alpha)Q=2R^{-3/4}\lambda R=2\lambda R^{1/4}.
\]
Thus
\[
\xi_3\geq c\lambda s_*-\frac{2C_g}{\tau}-2\lambda R^{1/4}.
\]
Using \(N=\lambda\tau\) and \(s_*=R^{2/5}\), we obtain
\[
\begin{aligned}
\frac{\xi_3}{\lambda s_*}
&\geq c-\frac{2C_g}{Ns_*}-\frac{2R^{1/4}}{R^{2/5}}\\
&=c-\frac{2C_g}{Ns_*}-2R^{-3/20}\geq\frac c2.
\end{aligned}
\]
Since \(\lambda=N/\tau\geq N\) and \(s_*\to\infty\), this proves \eqref{eq:stage-139}.

By \eqref{eq:stage-3}, \eqref{eq:stage-55}, and \eqref{eq:stage-140},
\begin{equation}\label{eq:stage-142}
\begin{aligned}
\frac{\tau_{j+1}}{\tau_j}
&=\frac{s_*}{Q\tau}=\frac1{NR^{3/5}},\\
N_{j+1}^2
&=\lambda_{j+1}^2\tau_{j+1}^2\\
&=\frac{d_3s_*^3}{Q^2}\\
&=\frac{d_3}{\lambda Q}\frac{R^{6/5}}R\\
&=\frac{d_3}{\lambda Q}R^{1/5}.
\end{aligned}
\end{equation}
Thus, by \eqref{eq:stage-87},
\[
N_{j+1}^2\asymp R^{1/5},\qquad N_{j+1}\asymp R^{1/10}.
\]
Since \(R=N^\nu\) and \(\nu>10\),
\[
\frac{N_{j+1}}{N_j}\asymp N^{\nu/10-1}\longrightarrow\infty,
\]
and
\[
\frac{N_{j+1}^2}{\sigma_{j+1}}\asymp\frac{R^{1/5}}{R^{2/5}}
=R^{-1/5}\longrightarrow0.
\]
This proves \eqref{eq:stage-141}.
\end{proof}

For \(\nu>10\) and \(N\) sufficiently large, \eqref{eq:stage-140} and \eqref{eq:stage-141} ensure that the time intervals and scales satisfy \eqref{eq:stage-5}.

By \eqref{eq:stage-139}, if the exact solution at step \(j+1\) satisfies the following bound at \(t=T_{j+1}^-\),
\begin{equation}\label{eq:stage-143}
\left|\omega^{(j+1)}\bigl(t,X^{(j+1)}(t,y_*)\bigr)-\xi_3(t)\right|\leq\frac12\xi_3(t),
\end{equation}
then
\[
\begin{aligned}
\omega^{(j+1)}\bigl(t,X^{(j+1)}(t,y_*)\bigr)
&\geq \xi_3(t)-\frac12\xi_3(t)\\
&=\frac12\xi_3(t)\geq N_j,
\end{aligned}
\]
which gives \eqref{eq:stage-6}.

\section{Phase analysis and lower bounds for the action}\label{sec:phase-action}

\subsection{Phases and action of the three shears}\label{subsec:phase-setup}

We continue to work at the fixed initial position \(y_*\). In \eqref{eq:stage-55} we now take \(\nu=1280\). By \eqref{eq:stage-140} and \eqref{eq:stage-141}, for sufficiently large \(N\),
\[
t_c<T_{j+1}^-<T_{j+1}^+<T^+,\qquad
\lambda_{j+1}^2=d_3s_*.
\]
We study the effect of the three shears on \eqref{eq:action-definition}. In particular, we ask whether the action controls the weighted integral on the next time interval with a factor of \(\lambda_{j+1}^2\).

\begin{definition}[Shear phases]\label{def:phase-path}
Let \(\alpha\) be a time-independent parameter, called the phase. Using the shear matrix in \eqref{eq:stage-45}, we define
\begin{equation}\label{eq:phase-path}
\left\{\begin{aligned}
P_{1,\alpha}&=FS(K_1,\alpha\mu_1),&&0\leq\alpha\leq1,\\
P_{2,\alpha}&=P_1S(K_2,-\alpha\mu_2),&&0\leq\alpha\leq1,\\
P_{3,\alpha}&=P_2S(K_3,\alpha\mu_3),&&0\leq\alpha\leq1-2R^{-3/4}.
\end{aligned}\right.
\end{equation}
Here \(P_1=P_{1,1}\), \(P_2=P_{2,1}\), and \(P_{3,\alpha}\) is the matrix denoted by \(P_3\) in \eqref{eq:stage-73}. The upper limit on the phase of the third shear is given by \eqref{eq:stage-138}.
\end{definition}

By \eqref{eq:stage-47}, at \(t=0\) all three matrices equal \(I_2\), and their determinants are identically \(1\).
For any one of these matrices \(P\), we keep \(f\) fixed and, following \eqref{eq:Ft-matrix}, \eqref{eq:action-columns}, and \eqref{eq:stage-43}, write
\begin{equation}\label{eq:phase-fields}
\begin{aligned}
A_P&=P_tP^{-1},\qquad \xi_P=(A_P)_{21}-(A_P)_{12},\\
g_P&=P^{-T}\nabla_ya_0(y_*),\qquad
n_P=\frac{g_P}{|g_P|},\qquad
w_P=\frac{|\nabla_ya_0(y_*)|^2}{|g_P|^2}.
\end{aligned}
\end{equation}
These quantities are well defined since \eqref{eq:stage-40} gives \(\nabla_ya_0(y_*)\ne0\). For an interval \(I\subset[0,T^+]\) and \(v\in H^1(I)\), set
\begin{equation}\label{eq:phase-I}
D_P=f\cdot g_P+2\xi_P n_P\cdot A_PJn_P,\qquad
\mathcal I_P(v;I)=\int_I w_P\bigl(|v_t|^2+D_P|v|^2\bigr)\dd t.
\end{equation}
All test functions in this section are real valued, and we use the absolutely continuous representative of each \(H^1\) function on an interval. When \(P=P_{i,\alpha}\), we abbreviate the subscript \(P\) to \(i,\alpha\); when \(P=P_i\), we write \(i\). For \(P=F\), we recover \eqref{eq:action-definition}.

\begin{lemma}[Dependence on the phase]\label{lem:phase-algebra}
Set \(P_0=F\), so that \(A_0=A,\ g_0=g\). For every phase in \eqref{eq:phase-path},
\begin{equation}\label{eq:phase-increment}
\begin{aligned}
A_{i,\alpha}-A_{i-1}
 &=(-1)^{i+1}\alpha V_i\,U_j
 \frac{J\kappa_i\otimes\kappa_i}{|\kappa_i|^2}U_j^T,\\
\xi_{i,\alpha}-\xi_{i-1}&=(-1)^{i+1}\alpha V_i,\qquad
\operatorname{tr}A_{i,\alpha}=0.
\end{aligned}
\end{equation}
The corresponding gradients of the reciprocal density satisfy
\begin{equation}\label{eq:phase-grad}
\left\{\begin{aligned}
U_j^Tg_{1,\alpha}
 &=U_j^Tg+\alpha\mu_1d_1h_1,\\
U_j^Tg_{2,\alpha}
 &=d_2h_1-(d_1+\alpha\mu_2d_2)\kappa_2,\\
U_j^Tg_{3,\alpha}
 &=d_3\bigl[(\beta+\alpha\mu_3)\kappa_3-\kappa_2\bigr].
\end{aligned}\right.
\end{equation}
\end{lemma}

\begin{proof}
By \eqref{eq:stage-46}, \eqref{eq:stage-50}, and \eqref{eq:stage-53},
\[
P_{i-1}^{-T}K_i=U_j\kappa_i,\qquad
((-1)^{i+1}\alpha\mu_i)'=(-1)^{i+1}\alpha V_i/|\kappa_i|^2.
\]
Since \(JU_j=U_jJ\), substitution gives the first identity in \eqref{eq:phase-increment}. The other two follow from \eqref{eq:stage-51} and
\(\operatorname{tr}A_{i,\alpha}=\partial_t\log\det P_{i,\alpha}=0\).

By \eqref{eq:stage-49},
\[
U_j^T(g_{i,\alpha}-g_{i-1})
 =(-1)^{i+1}\alpha\mu_i d_i\kappa_i.
\]
Taking \(i=1\) gives the first identity. Next, by \eqref{eq:stage-38}, \eqref{eq:stage-39}, \eqref{eq:stage-64}, and \eqref{eq:stage-65},
\[
\begin{aligned}
U_j^Tg_1
&=\bigl(d_2-\varepsilon d_1+\mu_1d_1\bigr)h_1-d_1h_2\\
&=d_2h_1-d_1\kappa_2.
\end{aligned}
\]
Taking \(i=2\) gives the second identity, and the third is \eqref{eq:stage-98}.
\end{proof}

\begin{definition}[Action condition at step \(j\) of the iteration]\label{def:phase-parent}
Assume the conditions of Definition~\ref{def:stage-center}. Let \(0<k_j\leq1\) and suppose that, independently of \(j\), we can choose \(c_*>0\) such that for every \(v\in H_0^1(0,T^+)\),
\begin{equation}\label{eq:phase-parent}
\mathcal I_F(v;[0,T^+])
\geq k_j\int_0^{T^+}w|v_t|^2\dd t
+c_*\lambda^2\int_{T^-}^{T^+}w|v|^2\dd t.
\end{equation}
With \(B\) as in \eqref{eq:stage-19}, we also require
\begin{equation}\label{eq:phase-old-cost}
k_j^{-1}\leq B,\qquad
\sup_{0\leq t\leq T^-}|F_t(t)|\leq B.
\end{equation}
Here we use the Euclidean operator norm for matrices. Since \(F_t=\nabla_y X_t\), Sobolev embedding in two dimensions gives
\[
|F_t(t,y_*)|\leq C\|\nabla_y X_t(t,\cdot)\|_{H^2}.
\]
\end{definition}

By Proposition~\ref{prop:stage-initial}, \eqref{eq:ann-action-local}, \eqref{eq:ann-scales}, and \eqref{eq:stage-4}, the initial solution satisfies the following estimate at \(y_*\):
\[
\mathcal I_F(v;[0,T_0])
\geq\frac12\int_0^{T_0}w|v_t|^2\dd t
+\frac{\lambda_0^2}2\int_{T_0^-}^{T_0^+}w|v|^2\dd t.
\]
Thus in \eqref{eq:phase-parent} we may take \(k_0=1/2\) and \(0<c_*\leq1/2\). By \eqref{eq:ann-crest-frame} and \eqref{eq:ann-scale-budget}, we have \(|F_t|=1\) and \(B_0\geq4\), so \eqref{eq:phase-old-cost} holds.

\subsection{Lower bounds for the action of the first two shears}\label{subsec:phase-first}

Assume the conditions of Definition~\ref{def:phase-parent}. Retaining the notation of \eqref{eq:stage-92} for \(\gamma,t_p\), set
\begin{equation}\label{eq:phase-times}
T=T_{j+1}^+,\qquad
t_l=t_c-\frac{5\gamma\tau}8,\qquad t_r=t_c-\frac{\gamma\tau}2.
\end{equation}
Then \(T^-<t_l<t_r<t_p<t_c<T\). We first compare the action of each of the three shears on \([0,t_r]\) with the original action.

\begin{lemma}[Perturbations of the coefficients of the action]\label{lem:phase-stable}
Let \(I\) be a bounded interval. Assume that all coefficients are bounded and measurable, with \(w\geq w_{\min}>0\), \(0<a\leq1\), and \(H\geq0\). If for every \(v\in H_0^1(I)\) we have
\begin{equation}\label{eq:phase-compare}
\int_I w\bigl(|v_t|^2+D|v|^2\bigr)\dd t
\geq a\int_I w|v_t|^2\dd t+\int_I wH|v|^2\dd t,
\end{equation}
and a second pair of bounded measurable coefficients satisfies
\begin{equation}\label{eq:phase-small}
\|\widetilde w-w\|_\infty+|I|^2
\|\widetilde w\widetilde D-wD\|_\infty\leq\frac{aw_{\min}}4,
\end{equation}
then \eqref{eq:phase-compare} also holds for \(\widetilde w,\widetilde D\), with \(a,H\) replaced by \(3a/8,H/2\), respectively.
\end{lemma}

\begin{proof}
Since \(v\) vanishes at the left endpoint, Cauchy--Schwarz gives \(\int_I|v|^2\dd t\leq |I|^2\int_I|v_t|^2\dd t\). Hence
\[
\left|\int_I\bigl[(\widetilde w-w)|v_t|^2+
(\widetilde w\widetilde D-wD)|v|^2\bigr]\dd t\right|
\leq\frac a4\int_I w|v_t|^2\dd t.
\]
The conclusion now follows from \(0<\widetilde w\leq2w\).
\end{proof}

\begin{lemma}[Control of the action coefficients by matrix and gradient errors]\label{lem:phase-matrix-transfer}
On an interval \(I\), consider two sets of data
\[
(P,f,G),\qquad(\widetilde P,\widetilde f,\widetilde G),\qquad
\det P=\det\widetilde P=1,\qquad G,\widetilde G\ne0.
\]
Use \(G,\widetilde G\), respectively, in place of \(\nabla_ya_0(y_*)\) in \eqref{eq:phase-fields} and \eqref{eq:phase-I} to define the corresponding quantities. Suppose that both sets of data satisfy
\[
|P|+|P_t|+|f|+|G|+|G|^{-1}\leq M_P,\qquad M_P\geq1 .
\]
If on \(I\) we have
\begin{equation}\label{eq:phase-data-error}
|\widetilde P-P|+|\widetilde P_t-P_t|+
|\widetilde f-f|+|\widetilde G-G|\leq e_0,
\end{equation}
then
\begin{equation}\label{eq:phase-coeff-error}
w_P\geq M_P^{-2},\quad
|\widetilde w-w_P|\leq CM_P^5 e_0,\quad
|\widetilde w\widetilde D-w_PD_P|\leq CM_P^9 e_0.
\end{equation}
If \(G=\widetilde G\), we may omit \(|G|^{-1}\) from the bound and allow \(G=0\). Use the same unit vector \(e\) for both sets of data: if \(G\ne0\), take \(e=G/|G|\); if \(G=0\), choose any fixed \(e\). Using \eqref{eq:action-frame} to define both pairs \(n,w\), we still have \eqref{eq:phase-coeff-error}.
\end{lemma}

\begin{proof}
For any nonzero vectors \(u,v\), the triangle inequality gives
\[
\left|\frac{u}{|u|}-\frac{v}{|v|}\right|
\leq\frac{|u-v|+\bigl||u|-|v|\bigr|}{|u|}\leq\frac{2|u-v|}{|u|}.
\]
If \(G\ne\widetilde G\), take \(e=G/|G|\) and \(\widetilde e=\widetilde G/|\widetilde G|\). The preceding estimate gives \(|\widetilde e-e|\leq2M_P e_0\). If \(G=\widetilde G\), then \(\widetilde e=e\), so this bound requires no positive lower bound on the gradient magnitude. Since \(P^{-T}=-JPJ\) and \(\det P=\det\widetilde P=1\),
\[
M_P^{-1}\leq |P^{-T}e|\leq M_P,\qquad
|\widetilde P^{-T}\widetilde e-P^{-T}e|\leq(1+2M_P^2)e_0.
\]
Since \(w_P=|P^{-T}e|^{-2}\), the mean value theorem and the estimate for the difference of unit vectors give
\[
M_P^{-2}\leq w_P\leq M_P^2,\qquad
|\widetilde w-w_P|\lesssim M_P^5e_0,\qquad
|\widetilde n-n_P|\lesssim M_P^3e_0.
\]
Moreover, by \eqref{eq:phase-fields},
\[
|A_P|+|\xi_P|+|g_P|\lesssim M_P^2,\qquad
|\widetilde A-A_P|+|\widetilde\xi-\xi_P|+|\widetilde g-g_P|
\lesssim M_P e_0 .
\]
Thus \(|D_P|\lesssim M_P^4\). Taking differences of the products in \eqref{eq:phase-I} term by term, we obtain
\[
\begin{aligned}
|\widetilde D-D_P|
&\lesssim M_P^2e_0+M_P^2\bigl(|\widetilde\xi-\xi_P|+|\widetilde A-A_P|\bigr)
+M_P^4|\widetilde n-n_P|\lesssim M_P^7 e_0,\\
|\widetilde w\widetilde D-w_PD_P|
&\leq|\widetilde w-w_P|\,|D_P|+\widetilde w|\widetilde D-D_P|
\lesssim M_P^9 e_0 .
\end{aligned}
\]
This proves \eqref{eq:phase-coeff-error}.
\end{proof}

\begin{lemma}[Action on the initial time interval]\label{lem:phase-early}
For any matrix \(P\) in \eqref{eq:phase-path} and every \(v\in H_0^1(0,t_r)\), we have
\begin{equation}\label{eq:phase-early}
\mathcal I_P(v;[0,t_r])
\geq\frac{3k_j}8\int_0^{t_r}w_P|v_t|^2\dd t
+\frac{c_*\lambda^2}2\int_{t_l}^{t_r}w_P|v|^2\dd t.
\end{equation}
\end{lemma}

\begin{proof}
Extend \(v\) by zero on \([t_r,T^+]\), and write \(\mathbf1_E\) for the indicator of a set \(E\). By \eqref{eq:phase-parent}, the original action satisfies \eqref{eq:phase-compare} with \(a=k_j\) and \(H=c_*\lambda^2\mathbf1_{[t_l,t_r]}\).

By \eqref{eq:stage-12}, \eqref{eq:stage-20}, \eqref{eq:stage-41}, \eqref{eq:stage-63}, and \eqref{eq:stage-69},
\[
|F|+|F^{-1}|\leq4B,\quad
\frac{\lambda^2}{2B}\leq|\nabla_ya_0(y_*)|\lesssim B\lambda^2,\quad
|K_i|\lesssim B(1+r_c).
\]
The lower bound on the gradient follows from \eqref{eq:stage-40} and \(|H_1|\leq2B\). By \(F_t=AF\), \eqref{eq:stage-16}, and \eqref{eq:phase-old-cost}, we have \(|F_t|\lesssim B(1+\tau^{-1})\lesssim B^2\). Differentiating the products in \eqref{eq:stage-45} term by term and using \eqref{eq:stage-93}, we obtain
\[
|P-F|+|P_t-F_t|\lesssim (|F|+|F_t|) B^2(1+r_c)^2 e^{-cN^{3/4}}
\leq e^{-c'N^{3/4}} .
\]
Here we used \(\tau^{-1}\leq\lambda\), \eqref{eq:stage-19}, and \eqref{eq:stage-87}.

Apply Lemma~\ref{lem:phase-matrix-transfer} to the two sets of data
\[
(F,f,\nabla_ya_0(y_*)),\qquad(P,f,\nabla_ya_0(y_*)).
\]
By \eqref{eq:stage-15} and the bounds above, we may take \(M_P=CB^3\). Since \(\log B\leq N^{1/12}\), \eqref{eq:phase-coeff-error} gives, after decreasing \(c'>0\),
\begin{equation}\label{eq:phase-early-diff}
\sup_{[0,t_r]}\bigl(|w_P-w|+|w_PD_P-wD|\bigr)\leq e^{-c'N^{3/4}}.
\end{equation}
By \eqref{eq:action-columns} and \(|F^{-1}|\leq2B\), we have \(w\geq(2B)^{-2}\). Together with \eqref{eq:phase-early-diff}, \(t_r\leq B\), and \(k_j^{-1}\leq B\), this gives \eqref{eq:phase-small}. Lemma~\ref{lem:phase-stable} now yields \eqref{eq:phase-early}.
\end{proof}

\begin{lemma}[Cutoffs in time]\label{lem:phase-cut}
Let \(I=[a,b]\), \(a<p<q<b\), \(I_1=[a,q]\), and \(I_2=[p,b]\). Let \(\psi\) increase linearly on \([p,q]\) from \(0\) to \(\pi/2\) and be constant on either side, with the corresponding endpoint values. Set
\[
\chi_1=\cos\psi,\qquad\chi_2=\sin\psi,\qquad v_i=\chi_i v.
\]
If \(v\in H_0^1(I)\), then \(v_i\in H_0^1(I_i)\) and
\begin{equation}\label{eq:phase-cut}
\mathcal I_P(v;I)=\sum_{i=1}^2\mathcal I_P(v_i;I_i)
-\frac{\pi^2}{4(q-p)^2}\int_p^q w_P|v|^2\dd t.
\end{equation}
\end{lemma}

\begin{proof}
Since \(\chi_1^2+\chi_2^2=1\) and \(\chi_1\chi_1'+\chi_2\chi_2'=0\),
\begin{equation}\label{eq:phase-cut-kinetic}
|v_1|^2+|v_2|^2=|v|^2,\qquad
|(v_1)_t|^2+|(v_2)_t|^2=|v_t|^2+|\psi'|^2|v|^2.
\end{equation}
Substituting these identities into \eqref{eq:phase-I} proves the claim.
\end{proof}

\begin{proposition}[The first two shears]\label{prop:phase-first}
For \(0\leq\alpha\leq1\), we have on \([t_l,T]\)
\begin{equation}\label{eq:phase-first-potential}
D_{1,\alpha}\geq c\lambda^2,\qquad
D_{2,\alpha}\geq c\lambda^2(1+\alpha\varepsilon\mu_2).
\end{equation}
Consequently, for \(i=1,2\) and \(v\in H_0^1(0,T)\),
\begin{equation}\label{eq:phase-first-action}
\mathcal I_{i,\alpha}(v;[0,T])
\geq\frac{3k_j}8\int_0^T w_{i,\alpha}|v_t|^2\dd t
+c\lambda^2\int_{t_r}^T w_{i,\alpha}|v|^2\dd t .
\end{equation}
\end{proposition}

\begin{proof}
By \eqref{eq:stage-16}, \eqref{eq:stage-81}, \eqref{eq:stage-82}, and \eqref{eq:stage-128},
\[
|A|\lesssim \tau^{-1}=\lambda/N,\qquad
0\leq\mu_1\lesssim\varepsilon,\qquad V_1\lesssim\varepsilon\lambda.
\]
Thus \eqref{eq:phase-increment} gives \(|A_{1,\alpha}|+|\xi_{1,\alpha}|\lesssim\varepsilon\lambda\). Moreover, by \eqref{eq:stage-22}, \eqref{eq:stage-38}, and \eqref{eq:phase-grad},
\[
f\cdot g_{1,\alpha}
=|f|\bigl[d_1(h_2)_2-\bigl((U_j^Tg)_1(t_c)+\alpha\mu_1d_1\bigr)(h_1)_2\bigr].
\]
By \eqref{eq:stage-15}, \eqref{eq:stage-18}, and \eqref{eq:stage-31}--\eqref{eq:stage-33},
\[
f\cdot g_{1,\alpha}\geq c\lambda^2,\qquad
|2\xi_{1,\alpha}n_{1,\alpha}\cdot A_{1,\alpha}Jn_{1,\alpha}|\lesssim\varepsilon^2\lambda^2.
\]
This proves the first bound in \eqref{eq:phase-first-potential}.

For the second shear, \eqref{eq:stage-31}, \eqref{eq:stage-64}, \eqref{eq:stage-84}, and \eqref{eq:stage-129} give
\[
(\kappa_2)_2\geq1/2,\qquad|\kappa_2|\asymp1.
\]
Since \(2/(\varepsilon\lambda)=o(\tau)\), it follows from \eqref{eq:stage-86} that on \([t_l,t_c]\) we have \(V_2\lesssim\varepsilon\lambda\mu_2\). On \([t_c,T]\), by \eqref{eq:stage-87} and \eqref{eq:stage-130},
\[
0<V_2\leq Q\lesssim\varepsilon\lambda r_c\leq\varepsilon\lambda\mu_2 .
\]
Set \(h_{2,\alpha}=1+\alpha\varepsilon\mu_2\). By \eqref{eq:stage-65} and \eqref{eq:phase-grad},
\begin{equation}\label{eq:phase-second-pressure}
f\cdot g_{2,\alpha}=|f|\bigl[(d_1+\alpha\mu_2d_2)(\kappa_2)_2
-d_2(h_1)_2\bigr]\geq c\lambda^2h_{2,\alpha} .
\end{equation}
In particular, \(|g_{2,\alpha}|\geq c\lambda^2h_{2,\alpha}\). Using \(\det(h_1,\kappa_2)=1\), we obtain
\[
|\det(\kappa_2,U_j^T n_{2,\alpha})|
=\frac{d_2}{|g_{2,\alpha}|}\lesssim\frac{\varepsilon}{h_{2,\alpha}}.
\]
For any vectors \(u,k\),
\begin{equation}\label{eq:phase-sine}
u\cdot (Jk\otimes k)Ju=(u\cdot Jk)(k\cdot Ju)=-\det(k,u)^2 .
\end{equation}
Thus \eqref{eq:phase-increment} gives
\[
\begin{aligned}
|\xi_{2,\alpha}|&\leq|\xi_1|+\alpha V_2\lesssim\lambda h_{2,\alpha},\\
|n_{2,\alpha}\cdot A_{2,\alpha}Jn_{2,\alpha}|
&\leq |A_1|+\alpha V_2
\frac{|\det(\kappa_2,U_j^T n_{2,\alpha})|^2}{|\kappa_2|^2}
\lesssim\varepsilon\lambda+\lambda h_{2,\alpha}\frac{\varepsilon^2}{h_{2,\alpha}^2}
\lesssim\varepsilon\lambda.
\end{aligned}
\]
The angular term is therefore bounded in absolute value by \(C\varepsilon\lambda^2h_{2,\alpha}\). Together with \eqref{eq:phase-second-pressure}, this proves \eqref{eq:phase-first-potential}.

In \eqref{eq:phase-cut}, take \(p=t_l,\ q=t_r\). For \(v_1,v_2\), use \eqref{eq:phase-early} and \eqref{eq:phase-first-potential}, respectively. Since
\[
\frac{\pi^2}{4(t_r-t_l)^2}=\frac{16\pi^2}{\gamma^2N^2}\lambda^2
\leq\min\{c_*/2,c\}\lambda^2,
\]
the sum of the two contributions on the overlap controls the cutoff error. Now \eqref{eq:phase-cut-kinetic} yields \eqref{eq:phase-first-action}.
\end{proof}

\subsection{Reduction of the action for the third shear}\label{subsec:phase-reduction}

On \([t_l,T]\), consider \(P_{3,\alpha}\). Set \(\delta=1-\alpha\), so that \(2R^{-3/4}\leq\delta\leq1\). By \eqref{eq:stage-70}, decomposing \(\kappa_3\) along \(\kappa_2,J\kappa_2\) gives
\[
\kappa_3=\frac{(\kappa_3\cdot\kappa_2)\kappa_2-J\kappa_2}{|\kappa_2|^2}.
\]
To decompose \(U_j^Tg_{3,\alpha}\) along \(J\kappa_2,\kappa_2\), set
\begin{equation}\label{eq:phase-geometry}
q_{23}=\kappa_3\cdot\kappa_2,\qquad
c_\perp=\frac{\beta+\alpha\mu_3}{|\kappa_2|^2},\qquad
c_\parallel=1-q_{23}c_\perp,\qquad W_\alpha=c_\perp^2+c_\parallel^2.
\end{equation}
For a fixed phase \(\alpha\), these quantities depend only on time. By \eqref{eq:phase-grad},
\begin{equation}\label{eq:phase-third-grad}
U_j^Tg_{3,\alpha}=-d_3(c_\perp J\kappa_2+c_\parallel\kappa_2),\qquad
w_{3,\alpha}=\frac{|\nabla_ya_0(y_*)|^2}{d_3^2|\kappa_2|^2W_\alpha}.
\end{equation}

Write \(\bar A_1=U_j^TA_1U_j\). In the orthonormal frame \((-J\kappa_2,\kappa_2)/|\kappa_2|\), since \(\operatorname{tr}\bar A_1=0\), we can represent \(\bar A_1\) by the matrix
\[
\begin{pmatrix}A_1^\parallel&b_A-\vartheta\\
                 \vartheta&-A_1^\parallel\end{pmatrix}.
\]
Thus \(A_1^\parallel=-\kappa_2\cdot \bar A_1\kappa_2/|\kappa_2|^2\), \(\vartheta=-\kappa_2\cdot \bar A_1 J\kappa_2/|\kappa_2|^2\), and \(b_A\) is the sum of the off-diagonal entries. By the estimate in the proof of Proposition~\ref{prop:phase-first} for \(A_1\),
\begin{equation}\label{eq:phase-rates}
\frac{|\xi_1|+|A_1^\parallel|+|b_A|+|\vartheta|}{Q}
\lesssim \frac{\varepsilon}{R}.
\end{equation}
We normalize the fluxes of the last two shears and the negative of the vorticity after the third shear by \(Q\). Set
\begin{equation}\label{eq:phase-normalize}
\begin{aligned}
\widehat V_i&=V_i/Q\quad(i=2,3),\qquad
\widehat{\xi}=-\xi_{3,\alpha}/Q=\widehat V_2-\alpha\widehat V_3-\xi_1/Q,\\
b_\alpha&=\frac{\alpha\widehat V_3}{1+q_{23}^2}
-\left(\widehat V_2+\frac{b_A}{Q}\right)c_\perp^2
-\frac{2A_1^\parallel}{Q}c_\perp c_\parallel.
\end{aligned}
\end{equation}

\begin{lemma}[Potential for the third shear]\label{lem:phase-potential}
We have
\begin{equation}\label{eq:phase-split}
\begin{aligned}
D_{3,\alpha}&=f_\alpha+\frac{2Q^2\widehat{\xi}b_\alpha}{W_\alpha},\\
f_\alpha&=d_3|f|\bigl[(\kappa_2)_1c_\perp+(\kappa_2)_2c_\parallel\bigr]
-2\xi_{3,\alpha}\vartheta .
\end{aligned}
\end{equation}
\end{lemma}

\begin{proof}
In the above frame, the coordinates of \(U_j^Tn_{3,\alpha}\) and \(U_j^TJn_{3,\alpha}\) are \((c_\perp,-c_\parallel)^T/\sqrt{W_\alpha}\) and \((c_\parallel,c_\perp)^T/\sqrt{W_\alpha}\), respectively. Thus
\[
n_{3,\alpha}\cdot A_1Jn_{3,\alpha}
=\frac{2A_1^\parallel c_\perp c_\parallel+(b_A-\vartheta)c_\perp^2-\vartheta c_\parallel^2}{W_\alpha}
=-\vartheta+\frac{b_Ac_\perp^2+2A_1^\parallel c_\perp c_\parallel}{W_\alpha} .
\]
By \eqref{eq:phase-third-grad}, \(\det(\kappa_3,\kappa_2)=1\), and \(|\kappa_3|^2|\kappa_2|^2=1+q_{23}^2\),
\[
\begin{aligned}
\frac{\det(\kappa_2,U_j^Tn_{3,\alpha})^2}{|\kappa_2|^2}
&=\frac{c_\perp^2}{W_\alpha},\\
\frac{\det(\kappa_3,U_j^Tn_{3,\alpha})^2}{|\kappa_3|^2}
&=\frac{1}{|\kappa_3|^2|\kappa_2|^2 W_\alpha}=\frac1{(1+q_{23}^2)W_\alpha}.
\end{aligned}
\]
Hence \eqref{eq:phase-increment} and \eqref{eq:phase-sine} give
\[
n_{3,\alpha}\cdot A_{3,\alpha}Jn_{3,\alpha}
=n_{3,\alpha}\cdot A_1Jn_{3,\alpha}
+V_2\frac{c_\perp^2}{W_\alpha}-\frac{\alpha V_3}{(1+q_{23}^2)W_\alpha}
=-\vartheta-\frac{Q b_\alpha}{W_\alpha}.
\]
Substituting this identity, \eqref{eq:stage-22}, and \eqref{eq:phase-third-grad} into \eqref{eq:phase-I} gives \eqref{eq:phase-split}.
\end{proof}

With \(c_0\) as in \eqref{eq:stage-89}, fix \(0<\eta_*<c_0\) and set \(b_{\mathrm{in}}=\eta_* r_c\). By \eqref{eq:stage-99} and \eqref{eq:stage-100},
\[
t_p<t(b_{\mathrm{in}})<t(b_{\mathrm{in}}/2)<t_c.
\]
We call \([t_l,t(b_{\mathrm{in}}/2)]\) the outer interval and \([t(b_{\mathrm{in}}),T]\) the inner interval. Their overlap corresponds to \(b_{\mathrm{in}}/2\leq b\leq b_{\mathrm{in}}\).

\begin{proposition}[Lower bound for the potential on the outer interval]\label{prop:phase-outer}
On the outer interval,
\begin{equation}\label{eq:phase-outer}
D_{3,\alpha}\geq c d_3 c_\parallel\geq c_{\eta_*}\lambda^2 .
\end{equation}
On the overlap we also have \(D_{3,\alpha}\geq c d_3\delta\).
\end{proposition}

\begin{proof}
For \(t_l\leq t\leq t_c\), write \(h_\parallel=(h_1\cdot\kappa_2)/|\kappa_2|^2\). By \eqref{eq:stage-70}, \eqref{eq:stage-84}, and \eqref{eq:phase-geometry},
\begin{equation}\label{eq:phase-b-identity}
0\leq h_\parallel\leq1,\qquad q_{23}=(b+h_\parallel)|\kappa_2|^2,\qquad
c_\parallel=1-(b+h_\parallel)(\beta+\alpha\mu_3).
\end{equation}
On the outer interval, \(b\geq\eta_* r_c/2\). By \eqref{eq:stage-125}, for \(t\geq t_p\) we have
\[
\mu_3\leq\frac{\mu_2}{r_cb}+e^{-cN^{3/4}}.
\]
By \eqref{eq:stage-93}, the same bound holds for \(t\leq t_p\). Thus \(c_\perp\lesssim_{\eta_*}1/r_c\) and \(q_{23}\asymp_{\eta_*} r_c\). Using \eqref{eq:stage-97}, we obtain
\[
\begin{aligned}
c_\parallel&\geq1-\frac{b}{r_c}\left(1-\frac{d_1}{d_3}\right)
-\frac{\alpha\mu_2}{r_c}-\frac{C_{\eta_*}}{r_c}-b e^{-cN^{3/4}}\\
&=\frac{b}{r_c}\frac{d_1}{d_3}+\delta\frac{\mu_2}{r_c}
-\frac{C_{\eta_*}}{r_c}-b e^{-cN^{3/4}}.
\end{aligned}
\]
Since \(1/r_c\lesssim\varepsilon/R\), fixing \(\eta_*\) and then taking \(N\) sufficiently large gives
\begin{equation}\label{eq:phase-outer-y}
1\geq c_\parallel\geq c_{\eta_*}/R+\delta\mu_2/r_c.
\end{equation}
By \eqref{eq:stage-86}, \eqref{eq:stage-87}, and \eqref{eq:stage-120},
\[
0<\widehat V_2\lesssim\frac{\mu_2}{r_c},\qquad
|\widehat V_3-\widehat V_2|\lesssim\frac{\log(2+R)}R.
\]
Hence \(|\widehat{\xi}|\leq\delta\widehat V_2+|\widehat V_3-\widehat V_2|+|\xi_1|/Q
\lesssim_{\eta_*} c_\parallel\log(2+R)\).

In \eqref{eq:phase-normalize}, use \(q_{23}c_\perp=1-c_\parallel\) to obtain
\begin{equation}\label{eq:phase-expand}
\begin{aligned}
q_{23}^2b_\alpha
&=\widehat V_2[c_\parallel(2-c_\parallel)-\delta]+\alpha(\widehat V_3-\widehat V_2)
-\frac{\alpha\widehat V_3}{1+q_{23}^2}\\
&\quad-\frac{b_A}Q(1-c_\parallel)^2-\frac{2A_1^\parallel}Q q_{23}(1-c_\parallel)c_\parallel.
\end{aligned}
\end{equation}
By \eqref{eq:phase-rates} and \(q_{23}\lesssim r_c\), we have \(|A_1^\parallel q_{23}|/Q\lesssim1\). Together with \eqref{eq:phase-outer-y}, this gives \(|q_{23}^2b_\alpha|\lesssim_{\eta_*} c_\parallel\log(2+R)\). Since \(W_\alpha\geq c_\parallel^2\),
\[
\frac{|\widehat{\xi}b_\alpha|}{W_\alpha}
\lesssim_{\eta_*}\frac{\log^2(2+R)}{r_c^2}
\lesssim_{\eta_*}\frac{\varepsilon^2\log^2(2+R)}{R^2}
=o(c_\parallel/R).
\]
The last step uses \(\varepsilon^2\log^2(2+R)=o(1)\) and \(c_\parallel\geq c_{\eta_*}/R\). Also, \(|\xi_{3,\alpha}\vartheta|/Q^2\lesssim_{\eta_*}\varepsilon c_\parallel\log(2+R)/R=o(c_\parallel/R)\).

By \eqref{eq:stage-83}, \eqref{eq:stage-87}, and the proof of Proposition~\ref{prop:phase-first},
\[
(\kappa_2)_1\geq0,\qquad(\kappa_2)_2\geq1/2,\qquad d_3\asymp Q^2/R .
\]
Substitution into \eqref{eq:phase-split} gives \eqref{eq:phase-outer}. On the overlap, \(\mu_2/r_c\geq1-\eta_*\geq1/2\), so \(c_\parallel\geq\delta/2\).
\end{proof}

On the inner interval we use \(s\) from \eqref{eq:stage-127} as the independent variable. We call \(-b_{\mathrm{in}}\leq s\leq0\) the incoming interval and \(0\leq s\leq2s_*\) the outgoing interval. By \eqref{eq:stage-91},
\[
m=\frac1Q\frac{\dd s}{\dd t}=
\begin{cases}
\widehat V_2/|\kappa_2|^2,&-b_{\mathrm{in}}\leq s\leq0,\\
1,&0\leq s\leq2s_*.
\end{cases}
\]
The two expressions agree at \(s=0\). We continue to denote the transformed function by \(v\). Set
\begin{equation}\label{eq:phase-inner-coeff}
\widehat w=\frac{m}{|\kappa_2|^2W_\alpha},\qquad
\widehat D=\frac{2\widehat{\xi}b_\alpha}{m|\kappa_2|^2W_\alpha^2}.
\end{equation}
Using \(v_t=Qm v_s\), \(\dd t=\dd s/(Qm)\), \eqref{eq:phase-third-grad}, and \eqref{eq:phase-split}, we obtain
\begin{equation}\label{eq:phase-inner-action}
\begin{aligned}
&\frac{d_3^2}{Q|\nabla_ya_0(y_*)|^2}
\mathcal I_{3,\alpha}(v;[t(b_{\mathrm{in}}),T])\\
&\qquad=\int_{-b_{\mathrm{in}}}^{2s_*}
\left[\widehat w|v_s|^2+\widehat D|v|^2+
\frac{\widehat w f_\alpha}{Q^2m^2}|v|^2\right]\dd s.
\end{aligned}
\end{equation}

\begin{lemma}[Coefficients on the incoming and outgoing intervals]\label{lem:phase-inner-coeff}
Take \(\eta_*\) sufficiently small and \(N\) sufficiently large. The implicit constants in the following estimates are independent of \(\eta_*,\alpha,N\), and \(o(1)\) denotes a quantity tending uniformly to zero as \(N\to\infty\).

On the incoming interval, where \(s=-b\),
\begin{equation}\label{eq:phase-incoming}
\begin{aligned}
&|m-1|+\bigl||\kappa_2|^2-1\bigr|+|\widehat V_2-1|\lesssim\eta_*,
\qquad |q_{23}-b|\lesssim\eta_* b,\\
&|\widehat V_3-\widehat V_2|\lesssim\frac{\log(2+R)}R,\qquad
\widehat{\xi}\asymp\delta,\qquad c_\perp\asymp\beta+\frac{\alpha}{1+b},\\
&|c_\parallel-(1-b\alpha\Theta(-b))|\lesssim(\eta_*+o(1))\delta,\qquad
3\delta/4\leq c_\parallel\leq1 .
\end{aligned}
\end{equation}
Moreover,
\begin{equation}\label{eq:phase-pressure-in}
f_\alpha\geq c d_3 c_\parallel\geq c' d_3\delta .
\end{equation}
On the outgoing interval,
\begin{equation}\label{eq:phase-outgoing}
\begin{aligned}
& m=1,\qquad |\widehat V_2-1|+|\widehat V_3-1|+\bigl||\kappa_2|^2-1\bigr|
\lesssim s/R,\\
& |q_{23}+s|\lesssim s(1+s)/R,\qquad
|c_\perp-\alpha\Theta(s)|\lesssim\frac{\varepsilon\delta+\alpha(1+s)}R,\qquad
c_\parallel\asymp 1+\alpha s,
\end{aligned}
\end{equation}
and
\begin{equation}\label{eq:phase-pressure-out}
f_\alpha\geq c d_3(1+\alpha s).
\end{equation}
\end{lemma}

\begin{proof}
\proofstep{The incoming interval.}
By \eqref{eq:stage-64}, \eqref{eq:stage-82}, \eqref{eq:stage-89}, and \eqref{eq:stage-106},
\[
|h_1-e_1|+|\kappa_2-e_2|
\lesssim (\tau^{-1}+\varepsilon\lambda)(t_c-t)
\lesssim\varepsilon b/R\lesssim\eta_*.
\]
Thus, in \eqref{eq:phase-b-identity}, we have \(0\leq h_\parallel\lesssim\varepsilon b/R\), and
\[
|q_{23}-b|\leq b\bigl||\kappa_2|^2-1\bigr|+|h_1\cdot\kappa_2|
\lesssim \eta_* b.
\]
Here we fixed \(\eta_*\) and then took \(\varepsilon/R\leq\eta_*\). Also, by \eqref{eq:stage-88}, \eqref{eq:stage-120}, and \eqref{eq:phase-rates},
\[
|1-\widehat V_2|\lesssim b/r_c,\qquad
|\widehat V_3-\widehat V_2|+|\widehat{\xi}-\delta\widehat V_2|
\lesssim\frac{\log(2+R)}R=o(\delta).
\]
Thus \(|m-1|\lesssim\eta_*\) and \(\widehat{\xi}\asymp\delta\).

Using \eqref{eq:stage-112} and the identity in \eqref{eq:stage-137}, we estimate \(\alpha|\beta+\mu_3-\Theta(-b)|\) by \eqref{eq:stage-119} to obtain
\[
\Theta(-b)\asymp\frac1{1+b},\qquad
\left|\beta+\alpha\mu_3-\alpha\Theta(-b)-\delta\beta\right|
\lesssim\frac{\alpha\log(2+b)}{R(1+b)} .
\]
Furthermore, \eqref{eq:stage-119} and \(\log(2+b)/R=o(1)\) give \(\beta+\mu_3\asymp(1+b)^{-1}\). Since \(\beta(1+b)\leq\beta+\eta_*\), taking \(\eta_*\) sufficiently small gives \(\mu_3\asymp(1+b)^{-1}\) and hence \(c_\perp\asymp\beta+\alpha/(1+b)\). By \eqref{eq:phase-b-identity},
\[
\begin{aligned}
|c_\parallel-(1-b\alpha\Theta(-b))|
&\leq b\delta\beta+b\alpha|\beta+\mu_3-\Theta(-b)|
+h_\parallel(\beta+\alpha\mu_3)\\
&\lesssim \eta_*\delta+\frac{\log(2+R)}R .
\end{aligned}
\]
Since \(1-b\alpha\Theta(-b)=\delta+\alpha(1-b\Theta(-b))\geq\delta\), we have \(c_\parallel\geq3\delta/4\). The bound \(q_{23}c_\perp\geq0\) gives \(c_\parallel\leq1\). Finally,
\[
|\xi_{3,\alpha}\vartheta|\lesssim Q^2\delta\varepsilon/R
\lesssim\varepsilon d_3\delta.
\]
As in the proof of Proposition~\ref{prop:phase-outer}, substituting \((\kappa_2)_1\geq0\) and \((\kappa_2)_2\geq1/2\) into \eqref{eq:phase-split} yields \eqref{eq:phase-pressure-in}.

\proofstep{The outgoing interval.}
The estimates for the fluxes and \(|\kappa_2|^2\) follow from \eqref{eq:stage-129}, \eqref{eq:stage-130}, and \eqref{eq:stage-134}. By \eqref{eq:stage-70},
\[
q_{23}+s=h_1\cdot\kappa_2-(\mu_2-r_c-s)|\kappa_2|^2
+s(1-|\kappa_2|^2).
\]
By \eqref{eq:stage-129}--\eqref{eq:stage-131}, we have \(|h_1\cdot\kappa_2|\lesssim s/R\), and the sum of the absolute values of the last two terms is at most \(Cs^2/R\). Thus \(|q_{23}+s|\lesssim s(1+s)/R\).

By \eqref{eq:stage-97}, \eqref{eq:stage-129}, and \eqref{eq:stage-137}, using \eqref{eq:stage-135} to bound the error proportional to \(\alpha\) on the outgoing interval, we obtain
\[
\begin{aligned}
|c_\perp-\alpha\Theta(s)|
&\leq\frac{\delta\beta+\alpha|\beta+\mu_3-\Theta(s)|
+\alpha\Theta(s)\bigl|1-|\kappa_2|^2\bigr|}{|\kappa_2|^2}\\
&\lesssim\frac{\varepsilon\delta+\alpha(1+s)}R.
\end{aligned}
\]
Since \(\mu_3\asymp1\), we have \(c_\perp\asymp\beta+\alpha\). Also, \(-q_{23}\asymp s\) and \(\beta s_*=o(1)\), so \(c_\parallel=1-q_{23}c_\perp\asymp1+\alpha s\). By \eqref{eq:stage-129}, \eqref{eq:phase-rates}, and \eqref{eq:phase-normalize},
\[
|(\kappa_2)_1c_\perp|\lesssim\varepsilon s(\beta+\alpha)/R=o(c_\parallel),\qquad
|\xi_{3,\alpha}\vartheta|\lesssim Q^2\varepsilon/R=o(d_3).
\]
Substituting \((\kappa_2)_2=1+o(1)\) into \eqref{eq:phase-split} gives \eqref{eq:phase-pressure-out}.
\end{proof}

Fix \(0<\alpha_0,\delta_*\leq1/4\). In view of \eqref{eq:phase-incoming} and \eqref{eq:phase-outgoing}, for \(\alpha_0\leq\alpha\leq1-\delta_*\) we make the following substitutions in \eqref{eq:phase-geometry} and \eqref{eq:phase-normalize}:
\[
\beta=0,\quad\mu_3=\Theta(s),\quad q_{23}=-s,\quad
m=|\kappa_2|^2=\widehat V_2=\widehat V_3=1,\quad
\xi_1=A_1^\parallel=b_A=0.
\]
The resulting model weight and potential are
\begin{equation}\label{eq:phase-model}
\begin{aligned}
c_{\perp,c}&=\alpha\Theta(s),\qquad c_{\parallel,c}=1+s c_{\perp,c},\qquad W_c=c_{\perp,c}^2+c_{\parallel,c}^2,\\
w_c&=1/W_c,\qquad
D_c=\frac{2\delta(c_{\perp,c}'-c_{\perp,c}^2)}{W_c},\qquad c_{\perp,c}'=\frac{\alpha}{1+s^2}.
\end{aligned}
\end{equation}
Here primes denote derivatives with respect to \(s\), and the model counterparts of \(\widehat w,\widehat D\) are \(w_c,w_cD_c\), respectively.

\begin{lemma}[Coefficient errors for intermediate phases]\label{lem:phase-compact-error}
For fixed \(\alpha_0,\delta_*\), we have, throughout \(\alpha_0\leq\alpha\leq1-\delta_*\) and \(-b_{\mathrm{in}}\leq s\leq2s_*\),
\begin{equation}\label{eq:phase-compact-error}
\left|\frac{\widehat w}{w_c}-1\right|
+(1+s^2)\left|\frac{\widehat D}{w_c}-D_c\right|
\leq C_{\alpha_0,\delta_*}\bigl(\eta_*+o(1)\bigr).
\end{equation}
\end{lemma}

\begin{proof}
On the incoming interval, \(\delta_*\leq c_{\parallel,c}\leq1\) and \(W_c\asymp1\). By \eqref{eq:phase-incoming} and its proof,
\[
(1+b)|c_\perp-c_{\perp,c}|+|c_\parallel-c_{\parallel,c}|+|W_\alpha-W_c|
\lesssim\eta_*+o(1).
\]
Since \(|q_{23}-b|\lesssim\eta_* b\),
\[
(1+b^2)\left|\frac{\alpha\widehat V_3}{1+q_{23}^2}-c_{\perp,c}'\right|
\lesssim|\widehat V_3-1|+\frac{|q_{23}^2-b^2|}{1+q_{23}^2}\lesssim\eta_*+o(1).
\]
We also have \(c_\perp+c_{\perp,c}\lesssim(1+b)^{-1}\), so
\[
\begin{aligned}
(1+b^2)|\widehat V_2c_\perp^2-c_{\perp,c}^2|&\lesssim|\widehat V_2-1|+(1+b)|c_\perp-c_{\perp,c}|,\\
(1+b^2)\frac{|b_A|c_\perp^2+2|A_1^\parallel c_\perp c_\parallel|}{Q}
&\lesssim\frac{\varepsilon(1+b)}R\lesssim\eta_*+o(1).
\end{aligned}
\]
Thus \((1+b^2)|b_\alpha-(c_{\perp,c}'-c_{\perp,c}^2)|\lesssim\eta_*+o(1)\).

On the outgoing interval, \(W_c\asymp(1+s)^2\). By \eqref{eq:phase-outgoing},
\[
|c_\perp-c_{\perp,c}|+\frac{|c_\parallel-c_{\parallel,c}|}{1+s}
\lesssim |c_\perp-c_{\perp,c}|+\frac{|q_{23}+s|\,c_\perp}{1+s}
\lesssim\frac{1+s}R=o(1).
\]
Hence \(W_\alpha/W_c=1+o(1)\). Since \(|c_\perp c_\parallel|\lesssim1+s\), the contribution of the terms in \eqref{eq:phase-rates} to \(b_\alpha\) is at most \(C\varepsilon(1+s)/R\). Also, \(|q_{23}^2-s^2|/(1+s^2)\lesssim(1+s)/R\), so \(b_\alpha-(c_{\perp,c}'-c_{\perp,c}^2)=o(1)\).

On both intervals, \(|\widehat{\xi}-\delta|+|m-1|+\bigl||\kappa_2|^2-1\bigr|\lesssim\eta_*+o(1)\). Substituting the preceding estimates into
\[
\frac{\widehat w}{w_c}=\frac{m W_c}{|\kappa_2|^2W_\alpha},\qquad
\frac{\widehat D}{w_c}
=\frac{2\widehat{\xi}}{m|\kappa_2|^2}\left(\frac{W_c}{W_\alpha}\right)^2\frac{b_\alpha}{W_c},
\]
and using \((1+s^2)|c_{\perp,c}'-c_{\perp,c}^2|/W_c\lesssim1\) gives \eqref{eq:phase-compact-error}.
\end{proof}

\subsection{Lower bound for the action in the weak phase regime}\label{subsec:phase-weak}

Suppose \(0\leq\alpha\leq\alpha_0\leq1/4\). Fix \(\alpha_0\) sufficiently small, then take \(\eta_*\) sufficiently small and \(N\) sufficiently large, in that order, so that \(b_{\mathrm{in}},2s_*>16\). Set
\begin{equation}\label{eq:weak-remainder}
D_{\mathrm w}=\widehat D+\frac{\widehat w f_\alpha}{2Q^2m^2},
\qquad h_\alpha(s)=1+\pi\alpha s\quad(s\geq0).
\end{equation}

\begin{lemma}[Weight and potential for weak phases]\label{lem:weak-coeff}
For \(-b_{\mathrm{in}}\leq s\leq16\),
\begin{equation}\label{eq:weak-center}
\widehat w\geq\frac{99}{100},\qquad
D_{\mathrm w}\geq\frac{99}{50}\frac{\alpha}{1+s^2}.
\end{equation}
For \(16\leq s\leq2s_*\),
\begin{equation}\label{eq:weak-tail}
\frac{99}{100h_\alpha^2}\leq\widehat w\leq\frac{101}{100h_\alpha^2},
\qquad
D_{\mathrm w}\geq-\frac{201}{100}\frac{(\pi\alpha)^2}{h_\alpha^4}.
\end{equation}
\end{lemma}

\begin{proof}
By \eqref{eq:phase-normalize}, \eqref{eq:phase-rates}, \eqref{eq:phase-incoming}, and \eqref{eq:phase-outgoing}, throughout the inner interval we have
\begin{equation}\label{eq:weak-small}
\begin{aligned}
&|\widehat{\xi}-1|+|m-1|+\bigl||\kappa_2|^2-1\bigr|
 +|\widehat V_2-1|+|\widehat V_3-1|\\
&\qquad+\left|\frac{1+q_{23}^2}{1+s^2}-1\right|
\lesssim\alpha_0+\eta_*+R^{-3/5}.
\end{aligned}
\end{equation}
Here we used \(2s_*/R=2R^{-3/5}\) and
\[
|q_{23}^2-s^2|\leq |q_{23}+s|\bigl(2|s|+|q_{23}+s|\bigr).
\]
For \(s=-b\leq0\), \eqref{eq:stage-97} and \eqref{eq:phase-incoming} give
\[
|c_\parallel-1|=|q_{23}c_\perp|\lesssim b\left(\beta+\frac{\alpha}{1+b}\right)
\lesssim\eta_*+\alpha_0,
\]
where \(\beta b\leq\eta_*\beta r_c\leq\eta_*\). For \(0\leq s\leq16\), \eqref{eq:phase-outgoing} gives
\[
|c_\parallel-1|\lesssim\alpha_0+R^{-1}.
\]
Thus, by \eqref{eq:phase-geometry},
\begin{equation}\label{eq:weak-shape}
|W_\alpha-1|\lesssim\alpha_0+\eta_*+R^{-1}
\qquad(-b_{\mathrm{in}}\leq s\leq16).
\end{equation}
For \(16\leq s\leq2s_*\), since \(0\leq\pi-\Theta(s)=\arctan(1/s)\leq1/s\), we have
\[
\begin{aligned}
|c_\parallel-h_\alpha|&\leq |q_{23}+s|\,c_\perp+s|c_\perp-\alpha\Theta(s)|
  +\alpha s|\pi-\Theta(s)|\\
&\lesssim\frac{s(1+s)}R(\beta+\alpha)
  +\frac{s}R\bigl(\varepsilon+\alpha(1+s)\bigr)+\alpha\\
&\lesssim(\alpha_0+R^{-3/5})h_\alpha.
\end{aligned}
\]
Here we used \((1+s)/R\lesssim R^{-3/5}\), \(\alpha s\leq h_\alpha/\pi\), and \(\beta\lesssim\varepsilon/R\). Since \(c_\perp\lesssim\beta+\alpha\), it follows that
\begin{equation}\label{eq:weak-shape-tail}
\left|\frac{W_\alpha}{h_\alpha^2}-1\right|
\leq\frac{c_\perp^2}{h_\alpha^2}
+\frac{|c_\parallel-h_\alpha|}{h_\alpha}\left(1+\frac{|c_\parallel|}{h_\alpha}\right)
\lesssim\alpha_0+R^{-3/5}.
\end{equation}
Equations \eqref{eq:phase-inner-coeff} and \eqref{eq:weak-small}--\eqref{eq:weak-shape-tail} give the weight bounds on both intervals, as well as \(W_\alpha\geq1/2\) and \(0<\widehat{\xi}\leq2\).

We now estimate \(D_{\mathrm w}\). By \eqref{eq:stage-55}, \eqref{eq:stage-87}, \eqref{eq:phase-pressure-in}, and \eqref{eq:phase-pressure-out},
\[
\frac{f_\alpha}{Q^2}\geq c\frac{d_3}{Q^2}\geq\frac cR,
\]
where we used \(\delta=1-\alpha\geq1/2\). By \eqref{eq:stage-97}, \eqref{eq:stage-119}, and \eqref{eq:stage-134}, we have \(\beta\lesssim\varepsilon/R\) and \(\mu_3\lesssim1\) on the inner interval. By \eqref{eq:phase-geometry},
\[
c_\perp^2-\left(\frac{\alpha\mu_3}{|\kappa_2|^2}\right)^2
=\frac{2\alpha\beta\mu_3+\beta^2}{|\kappa_2|^4}
\lesssim\frac{\varepsilon}{R}.
\]
Since \(W_\alpha\geq1/2\) and \(2|c_\perp c_\parallel|\leq W_\alpha\), \eqref{eq:phase-rates} and \eqref{eq:phase-normalize} give
\[
b_\alpha\geq\frac{\alpha\widehat V_3}{1+q_{23}^2}
-\widehat V_2\left(\frac{\alpha\mu_3}{|\kappa_2|^2}\right)^2
-C\frac{\varepsilon}R W_\alpha.
\]
For sufficiently large \(N\), we have \(2\widehat{\xi}C\varepsilon/R\leq f_\alpha/(2Q^2)\).
Substituting into \eqref{eq:phase-inner-coeff} and \eqref{eq:weak-remainder}, we obtain
\begin{equation}\label{eq:weak-principal}
D_{\mathrm w}\geq
\frac{2\widehat{\xi}}{m|\kappa_2|^2W_\alpha^2}
\left[\frac{\alpha\widehat V_3}{1+q_{23}^2}
 -\widehat V_2
 \left(\frac{\alpha\mu_3}{|\kappa_2|^2}\right)^2\right].
\end{equation}

For \(-b_{\mathrm{in}}\leq s\leq16\), the estimates on the incoming interval in the proof of Lemma~\ref{lem:phase-inner-coeff}, together with \eqref{eq:stage-134}, give
\[
0\leq\mu_3\lesssim
\begin{cases}
(1+|s|)^{-1},&s\leq0,\\
1,&0\leq s\leq16.
\end{cases}
\qquad
(1+s^2)\mu_3^2\lesssim1.
\]
By \eqref{eq:weak-small}, \eqref{eq:weak-shape}, and \eqref{eq:weak-principal},
\[
D_{\mathrm w}\geq\frac{2\alpha}{1+s^2}
\bigl[1-C(\alpha_0+\eta_*+R^{-3/5})\bigr].
\]
This gives \eqref{eq:weak-center}.

For \(16\leq s\leq2s_*\), we have \(m=1\). By \eqref{eq:stage-135} and \(\Theta(s)\leq\pi\),
\[
\mu_3\leq\pi+C\frac{\log(2+R)}{R}.
\]
Dropping the nonnegative term in \eqref{eq:weak-principal} and using \eqref{eq:weak-small} and \eqref{eq:weak-shape-tail}, we obtain
\[
\begin{aligned}
D_{\mathrm w}
&\geq-\frac{2\widehat{\xi}\widehat V_2\alpha^2\mu_3^2}
 {|\kappa_2|^6W_\alpha^2}\\
&\geq-2\bigl[1+C(\alpha_0+\eta_*+R^{-3/5})\bigr]
\frac{(\pi\alpha)^2}{h_\alpha^4}.
\end{aligned}
\]
Since \(2<201/100\), this proves \eqref{eq:weak-tail}.
\end{proof}

\begin{lemma}[Weighted Hardy inequality with a boundary term]\label{lem:weak-hardy}
Let \(0\leq a<b\) and \(k\geq0\). For every \(v\in H^1(a,b)\) with \(v(b)=0\),
\begin{equation}\label{eq:weak-hardy}
\frac{9k^2}4\int_a^b\frac{|v|^2}{(1+ks)^4}\dd s
\leq\int_a^b\frac{|v_s|^2}{(1+ks)^2}\dd s
+\frac{3k}2\frac{|v(a)|^2}{(1+ka)^3}.
\end{equation}
\end{lemma}

\begin{proof}
Expanding the square gives
\[
\begin{aligned}
\frac1{(1+ks)^2}\left|v_s-\frac{3kv}{2(1+ks)}\right|^2
&=\frac{|v_s|^2}{(1+ks)^2}-\frac{9k^2|v|^2}{4(1+ks)^4}\\
&\quad-\frac{3k}2\frac{\mathrm d}{\mathrm ds}
\left(\frac{|v|^2}{(1+ks)^3}\right).
\end{aligned}
\]
Integrating over \([a,b]\) and using \(v(b)=0\) yields \eqref{eq:weak-hardy}.
\end{proof}

\begin{proposition}[Lower bound for the action in the weak phase regime]\label{prop:phase-weak}
If \(0\leq\alpha\leq\alpha_0\), then for any \(v\in H^1(-b_{\mathrm{in}},2s_*)\) with \(v(2s_*)=0\),
\begin{equation}\label{eq:weak-action}
\begin{aligned}
&\int_{-b_{\mathrm{in}}}^{2s_*}
\left[\widehat w|v_s|^2+
\left(\widehat D+\frac{\widehat w f_\alpha}{2Q^2m^2}\right)|v|^2\right]\dd s\\
&\qquad\geq\frac1{20}\int_{-b_{\mathrm{in}}}^{2s_*}\widehat w|v_s|^2\dd s
+\frac{\pi\alpha}5 |v(16)|^2.
\end{aligned}
\end{equation}
\end{proposition}

\begin{proof}
On \([16,2s_*]\), apply \eqref{eq:weak-hardy} with \(k=\pi\alpha\). By \eqref{eq:weak-tail} and \(h_\alpha(16)\geq1\),
\[
\begin{aligned}
-\int_{16}^{2s_*}D_{\mathrm w}|v|^2\dd s
&\leq\frac{201}{100}(\pi\alpha)^2
   \int_{16}^{2s_*}\frac{|v|^2}{h_\alpha^4}\dd s\\
&\leq\frac{201}{100}\frac49
\left(\int_{16}^{2s_*}\frac{|v_s|^2}{h_\alpha^2}\dd s
+\frac{3\pi\alpha}2|v(16)|^2\right)\\
&\leq\frac{19}{20}\int_{16}^{2s_*}\widehat w|v_s|^2\dd s
+\frac{3\pi\alpha}2|v(16)|^2,
\end{aligned}
\]
where we used \(4\cdot201/(9\cdot99)<19/20\).

On \([-16,16]\), Cauchy--Schwarz gives
\[
|v(16)-v(s)|^2
\leq (16-s)\int_s^{16}|v_s(u)|^2\dd u
\leq32\int_{-16}^{16}|v_s(u)|^2\dd u.
\]
Applying Young's inequality to \(v(s)=v(16)-(v(16)-v(s))\), we obtain
\[
|v(s)|^2\geq\frac{39}{40}|v(16)|^2-39|v(16)-v(s)|^2.
\]
By \eqref{eq:weak-center} and
\(\int_{-16}^{16}(1+s^2)^{-1}\dd s=2\arctan16\),
\[
\begin{aligned}
\int_{-16}^{16}D_{\mathrm w}|v|^2\dd s
&\geq\frac{99}{50}\alpha\int_{-16}^{16}\frac{|v|^2}{1+s^2}\dd s\\
&\geq\frac{99}{25}\alpha\arctan16
\left(\frac{39}{40}|v(16)|^2
-39\cdot32\int_{-16}^{16}|v_s|^2\dd s\right).
\end{aligned}
\]
Since \(\arctan16=\pi/2-\arctan(1/16)\geq\pi/2-1/16\), taking \(\alpha_0\) sufficiently small gives
\[
\frac{99}{25}\frac{39}{40}\arctan16\geq\frac{17\pi}{10},
\qquad
\frac{99}{25}\alpha_0\arctan16\cdot39\cdot32\leq\frac{99}{400}.
\]
Hence, by \eqref{eq:weak-center},
\[
\int_{-16}^{16}D_{\mathrm w}|v|^2\dd s
\geq\frac{17\pi\alpha}{10}|v(16)|^2
-\frac14\int_{-16}^{16}\widehat w|v_s|^2\dd s.
\]
By \eqref{eq:weak-center} again, on \([-b_{\mathrm{in}},-16]\) we have \(D_{\mathrm w}\geq0\). Adding the estimates on the three intervals and using \(17/10-3/2=1/5\) proves \eqref{eq:weak-action}.
\end{proof}

\subsection{Lower bound for the action in the intermediate phase regime}\label{subsec:phase-middle}

Suppose \(\alpha_0\leq\alpha\leq1-\delta_*\) and \(\delta=1-\alpha\). Take \(N\) sufficiently large that \(b_{\mathrm{in}}\geq1\). On \([-b_{\mathrm{in}},2s_*]\) we study the model \eqref{eq:phase-model}, with primes denoting derivatives with respect to \(s\). The constants below depend only on \(\alpha_0,\delta_*\) and the basic constants fixed earlier.

By \eqref{eq:stage-108} and \eqref{eq:stage-112}, for \(s<0\),
\[
0<\Theta(s)=\int_{|s|}^\infty\frac{\mathrm du}{1+u^2}
\leq\frac1{|s|},\qquad \Theta(s)\lesssim\frac1{1+|s|}.
\]
For \(s\geq0\), we have \(\pi/2\leq\Theta(s)<\pi\). Hence
\begin{equation}\label{eq:mid-profile}
\begin{aligned}
&\delta_*\leq\delta\leq c_{\parallel,c}\leq1,\quad 0<c_{\perp,c}\lesssim(1+|s|)^{-1}
&& (s\leq0),\\
&1+\tfrac{\pi}2\alpha_0s\leq c_{\parallel,c}\leq1+\pi s,\quad
\tfrac{\pi}2\alpha_0\leq c_{\perp,c}\leq\pi && (s\geq0).
\end{aligned}
\end{equation}
In particular, since \(c_{\perp,c}'=\alpha/(1+s^2)\),
\begin{equation}\label{eq:mid-model-bounds}
W_c\asymp c_{\parallel,c}^2,\qquad
|D_c|\leq\frac{2(c_{\perp,c}'+c_{\perp,c}^2)}{W_c}\lesssim\frac1{1+s^2}.
\end{equation}

\begin{lemma}[A positive solution of the model Jacobi equation]\label{lem:mid-positive}
There exists a positive function \(\varphi\) satisfying
\begin{equation}\label{eq:mid-jacobi}
(w_c\varphi')'=w_cD_c\varphi.
\end{equation}
Specifically, let \(r\) solve the initial value problem
\begin{equation}\label{eq:mid-r}
\left\{\begin{aligned}
r''&=\frac{2\alpha}{1+s^2}r,\\
r(-b_{\mathrm{in}})&=1,\qquad r'(-b_{\mathrm{in}})=0.
\end{aligned}\right.
\end{equation}
Introduce the auxiliary function \(h_c\) and set
\begin{equation}\label{eq:mid-phi}
h_c=c_{\perp,c}+s c_{\parallel,c},\qquad
\varphi=c_{\parallel,c} r-\frac12 h_c r'.
\end{equation}
Moreover,
\begin{equation}\label{eq:mid-phi-bounds}
w_c\varphi^2\asymp r^2,\qquad
0\leq\frac{\varphi'}{\varphi}\lesssim\frac1{1+|s|}.
\end{equation}
\end{lemma}

\begin{proof}
Since \(c_{\parallel,c}=1+s c_{\perp,c}\), we have
\[
\begin{aligned}
h_c&=s+(1+s^2)c_{\perp,c},\qquad W_c=c_{\parallel,c}+c_{\perp,c} h_c,\\
h_c'&=1+2s c_{\perp,c}+\alpha=2c_{\parallel,c}-\delta,\\
c_{\parallel,c}'-h_c c_{\perp,c}'&=c_{\perp,c}-(1+s^2)c_{\perp,c} c_{\perp,c}'=\delta c_{\perp,c}.
\end{aligned}
\]
Thus for any twice differentiable function \(r\),
\[
\left(c_{\parallel,c} r-\tfrac12h_c r'\right)'
=\delta\left(c_{\perp,c} r+\tfrac12r'\right)
-\tfrac12 h_c(r''-2c_{\perp,c}'r).
\]
To eliminate the last term, take the solution of \eqref{eq:mid-r}. This linear equation has smooth coefficients, so the solution exists and is unique on the entire interval. We then have
\begin{equation}\label{eq:mid-phi-deriv}
\varphi'=\delta\left(c_{\perp,c} r+\tfrac12r'\right),\qquad
\varphi''=\delta(2c_{\perp,c}'r+c_{\perp,c} r').
\end{equation}
From \(W_c'/2=c_{\perp,c} c_{\perp,c}'+c_{\parallel,c} c_{\parallel,c}'=c_{\perp,c} c_{\parallel,c}+h_c c_{\perp,c}'\), we obtain
\[
\begin{aligned}
2c_{\perp,c}'W_c-c_{\perp,c} W_c'&=2c_{\parallel,c}(c_{\perp,c}'-c_{\perp,c}^2),\\
c_{\perp,c} W_c-\tfrac12W_c'&=-h_c(c_{\perp,c}'-c_{\perp,c}^2).
\end{aligned}
\]
Combining this with \eqref{eq:mid-phi-deriv} gives
\[
\begin{aligned}
W_c\varphi''-W_c'\varphi'
&=\delta\bigl[(2c_{\perp,c}'W_c-c_{\perp,c} W_c')r
+(c_{\perp,c} W_c-\tfrac12W_c')r'\bigr]\\
&=2\delta(c_{\perp,c}'-c_{\perp,c}^2)\varphi.
\end{aligned}
\]
Dividing both sides by \(W_c^2\) and using \eqref{eq:phase-model} gives \eqref{eq:mid-jacobi}.

Starting at \(-b_{\mathrm{in}}\), as long as \(r>0\) we have \(r''>0\), whence \(r'\geq0\) and \(r\geq1\). By continuity, both inequalities hold throughout the interval. Now \eqref{eq:mid-phi-deriv} gives
\begin{equation}\label{eq:mid-phi-positive}
\varphi(s)\geq c_{\parallel,c}(-b_{\mathrm{in}})+\frac{\delta}{2}\bigl(r(s)-1\bigr)
\geq\frac{\delta}{2}r(s)>0.
\end{equation}

By \eqref{eq:mid-r}, the monotonicity of \(r\), and \eqref{eq:stage-108},
\[
0\leq\frac{r'(s)}{r(s)}
=2\alpha\int_{-b_{\mathrm{in}}}^s\frac{r(u)}{r(s)}\frac{\dd u}{1+u^2}
\leq2\alpha\Theta(s).
\]
For \(s>0\), \eqref{eq:mid-r} gives
\[
(s^2r'-2sr)'=s^2r''-2r
=2\left(\frac{\alpha s^2}{1+s^2}-1\right)r\leq0.
\]
Since \(s^2r'-2sr\) vanishes at \(s=0\), we have \(r'/r\leq2/s\). Combining this with \eqref{eq:mid-profile} gives
\begin{equation}\label{eq:mid-rates}
0\leq\frac{r'}r\leq 2\alpha\Theta(s)\leq2\pi,\qquad
\frac{r'}r\leq
\begin{cases}
C/(1+|s|),&s\leq0,\\
2/s,&s>0.
\end{cases}
\end{equation}

For \(s\leq0\), we have \(|h_c|\lesssim1+|s|\), so \eqref{eq:mid-phi}, \eqref{eq:mid-phi-positive}, and \eqref{eq:mid-rates} give
\[
\frac{\delta_*}2 r\leq\varphi\leq c_{\parallel,c} r+C\frac{|h_c|}{1+|s|}r\lesssim r.
\]
For \(s\geq0\), we have \(h_c>0\), so \(\varphi\leq c_{\parallel,c} r\). For \(s>0\), by \eqref{eq:mid-rates},
\[
\log\frac{r(s)}{r(s/2)}
\leq\int_{s/2}^s\frac2u\dd u=2\log2.
\]
Using \eqref{eq:mid-profile}, \eqref{eq:mid-phi-deriv}, and the monotonicity of \(r\), we obtain
\[
\varphi(s)\geq\delta\int_{s/2}^s c_{\perp,c}(u)r(u)\dd u
\geq\frac{\pi\delta_*\alpha_0}4 s r(s/2)
\geq\frac{\pi\delta_*\alpha_0}{16}s r(s).
\]
Together with \eqref{eq:mid-phi-positive}, this gives \(\varphi\asymp c_{\parallel,c} r\). By \eqref{eq:mid-model-bounds}, we have \(w_c\varphi^2\asymp r^2\). Finally, by \eqref{eq:mid-phi-deriv}, \eqref{eq:mid-rates}, and \eqref{eq:mid-profile},
\[
0\leq\frac{\varphi'}{\varphi}
\lesssim\frac{c_{\perp,c}+r'/r}{c_{\parallel,c}}\lesssim\frac1{1+|s|}.
\]
\end{proof}

\begin{lemma}[A weighted Hardy inequality across the contact time]\label{lem:mid-hardy}
Let \(r\) be given by \eqref{eq:mid-r}. For every \(q\in H_0^1(-b_{\mathrm{in}},2s_*)\),
\begin{equation}\label{eq:mid-hardy}
\int_{-b_{\mathrm{in}}}^{2s_*}\frac{r^2}{1+s^2}|q|^2\dd s
\leq\frac1{2\alpha_0}\int_{-b_{\mathrm{in}}}^{2s_*}r^2|q'|^2\dd s.
\end{equation}
\end{lemma}

\begin{proof}
Expanding the square and using \eqref{eq:mid-r}, we find
\[
|(rq)'|^2
=r^2|q'|^2+\bigl(rr'|q|^2\bigr)'-rr''|q|^2
=r^2|q'|^2+\bigl(rr'|q|^2\bigr)'-\frac{2\alpha r^2}{1+s^2}|q|^2 .
\]
Since \(q(-b_{\mathrm{in}})=q(2s_*)=0\), integration gives
\[
\int_{-b_{\mathrm{in}}}^{2s_*}r^2|q'|^2\dd s
=\int_{-b_{\mathrm{in}}}^{2s_*}|(rq)'|^2\dd s
+2\alpha\int_{-b_{\mathrm{in}}}^{2s_*}\frac{r^2|q|^2}{1+s^2}\dd s .
\]
Dropping the first term on the right and using \(\alpha\geq\alpha_0\) yields \eqref{eq:mid-hardy}.
\end{proof}

\begin{proposition}[Lower bound for the action in the intermediate phase regime]\label{prop:phase-middle}
Suppose \(\alpha_0\leq\alpha\leq1-\delta_*\). Uniformly in \(j,\alpha\), there exists a constant \(c>0\) such that for every \(v\in H_0^1(-b_{\mathrm{in}},2s_*)\),
\begin{equation}\label{eq:mid-model-lower}
\int_{-b_{\mathrm{in}}}^{2s_*}w_c\bigl(|v'|^2+D_c|v|^2\bigr)\dd s
\geq c\int_{-b_{\mathrm{in}}}^{2s_*}w_c\left(|v'|^2+\frac{|v|^2}{1+s^2}\right)\dd s.
\end{equation}
If we first take \(\eta_*\) sufficiently small and then \(N\) sufficiently large, we also have
\begin{equation}\label{eq:mid-lower}
\int_{-b_{\mathrm{in}}}^{2s_*}\bigl(\widehat w|v'|^2+\widehat D|v|^2\bigr)\dd s
\geq\frac c4\int_{-b_{\mathrm{in}}}^{2s_*}\widehat w
\left(|v'|^2+\frac{|v|^2}{1+s^2}\right)\dd s.
\end{equation}
\end{proposition}

\begin{proof}
Let \(\varphi\) be the positive solution from Lemma~\ref{lem:mid-positive} and set \(q=v/\varphi\). By \eqref{eq:mid-phi-positive}, \(q\in H_0^1(-b_{\mathrm{in}},2s_*)\). Using \eqref{eq:mid-jacobi}, we obtain
\[
\begin{aligned}
w_c\bigl(|v'|^2+D_c|v|^2\bigr)
&=w_c\varphi^2|q'|^2+2w_c\varphi\varphi'qq'\\
&\quad+\bigl(w_c|\varphi'|^2+\varphi(w_c\varphi')'\bigr)|q|^2\\
&=w_c\varphi^2|q'|^2+\bigl(w_c\varphi\varphi'|q|^2\bigr)'.
\end{aligned}
\]
Since the boundary values vanish at both endpoints, \eqref{eq:mid-phi-bounds} gives
\begin{equation}\label{eq:mid-square}
\begin{aligned}
\int_{-b_{\mathrm{in}}}^{2s_*}w_c\bigl(|v'|^2+D_c|v|^2\bigr)\dd s
&=\int_{-b_{\mathrm{in}}}^{2s_*}w_c\varphi^2|q'|^2\dd s\\
&\asymp\int_{-b_{\mathrm{in}}}^{2s_*}r^2|q'|^2\dd s.
\end{aligned}
\end{equation}
On the other hand, by \(v'=\varphi q'+\varphi' q\) and \eqref{eq:mid-phi-bounds},
\[
\begin{aligned}
w_c\left(|v'|^2+\frac{|v|^2}{1+s^2}\right)
&\leq w_c\varphi^2\left[
2|q'|^2+\left(2\frac{|\varphi'|^2}{\varphi^2}
+\frac1{1+s^2}\right)|q|^2\right]\\
&\lesssim r^2\left(|q'|^2+\frac{|q|^2}{1+s^2}\right).
\end{aligned}
\]
Integrating and applying \eqref{eq:mid-hardy} followed by \eqref{eq:mid-square} proves \eqref{eq:mid-model-lower}.

By \eqref{eq:phase-compact-error}, we may first take \(\eta_*\) sufficiently small and then \(N\) sufficiently large that
\[
\left|\frac{\widehat w}{w_c}-1\right|
+(1+s^2)\left|\frac{\widehat D}{w_c}-D_c\right|
\leq\min\left\{\frac12,\frac c2\right\}.
\]
Then \(\widehat w\leq2w_c\) and
\[
\begin{aligned}
&\left|\int_{-b_{\mathrm{in}}}^{2s_*}
\bigl[(\widehat w-w_c)|v'|^2+(\widehat D-w_cD_c)|v|^2\bigr]\dd s\right|\\
&\qquad\leq\frac c2\int_{-b_{\mathrm{in}}}^{2s_*}
w_c\left(|v'|^2+\frac{|v|^2}{1+s^2}\right)\dd s.
\end{aligned}
\]
Subtracting this error from the right-hand side of \eqref{eq:mid-model-lower} gives \eqref{eq:mid-lower}.
\end{proof}

\subsection{Lower bound for the action near the crest}\label{subsec:phase-crest}

Suppose \(2R^{-3/4}\leq\delta=1-\alpha\leq\delta_*\), where \(0<\delta_*\leq1/4\). By \eqref{eq:stage-87} and \(b_{\mathrm{in}}=\eta_* r_c\), for fixed \(\eta_*>0\) and sufficiently large \(N\),
\begin{equation}\label{eq:crest-scales}
\frac{\log(2+R)}{R\delta}\leq\frac{\log(2+R)}{2R^{1/4}}=o(1),
\qquad
\frac2\delta\leq R^{3/4}\leq b_{\mathrm{in}}.
\end{equation}
All estimates below are uniform in \(\delta\) in this range. We first find a subinterval of the incoming interval on which \(\widehat D\) has a positive lower bound. We use this bound to control the trace at the contact time.

\begin{lemma}[A region of positive potential on the incoming interval]\label{lem:crest-in}
There are fixed constants \(M_*>1\) and \(c,C>0\) such that, on taking \(\delta_*,\eta_*\) sufficiently small in succession and then \(N\) sufficiently large, we have
\begin{equation}\label{eq:crest-in-weight}
\widehat w(-b)\asymp\frac1{\delta^2+(1+b)^{-2}}
\qquad (0\leq b\leq b_{\mathrm{in}}),
\end{equation}
and
\begin{equation}\label{eq:crest-in-sign}
\begin{aligned}
\widehat D(-b)&\geq-C\delta
&& (0\leq b\leq M_*/\sqrt\delta),\\
\widehat D(-b)&\geq0
&& (M_*/\sqrt\delta\leq b\leq b_{\mathrm{in}}),\\
\widehat D(-b)&\geq c
&& (1/\delta\leq b\leq2/\delta).
\end{aligned}
\end{equation}
\end{lemma}

\begin{proof}
In this proof all quantities are evaluated at \(s=-b\). Since \(\alpha\geq3/4\) and \(\beta(1+b)\leq\beta+\eta_*\), \eqref{eq:stage-112} and \eqref{eq:phase-incoming} give
\[
c_\perp\asymp(1+b)^{-1},\qquad
\frac34\delta\leq c_\parallel\leq1,\qquad c_\parallel\lesssim\delta+(1+b)^{-2}.
\]
Thus
\begin{equation}\label{eq:crest-size}
W_\alpha=c_\perp^2+c_\parallel^2\asymp\delta^2+(1+b)^{-2},\qquad
\widehat{\xi}\asymp\delta,\qquad m\asymp|\kappa_2|^2\asymp\widehat V_2\asymp1.
\end{equation}
Equation \eqref{eq:phase-inner-coeff} gives \eqref{eq:crest-in-weight}. For \(0\leq b\leq1\), we have \(W_\alpha\asymp1\), and \eqref{eq:phase-normalize} and \eqref{eq:phase-rates} give \(|b_\alpha|\lesssim1\). Hence \(|\widehat D|\lesssim\delta\).

Suppose \(1\leq b\leq b_{\mathrm{in}}\). Then \(q_{23}\asymp b\). Dividing \eqref{eq:phase-expand} by \(\widehat V_2\) gives
\begin{equation}\label{eq:crest-expand}
\begin{aligned}
\frac{q_{23}^2b_\alpha}{\widehat V_2}
&=c_\parallel(2-c_\parallel)-\delta+\alpha\left(\frac{\widehat V_3-\widehat V_2}{\widehat V_2}\frac{q_{23}^2}{1+q_{23}^2}
-\frac1{1+q_{23}^2}\right)\\
&\quad-\frac{b_A}{Q\widehat V_2}(1-c_\parallel)^2
-\frac{2A_1^\parallel}{Q\widehat V_2}q_{23}(1-c_\parallel)c_\parallel .
\end{aligned}
\end{equation}
Since \(b\leq\eta_* r_c\), it follows from \eqref{eq:stage-87}, \eqref{eq:phase-rates}, and \eqref{eq:phase-incoming} that
\[
\frac{|\widehat V_3-\widehat V_2|}{\widehat V_2}+\frac{|b_A|}{Q\widehat V_2}
\lesssim\frac{\log(2+R)}R,\qquad
\frac{|A_1^\parallel|\,|q_{23}|}{Q\widehat V_2}
\lesssim\frac{\varepsilon b}R\lesssim\eta_*.
\]
Thus, by \eqref{eq:crest-scales} and \eqref{eq:crest-expand},
\begin{equation}\label{eq:crest-numerator}
\frac{q_{23}^2b_\alpha}{\widehat V_2}
\geq c_\parallel(2-c_\parallel-C\eta_*)-\delta-\frac C{b^2}-o(1)\delta.
\end{equation}

For \(1\leq b\leq M_*/\sqrt\delta\), take \(C\eta_*\leq1\), so that \(c_\parallel(2-c_\parallel-C\eta_*)\geq0\). Since \(\delta b^2\leq M_*^2\),
\[
b_\alpha\geq-\frac{C}{b^2}\left(\delta+\frac1{b^2}\right)
\geq-\frac{C(1+M_*^2)}{b^4}.
\]
By \eqref{eq:crest-size}, we have \(W_\alpha\geq c/b^2\), so
\[
\widehat D=\frac{2\widehat{\xi}b_\alpha}{m|\kappa_2|^2 W_\alpha^2}
\geq-C(1+M_*^2)\delta.
\]

For \(M_*/\sqrt\delta\leq b\leq b_{\mathrm{in}}\), we have \(c_\parallel\leq C\delta\). Thus \eqref{eq:crest-numerator} gives
\[
\frac{q_{23}^2b_\alpha}{\widehat V_2}
\geq\left[\frac34(2-C\delta_*-C\eta_*)-1-\frac C{M_*^2}-o(1)\right]\delta.
\]
First fix \(M_*\) sufficiently large, then take \(\delta_*,\eta_*\) sufficiently small in succession and \(N\) sufficiently large, so that the expression in brackets is at least \(1/4\) and \(M_*\sqrt{\delta_*}\leq1\). Hence
\begin{equation}\label{eq:crest-positive}
b_\alpha\geq c\frac{\delta}{b^2},\qquad
\widehat D\geq c\frac{\delta^2}{b^2W_\alpha^2}>0.
\end{equation}
In particular, by \eqref{eq:crest-scales},
\[
\frac{M_*}{\sqrt\delta}\leq\frac1\delta<\frac2\delta\leq b_{\mathrm{in}}.
\]
For \(1/\delta\leq b\leq2/\delta\), we have \(W_\alpha\asymp\delta^2\), so \eqref{eq:crest-positive} gives \(\widehat D\geq c\). Absorbing the fixed \(M_*\) into the constants gives \eqref{eq:crest-in-sign}.
\end{proof}

\begin{lemma}[Lower bound for the potential on the outgoing interval]\label{lem:crest-out}
For \(0\leq s\leq2s_*\),
\begin{equation}\label{eq:crest-out}
\widehat w(s)\asymp(1+s)^{-2},\qquad
\widehat D(s)\geq-\frac{C\delta}{(1+s)^4}.
\end{equation}
\end{lemma}

\begin{proof}
By \eqref{eq:stage-108}, \(\pi/2\leq\Theta(s)<\pi\). Since \(\alpha\geq3/4\) and \(s_*/R=o(1)\), \eqref{eq:phase-outgoing} gives
\[
m=1,\qquad |\kappa_2|^2\asymp1,\qquad c_\perp\asymp1,\qquad
c_\parallel\asymp1+s,\qquad W_\alpha\asymp(1+s)^2.
\]
By \eqref{eq:phase-inner-coeff}, this gives the estimate for \(\widehat w\). Moreover, by \eqref{eq:phase-outgoing},
\[
c_\perp=\alpha\Theta(s)+o(1)\geq\frac{3\pi}8-o(1),\qquad
\widehat V_2=1+o(1),\qquad\widehat V_3=1+o(1).
\]
By \eqref{eq:phase-rates}, the sum of the two terms involving \(b_A,A_1^\parallel\) is bounded in absolute value by \(C\varepsilon(1+s)/R=o(1)\). Thus \eqref{eq:phase-normalize} gives, throughout the outgoing interval,
\begin{equation}\label{eq:crest-out-sign}
-C\leq b_\alpha
=\frac{\alpha\widehat V_3}{1+q_{23}^2}-\widehat V_2c_\perp^2+o(1)
\leq1-\left(\frac{3\pi}8\right)^2+o(1)<0.
\end{equation}
By \eqref{eq:stage-130} and \eqref{eq:stage-134}, \(\widehat V_2\leq1\leq\widehat V_3\). Combining this with \eqref{eq:phase-rates} and \eqref{eq:crest-scales} gives
\[
\widehat{\xi}=\widehat V_2-\alpha\widehat V_3-\xi_1/Q
\leq\delta+C\varepsilon/R\leq2\delta.
\]
By \eqref{eq:crest-out-sign}, \(\widehat{\xi}b_\alpha\geq2\delta b_\alpha\geq-C\delta\). Substitution into \eqref{eq:phase-inner-coeff} yields \eqref{eq:crest-out}.
\end{proof}

\begin{proposition}[Lower bound for the action near the crest]\label{prop:phase-crest}
Suppose \(2R^{-3/4}\leq\delta=1-\alpha\leq\delta_*\). Take \(\delta_*,\eta_*\) sufficiently small in succession and then \(N\) sufficiently large. For every \(v\in H^1(-b_{\mathrm{in}},2s_*)\) with \(v(2s_*)=0\), we have
\begin{equation}\label{eq:crest-lower}
\begin{aligned}
&\int_{-b_{\mathrm{in}}}^{2s_*}\bigl(\widehat w|v_s|^2+\widehat D|v|^2\bigr)\dd s\\
&\qquad\geq\frac12\int_{-b_{\mathrm{in}}}^{2s_*}\widehat w|v_s|^2\dd s
+c\int_{1/\delta}^{2/\delta}|v(-b)|^2\dd b ,
\end{aligned}
\end{equation}
where \(c>0\) is independent of \(j,\alpha\).
\end{proposition}

\begin{proof}
Write \(\widehat D_-=\max\{-\widehat D,0\}\) and set
\begin{equation}\label{eq:crest-energy}
\mathcal E=\int_{-b_{\mathrm{in}}}^{2s_*}\widehat w|v_s|^2\dd s,\qquad
\mathcal J=\int_{1/\delta}^{2/\delta}\widehat D(-b)|v(-b)|^2\dd b .
\end{equation}
By \eqref{eq:crest-in-sign},
\begin{equation}\label{eq:crest-bank}
\mathcal J\geq c\int_{1/\delta}^{2/\delta}|v(-b)|^2\dd b.
\end{equation}
Since the interval has length \(1/\delta\), we can choose \(b_1\in[1/\delta,2/\delta]\) such that
\[
|v(-b_1)|^2\leq\delta\int_{1/\delta}^{2/\delta}|v(-b)|^2\dd b
\leq C\delta \mathcal J.
\]
For \(0\leq b\leq M_*/\sqrt\delta\leq b_1\), \eqref{eq:crest-in-weight} gives
\[
\begin{aligned}
\int_b^{b_1}\frac{\mathrm du}{\widehat w(-u)}
&\leq C\int_b^{2/\delta}\left(\delta^2+\frac1{(1+u)^2}\right)\dd u\\
&\leq C\left(2\delta+\frac1{1+b}\right)\leq\frac C{1+b}.
\end{aligned}
\]
The last step uses \(b\leq1/\delta\). Thus Cauchy--Schwarz gives
\begin{equation}\label{eq:crest-trace}
\begin{aligned}
|v(-b)|^2
&\leq2|v(-b_1)|^2+2\left|\int_b^{b_1}v_s(-u)\dd u\right|^2\\
&\leq2|v(-b_1)|^2
+2\int_b^{b_1}\widehat w(-u)|v_s(-u)|^2\dd u
\int_b^{b_1}\frac{\mathrm du}{\widehat w(-u)}\\
&\leq C\left(\delta \mathcal J+\frac{\mathcal E}{1+b}\right).
\end{aligned}
\end{equation}
By \eqref{eq:crest-in-sign}, the negative part of the potential on the incoming interval satisfies
\begin{equation}\label{eq:crest-in-cost}
\begin{aligned}
\int_{-b_{\mathrm{in}}}^0\widehat D_-|v|^2\dd s
&\leq C\delta\int_0^{M_*/\sqrt\delta}|v(-b)|^2\dd b\\
&\leq C\delta\left(M_*\sqrt\delta \mathcal J+
\log(1+M_*/\sqrt\delta)\mathcal E\right)\\
&\leq C\left(\delta^{3/2}\mathcal J+\delta\log(2/\delta)\mathcal E\right).
\end{aligned}
\end{equation}

On the outgoing interval, \(v\) satisfies \eqref{eq:weak-hardy} on \([0,2s_*]\) with \(k=1\), giving
\[
\int_0^{2s_*}\frac{|v|^2}{(1+s)^4}\dd s
\leq\frac49\int_0^{2s_*}\frac{|v_s|^2}{(1+s)^2}\dd s
+\frac23|v(0)|^2.
\]
By \eqref{eq:crest-out} and the bound in \eqref{eq:crest-trace} at \(b=0\),
\begin{equation}\label{eq:crest-out-cost}
\begin{aligned}
\int_0^{2s_*}\widehat D_-|v|^2\dd s
&\leq C\delta\int_0^{2s_*}\frac{|v|^2}{(1+s)^4}\dd s\\
&\leq C\delta\bigl(\mathcal E+|v(0)|^2\bigr)
\leq C\delta(\mathcal E+\delta \mathcal J).
\end{aligned}
\end{equation}

Since \(\lim_{\delta\downarrow0}\delta\log(2/\delta)=0\), taking \(\delta_*\) sufficiently small in \eqref{eq:crest-in-cost} and \eqref{eq:crest-out-cost} gives
\[
\int_{-b_{\mathrm{in}}}^{2s_*}\widehat D_-|v|^2\dd s\leq\tfrac12(\mathcal E+\mathcal J).
\]
By \eqref{eq:crest-in-sign}, the positive part of the potential contributes at least \(\mathcal J\), so
\[
\int_{-b_{\mathrm{in}}}^{2s_*}\bigl(\widehat w|v_s|^2+\widehat D|v|^2\bigr)\dd s
\geq \mathcal E+\mathcal J-\int_{-b_{\mathrm{in}}}^{2s_*}\widehat D_-|v|^2\dd s
\geq\tfrac12(\mathcal E+\mathcal J).
\]
Together with \eqref{eq:crest-bank}, this proves \eqref{eq:crest-lower}.
\end{proof}

\subsection{Lower bound for the action on the full time interval}\label{subsec:phase-global}

As in Propositions~\ref{prop:phase-weak} and~\ref{prop:phase-crest}, fix \(\alpha_0,\delta_*\), and then take \(\eta_*\) sufficiently small that the estimates in all three phase regimes hold simultaneously. In what follows, take \(N\) sufficiently large that \(2R^{-3/4}\leq\delta_*\).

\begin{proposition}[Lower bound for the third shear on the inner interval]\label{prop:phase-inner}
For \(0\leq\alpha\leq1-2R^{-3/4}\) and \(v\in H_0^1(t(b_{\mathrm{in}}),T)\),
\begin{equation}\label{eq:phase-inner-lower}
\begin{aligned}
\mathcal I_{3,\alpha}(v;[t(b_{\mathrm{in}}),T])
&\geq c\int_{t(b_{\mathrm{in}})}^T w_{3,\alpha}|v_t|^2\dd t\\
&\quad+\frac12\int_{t(b_{\mathrm{in}})}^T w_{3,\alpha}f_\alpha|v|^2\dd t .
\end{aligned}
\end{equation}
The constant \(c>0\) is independent of \(j,\alpha\).
\end{proposition}

\begin{proof}
After the change of variables, \(v(-b_{\mathrm{in}})=v(2s_*)=0\). For \(0\leq\alpha\leq\alpha_0\), use \eqref{eq:weak-action}; for \(\alpha_0\leq\alpha\leq1-\delta_*\), use \eqref{eq:mid-lower}; and for \(1-\delta_*\leq\alpha\leq1-2R^{-3/4}\), use \eqref{eq:crest-lower}. By \eqref{eq:phase-pressure-in} and \eqref{eq:phase-pressure-out}, \(f_\alpha\geq0\), so in all three cases we have
\[
\int_{-b_{\mathrm{in}}}^{2s_*}
\left[\widehat w|v_s|^2+
\left(\widehat D+\frac{\widehat w f_\alpha}{2Q^2m^2}\right)|v|^2\right]\dd s
\geq c\int_{-b_{\mathrm{in}}}^{2s_*}\widehat w|v_s|^2\dd s.
\]
Here \(c\) is the minimum of \(1/20\), the coefficient of the derivative term in \eqref{eq:mid-lower}, and \(1/2\). In \eqref{eq:phase-inner-action}, we retain the other half of the integral involving \(f_\alpha\) on the right-hand side. Returning to \(t\) gives the conclusion.
\end{proof}

\begin{theorem}[Lower bounds for the action of the three shears]\label{thm:phase-action}
Assume the conditions of Definition~\ref{def:phase-parent} and take \(\nu=1280\). Independently of \(j\) and the phase, we can choose constants \(a_1,a_2\in(0,1)\) such that, for sufficiently large \(N\), the following bound holds for every \(P\) in \eqref{eq:phase-path} and every \(v\in H_0^1(0,T)\):
\begin{equation}\label{eq:phase-global}
\mathcal I_P(v;[0,T])
\geq a_1 k_j\int_0^T w_P|v_t|^2\dd t .
\end{equation}
If \(P=P_{3,\alpha}\) and \(1-\delta_*\leq\alpha\leq1-2R^{-3/4}\), then
\begin{equation}\label{eq:phase-strong}
\begin{aligned}
\mathcal I_P(v;[0,T])
&\geq a_1 k_j\int_0^T w_P|v_t|^2\dd t\\
&\quad+a_2\lambda_{j+1}^2
\int_{T_{j+1}^-}^{T_{j+1}^+}w_P|v|^2\dd t .
\end{aligned}
\end{equation}
\end{theorem}

\begin{proof}
For the first two shears the conclusion follows from \eqref{eq:phase-first-action}. We now take \(P=P_{3,\alpha}\).

\proofstep{Combining the inner and outer intervals.}
On \([t_l,T]\), apply Lemma~\ref{lem:phase-cut} with
\[
p=t(b_{\mathrm{in}}),\qquad q=t(b_{\mathrm{in}}/2).
\]
By \eqref{eq:stage-84}, \eqref{eq:stage-89}, and \eqref{eq:stage-100},
\[
q-p=\int_{b_{\mathrm{in}}/2}^{b_{\mathrm{in}}}\frac{|\kappa_2|^2}{V_2}\dd b
\geq\frac{b_{\mathrm{in}}}{4Q}.
\]
Thus \eqref{eq:stage-87} and \(\delta\geq2R^{-3/4}\) give
\begin{equation}\label{eq:phase-glue-small}
\frac{\pi^2}{4(q-p)^2}\lesssim_{\eta_*}
\frac{Q^2}{r_c^2}\lesssim\varepsilon^2\lambda^2
=o(d_3\delta).
\end{equation}
Here \(d_3\delta\geq c\lambda^2R^{1/4}\). On \([p,q]\), Proposition~\ref{prop:phase-outer} and \eqref{eq:phase-pressure-in} give
\[
D_{3,\alpha}\geq c d_3\delta,\qquad f_\alpha/2\geq c d_3\delta .
\]
By \eqref{eq:phase-cut-kinetic}, multiplying these two bounds by \(w_P|v_1|^2,w_P|v_2|^2\), respectively, and adding the resulting integrals controls the cutoff error in \eqref{eq:phase-glue-small}.

Since \(t_r<p<q<t_c\), on \([t_l,t_r]\) we have \(v_1=v\), and on \([t_c,T]\) we have \(v_2=v\). Substituting \eqref{eq:phase-outer} and \eqref{eq:phase-inner-lower} into \eqref{eq:phase-cut}, we obtain, for every \(v\in H_0^1(t_l,T)\),
\begin{equation}\label{eq:phase-late}
\begin{aligned}
\mathcal I_P(v;[t_l,T])
&\geq c\int_{t_l}^T w_P|v_t|^2\dd t
+c_{\eta_*}\lambda^2\int_{t_l}^{t_r}w_P|v|^2\dd t\\
&\quad+\frac12\int_{t_c}^T w_P f_\alpha|v|^2\dd t.
\end{aligned}
\end{equation}

\proofstep{Combining with the initial time interval.}
On \([0,T]\), take \(p=t_l,\ q=t_r\). For \(\chi_1 v,\chi_2 v\), use \eqref{eq:phase-early} and \eqref{eq:phase-late}, respectively. Since \(\eta_*\) is fixed,
\[
\frac{\pi^2}{4(t_r-t_l)^2}
\leq\min\{c_*/2,c_{\eta_*}\}\lambda^2.
\]
By \eqref{eq:phase-cut} and \eqref{eq:phase-cut-kinetic},
\[
\mathcal I_P(v;[0,T])
\geq\min\{3k_j/8,c\}\int_0^T w_P|v_t|^2\dd t
+\frac12\int_{t_c}^T w_P f_\alpha|v|^2\dd t.
\]
Since \(k_j\leq1\), choosing \(a_1=\min\{3/8,c\}\) yields \eqref{eq:phase-global}.

\proofstep{The positive term on the next time interval.}
If \(\alpha\geq1-\delta_*\), then \(\alpha\geq3/4\). By \eqref{eq:stage-140}, for \(T_{j+1}^-\leq t\leq T_{j+1}^+\) we have \(s_*\leq s\leq2s_*\). By \eqref{eq:phase-pressure-out},
\[
\frac{f_\alpha}{2}\geq c d_3(1+\alpha s)
\geq a_2 d_3s_*=a_2\lambda_{j+1}^2 .
\]
Restricting the last integral to this interval gives \eqref{eq:phase-strong}.
\end{proof}

\begin{corollary}[Lower bound for the perturbed action]\label{cor:phase-transfer}
In Theorem~\ref{thm:phase-action}, fix any admissible matrix \(P\). Suppose the bounded measurable coefficients \(\widetilde w,\widetilde D\) on \([0,T]\) satisfy
\begin{equation}\label{eq:phase-transfer-cond}
\|\widetilde w-w_P\|_\infty
+T^2\|\widetilde w\widetilde D-w_PD_P\|_\infty
\leq\frac{a_1k_j}{4}\inf_{[0,T]}w_P .
\end{equation}
Then \eqref{eq:phase-global} holds for the new coefficients with \(a_1\) replaced by \(3a_1/8\). In particular, at the phase in \eqref{eq:stage-138}, if \(0<c_*\leq\min\{1/2,a_2/2\}\), then for every \(v\in H_0^1(0,T)\),
\begin{equation}\label{eq:phase-transfer}
\begin{aligned}
\int_0^T\widetilde w\bigl(|v_t|^2+\widetilde D|v|^2\bigr)\dd t
&\geq\frac{3a_1k_j}8\int_0^T\widetilde w|v_t|^2\dd t\\
&\quad+c_*\lambda_{j+1}^2
\int_{T_{j+1}^-}^{T_{j+1}^+}\widetilde w|v|^2\dd t .
\end{aligned}
\end{equation}
\end{corollary}

\begin{proof}
For \eqref{eq:phase-global}, apply Lemma~\ref{lem:phase-stable} with \(a=a_1 k_j,\ H=0\). For \(\alpha=1-2R^{-3/4}\), \eqref{eq:phase-strong} allows us to take
\[
H=a_2\lambda_{j+1}^2\mathbf1_{[T_{j+1}^-,T_{j+1}^+]}.
\]
Since \(a_2/2\geq c_*\), another application of the lemma gives \eqref{eq:phase-transfer}.
\end{proof}

In Lemma~\ref{lem:phase-matrix-transfer}, take \(I=[0,T]\). By \eqref{eq:phase-coeff-error}, the left-hand side of \eqref{eq:phase-transfer-cond} is at most \(C(1+T^2)M_P^9e_0\), and \(\inf_{[0,T]}w_P\geq M_P^{-2}\). Thus, if
\begin{equation}\label{eq:phase-tolerance}
e_0\leq\frac{a_1k_j}{4C(1+T^2)M_P^{11}},
\end{equation}
then \eqref{eq:phase-transfer-cond} holds. At the phase in \eqref{eq:stage-138}, \eqref{eq:phase-transfer} allows us to take \(k_{j+1}=3a_1k_j/8\) while keeping \(c_*\) fixed.

\section{Approximate solutions and exact correction}\label{sec:exact-step}
\subsection{Shear scales and estimates for the standard pressure}\label{subsec:step-data}

As before, let \(T=T_{j+1}^+\) and set \(I=[0,T]\). For a Banach space \(\mathcal B\), write \(C_t^b \mathcal B=C^b(I;\mathcal B)\) and \(C_t \mathcal B=C_t^0 \mathcal B\). On \(I\), we start from \(X^{(j)}\) and apply three successive shears. After each shear we solve
\begin{equation}\label{eq:step-target}
\left\{\begin{aligned}
Y_{tt}+a_0 f_Y&=0,\qquad f_Y=(\nabla_xp_Y)\circ Y,\\
\det\nabla_yY&=1,\qquad Y(0,y)=y,
\end{aligned}\right.
\end{equation}
where \(p_Y\) is the standard pressure. The resulting exact flow serves as the input for the next shear.

\begin{definition}[Input for a single shear]\label{def:step-data}
Fix \(i\in\{1,2,3\}\). Of the three covectors defined in \eqref{eq:stage-59}, \eqref{eq:stage-63}, and \eqref{eq:stage-69}, take \(K_i\) and set
\begin{equation}\label{eq:step-scales}
\begin{aligned}
K&=K_i,\qquad h=h^{(i)}=\exp(-N^{p_i}),\qquad
(p_1,p_2,p_3)=(1/8,1/4,1/2),\\
(\gamma_1,\gamma_2,\gamma_3)&=(1,-1,1-2R^{-3/4}),\qquad
\theta_h(y)=K\cdot(y-y_*)/h .
\end{aligned}
\end{equation}
Let \(X\) be the exact input flow and write \(F=\nabla_yX,\ f=(\nabla_xp)\circ X\). Denote the Lagrangian pressure by \(\pi_X=p\circ X\) and set \(H=(\nabla_x^2p)\circ X\). By \eqref{eq:material-identities},
\begin{equation}\label{eq:step-acceleration}
X_{tt}=-a_0 f,\qquad
\nabla_y f=HF,\qquad F_{tt}=-f\otimes\nabla_ya_0-a_0HF.
\end{equation}

Suppose that the solution at the \(j\)th step of the iteration satisfies Definition~\ref{def:phase-parent}. Set \(B^{[0]}=B\) and let \(B^{[i]}\geq B^{[i-1]}\) be the bound after the \(i\)th shear. Assume that there exist \(0<r_i\leq1\) and \(0<k\leq1\) such that
\begin{equation}\label{eq:step-data}
\begin{aligned}
&r_i^{-1}+k^{-1}+
\|a_0-1\|_{G^2_{r_i}(H^6)}
+\|\rho_0-1\|_{G^2_{r_i}(H^6)}\\
&\quad+\|X_t\|_{G^2_{r_i}(C_tH^6)}
+\|F-I_2\|_{G^2_{r_i}(C_tH^6)}
+\|f\|_{G^2_{r_i}(C_tH^6)}\leq B^{[i-1]} .
\end{aligned}
\end{equation}
At each initial position \(y\), use \eqref{eq:action-frame} and \eqref{eq:action-definition} to define \(w,D_X\) and require that
\begin{equation}\label{eq:step-action}
\mathcal I_X(v;I)\geq k\int_0^T w|v_t|^2\dd t
\qquad(v\in H_0^1(0,T)).
\end{equation}
Wherever \(\nabla_ya_0=0\), we fix \(e=e_1\). For the first shear, if this lower bound holds on \([0,T^+]\), it suffices to extend \(v\) by zero.
\end{definition}

For the annular steady solution of Section~\ref{sec:annular}, take \(r_1=\delta_0\). By \eqref{eq:ann-action-global} we may take \(k=1/2\). The bound on the support of \(\rho_0-1\) in \eqref{eq:ann-support} and the estimate \eqref{eq:ann-coeff-mass} give
\[
\|\rho_0-1\|_{G^2_{\delta_0}(H^6)}
\leq C\|\rho_0-1\|_{G^2_{\delta_0}(W^{6,\infty})}\leq C L^6.
\]
Combine this with \eqref{eq:ann-common-mass}, \eqref{eq:ann-mixed-mass}, and Proposition~\ref{prop:ann-scale}. In \eqref{eq:ann-budget}, taking \(m=6\) and increasing the constant gives \eqref{eq:step-data} while preserving \eqref{eq:ann-log-small}.

Let \(P_{i-1}\) be the reference matrix in \eqref{eq:phase-path} just before the current shear, with \(P_0=F^{(j)}(\cdot,y_*)\). Set
\begin{equation}\label{eq:step-center}
e_c=\|F(\cdot,y_*)-P_{i-1}\|_{C^1(I)}
+\|f(\cdot,y_*)-f^{(j)}(\cdot,y_*)\|_{C^1(I)}.
\end{equation}
For the first shear, \(e_c=0\). In terms of the initial bound \(B\) for this step of the iteration and the \(i\)th shear's input bound \(B^{[i-1]}\), set
\begin{equation}\label{eq:step-cost}
\begin{aligned}
\overline M_0&=(C B(1+N))^C,&
\underline M_0&=(\overline M_0)^{-1},\\
\overline M_i&=(C B^{[i-1]}(1+N))^C,&
\underline M_i&=(\overline M_i)^{-1}\qquad(1\leq i\leq3).
\end{aligned}
\end{equation}
Once finitely many orders of differentiation have been fixed, \(C\geq1\) depends only on these orders and the previously fixed constants. We may increase \(C\) from one estimate to the next to relax the upper and lower bounds. Neither bound involves powers of \(h^{-1}\) for the current shear.

By \eqref{eq:stage-12}, \eqref{eq:stage-19}, \eqref{eq:stage-20}, and \eqref{eq:stage-87}, we have \(|K_i|\leq\overline M_0\). Since \(\det(K_1,K_2)=\det(K_3,K_2)=1\), we also have \(|K_i|^{-1}\leq\overline M_0\). For \(t\geq t_c\),
\[
|F^{(j)}(t,y_*)|\leq2B\exp(2C_g(t-t_c)/\tau)\leq 2B e^{C_g}.
\]
The corresponding bound on the time derivative follows from \eqref{eq:stage-16} and \eqref{eq:phase-old-cost}. Moreover, \eqref{eq:stage-61}, \eqref{eq:stage-67}, \eqref{eq:stage-72}, \eqref{eq:stage-81}, \eqref{eq:stage-121}, and \eqref{eq:stage-128}--\eqref{eq:stage-135} give
\[
\sup_I\sum_{i=1}^3(|\mu_i|+|V_i|)\leq \overline M_0.
\]
Substituting the amplitudes into the shear matrices and using \(|P^{-1}|=|P|\) and \(|P^{-T}K|\geq |K|/|P|\), we obtain successively from \eqref{eq:stage-53} and \eqref{eq:phase-increment} that
\begin{equation}\label{eq:step-nominal}
\begin{aligned}
&|K_i|+|K_i|^{-1}+\|\mu_i\|_{C^1(I)}+\|V_i\|_{C^1(I)}
+\|P_{i-1}\|_{C^1(I)}\\
&\qquad+\sup_I\bigl(|P_{i-1}^{-T}K_i|+|P_{i-1}^{-T}K_i|^{-1}\bigr)
\leq\overline M_0.
\end{aligned}
\end{equation}

\begin{definition}[Scaled norms]\label{def:step-norm}
Given an integer \(m\geq6\), set \(s=m+4,\ \ell=m\). For nonnegative integers \(a,b\) and \(0<h\leq1\), define
\[
\|u\|_{H_h^a}=\sum_{|\beta|\leq a}h^{|\beta|}\|\partial_y^\beta u\|_2,\qquad
\|u\|_{W_h^{a,\infty}}=\sum_{|\beta|\leq a}h^{|\beta|}\|\partial_y^\beta u\|_\infty .
\]
With the notation of \eqref{eq:ann-gevrey-norm}, write
\begin{equation}\label{eq:step-norm}
\begin{aligned}
\mathcal X_{a,b}(r)&=G^2_r(C^b(I;H_h^a)),\qquad
\mathcal M_{a,b}(r)=G^2_r(C^b(I;W_h^{a,\infty})),\\
\|u\|_{C^b(I;\mathcal B)}&=\sum_{j'=0}^b\sup_{t\in I}\|\partial_t^{j'}u(t)\|_{\mathcal B} .
\end{aligned}
\end{equation}
When \(r\) is omitted, all norms are taken at the same radius. Before substituting \(\theta_h\), we take all spatial norms at scale \(1\).
\end{definition}

\begin{lemma}[Products, loss of radius, and phase substitution]\label{lem:step-product}
For \(a\geq 4\), we have
\begin{equation}\label{eq:step-product}
\begin{aligned}
\|u\|_{\mathcal M_{a-2,b}}&\leq C h^{-1}\|u\|_{\mathcal X_{a,b}},\\
\|uv\|_{\mathcal X_{a,b}}&\leq C h^{-1}\|u\|_{\mathcal X_{a,b}}\|v\|_{\mathcal X_{a,b}},\\
\|Au\|_{\mathcal X_{a,b}}&\leq C\|A\|_{\mathcal M_{a,b}}\|u\|_{\mathcal X_{a,b}} .
\end{aligned}
\end{equation}
The third estimate holds for \(a\geq0\) and remains valid if \(\mathcal X\) is replaced by \(\mathcal M\) on both sides.
The subscript \(>0\) restricts the sum in \eqref{eq:ann-gevrey-norm} to terms with \(|\alpha|>0\). If \(0<r\leq r_0\leq1\), then
\begin{equation}\label{eq:step-shrink}
\begin{aligned}
\|u\|_{G^2_r(\mathcal B),>0}&\leq(r/r_0)\|u\|_{G^2_{r_0}(\mathcal B)},\\
\|\partial_y^\beta u\|_{G^2_{r_0/2}(\mathcal B)}
&\leq C_\beta r_0^{-|\beta|}\|u\|_{G^2_{r_0}(\mathcal B)}.
\end{aligned}
\end{equation}
If \(A\) is scalar-valued, \(A\geq\underline M_i\), and \(\|A\|_{\mathcal M_{a,b}(r_0)}\leq\overline M_i\), then
\begin{equation}\label{eq:step-reciprocal}
\|1/A\|_{\mathcal M_{a,b}(r)}\leq\overline M_i
\qquad (0<r\leq r_0/\overline M_i).
\end{equation}

Let \(U(t,y,\theta)\) be periodic in \(\theta\) with period \(1\). Taking its smooth representative in \((y,\theta)\), write \(E_h U(t,y)=U(t,y,\theta_h(y))\). For \(r_y,r_\theta\in(0,1]\), define
\[
\|U\|_{r_y,r_\theta;\mathcal B}=
\sum_{\alpha,n}\frac{r_y^{|\alpha|}r_\theta^n}{(\alpha!)^2(n!)^2}
\sup_\theta\|\partial_y^\alpha\partial_\theta^n U(\cdot,\cdot,\theta)\|_{\mathcal B}.
\]
If \(r_y^{-1}+r_\theta^{-1}\leq\overline M_i\), there exists \(r\geq h\underline M_i\) such that
\begin{equation}\label{eq:step-eval}
\|E_h U\|_{\mathcal X_{a,b}(r)}
\leq\overline M_i\|U\|_{r_y,r_\theta;C^b_tL^2_y},\qquad
\|E_h U\|_{\mathcal M_{a,b}(r)}
\leq\overline M_i\|U\|_{r_y,r_\theta;C^b_tL^\infty_y}.
\end{equation}
\end{lemma}

\begin{proof}
Applying the two-dimensional embedding \(H^2\subset L^\infty\) to \(u(h\,\cdot)\) and its derivatives gives
\[
h^{|\beta|}\|\partial^\beta u\|_\infty
\leq Ch^{-1}\|u\|_{H_h^{|\beta|+2}}.
\]
In the Leibniz expansion for the spatial derivatives of \(uv\) in the scaled Sobolev norm, at least one factor in each term carries at most \(a-2\) derivatives. For \(Au\), we estimate all derivatives of \(A\) directly in \(L^\infty\). Using the identity
\[
\frac{r^{|\alpha|}}{(\alpha!)^2}\binom{\alpha}{\beta}
=\binom{\alpha}{\beta}^{-1}
\frac{r^{|\beta|}}{(\beta!)^2}
\frac{r^{|\alpha-\beta|}}{((\alpha-\beta)!)^2}
\]
and the finite Leibniz expansion for time derivatives, we sum to obtain \eqref{eq:step-product}.
The first radius estimate holds term by term. For the second we use
\[
\sup_{\alpha}2^{-|\alpha|}
\left(\frac{(\alpha+\beta)!}{\alpha!}\right)^2<\infty .
\]
Differentiating \(A A^{-1}=1\) to finite order and solving successively for the derivatives of \(A^{-1}\) gives its \(C_t^bW_h^{a,\infty}\) bound. For \(|\alpha|>0\),
\[
\partial^\alpha A^{-1}
=-A^{-1}\sum_{0<\beta\leq\alpha}\binom{\alpha}{\beta}
(\partial^\beta A)\partial^{\alpha-\beta}A^{-1}.
\]
Let \(S_n\) be the partial sum defining the norm of \(A^{-1}\), restricted to \(|\alpha|\leq n\). By \eqref{eq:step-shrink},
\[
S_n\leq\overline M_i+\overline M_i\|A\|_{\mathcal M_{a,b}(r),>0}S_n
\leq\overline M_i+\tfrac12S_n
\]
provided \(r/r_0\) is sufficiently small. Letting \(n\to\infty\) gives \eqref{eq:step-reciprocal}.

For the phase substitution, the fundamental theorem of calculus and Minkowski's integral inequality give, for \(p=2,\infty\),
\[
\|E_h U\|_{L^p_y}
\leq\int_0^1(\|U(\cdot,\theta)\|_{L^p_y}
+\|\partial_\theta U(\cdot,\theta)\|_{L^p_y})\dd\theta .
\]
The spatial derivatives satisfy
\[
\partial_y^\alpha E_h U
=\sum_{\beta\leq\alpha}\binom\alpha\beta h^{-|\beta|}K^\beta
 E_h(\partial_y^{\alpha-\beta}\partial_\theta^{|\beta|} U).
\]
Since \(|\beta|!/\beta!\leq 2^{|\beta|}\), multiplying each term by \(r^{|\alpha|}/(\alpha!)^2\) and dividing by the corresponding weight at radii \(r_y/2,r_\theta/2\) leaves a coefficient bounded by
\[
\left(\frac{2r}{r_y}\right)^{|\alpha-\beta|}
\left(\frac{8r(1+|K|)}{h r_\theta}\right)^{|\beta|}.
\]
With \(r=\min\{r_y/4,h r_\theta/[16(1+|K|)]\}\), this bound is summable in \(\alpha-\beta,\beta\). The remaining derivatives are obtained by finitely many applications of \(h\partial_y+K\partial_\theta\) and one application of \(\partial_\theta\). Applying \eqref{eq:step-shrink} gives \eqref{eq:step-eval}.
\end{proof}

Let \(\Pi\) and \(\mathbb P\) denote the orthogonal projections of \(L^2_y\) onto the closed space of gradients \(G\) and the divergence-free subspace \(G^\perp\), respectively:
\begin{equation}\label{eq:step-projections}
\Pi=\nabla_y\Delta_y^{-1}\Div_y,\qquad \mathbb P=I_2-\Pi.
\end{equation}
Since the Fourier symbol of \(\Pi\) is \(\zeta\otimes\zeta/|\zeta|^2\), both projections commute with differentiation and are bounded on \(\mathcal X_{a,b}(r)\).

Suppose that each \(Z(t,\cdot)\) is an area-preserving diffeomorphism of \(\R^2\) and that \(Z_t\in C_tH^\infty\). Following Lemma~\ref{lem:pressure-lagrangian}, set
\[
F_Z=\nabla_y Z,\qquad C_Z=a_0 F_Z^{-1}F_Z^{-T},\qquad
\nabla_{F_Z}z=(\nabla_y z)F_Z^{-1}.
\]
Write \(\Div_{F_Z}z,\curl_{F_Z}z\) for the trace of this matrix and the difference between its \(21\) and \(12\) entries, respectively. Define \(\nabla_{F_Z}^{\,n}\) by iterating the derivative componentwise, with the identity at order zero. Set
\[
\mathcal L_Z z=(h\Div_{F_Z}(a_0z),h\curl_{F_Z}z).
\]

\begin{proposition}[Pressure estimates at a common radius]\label{prop:step-pressure}
In this proposition the orders of differentiation in space and time, \(s\geq1\) and \(\ell\geq0\), are arbitrary, independently chosen integers. Suppose that \(0<r_0\leq1\) and
\[
\|F_Z\|_{\mathcal M_{s,\ell}(r_0)}
+\|a_0\|_{\mathcal M_{s,\ell}(r_0)}
+\|\rho_0\|_{\mathcal M_{s,\ell}(r_0)}
\leq\overline M_i.
\]
Then there exists \(r_*\geq r_0\underline M_i\) such that for \(0<r\leq r_*\), \(0\leq a\leq s\), and \(S\in\mathcal X_{a,\ell}(r)\), the equation
\(\Div_y(C_Z\mathcal E_Z S)=\Div_y S\) has a unique solution in \(G\), and
\begin{equation}\label{eq:step-elliptic}
\|\mathcal E_Z S\|_{\mathcal X_{a,\ell}(r)}
\leq\overline M_i\|S\|_{\mathcal X_{a,\ell}(r)}
\qquad(0\leq a\leq s).
\end{equation}
Moreover, if \(z\in\mathcal X_{0,\ell}(r)\) and \(\mathcal L_Zz\in\mathcal X_{s-1,\ell}(r)\), then
\begin{equation}\label{eq:step-divcurl}
\|z\|_{\mathcal X_{s,\ell}(r)}
\leq\overline M_i\bigl(\|z\|_{\mathcal X_{0,\ell}(r)}
+\|\mathcal L_Z z\|_{\mathcal X_{s-1,\ell}(r)}\bigr).
\end{equation}
For a vector field \(v=(v_1,v_2)^T\), set \(S(v)=-2v_1J\nabla_y v_2\). The identities
\begin{equation}\label{eq:step-pressure}
\left\{\begin{aligned}
\nabla_y\pi_Z&=\mathcal E_Z S(Z_t),\qquad f_Z=F_Z^{-T}\nabla_y\pi_Z,\\
\mathcal L_Z f_Z&=(2h\det\nabla_y Z_t,0)
\end{aligned}\right.
\end{equation}
determine the standard pressure.
\end{proposition}

\begin{proof}
\proofstep{Estimate on the closed space of gradients.}
By \eqref{eq:cofactor}, the entries of \(F_Z^{-1}\) are linear combinations of the entries of \(F_Z\), so \(\|C_Z\|_{\mathcal M_{s,\ell}(r_0)}\leq\overline M_i\).
Replace the right-hand side in the weak formulation of Lemma~\ref{lem:pressure-lagrangian} by \(v\mapsto\int_{\R^2}S\cdot v\dd y\). The same lower bound on the ellipticity constant and the Lax--Milgram theorem give a unique \(g=\mathcal E_Z S\in G\) with
\[
\|g\|_2\leq\|\rho_0\|_\infty\|F_Z\|_\infty^2\|S\|_2\leq\overline M_i\|S\|_2 .
\]
Writing \(\partial^\beta=\partial_y^\beta\) and differentiating the equation, we obtain
\begin{equation}\label{eq:step-elliptic-comm}
\Div_y(C_Z\partial^\beta g)
=\Div_y\left(\partial^\beta S-
\sum_{0<\sigma\leq\beta}\binom\beta\sigma
(\partial^\sigma C_Z)\partial^{\beta-\sigma}g\right).
\end{equation}
Distributing \(h^{|\beta|}\) between the two factors and applying the zeroth-order estimate inductively gives the \(H_h^a\) bound. For a weak solution, first replace \(\partial_{y_j}\) by a difference quotient. The translated coefficient in the product rule satisfies the same lower bound, so the difference quotients are uniformly bounded in \(L^2\) and we may pass to a weak limit.

Differentiation in time gives
\[
\Div_y(C_Z\partial_t^b g)=\Div_y\left(\partial_t^b S-
\sum_{q=1}^b\binom bq(\partial_t^q C_Z)\partial_t^{b-q}g\right).
\]
Applying the same estimate to the difference of the equations at two times gives continuity. Subtracting the differentiated equation from the equation for the time difference quotient leaves a right-hand side tending to zero. Iteration gives the \(C^\ell_t H_h^a\) bound.

In \eqref{eq:step-elliptic-comm}, apply the preceding estimates to \(\partial^\alpha g\). Let \(S_n(g)\) denote the sum defining the norm truncated at \(|\alpha|\leq n\). By \eqref{eq:step-product},
\begin{equation}\label{eq:step-absorb}
S_n(g)\leq\overline M_i\|S\|_{\mathcal X_{a,\ell}(r)}
+\overline M_i\|C_Z\|_{\mathcal M_{a,\ell}(r),>0} S_n(g).
\end{equation}
By \eqref{eq:step-shrink} we can make the last coefficient at most \(1/2\). Letting \(n\to\infty\) gives \eqref{eq:step-elliptic}.

\proofstep{Div--curl estimate.}
For \(z^\sharp=z\circ Z^{-1}\), Plancherel's identity and \(\det F_Z=1\) give
\[
\begin{aligned}
\|\nabla_{F_Z}z\|_2^2&=\|\nabla_x z^\sharp\|_2^2
=\|\Div_{F_Z}z\|_2^2+\|\curl_{F_Z}z\|_2^2,\\
a_0\Div_{F_Z}z&=\Div_{F_Z}(a_0z)-(F_Z^{-T}\nabla_ya_0)\cdot z .
\end{aligned}
\]
Thus \(\|h\nabla_yz\|_2\leq\overline M_i(\|\mathcal L_Z z\|_2+\|z\|_2)\). This argument also holds in the sense of distributions, since finiteness of the right-hand side implies that the divergence and curl of \(z^\sharp\) belong to \(L^2\).

Write \(\mathcal L_Z=\sum_{j'=1}^2 A_{j'}h\partial_{y_{j'}}+A_0\), where \(A_0\) contains the factor \(h\nabla_y a_0\).
For \(|\beta|=a<s\), commuting derivatives gives
\[
[\partial^\beta,\mathcal L_Z]z
=\sum_{0<\sigma\leq\beta}\binom\beta\sigma
\left[\sum_{j'=1}^2(\partial^\sigma A_{j'})h\partial_{y_{j'}}
+(\partial^\sigma A_0)\right]\partial^{\beta-\sigma}z .
\]
Since \(1+|\beta-\sigma|\leq a\), we obtain
\[
\|z\|_{H_h^{a+1}}\leq
\overline M_i\bigl(\|\mathcal L_Zz\|_{H_h^a}+\|z\|_{H_h^a}\bigr).
\]
Iterate up to order \(s\). When we differentiate in time, each commutator term contains at least one fewer time derivative of \(z\), so we may induct on the time order. Since \(A_0\) contains the factor \(h\nabla_y a_0\), we obtain from \eqref{eq:step-product} that
\[
\sum_{j'=0}^2\|A_{j'}\|_{\mathcal M_{s-1,\ell}(r_0)}\leq\overline M_i .
\]
Truncating the sum as in \eqref{eq:step-absorb}, we find that the coefficient of the commutator terms is
\(\overline M_i\sum_{j'=0}^2\|A_{j'}\|_{\mathcal M_{s-1,\ell}(r),>0}\). By \eqref{eq:step-shrink}, we can choose a common \(r_*\geq r_0\underline M_i\) so that the commutator terms in both estimates can be absorbed at every truncation order. Letting this order tend to infinity gives \eqref{eq:step-divcurl}.

Finally, \eqref{eq:C-pressure-trace}, \eqref{eq:Piola}, and \(\curl_x\nabla_xp_Z=0\) give \eqref{eq:step-pressure}.
\end{proof}

\begin{corollary}[Higher-order estimates for the input flow]\label{cor:step-higher}
Under \eqref{eq:step-data}, for any fixed nonnegative integers \(a,b\), there exists \(r\geq\underline M_i\) such that at scale \(1\),
\begin{equation}\label{eq:step-higher}
\begin{aligned}
&\|X-y\|_{\mathcal X_{a,b}(r)}+\|X_t\|_{\mathcal X_{a,b}(r)}
+\|F-I_2\|_{\mathcal X_{a,b}(r)}\\
&\quad+\|f\|_{\mathcal X_{a,b}(r)}+\|H\|_{\mathcal X_{a,b}(r)}
+\|a_0\|_{\mathcal M_{a,b}(r)}+\|\rho_0\|_{\mathcal M_{a,b}(r)}
\leq\overline M_i .
\end{aligned}
\end{equation}
\end{corollary}

\begin{proof}
First take \(b=0\). By \eqref{eq:step-data} and \eqref{eq:step-shrink}, at radius \(r_i/2\) the spatial norms of \(X_t,F-I_2,f,a_0-1,\rho_0-1\) are bounded at every fixed order. By \eqref{eq:step-product} and \eqref{eq:cofactor} we obtain multiplier bounds for \(F^{-1},a_0,\rho_0\). Using
\[
X-y=\int_0^t X_t(t',y)\dd t',\qquad H=(\nabla_y f)F^{-1},
\]
gives the estimate without time derivatives.

Suppose that the estimates hold for up to \(b\) time derivatives at every fixed spatial order. By \eqref{eq:step-acceleration},
\[
\partial_t^{b+1}(X-y)=\partial_t^b X_t,\qquad \partial_t^{b+1}X_t=-a_0\partial_t^bf,\qquad
\partial_t^{b+1}F=\nabla_y\partial_t^b X_t .
\]
We thus control \(X_t,F\) and \(S(X_t)=-2X_{1,t}J\nabla_yX_{2,t}\) together with their time derivatives through order \(b+1\). Taking \(\ell=b+1,\ s=a+1\) in \eqref{eq:step-elliptic} and \eqref{eq:step-pressure}, we obtain
\[
\|\nabla_y\pi_X\|_{\mathcal X_{a+1,b+1}(r)}
\leq\overline M_i\|S(X_t)\|_{\mathcal X_{a+1,b+1}(r)}\leq\overline M_i .
\]
Substituting successively into \(f=F^{-T}\nabla_y\pi_X\) and \(H=(\nabla_y f)F^{-1}\) gives the bounds on the time derivatives of both quantities through order \(b+1\). The finitely many extra spatial derivatives required at each step are supplied by \eqref{eq:step-shrink}. We reduce the radius only finitely many times, so \(r^{-1}\leq\overline M_i\).
\end{proof}

\subsection{The vector action and boundary value problems in time}\label{subsec:vector-inverse}

As before, let \(Z(t,\cdot)\) be an area-preserving diffeomorphism and take its standard pressure. Following \eqref{eq:step-pressure} and \eqref{eq:action-frame}, write
\[
\begin{aligned}
F_Z&=\nabla_yZ,\qquad A_Z=F_{Z,t}F_Z^{-1},\qquad
\xi_Z=(A_Z)_{21}-(A_Z)_{12},\\
g_Z&=F_Z^{-T}\nabla_y a_0,\qquad
H_Z=(\nabla_y f_Z)F_Z^{-1},\qquad E_Z=Z_{tt}+a_0 f_Z .
\end{aligned}
\]
Here \(H_Z=(\nabla_x^2p_Z)\circ Z\) is symmetric and \(E_Z\) is the residual in the momentum equation. For \(q\in H_0^1(I;\R^2)\) and a fixed initial position \(y\), define
\begin{equation}\label{eq:vector-action}
b_Z(q,q;y)
=\int_0^T\left[\rho_0|(F_Zq)_t|^2
-(F_Zq)\cdot H_Z(F_Zq)\right]\dd t.
\end{equation}

\begin{proposition}[Completing the square in the vector action]\label{prop:vector-action}
In this proposition we suppress the subscript \(Z\) and write \(\ell_F=|FJe|\) for the length in \eqref{eq:action-frame}. Set
\begin{equation}\label{eq:vector-coordinates}
\gamma_F=\frac{Fe\cdot FJe}{|FJe|^2},\qquad
u=e\cdot q,\qquad v=Je\cdot q+\gamma_Fu .
\end{equation}
Then at each initial position we have
\begin{equation}\label{eq:vector-square}
\begin{aligned}
\frac{b_Z(q,q;y)}{\rho_0}
&=\mathcal I_Z(u;I)
+\int_0^T w^{-1}|v_t-(\gamma_F)_t u+w\xi u|^2\dd t\\
&\quad+\int_0^T\left[(\xi_t-\det(f,g))uv
-(Fq)\cdot(\nabla_y E)q\right]\dd t .
\end{aligned}
\end{equation}
Here \(\mathcal I_Z\) is defined by \eqref{eq:action-definition} with vorticity \(\xi\). If \(Z\) is an exact flow, the second line vanishes identically.
\end{proposition}

\begin{proof}
From \(Z_{tt}=E-a_0f\), \(\nabla_yf=HF\), and \(F^TJF=J\), we obtain
\begin{equation}\label{eq:vector-derivatives}
F_{tt}=\nabla_y E-f\otimes\nabla_y a_0-a_0HF,\qquad
F^TF_t-F_t^TF=F^T(A-A^T)F=\xi J.
\end{equation}
We also have \(A_t=F_{tt}F^{-1}-A^2\), and \(\operatorname{tr}A=0\) implies \(A^2=-(\det A)I_2\). Taking the difference of the off-diagonal entries gives
\begin{equation}\label{eq:vector-curl-error}
\xi_t-\det(f,g)=\bigl((\nabla_yE)F^{-1}\bigr)_{21}
-\bigl((\nabla_yE)F^{-1}\bigr)_{12}.
\end{equation}
Expanding the square in \eqref{eq:vector-action} and integrating by parts using \(q(0)=q(T)=0\), we find
\[
\int_0^T|F_tq|^2\dd t
=-\int_0^T\bigl[(Fq_t)\cdot F_tq
+(Fq)\cdot F_{tt}q+(Fq)\cdot F_tq_t\bigr]\dd t.
\]
By \eqref{eq:vector-derivatives}, the terms involving the pressure Hessian cancel exactly, giving
\begin{equation}\label{eq:vector-reduced}
\begin{aligned}
\frac{b_Z(q,q;y)}{\rho_0}
&=\int_0^T\left[|Fq_t|^2+\xi q_t\cdot Jq
+(f\cdot Fq)(\nabla_y a_0\cdot q)\right]\dd t\\
&\quad-\int_0^T(Fq)\cdot(\nabla_y E)q\dd t .
\end{aligned}
\end{equation}

By \eqref{eq:action-columns}, \(Fe\cdot n=1/\ell_F\) and \(FJe=\ell_F Jn\), so
\[
Fe=\frac n{\ell_F}+\gamma_F FJe,\qquad
q=ue+(v-\gamma_Fu)Je,\qquad
Fq=\frac u{\ell_F}n+vFJe.
\]
Differentiating \(\gamma_F\) and using \(F_t=AF\), we obtain
\begin{equation}\label{eq:vector-shear-rate}
\begin{aligned}
(\gamma_F)_t
&=\frac{(Fe-\gamma_F FJe)\cdot(A^T+A)FJe}{\ell_F^2}\\
&=w\,n\cdot(A^T+A)Jn=w(\xi+2n\cdot AJn).
\end{aligned}
\end{equation}
Since \(e\) is independent of time, it follows from \eqref{eq:action-pressure} that
\[
\begin{aligned}
|Fq_t|^2&=w|u_t|^2+w^{-1}|v_t-(\gamma_F)_t u|^2,\\
q_t\cdot Jq&=uv_t-vu_t-(\gamma_F)_t u^2,\\
(f\cdot Fq)(\nabla_y a_0\cdot q)
&=w(f\cdot g)u^2-\det(f,g)uv .
\end{aligned}
\]
We integrate \(-\xi vu_t\) by parts in time and use the identity
\[
\begin{aligned}
&w^{-1}|v_t-(\gamma_F)_t u|^2+2\xi uv_t-\xi(\gamma_F)_t u^2\\
&\qquad=w^{-1}|v_t-(\gamma_F)_t u+w\xi u|^2
+\xi\bigl((\gamma_F)_t-w\xi\bigr)u^2 .
\end{aligned}
\]
By \eqref{eq:vector-shear-rate}, the last term is \(2w\xi(n\cdot AJn)u^2\). Substitution into \eqref{eq:vector-reduced} gives \eqref{eq:vector-square}. The calculation remains valid where \(\nabla_y a_0=0\).
\end{proof}

\begin{corollary}[Coercivity of the action]\label{cor:vector-positive}
Suppose that \(Z\) satisfies \eqref{eq:step-action} at every initial position with \(0<k\leq1\). If the uniform norms of \(F_Z,F_{Z,t},f_Z\), as well as \(T+T^{-1}\) and \(\rho_++\rho_-^{-1}\), are bounded by \(\overline M_i\), then
\begin{equation}\label{eq:vector-positive}
b_Z(q,q;y)\geq
\left(k\underline M_i-\overline M_i\|\nabla_y E_Z\|_\infty\right)
\int_0^T |q_t|^2\dd t .
\end{equation}
\end{corollary}

\begin{proof}
Use \eqref{eq:vector-coordinates} to decompose \(q\) and set \(b_\perp=v_t-(\gamma_F)_tu+w\xi u\). By \eqref{eq:vector-shear-rate} and \(w+w^{-1}\leq\overline M_i\),
\[
q_t=u_te+(b_\perp-w\xi u-\gamma_F u_t)Je,\qquad
\|q_t\|_{L^2_t}^2\leq\overline M_i
\int_0^T\bigl(w|u_t|^2+w^{-1}|b_\perp|^2\bigr)\dd t .
\]
Here we used \(\|u\|_{L^2_t}\leq T\|u_t\|_{L^2_t}\). By \eqref{eq:vector-curl-error} and \(|u|+|v|\leq\overline M_i|q|\), the absolute value of the second line of \eqref{eq:vector-square} is bounded by
\[
\overline M_i\|\nabla_y E_Z\|_\infty\int_0^T |q|^2\dd t
\leq\overline M_i T^2\|\nabla_y E_Z\|_\infty\int_0^T |q_t|^2\dd t.
\]
Combining this with \eqref{eq:step-action} gives \eqref{eq:vector-positive}.
\end{proof}

For an area-preserving variation of \(Z\), write the displacement as \(F_Zq\). By \eqref{eq:cofactor} and the formula for the derivative of the determinant,
\[
\left.\frac{\dd}{\dd\epsilon}\det\nabla_y(Z+\epsilon F_Zq)\right|_{\epsilon=0}
=\Div_y(F_Z^{-1}F_Zq)=\Div_yq.
\]
We therefore define the following operator on divergence-free vector fields:
\begin{equation}\label{eq:vector-operator}
L_Zq=\mathbb P F_Z^T\left[\rho_0(F_Zq)_{tt}+H_Z F_Zq\right].
\end{equation}

\begin{proposition}[The vector boundary value problem in time]\label{prop:vector-inverse}
Under the hypotheses of Corollary~\ref{cor:vector-positive}, suppose the coefficient in parentheses on the right of \eqref{eq:vector-positive} has a positive lower bound \(\underline M_i\), possibly with a different \(C\). Assume that at radius \(r_0\),
\[
\|F_Z\|_{\mathcal M_{s,\ell+2}(r_0)}
+\|\rho_0\|_{\mathcal M_{s,\ell}(r_0)}
+\|H_Z\|_{\mathcal M_{s,\ell}(r_0)}\leq\overline M_i .
\]
Then for \(0<r\leq r_0/\overline M_i\) and every right-hand side satisfying \(\mathbb P \boldsymbol b=\boldsymbol b\) and \(\boldsymbol b\in\mathcal X_{s,\ell}(r)\), the boundary value problem
\[
\left\{\begin{aligned}
L_Z q&=\boldsymbol b,\qquad \Div_y q=0,\\
q(0)&=q(T)=0
\end{aligned}\right.
\]
has a unique solution satisfying
\begin{equation}\label{eq:vector-inverse}
\|q\|_{\mathcal X_{s,\ell+2}(r)}\leq
\overline M_i\|\boldsymbol b\|_{\mathcal X_{s,\ell}(r)} .
\end{equation}
\end{proposition}

\begin{proof}
\proofstep{Weak solution and spatial derivatives.}
Polarizing \eqref{eq:vector-action} gives \(b_Z(q,z;y)\). Equip \(H_0^1(I;G^\perp)\) with the norm \(\|q_t\|_{L^2_{t,y}}\). Integration by parts in time gives the weak formulation
\begin{equation}\label{eq:vector-weak}
\int_{\R^2}b_Z(q,z;y)\dd y
=-\int_0^T\!\int_{\R^2}\boldsymbol b\cdot z\dd y\dd t .
\end{equation}
The left-hand side is a bounded coercive bilinear form, and the absolute value of the right-hand side is at most \(T\|\boldsymbol b\|_{L^2_{t,y}}\|z_t\|_{L^2_{t,y}}\). The Lax--Milgram theorem gives a unique weak solution with
\[
\|q\|_{L^2_{t,y}}+\|q_t\|_{L^2_{t,y}}
\leq \overline M_i\|\boldsymbol b\|_{L^2_{t,y}}.
\]

Expand the left-hand side in \(q,q_t\) and \(z,z_t\), and denote the four coefficient matrices by \(A_{ab}\), \(a,b=0,1\), with the indices indicating the orders of the time derivatives. The commutator terms in the equation for \(\partial_y^\beta q\) are
\[
-\sum_{a,b=0}^1\sum_{0<\sigma\leq\beta}\binom\beta\sigma
\int_0^T\!\!\int_{\R^2}
\bigl((\partial_y^\sigma A_{ab})\partial_y^{\beta-\sigma}\partial_t^a q\bigr)
\cdot\partial_t^b z\dd y\dd t .
\]
Spatial difference quotients preserve the divergence constraint and the zero traces at both endpoints. Testing the difference quotient equation with the difference quotient itself and using \eqref{eq:vector-positive} gives the first-order estimate. Iteration, with \(h^{|\beta|}\) distributed between the two factors, yields
\begin{equation}\label{eq:vector-space-bound}
\|q\|_{L^2_t H_h^s}+\|q_t\|_{L^2_t H_h^s}
\leq \overline M_i\|\boldsymbol b\|_{L^2_t H_h^s}.
\end{equation}
For the derivatives \(\partial_y^\alpha\), truncate the sum as in \eqref{eq:step-absorb}. Choose \(r\leq r_0/\overline M_i\) so that
\[
\overline M_i\sum_{a,b}\|A_{ab}\|_{\mathcal M_{s,0}(r),>0}\leq\tfrac12,
\]
and absorb the commutator terms to obtain the Gevrey analogue of \eqref{eq:vector-space-bound}.

\proofstep{Time derivatives.}
Set \(M_Z=\rho_0 F_Z^TF_Z\). On \(G^\perp\), for each \(t\) we have
\[
\langle\mathbb P(M_Z z),z\rangle
=\int_{\R^2}\rho_0|F_Zz|^2\dd y
\geq\frac{\rho_-}{\|F_Z^{-1}\|_\infty^2}\|z\|_2^2.
\]
Thus \(z\mapsto\mathbb P(M_Z z)\) is invertible on \(G^\perp\). Since \(\mathbb P\) commutes with spatial difference quotients, the spatial estimates for the inverse follow as in \eqref{eq:step-elliptic-comm}, with the closed space of gradients replaced by \(G^\perp\) and \(C_Z\) by \(M_Z\).

By \eqref{eq:vector-operator}, in the sense of distributions in time,
\begin{equation}\label{eq:vector-mass}
\mathbb P(M_Z q_{tt})=\boldsymbol b-\mathbb P F_Z^T
\left[2\rho_0 F_{Z,t}q_t+(\rho_0 F_{Z,tt}+H_ZF_Z)q\right].
\end{equation}
The inverse is continuously differentiable in \(t\): the difference of the inverses at two times is the product of the first inverse, the difference of the operators in reverse order, and the second inverse. Hence \eqref{eq:vector-space-bound} also gives the bound for \(q_{tt}\) in \(L^2_tH_h^s\) and the corresponding Gevrey sum. Applying to each spatial derivative the inequality
\[
\|v\|_{C_tH_h^s}\leq T^{-1/2}\|v\|_{L^2_t H_h^s}
+T^{1/2}\|v_t\|_{L^2_t H_h^s},
\]
we first obtain continuity of \(q,q_t\). Then \eqref{eq:vector-mass} gives continuity of \(q_{tt}\). Differentiate successively up to order \(\ell\), keeping the leading term \(\mathbb P(M_Z\partial_t^{b+2}q)\) on the left at each step. All other terms involve at most \(b+1\) time derivatives. Since \(T^{-1}\leq2/\tau\leq2B\), this gives \eqref{eq:vector-inverse}.
\end{proof}

\begin{proposition}[The scalar boundary value problem in the shear direction]\label{prop:scalar-inverse}
For the exact input flow \(X\), define
\begin{equation}\label{eq:scalar-operator}
\begin{aligned}
k_F&=F^{-T}K,\qquad m_K=|k_F|^2,\qquad
d=\det(\nabla_ya_0,K),\\
C_K&=d\det(f,k_F),\qquad
L_K u=-\partial_t(m_K u_t)+C_Ku .
\end{aligned}
\end{equation}
In this proposition \(s,\ell\) are arbitrary, independently chosen nonnegative integers. For each \(y\) and \(b_K(\cdot,y)\in C^\ell(I)\), the problem \(L_K u=b_K,\ u(0)=u(T)=0\) has a unique solution \(u(\cdot,y)\in C^{\ell+2}(I)\).
At scale \(1\), there exists \(r_*\geq\underline M_i\) such that for \(0<r\leq r_*\) the following estimates hold whenever the respective right-hand sides are finite:
\begin{equation}\label{eq:scalar-inverse}
\|u\|_{\mathcal X_{s,\ell+2}(r)}\leq\overline M_i\|b_K\|_{\mathcal X_{s,\ell}(r)},\qquad
\|u\|_{\mathcal M_{s,\ell+2}(r)}\leq\overline M_i\|b_K\|_{\mathcal M_{s,\ell}(r)}.
\end{equation}
If \(b_K\) also depends on a periodic variable \(\theta\), the estimates remain valid after differentiation in \(\theta\).
\end{proposition}

\begin{proof}
Fix \(y\). In \eqref{eq:vector-reduced}, take \(q=JKu\). Since \(E_X=0\) and \(FJK=Jk_F\),
\[
q_t\cdot Jq=0,\quad
f\cdot FJK=-\det(f,k_F),\quad
\nabla_y a_0\cdot JK=-d .
\]
Thus \eqref{eq:step-action}, \eqref{eq:vector-positive}, and \eqref{eq:step-nominal} give
\begin{equation}\label{eq:scalar-positive}
\int_0^T\bigl(m_K|u_t|^2+C_K|u|^2\bigr)\dd t
=\frac{b_X(JKu,JKu;y)}{\rho_0}
\geq\underline M_i\int_0^T|u_t|^2\dd t .
\end{equation}
This does not require \(C_K\) to be nonnegative throughout the time interval. By \eqref{eq:step-acceleration} we also have
\begin{equation}\label{eq:scalar-jacobi}
(FJK)\cdot\bigl[\rho_0(FJKu)_{tt}+H FJKu\bigr]
=\rho_0\bigl[(m_K u_t)_t-C_Ku\bigr].
\end{equation}
Indeed, \(2FJK\cdot F_tJK=(m_K)_t\), while
\[
(\rho_0 F_{tt}+HF)JK=\rho_0 d f,\qquad
\rho_0 d f\cdot FJK=-\rho_0 C_K.
\]

By \eqref{eq:scalar-positive} and the Lax--Milgram theorem, there is a unique weak solution in \(H_0^1(I)\). Testing with \(u\) and using \(\|u\|_{L^2_t}\leq T\|u_t\|_{L^2_t}\), we obtain
\[
\underline M_i\|u_t\|_{L^2_t}^2\leq\int_0^T b_Ku\dd t
\leq T\|b_K\|_{L^2_t}\|u_t\|_{L^2_t}.
\]
By \eqref{eq:step-nominal} and \eqref{eq:step-higher}, \(m_K\geq |K|^2/\|F\|_\infty^2\geq\underline M_i\). Thus \eqref{eq:step-reciprocal} gives a radius at which the multiplier norms of the coefficients in the following equation, up to any prescribed finite order, are bounded by \(\overline M_i\):
\[
u_{tt}=m_K^{-1}(C_Ku-(m_K)_t u_t-b_K).
\]
Hence \(u\in H^2(I)\), and the embedding \(H^1(I)\subset C(I)\) and iteration of this equation give \(u\in C^{\ell+2}(I)\). Squaring the pointwise estimates and integrating in \(y\), we find
\[
\|u\|_{L^2_{t,y}}+\|u_t\|_{L^2_{t,y}}+\|u_{tt}\|_{L^2_{t,y}}
\leq\overline M_i\|b_K\|_{L^2_{t,y}} .
\]
Sobolev embedding in time first bounds \(u,u_t\) in \(C_t L_y^2\). The equation then gives the estimates through order \(\ell+2\). For \(L_y^\infty\), we apply the same argument at fixed \(y\) and take the supremum.

Subtracting the equations at two points gives an equation with zero endpoint data. Apply the preceding estimates to the difference between the difference quotient and the solution of the differentiated equation. The right-hand side tends to zero with the increment, justifying successive differentiation in \(y\). We obtain
\[
L_K\partial_y^\alpha u-\partial_y^\alpha b_K
=\sum_{0<\beta\leq\alpha}\binom\alpha\beta
\left[\partial_t\bigl((\partial_y^\beta m_K)\partial_y^{\alpha-\beta}u_t\bigr)
-(\partial_y^\beta C_K)\partial_y^{\alpha-\beta}u\right].
\]
Each term on the right involves strictly fewer spatial derivatives of \(u\) and, after time differentiation, at most \(\ell+2\) time derivatives. First argue by induction up to spatial order \(s\), then truncate the sum as in \eqref{eq:step-absorb}. By \eqref{eq:step-shrink}, we may choose \(r_*\geq\underline M_i\) so that for \(0<r\leq r_*\),
\[
\overline M_i\bigl(\|m_K\|_{\mathcal M_{s,\ell+1}(r),>0}
+\|C_K\|_{\mathcal M_{s,\ell}(r),>0}\bigr)\leq\tfrac12 .
\]
Absorbing the commutator terms gives \eqref{eq:scalar-inverse}. Since \(m_K,C_K\) are independent of \(\theta\), \(\partial_\theta\) commutes with \(L_K\), and we may take the supremum in \(\theta\) at each spatial order before summing.
\end{proof}

\subsection{Leading amplitude and early-time estimates for a localized shear}\label{subsec:launch}

Fix the \(i\)th shear and take \(K,\gamma_i,h\) as in \eqref{eq:step-scales}. In \eqref{eq:scalar-operator}, substitute \(P_{i-1}(t),f^{(j)}(t,y_*),\nabla_y a_0(y_*)\) for \(F,f,\nabla_y a_0\), respectively, and denote the resulting coefficients by \(m_K^0,C_K^0\). By \eqref{eq:stage-22} and \eqref{eq:stage-46},
\begin{equation}\label{eq:launch-matrix}
m_K^0=|\kappa_i|^2,\qquad C_K^0=|f^{(j)}(t,y_*)|d_i(\kappa_i)_1,\qquad
A_K=\begin{pmatrix}0&m_K^{-1}\\ C_K&0\end{pmatrix}.
\end{equation}
Let \(A_K^0\) denote the matrix obtained by using the reference coefficients. By \eqref{eq:stage-60}, \eqref{eq:stage-66} and \eqref{eq:stage-72},
\[
\frac{\dd}{\dd t}\binom{\mu_i}{V_i}=A_K^0\binom{\mu_i}{V_i},
\qquad \mu_i(0)=0,\quad V_i(0)>0.
\]

\proofstep{Spatial cutoff and periodic profile.}
Choose \(0<r_0\leq1\) with \(r_0^{-1}\leq\overline M_i\). If any shears have already been applied in this step of the iteration, require that \(B_{r_0}(y_*)\) lie in the region where the cutoff and the phase derivative of each preceding shear are both \(1\). Given \(e_s>0,\ e_s^{-1}\leq\overline M_0\), set
\[
D_{\mathrm{in}}=(F,F_t,f,\nabla_y a_0),\qquad
r_s=\frac14\min\left\{r_0,\frac{e_s}{1+\|\nabla_y D_{\mathrm{in}}\|_{L^\infty(I\times B_{r_0}(y_*))}}\right\}.
\]
Denote the one-dimensional cutoff in \eqref{eq:ann-cutoff} by \(\chi_0\). By \eqref{eq:step-higher}, \eqref{eq:ann-plateau} and the mean value theorem, \(r_s^{-1}\leq\overline M_i\) and
\begin{equation}\label{eq:launch-support}
\begin{aligned}
&\sup_{|y-y_*|\leq 2r_s}\|D_{\mathrm{in}}(\cdot,y)-D_{\mathrm{in}}(\cdot,y_*)\|_{C_t}\leq e_s,\\
&\chi(y)=\prod_{a=1}^2\chi_0\left(\frac{2(y_a-y_{*,a})}{r_s}\right),\qquad
0\leq\chi\leq1,\\
&\operatorname{supp}\chi\subset B_{r_s}(y_*),\qquad
\chi|_{B_{r_s/4}(y_*)}=1.
\end{aligned}
\end{equation}
Since \(\det F=\det P_{i-1}=1\), the entries of each inverse transpose are linear in those of the original matrix. By \eqref{eq:step-center} and \eqref{eq:step-nominal}, if \(e_c+e_s\) is sufficiently small, then on \(B_{2r_s}(y_*)\) we have
\begin{equation}\label{eq:launch-variation}
\begin{aligned}
&\|m_K-m_K^0\|_{C_t^1}+\|A_K-A_K^0\|_{C_t}
\leq\overline M_0(e_c+e_s),\\
&\|A_K(\cdot,y_*)-A_K^0\|_{C_t}\leq\overline M_0 e_c .
\end{aligned}
\end{equation}
Indeed, we first estimate the differences in \(k_F\) and \(m_K\), then use \(m_K\geq m_K^0/2\) and \(m_K^{-1}-(m_K^0)^{-1}=(m_K^0-m_K)/(m_K m_K^0)\). All subsequent smallness conditions on \(e_c+e_s\) can be met by imposing a single bound of the form \(\overline M_0^{-1}\).

For functions of the phase variable \(\theta\) with period \(1\), we use the following notation for the mean and oscillatory part of \(u\):
\[
\langle u\rangle=\int_0^1 u(\theta)\dd\theta,\qquad
\bar u=u-\langle u\rangle .
\]
Take \(0<d_\theta\leq1/4\) and set
\[
\chi_p(\theta)=\sum_{n\in\mathbb Z}\chi_0\left(\frac{\theta-n}{d_\theta}\right),\qquad
\Psi'=\frac{\bar\chi_p}{1-\langle\chi_p\rangle},
\qquad\langle\Psi\rangle=0.
\]
Since \(\langle\Psi'\rangle=0\), these conditions uniquely determine the \(1\)-periodic function \(\Psi\). From \(0\leq\langle\chi_p\rangle\leq2d_\theta\leq1/2\) we obtain
\begin{equation}\label{eq:launch-phase}
-4d_\theta\leq\Psi'\leq1,\qquad
\Psi'(\theta)=1\quad\bigl(\operatorname{dist}(\theta,\mathbb Z)\leq d_\theta/2\bigr).
\end{equation}
Given a bound \(0<\delta_\theta\leq1\) on the magnitude of the negative phase, take \(d_\theta=\delta_\theta/4\). If \(\delta_\theta^{-1}\leq\overline M_0\), then \(d_\theta^{-1}\leq\overline M_0\). By \eqref{eq:ann-cutoff-jets},
\[
\|\partial_y^\alpha\chi\|_\infty\leq C(C/r_s)^{|\alpha|}(\alpha!)^2,\qquad
\|\partial_\theta^n\Psi\|_\infty\leq C(C/d_\theta)^n(n!)^2 .
\]
For \(\theta_h=K\cdot(y-y_*)/h\), we have
\begin{equation}\label{eq:launch-plateau}
\chi(y)=\Psi'(\theta_h(y))=1\quad\text{if}\quad
|y-y_*|\leq\min\left\{\frac{r_s}4,\frac{h d_\theta}{2(1+|K|)}\right\}.
\end{equation}

\begin{definition}[Leading amplitude and flux]\label{def:launch-pair}
At each initial position \(y\), let the amplitude \(\mu\) and flux \(V\) solve
\begin{equation}\label{eq:launch-ode}
\left\{\begin{aligned}
V&=m_K\mu_t,\qquad V_t=C_K\mu,\\
\mu(0,y)&=0,\qquad V(0,y)=\gamma_i\chi(y)V_i(0).
\end{aligned}\right.
\end{equation}
Thus \(L_K\mu=0\). Define the first-order coefficient in the displacement expansion by
\begin{equation}\label{eq:launch-row}
X_1(t,y,\theta)=F(t,y)JK\,\mu(t,y)\Psi(\theta),\qquad
\langle X_1\rangle=0,\qquad X_1(0,y,\theta)=0.
\end{equation}
\end{definition}

By uniqueness for the linear system, the spatial supports of \(\mu,V\) are contained in \(\operatorname{supp}\chi\). In the reference system we now replace \(C_K^0\) by \(|C_K^0|\) and take a strictly positive initial amplitude.

\begin{lemma}[Positive envelope for the reference system]\label{lem:launch-envelope}
One can choose \(2\leq M_\mu\leq\overline M_0\) so that the solution of
\begin{equation}\label{eq:launch-envelope}
\left\{\begin{aligned}
\bar\mu'&=\bar V/m_K^0,\qquad &\bar\mu(0)&=M_\mu^{-2}V_i(0),\\
\bar V'&=|C_K^0|\bar\mu, &\bar V(0)&=V_i(0)
\end{aligned}\right.
\end{equation}
satisfies, on \(I\), both \(\bar\mu,\bar V>0\) and
\begin{equation}\label{eq:launch-ratio}
\bar\mu+\bar V+\frac{\bar\mu}{\bar V}+\frac{\bar V}{\bar\mu}\leq\overline M_0 .
\end{equation}
\end{lemma}

\begin{proof}
By \eqref{eq:step-nominal}, we may choose \(M_\mu\) as above so that \(M_\mu^{-2}\leq t_c\) and
\[
M_\mu^{-1}\leq(m_K^0)^{-1}\leq M_\mu,\qquad |C_K^0|\leq M_\mu.
\]
Here we used \(t_c\geq\tau/2=N/(2\lambda)\). By \eqref{eq:launch-envelope}, both components are positive and nondecreasing. The ratio \(q=\bar\mu/\bar V\) satisfies
\[
q'=(m_K^0)^{-1}-|C_K^0|q^2,\qquad
M_\mu^{-2}\leq q(t)\leq M_\mu^{-2}+M_\mu T,
\]
since at \(q=M_\mu^{-2}\) we have \(q'\geq M_\mu^{-1}-M_\mu^{-3}>0\).

Set \(t_\circ=M_\mu^{-2}\). On \([0,t_\circ]\), \eqref{eq:launch-envelope} and Gronwall's inequality give
\[
\max\{\bar\mu(t),\bar V(t)\}\leq e^{M_\mu t}V_i(0)\leq e^{1/M_\mu}V_i(0)\leq 2V_i(0).
\]
On the other hand, by \eqref{eq:stage-58},
\[
\mu_i(t_\circ)=\int_0^{t_\circ}\frac{V_i(t)}{m_K^0(t)}\dd t
\geq M_\mu^{-3}V_i(0),\qquad V_i(t_\circ)\geq V_i(0).
\]
On \([t_\circ,t_c]\) we have \(C_K^0\geq0\). Thus \(2M_\mu^3(\mu_i,V_i)-(\bar\mu,\bar V)\) satisfies the differential equations in \eqref{eq:launch-envelope} and is componentwise nonnegative at \(t_\circ\). Successive approximation in the integral equations yields
\[
\bar\mu(t)\leq2M_\mu^3\mu_i(t),\qquad \bar V(t)\leq2M_\mu^3 V_i(t)
\qquad(t_\circ\leq t\leq t_c).
\]
For \(i=1,3\), \eqref{eq:stage-31}, \eqref{eq:stage-126} and \eqref{eq:stage-133} show that \(C_K^0\geq0\) also after contact. Hence, by \eqref{eq:step-nominal},
\[
\sup_I(\bar\mu+\bar V)\leq 2M_\mu^3\sup_I(\mu_i+V_i)\leq\overline M_0 .
\]

For \(i=2\), set \(k_g=\varepsilon\lambda\). By \eqref{eq:stage-78}, \eqref{eq:stage-84} and \eqref{eq:stage-90}, on \([t_c-2/k_g,t_c]\) we may apply Lemma~\ref{lem:stage-ratio} to \(\bar\mu,\bar V\). Thus \eqref{eq:stage-87} gives
\[
\bar\mu(t_c)/\bar V(t_c)\asymp k_g^{-1}\asymp r_c/Q .
\]
By \eqref{eq:launch-envelope}, on \([t_c,T]\) we have
\[
\left(\frac{\bar\mu}{r_c}+\frac{\bar V}{Q}\right)'
=\frac{Q}{r_c m_K^0}\frac{\bar V}{Q}+\frac{r_c|C_K^0|}{Q}\frac{\bar\mu}{r_c}.
\]
Set \(s=Q(t-t_c)\). By \eqref{eq:stage-65} and \eqref{eq:stage-129}, \((m_K^0)^{-1}\lesssim1\) and \(|C_K^0|\lesssim k_g^2s/R\). Hence
\begin{equation}\label{eq:launch-out}
\begin{aligned}
\int_{t_c}^T\left(\frac{Q}{r_c m_K^0}+\frac{r_c|C_K^0|}Q\right)\dd t
&=\int_0^{2s_*}\left(\frac{1}{r_c m_K^0}+\frac{r_c|C_K^0|}{Q^2}\right)\dd s\\
&\lesssim\frac{\varepsilon s_*}R+\frac{\varepsilon s_*^2}{R^2}=o(1).
\end{aligned}
\end{equation}
Gronwall's inequality and the ratio estimate at the contact time give
\[
\frac{\bar\mu(t)}{r_c}+\frac{\bar V(t)}{Q}
\leq2\left(\frac{\bar\mu(t_c)}{r_c}+\frac{\bar V(t_c)}{Q}\right)
\asymp\frac{\bar V(t_c)}Q\asymp\frac{\bar\mu(t_c)}{r_c}.
\]
By monotonicity, \(\bar\mu(t)\asymp\bar\mu(t_c)\) and \(\bar V(t)\asymp\bar V(t_c)\). Applying \eqref{eq:step-nominal} once more gives \eqref{eq:launch-ratio}.
\end{proof}

\begin{proposition}[Comparison and spatial derivative estimates for the leading amplitude]\label{prop:launch-compare}
If \(e_c+e_s\leq\overline M_0^{-1}\), then the solution of \eqref{eq:launch-ode} satisfies
\begin{equation}\label{eq:launch-compare}
\begin{aligned}
\sup_y\|(\mu,V)(\cdot,y)-\gamma_i\chi(y)(\mu_i,V_i)\|_{C^1(I)}
&\leq\overline M_0(e_c+e_s),\\
\|(\mu,V)(\cdot,y_*)-\gamma_i(\mu_i,V_i)\|_{C^1(I)}
&\leq\overline M_0 e_c .
\end{aligned}
\end{equation}
Normalize the amplitude and flux by the corresponding components of the positive envelope:
\[
w=(w_1,w_2)^T,\qquad w_1=\frac{\mu}{\bar\mu},\qquad w_2=\frac{V}{\bar V}.
\]
Then one can choose \(r_y^{-1}\leq\overline M_i\) so that
\begin{equation}\label{eq:launch-gevrey}
\|w\|_{G^2_{r_y}(C_tL^\infty_y)}
\leq 2\|w(0)\|_{G^2_{r_y}(L^\infty_y)}\leq C .
\end{equation}
\end{proposition}

\begin{proof}
As before, write \(q=\bar\mu/\bar V\). Use the maximum norm on vectors and the induced operator norm on matrices. Differentiating the two quotients and using \eqref{eq:launch-ode} and \eqref{eq:launch-envelope}, we obtain
\[
\left\{\begin{aligned}
\partial_t w_1&=\frac{w_2-w_1}{q m_K^0}+\frac{m_K^{-1}-(m_K^0)^{-1}}q\,w_2,\\
\partial_t w_2&=q(C_K^0 w_1-|C_K^0|w_2)+q(C_K-C_K^0)w_1.
\end{aligned}\right.
\]
Let \(U(t,t')\) be the evolution matrix of the system obtained by dropping the last term on each right-hand side. Every solution \(v\) of this system satisfies
\[
\begin{aligned}
|v_1|\geq|v_2|&\quad\Longrightarrow\quad
v_1 v_1'=\frac{v_1v_2-v_1^2}{q m_K^0}\leq0,\\
|v_2|\geq|v_1|&\quad\Longrightarrow\quad
v_2 v_2'\leq q|C_K^0|\bigl(|v_1v_2|-v_2^2\bigr)\leq0 .
\end{aligned}
\]
Hence the right derivative of \(\max\{v_1^2,v_2^2\}\) is nonpositive. Even when \(C_K^0\) changes sign in the second shear, we have
\[
\|U(t,t')\|_\infty\leq1\qquad(0\leq t'\leq t\leq T).
\]
Using the reference equations and the initial value \(w(0)=(0,\gamma_i\chi)^T\), the variation of constants formula gives
\begin{equation}\label{eq:launch-volterra}
\begin{aligned}
w^0(t)&=\gamma_i\chi\left(\frac{\mu_i(t)}{\bar\mu(t)},\frac{V_i(t)}{\bar V(t)}\right)^T
=U(t,0)w(0),\\
w(t)&=w^0(t)+\int_0^t U(t,t')
\begin{pmatrix}
q^{-1}\bigl(m_K^{-1}-(m_K^0)^{-1}\bigr)w_2\\
q(C_K-C_K^0)w_1
\end{pmatrix}\!(t',y)\dd t'.
\end{aligned}
\end{equation}
For \(y\in B_{r_s}(y_*)\), \eqref{eq:launch-variation} and \eqref{eq:launch-ratio} give
\[
\begin{aligned}
e_A(y)&=\int_I\max\{q,q^{-1}\}\|A_K(t,y)-A_K^0(t)\|_\infty\dd t
\leq\overline M_0(e_c+e_s)\leq\tfrac14,\\
e_A(y_*)&\leq\overline M_0 e_c .
\end{aligned}
\]
Since \(\|w^0\|_{C_t}\leq1\), we have
\[
\|w\|_{C_t}\leq1+e_A(y)\|w\|_{C_t},\qquad
\|w\|_{C_t}\leq\tfrac43,\qquad
\|w-w^0\|_{C_t}\leq\tfrac43e_A(y).
\]
Multiplying the two components by \(\bar\mu,\bar V\), respectively, and subtracting the original equations, we obtain
\[
\partial_t\left[\binom{\mu}{V}-\gamma_i\chi\binom{\mu_i}{V_i}\right]
=A_K^0\left[\binom{\mu}{V}-\gamma_i\chi\binom{\mu_i}{V_i}\right]
+(A_K-A_K^0)\binom{\mu}{V} .
\]
Now \eqref{eq:step-nominal} and \eqref{eq:launch-variation} yield \eqref{eq:launch-compare}. At \(y_*\) we need only the bound for \(e_A(y_*)\) and the second inequality in \eqref{eq:launch-variation}.

By \eqref{eq:step-reciprocal} and \eqref{eq:step-higher}, at some radius whose reciprocal is at most \(\overline M_i\) we have \(\|A_K\|_{G^2_{r_y}(C_tL^\infty_y)}\leq\overline M_i\). By \eqref{eq:launch-ratio} and \eqref{eq:step-shrink}, we may take \(r_y\leq c r_s\) so that
\[
T\sup_I\max\{q,q^{-1}\}\,\|A_K\|_{G^2_{r_y}(C_tL^\infty_y),>0}\leq\tfrac14 .
\]
By \eqref{eq:launch-ode}, \(w\) depends smoothly on \(y\), and all its spatial derivatives vanish outside the ball. In differentiating \eqref{eq:launch-volterra} in space, note that \(U,q,A_K^0\) are independent of \(y\). Let \(S_n\) denote the sum on the left of \eqref{eq:launch-gevrey} truncated at \(|\alpha|\leq n\).
\[
S_n\leq\|w(0)\|_{G^2_{r_y}(L^\infty_y)}
+\left(\tfrac14+T\sup_I\max\{q,q^{-1}\}\,\|A_K\|_{G^2_{r_y}(C_tL^\infty_y),>0}\right)S_n .
\]
The first term in parentheses comes from the terms in which all derivatives fall on \(w\), using \(e_A(y)\leq1/4\). For the remaining terms we use the convolution estimate in \eqref{eq:step-product}. Absorbing the last term and letting \(n\to\infty\), we obtain \eqref{eq:launch-gevrey} from the derivative bounds for the cutoff.
\end{proof}

\proofstep{Growth interval and time weight.}
Retain \(I_g=[t_{g,1},t_{g,2}]\) from \eqref{eq:stage-92} and set \(k_g=\varepsilon\lambda\). By \eqref{eq:stage-78}, \(k_g\tau=N^{3/4}\). In what follows, \(c,C\) are independent of both the shear index and the step of the iteration.

\begin{lemma}[Coefficients and envelope on the growth interval]\label{lem:launch-growth}
If \(e_c+e_s\leq\overline M_0^{-1}\), then on \(B_{r_s}(y_*)\) we have
\begin{equation}\label{eq:launch-band}
\begin{aligned}
C_K&\geq\underline M_0 && (0\leq t\leq t_{g,2}),\\
C_K/m_K&\geq c_1 k_g^2,\qquad |(m_K)_t/m_K|\leq C/\tau && (t\in I_g).
\end{aligned}
\end{equation}
There exists \(c_2>0\) such that both components in \eqref{eq:launch-envelope} satisfy
\begin{equation}\label{eq:launch-growth}
v(t)\leq 2v(t_{g,2})e^{-c_2 k_g(t_{g,2}-\max\{t,t_{g,1}\})}
\qquad(0\leq t\leq t_{g,2},\ v=\bar\mu,\bar V).
\end{equation}
\end{lemma}

\begin{proof}
By \eqref{eq:stage-82} and the monotonicity of \(\mu_1\), for \(t\leq t_{g,2}\) we have \(\varepsilon-\mu_1(t)\geq c\varepsilon\). By \eqref{eq:stage-20}, \eqref{eq:stage-64} and \eqref{eq:stage-70},
\[
(\kappa_1)_1\geq B^{-1},\qquad
(\kappa_2)_1\geq c\varepsilon B^{-1},\qquad
(\kappa_3)_1\geq B^{-1}.
\]
Together with \eqref{eq:stage-15}, \eqref{eq:stage-40}, \eqref{eq:stage-65} and \eqref{eq:stage-87}, this gives \(C_K^0\geq\underline M_0\). On \(I_g\), by \eqref{eq:stage-31}, \eqref{eq:stage-84}, \eqref{eq:stage-90} and \eqref{eq:stage-95},
\begin{equation}\label{eq:launch-scales}
m_K^0\leq C \ell_i,\qquad C_K^0\geq c k_g^2 \ell_i,\qquad
(\ell_1,\ell_2,\ell_3)=(1,1,r_c^2).
\end{equation}
For the third shear we used \(\lambda Q\varepsilon r_c\asymp k_g^2r_c^2\).

Set \(k^0=P_{i-1}^{-T}K\). By \eqref{eq:phase-fields},
\[
(k^0)_t=-A_{i-1}^Tk^0,\qquad
\frac{|(m_K^0)_t|}{m_K^0}\leq2|A_{i-1}|
\lesssim \frac1\tau+V_1+V_2\lesssim\frac1\tau .
\]
The last two inequalities follow from \eqref{eq:stage-16}, \eqref{eq:phase-increment} and \eqref{eq:stage-94}. By \eqref{eq:stage-19}, \(\log Q=O(\log B+\log N)=o(N^{3/4})\). Applying \eqref{eq:launch-variation} to the three estimates above yields \eqref{eq:launch-band}.

On \(I_g\), \eqref{eq:launch-envelope} and \eqref{eq:launch-scales} give the componentwise inequality
\[
\frac{\dd}{\dd t}\binom{k_g\ell_i\bar\mu}{\bar V}
\geq c_2k_g\begin{pmatrix}0&1\\1&0\end{pmatrix}
\binom{k_g\ell_i\bar\mu}{\bar V}.
\]
For positive times the exponential of the constant matrix on the right has nonnegative entries, with hyperbolic cosines on the diagonal. Thus for \(v=\bar\mu,\bar V\),
\[
v(t_{g,2})\geq v(t)\cosh\bigl(c_2 k_g(t_{g,2}-t)\bigr)
\geq\tfrac12 v(t)e^{c_2 k_g(t_{g,2}-t)}.
\]
The monotonicity of \(v\) on \([0,t_{g,1}]\) now gives \eqref{eq:launch-growth}.
\end{proof}

Choose \(\eta_g\in C_c^\infty((t_{g,1},t_{g,2}))\), \(0\leq\eta_g\leq1\), so that on the middle half of \(I_g\) it equals \(1\) and \(|\eta_g'|\leq C/\tau\) everywhere. Take \(0<c_w\leq\min\{c_2,\sqrt{c_1}/2\}\) and set
\begin{equation}\label{eq:launch-weight}
\mu_w=c_w k_g,\qquad
W_g(t)=\exp\left(-\mu_w\int_t^{t_{g,2}}\eta_g(t')\dd t'\right).
\end{equation}
Then \(0<W_g\leq1\) and \(W_g|_{[t_{g,2},T]}=1\). By \eqref{eq:stage-92} and \eqref{eq:launch-growth},
\begin{equation}\label{eq:launch-small}
\sup_{0\leq t\leq t_p}W_g(t)\leq e^{-cN^{3/4}},
\qquad \sup_I\frac{\bar\mu+\bar V}{W_g}\leq\overline M_0 .
\end{equation}
Indeed, for \(t\leq t_p<t_{g,1}\) the integral is at least \(\gamma\tau/16\), while for \(t\leq t_{g,2}\) it is at most \(t_{g,2}-\max\{t,t_{g,1}\}\).

We continue to assume \(e_c+e_s\leq\overline M_0^{-1}\), so that \eqref{eq:launch-band} holds.

\begin{lemma}[Weighted estimate for the scalar Dirichlet problem]\label{lem:launch-dirichlet}
Fix \(y\in B_{r_s}(y_*)\) and \(\theta\). With
\[
L_Ku=g,\qquad u(0)=u(T)=0,\qquad
|v|_{W_g}=\sup_{0\leq t\leq t_{g,2}}\frac{|v(t)|}{W_g(t)},
\]
we have
\begin{equation}\label{eq:launch-value}
|u|_{W_g}+|u_t|_{W_g}\leq\overline M_0\bigl(|u(t_{g,2})|+|g|_{W_g}\bigr).
\end{equation}
\end{lemma}

\begin{proof}
On \(I_g\), \eqref{eq:launch-band} gives
\[
\begin{aligned}
\frac{L_KW_g}{m_K W_g}
&=\frac{C_K}{m_K}-\mu_w\eta_g'-\mu_w^2\eta_g^2
-\frac{(m_K)_t}{m_K}\mu_w\eta_g\\
&\geq k_g^2\left(c_1-c_w^2-\frac{Cc_w}{k_g\tau}\right)
\geq\frac{c_1}2 k_g^2 .
\end{aligned}
\]
On \([0,t_{g,1}]\) we have \(L_KW_g=C_KW_g\). Since \(m_K\geq\underline M_0\), it follows that \(L_KW_g\geq\underline M_0 W_g\) on \([0,t_{g,2}]\). We thus have
\[
M_{W_g}=|u(t_{g,2})|+\overline M_0|g|_{W_g},\qquad L_K(M_{W_g} W_g\pm u)=M_{W_g} L_KW_g\pm g\geq0 .
\]
Both \(M_{W_g} W_g\pm u\) are nonnegative at the endpoints. Since \(m_K,C_K>0\), a negative interior minimum would give the opposite strict inequality. Hence \(|u|_{W_g}\leq M_{W_g}\).

Set
\[
\tau_{W_g}=\min\bigl\{t_{g,2}/2,(1+\mu_w+\|(m_K)_t/m_K\|_{L^\infty(0,t_{g,2})})^{-1}\bigr\}.
\]
By \eqref{eq:launch-variation}, \eqref{eq:step-nominal} and \(t_{g,2}\geq \tau/4\), we have \(\tau_{W_g}^{-1}\leq\overline M_0\). For each \(t\in[0,t_{g,2}]\), choose within this interval a subinterval of length \(\tau_{W_g}\) containing \(t\). For each of \(W_g\) and \(m_K\), the ratio of the maximum to the minimum on the subinterval is at most \(e\). By the mean value theorem, there is a point \(t'\) in the subinterval such that
\[
|u_t(t')|\leq 2e\,\tau_{W_g}^{-1}W_g(t)|u|_{W_g} .
\]
Integrating \((m_K u_t)_t=C_Ku-g\) from \(t'\) to \(t\) gives
\[
|u_t|_{W_g}\leq 2e^2\tau_{W_g}^{-1}|u|_{W_g}+
e^2\tau_{W_g}\left(\|C_K/m_K\|_{L^\infty(0,t_{g,2})}|u|_{W_g}+|g/m_K|_{W_g}\right).
\]
Substitution of \(|u|_{W_g}\leq M_{W_g}\) yields \eqref{eq:launch-value}.
\end{proof}

We use the norm with two radii from Lemma~\ref{lem:step-product}. For nonnegative integers \(s,b\), set
\begin{equation}\label{eq:launch-norm}
\|v\|_{*,W_g;b}=
\sum_{\substack{|\beta|\leq s,\ 0\leq n\leq s\\0\leq a\leq b}}
\left\|\frac{\partial_y^\beta\partial_\theta^n\partial_t^a v}{W_g}\right\|_{r_y,r_\theta;\,C_t(L^2_y\cap L^\infty_y)} .
\end{equation}
On the intersection we take the sum of the two norms. Omitting \(W_g\) gives the norm \(\|v\|_{*;b}\). We suppress \(b\) when the order is fixed.

\begin{proposition}[Early-time estimates for the leading amplitude and the scalar inverse]\label{prop:launch-weighted}
Assume \(e_c+e_s\leq\overline M_0^{-1}\) and \(d_\theta^{-1}\leq\overline M_0\). For \(g\) supported in \(B_{r_s}(y_*)\) in the spatial variable, let \(u=L_K^{-1}g\) have zero endpoint values. For any fixed \(s,b\), one can choose radii with \(r_y^{-1}+r_\theta^{-1}\leq\overline M_i\) such that, whenever \(\|g\|_{*,W_g;b}<\infty\),
\begin{equation}\label{eq:launch-weighted}
\begin{aligned}
\|(\mu,V)\|_{*,W_g;b}+\|X_1\|_{*,W_g;b}&\leq\overline M_i,\\
\|u\|_{*,W_g;b+2}&\leq \overline M_i\|g\|_{*,W_g;b}.
\end{aligned}
\end{equation}
If the left-hand sides are replaced by the corresponding unweighted norms on \([0,t_p]\), both right-hand sides gain a factor \(e^{-cN^{3/4}}\), with \(\|g\|_{*,W_g;b}\) still taken over all of \(I\).
\end{proposition}

\begin{proof}
Substituting \(\mu=\bar\mu w_1,\ V=\bar V w_2\) and using \eqref{eq:launch-gevrey} and \eqref{eq:launch-small}, we get
\[
\|(\mu,V)/W_g\|_{G^2_{r_y}(C_tL^\infty_y)}\leq\overline M_0 .
\]
Write \(\boldsymbol v=(\mu,V)^T\). By \eqref{eq:launch-ode},
\[
\frac{\partial_t^{a+1}\boldsymbol v}{W_g}
=\sum_{j'=0}^a\binom a{j'}(\partial_t^{j'}A_K)
\frac{\partial_t^{a-j'}\boldsymbol v}{W_g}.
\]
By \eqref{eq:step-higher} and \eqref{eq:step-reciprocal}, the multiplier norms of all fixed-order time derivatives of the coefficients are bounded by \(\overline M_i\). We proceed by induction on \(a\), using \eqref{eq:step-shrink} to obtain the required spatial derivatives of fixed order. The support bound gives
\[
\|\partial_y^\beta\partial_t^a \boldsymbol v/W_g\|_{C_t L^2_y}
\leq \sqrt{\pi}\,r_s\|\partial_y^\beta\partial_t^a \boldsymbol v/W_g\|_{C_t L^\infty_y}.
\]
Taking \(r_\theta\leq c d_\theta\), we obtain the first estimate from the derivative bounds for \(\Psi\) and \eqref{eq:launch-row}.

For the second estimate, pointwise uniqueness gives \(u=0\) outside the ball. Take \(\ell=b\) in Proposition~\ref{prop:scalar-inverse}. For each phase derivative take \(\sup_\theta\), then sum with the weights in \eqref{eq:launch-norm}. Since \(0<W_g\leq1\), this gives
\[
\|u\|_{*;b+2}\leq\overline M_i\|g\|_{*;b}
\leq\overline M_i\|g\|_{*,W_g;b}.
\]
This controls the spatial and phase derivatives of \(u(t_{g,2})\) and, since \(W_g=1\) on \([t_{g,2},T]\), all the required norms there. On \([0,t_{g,2}]\), write the equation as
\[
u_{tt}=\frac{C_K}{m_K} u-\frac{(m_K)_t}{m_K} u_t-\frac{g}{m_K} .
\]
Differentiating in \(y\) with multi-index \(\alpha\) and moving the two terms with undifferentiated coefficients to the left, we obtain
\begin{equation}\label{eq:launch-commutator}
\begin{aligned}
m_K^{-1}L_K\partial_y^\alpha u
&=\partial_y^\alpha(g/m_K)\\
&\quad+\sum_{0<\beta\leq\alpha}\binom\alpha\beta
\left[
\partial_y^\beta((m_K)_t/m_K)\partial_y^{\alpha-\beta}u_t
-\partial_y^\beta(C_K/m_K)\partial_y^{\alpha-\beta}u
\right].
\end{aligned}
\end{equation}
Since \(\partial_\theta\) commutes with \(L_K\), we may take any number of phase derivatives of this identity and multiply both sides by \(m_K\) to apply \eqref{eq:launch-value} to the corresponding derivative. By \eqref{eq:step-nominal} and \eqref{eq:launch-variation}, \(m_K\leq\overline M_0\) in the ball.

To define \(S_n\), restrict to \([0,t_{g,2}]\) and take from \(\|u\|_{*,W_g;1}\) only its \(L^\infty_y\) part, truncating the outer spatial and phase derivatives each at order \(n\). Set
\[
m_{>0}=\|(m_K)_t/m_K\|_{\mathcal M_{s,0}(r_y),>0}
+\|C_K/m_K\|_{\mathcal M_{s,0}(r_y),>0},
\]
where the spatial scale is \(1\). Apply the Leibniz rule separately to the fixed-order derivatives and the outer derivatives. Terms with outer derivatives on the coefficients contribute \(m_{>0} S_n\); those with only fixed-order derivatives on the coefficients are estimated by induction on that order. By \eqref{eq:launch-value}, \eqref{eq:launch-commutator} and \eqref{eq:step-product},
\[
S_n\leq\overline M_i\bigl(\|g\|_{*,W_g;b}+m_{>0} S_n\bigr).
\]
By \eqref{eq:step-shrink} we may arrange that \(\overline M_i m_{>0}\leq1/2\). Absorb the last term and let \(n\to\infty\). Differentiate the equation for \(u_{tt}\) in time \(a\) times before dividing both sides by \(W_g\). The right-hand side involves time derivatives up to order \(a+1\) for \(u\) and up to order \(a\) for \(g\), but no derivatives of \(W_g\). Taking \(0\leq a\leq b\) successively gives the estimate of order \(b+2\) at the same radii. Finally, the support bound gives the \(L^2_y\) estimate, and \eqref{eq:launch-small} yields the early-time exponential factor.
\end{proof}

\subsection{Finite-order expansion and coefficient matching}\label{subsec:match}

Independently of \(h\), fix an integer \(D\geq s+5\). With \(X_1\) from \eqref{eq:launch-row} as the first-order coefficient, define the periodic displacement \(X^h\) and the approximate flow map \(\widehat X\) by
\begin{equation}\label{eq:match-trial}
\begin{aligned}
X^h(t,y,\theta)&=\sum_{n=1}^D h^n X_n(t,y,\theta),\\
\widehat X(t,y)&=X(t,y)+E_h X^h(t,y)
=X(t,y)+\sum_{n=1}^D h^n X_n(t,y,\theta_h(y)),\\
F_a&=\nabla_y\widehat X .
\end{aligned}
\end{equation}
Each \(X_n\) is periodic in \(\theta\) with period \(1\). In both \(\det F_a-1\) and \(\curl_y(\rho_0 F_a^T\widehat X_{tt})\), we require all coefficients of order below \(h^D\) to vanish.

Denote by \(\mathcal J_\theta u\) the periodic primitive of \(\bar u\) with zero mean, that is,
\[
\mathcal J_\theta u=\overline{\int_0^\theta\bar u(t,y,\tau)\dd\tau},
\qquad \partial_\theta\mathcal J_\theta u=\bar u.
\]
Before substituting \(\theta_h\), replace in \(\nabla_y\) each component \(\partial_{y_a}\) by \(\partial_{y_a}+h^{-1}(K)_a\partial_\theta\). Denote the resulting gradient, divergence and curl by \(\nabla_h,\Div_h,\curl_h\), respectively. For any vector fields \(b_{\mathrm v},b_{\mathrm m}\),
\begin{equation}\label{eq:match-fast}
\Div_h b_{\mathrm v}=\Div_y b_{\mathrm v}+h^{-1}K\cdot\partial_\theta b_{\mathrm v},\qquad
\curl_h b_{\mathrm m}=\curl_y b_{\mathrm m}+h^{-1}JK\cdot\partial_\theta b_{\mathrm m}.
\end{equation}

\begin{lemma}[Coefficients of the volume and momentum terms]\label{lem:match-coeff}
Write \(X^h=(X^h_1,X^h_2)^T\) and \(X^h_{tt}=\partial_t^2 X^h\). Define the volume term \(b_{\mathrm v}\) and the momentum term \(b_{\mathrm m}\) by
\begin{equation}\label{eq:match-flux}
b_{\mathrm v}=F^{-1}X^h-X^h_1J\nabla_h X^h_2,\qquad
b_{\mathrm m}=\rho_0(F+\nabla_h X^h)^T(X_{tt}+X^h_{tt}).
\end{equation}
Then \(\det(F+\nabla_h X^h)-1=\Div_h b_{\mathrm v}\). Write \(b_{\mathrm v,n}=[h^n]b_{\mathrm v},\ b_{\mathrm m,n}=[h^n]b_{\mathrm m}\), where \([h^n]\) extracts the coefficient of \(h^n\). Set
\begin{equation}\label{eq:match-linear}
\mathcal N X^h=\rho_0 F^T X^h_{tt}-(\nabla_y X^h)^Tf
=F^T(\rho_0 X^h_{tt}+H X^h)-\nabla_y(f\cdot X^h).
\end{equation}
For each \(n\), write \(X_n=(X_{n,1},X_{n,2})^T\) and \(X_{n,tt}=\partial_t^2 X_n\). For \(n\notin[1,D]\) set \(X_n=0\). In the sums below, \(a,b\) range over the positive integers. For \(n\geq0\),
\begin{equation}\label{eq:match-coeff}
\begin{aligned}
b_{\mathrm v,n}={}&F^{-1}X_n-\sum_{a+b=n}X_{a,1}J\nabla_y X_{b,2}
-\sum_{a+b=n+1}X_{a,1}JK\,\partial_\theta X_{b,2},\\
b_{\mathrm m,n}={}&-\mathbf1_{\{n=0\}}\nabla_y\pi_X+\mathcal N X_n
 +\rho_0\sum_{a+b=n}(\nabla_y X_a)^TX_{b,tt}\\
 &+K\left[-f\cdot\partial_\theta X_{n+1}
 +\rho_0\sum_{a+b=n+1}\partial_\theta X_a\cdot X_{b,tt}\right].
\end{aligned}
\end{equation}
\end{lemma}

\begin{proof}
By \(\det F=1\) and the Piola identity \eqref{eq:Piola},
\[
\det(F+\nabla_h X^h)-1
=\operatorname{tr}(F^{-1}\nabla_h X^h)+\det\nabla_h X^h
=\Div_h(F^{-1}X^h)-\Div_h(X^h_1J\nabla_h X^h_2).
\]
Here \(F\) is independent of \(\theta\), and the two components of \(\nabla_h\) commute, so \(\Div_h(J\nabla_h X^h_2)=0\).
From \eqref{eq:step-acceleration} and \(H^T=H\) we obtain \eqref{eq:match-linear}. Using
\[
\rho_0 X_{tt}=-f,\qquad F^Tf=\nabla_y\pi_X,\qquad
\nabla_h X^h=\nabla_y X^h+h^{-1}\partial_\theta X^h\otimes K,
\]
we expand \eqref{eq:match-flux} and collect powers of \(h\) to obtain \eqref{eq:match-coeff}.
\end{proof}

By \eqref{eq:match-coeff}, \(b_{\mathrm v,0}=0\) and \(\bar b_{\mathrm m,0}\) is parallel to \(K\). Hence both coefficients of \(h^{-1}\) in \eqref{eq:match-fast} vanish. It remains to solve
\begin{equation}\label{eq:match-system}
\left\{\begin{aligned}
D_n&=\Div_yb_{\mathrm v,n}+K\cdot\partial_\theta b_{\mathrm v,n+1}=0,\\
C_n&=\curl_y b_{\mathrm m,n}+JK\cdot\partial_\theta b_{\mathrm m,n+1}=0
\end{aligned}\right.
\qquad(0\leq n<D).
\end{equation}

\begin{lemma}[Contribution of the next coefficient]\label{lem:match-next}
Fix \(X_1,\ldots,X_n\) and temporarily set the remaining coefficients to zero. Denote the two left-hand sides of \eqref{eq:match-system} by \(D_n^0,C_n^0\). Set \(H_K=FJK=Jk_F\). Upon adding \(X_{n+1}=\eta\), we obtain
\begin{equation}\label{eq:match-next}
\left\{\begin{aligned}
D_n&=D_n^0+K\cdot F^{-1}\partial_\theta\eta,\\
C_n&=C_n^0+\partial_\theta\bigl[H_K\cdot(\rho_0\eta_{tt}+H\eta)\bigr].
\end{aligned}\right.
\end{equation}
Both expressions are independent of \(\langle\eta\rangle\) and of all higher-order coefficients.
\end{lemma}

\begin{proof}
In \eqref{eq:match-coeff}, \(a+b=n+1\) implies \(a,b\leq n\). The terms involving phase derivatives in \(b_{\mathrm v,n+1},b_{\mathrm m,n+1}\) are parallel to \(JK,K\), respectively, so they vanish in \eqref{eq:match-system}. Thus the only contribution to \(D_n\) is \(K\cdot F^{-1}\partial_\theta\eta\). Using \(\curl_y(K\varphi)=-JK\cdot\nabla_y\varphi\) and \eqref{eq:match-linear}, we find
\[
\begin{aligned}
C_n-C_n^0
&=\curl_y\bigl(-K(f\cdot\partial_\theta\eta)\bigr)+JK\cdot\partial_\theta(\mathcal N\eta)\\
&=\partial_\theta\bigl[JK\cdot(\nabla_y(f\cdot\eta)+\mathcal N\eta)\bigr]\\
&=\partial_\theta\bigl[H_K\cdot(\rho_0\eta_{tt}+H\eta)\bigr].
\end{aligned}
\]
\end{proof}

\begin{proposition}[Determination of the expansion coefficients order by order]\label{prop:match-recursion}
Given \(X_1\) as in \eqref{eq:launch-row}, one can determine \(X_2,\ldots,X_D\) successively so that \eqref{eq:match-system} holds and
\begin{equation}\label{eq:match-zero}
X_n(0,y,\theta)=0\quad(1\leq n\leq D),\qquad
\langle X_1\rangle=\langle X_D\rangle=0 .
\end{equation}
\end{proposition}

\begin{proof}
For \(n=0\), \(D_0^0=C_0^0=0\). Since \(X_1=H_K \mu\Psi\), \eqref{eq:match-next}, \eqref{eq:scalar-jacobi} and \eqref{eq:launch-ode} give
\[
D_0=(K\cdot JK)\mu\Psi'=0,\qquad
C_0=-\rho_0(L_K\mu)\Psi'=0.
\]

\proofstep{The mean at order \(n\).}
Suppose \(1\leq n<D\) and that \(X_1,\ldots,X_{n-1}\) and \(\bar X_n\) are known.
Temporarily set \(\langle X_n\rangle=0\) and all higher-order coefficients to zero. Denote the resulting expressions in \eqref{eq:match-coeff} by \(b_{\mathrm v,n}^0,b_{\mathrm m,n}^0\). Restoring the mean gives
\begin{equation}\label{eq:match-averages}
\langle b_{\mathrm v,n}\rangle=\langle b_{\mathrm v,n}^0\rangle+F^{-1}\langle X_n\rangle,\qquad
\langle b_{\mathrm m,n}\rangle=\langle b_{\mathrm m,n}^0\rangle+\mathcal N\langle X_n\rangle .
\end{equation}
Indeed, the quadratic terms involving \(X_n\) occur only in the sums with \(a+b=n+1\). If \(\partial_\theta\) acts on the mean, the term vanishes. Otherwise the other factor is a phase derivative and has zero mean.

Set
\begin{equation}\label{eq:match-mean}
\left\{\begin{aligned}
v_n&=-\Pi\langle b_{\mathrm v,n}^0\rangle,\qquad \langle X_n\rangle=F(v_n+q_n),\\
L_Xq_n&=-\mathbb P\bigl[\langle b_{\mathrm m,n}^0\rangle+\mathcal N(Fv_n)\bigr],\\
\Div_y q_n&=0,\qquad q_n(0)=q_n(T)=0 .
\end{aligned}\right.
\end{equation}
Since \(X\) is an exact solution, \(E_X=0\). Thus \eqref{eq:step-action} and \eqref{eq:vector-inverse} determine \(q_n\) uniquely.
By \eqref{eq:match-linear}, \(\mathbb P\mathcal N(Fq_n)=L_Xq_n\). Together with \eqref{eq:match-averages}, this gives
\[
\langle b_{\mathrm v,n}\rangle=\mathbb P\langle b_{\mathrm v,n}^0\rangle+q_n,\qquad
\mathbb P\langle b_{\mathrm m,n}\rangle=0 .
\]
The first expression is divergence-free, and the second identity implies \(\langle b_{\mathrm m,n}\rangle\in G\). Averaging \eqref{eq:match-system} now gives
\begin{equation}\label{eq:match-source-mean}
\langle D_n^0\rangle=\Div_y\langle b_{\mathrm v,n}\rangle=0,\qquad
\langle C_n^0\rangle=\curl_y\langle b_{\mathrm m,n}\rangle=0 .
\end{equation}
For \(n=1\) the linear oscillatory terms have zero mean. For the quadratic terms we have
\[
\langle\Psi\Psi'\rangle=[\Psi^2]_0^1/2=0,\qquad
\langle b_{\mathrm v,1}^0\rangle=\langle b_{\mathrm m,1}^0\rangle=0.
\]
Thus \(v_1=q_1=0\), in agreement with \eqref{eq:launch-row}.

\proofstep{The oscillatory part at order \(n+1\).}
In \eqref{eq:match-next}, \(D_n^0,C_n^0\) are already determined by the full coefficients through order \(n\). Set
\begin{equation}\label{eq:match-normal}
b_{n+1}=-\frac{FK}{|K|^2}\mathcal J_\theta D_n^0,\qquad
\bar X_{n+1}=b_{n+1}+H_Ku_{n+1}.
\end{equation}
By \eqref{eq:match-source-mean},
\[
K\cdot F^{-1}\partial_\theta b_{n+1}=-D_n^0,\qquad K\cdot F^{-1}H_K=0,
\]
so \(D_n=0\). By \eqref{eq:scalar-jacobi},
\[
C_n=\partial_\theta\left[\mathcal J_\theta C_n^0
+H_K\cdot(\rho_0 b_{n+1,tt}+H b_{n+1})-\rho_0 L_Ku_{n+1}\right].
\]
We therefore take
\begin{equation}\label{eq:match-tangent-ode}
\left\{\begin{aligned}
L_Ku_{n+1}&=a_0\bigl[\mathcal J_\theta C_n^0
+H_K\cdot(\rho_0 b_{n+1,tt}+H b_{n+1})\bigr],\\
u_{n+1}(0)&=u_{n+1}(T)=0 .
\end{aligned}\right.
\end{equation}
By \eqref{eq:scalar-inverse}, this problem has a unique solution. The right-hand side has zero mean, so
\[
L_K\langle u_{n+1}\rangle=0,\qquad
\langle u_{n+1}\rangle(0)=\langle u_{n+1}\rangle(T)=0.
\]
Hence \(\langle u_{n+1}\rangle=0\), and substitution into \eqref{eq:match-normal} gives \(C_n=0\).

\proofstep{Initial values and the final order.}
If all known terms vanish initially, so do their spatial and phase derivatives. By \eqref{eq:match-coeff} and \eqref{eq:match-mean},
\[
b_{\mathrm v,n}^0(0)=0,\qquad v_n(0)=q_n(0)=0,\qquad X_n(0)=0 .
\]
Likewise, in the computation of \(D_n^0\), both \(b_{\mathrm v,n},b_{\mathrm v,n+1}\) vanish at \(t=0\), so \(D_n^0(0)=0\).
It follows from \eqref{eq:match-normal} and \eqref{eq:match-tangent-ode} that \(\bar X_{n+1}(0)=0\).
Continue the recursion through \(n=D-1\). By \eqref{eq:match-next}, \(\langle X_D\rangle\) does not affect any of the equations already solved. Setting it to zero gives \eqref{eq:match-zero}.
\end{proof}

\begin{proposition}[Estimates for the coefficients of the finite expansion]\label{prop:match-rows}
Use the norms in \eqref{eq:launch-norm}. For any prescribed orders of differentiation, one can choose common radii \(r_y,r_\theta>0\) such that \(r_y^{-1}+r_\theta^{-1}\leq\overline M_i\) and
\begin{equation}\label{eq:match-rows}
\begin{aligned}
&\|X_n\|_*+\|\bar X_n\|_{*,W_g}\leq\overline M_i,\qquad
\operatorname{supp}_y\bar X_n\subset B_{r_s}(y_*)\quad(1\leq n\leq D),\\
&\left\|\langle X^h\rangle\right\|_*\leq\overline M_i h^2,\qquad
\|\bar X^h\|_{*;\,[0,t_p]}\leq\overline M_i h e^{-cN^{3/4}} .
\end{aligned}
\end{equation}
The time interval in the subscript on the second line indicates restriction of the norm to that interval.
\end{proposition}

\begin{proof}
By \eqref{eq:launch-row} and \eqref{eq:launch-weighted}, the leading term satisfies the first line. To estimate the mean, apply Jensen's inequality to the time and space derivatives. Since \(\partial_\theta\mathcal J_\theta u=\bar u\), integration over a period controls the zeroth-order norm of the primitive, and positive-order derivatives require only derivatives of \(\bar u\) of one order less. Both operations commute with time and space differentiation and with multiplication by \(W_g^{-1}\).

Setting \(X_{n+1}\) and all higher-order coefficients to zero in \eqref{eq:match-system} and using \eqref{eq:match-source-mean}, we may write
\[
\begin{aligned}
D_n^0&=\Div_y\bar b_{\mathrm v,n}+K\cdot\partial_\theta b_{\mathrm v,n+1},\\
C_n^0&=\curl_y\bar b_{\mathrm m,n}+JK\cdot\partial_\theta b_{\mathrm m,n+1}.
\end{aligned}
\]
Substitute \(X_a=\langle X_a\rangle+\bar X_a\). Terms containing only means have zero oscillatory part and zero phase derivative, so each remaining product contains at least one oscillatory factor.
Apply \eqref{eq:step-product} at scale \(1\), placing the weight \(W_g^{-1}\) on that factor. If both factors are oscillatory, use \(W_g^2\leq W_g\).

Let \(M_{X,n}\) be the maximum, over the first \(n\) orders, of the sum of the norms in the first line of \eqref{eq:match-rows}. By \eqref{eq:match-coeff}, \eqref{eq:match-normal} and \eqref{eq:match-tangent-ode}, we obtain successively
\[
\begin{aligned}
\|D_n^0\|_{*,W_g;\ell+2}+\|C_n^0\|_{*,W_g;\ell}
&\leq\overline M_i(1+M_{X,n})^2,\\
\|b_{n+1}\|_{*,W_g;\ell+2}+\|u_{n+1}\|_{*,W_g;\ell+2}
&\leq\overline M_i(1+M_{X,n})^2 .
\end{aligned}
\]
On the right, \(M_{X,n}\) includes time derivatives through order \(\ell+2\): \(D_n^0\) involves no time derivatives and \(C_n^0\) involves at most two. The second line uses \eqref{eq:launch-weighted}. By uniqueness for the scalar equation,
\[
y\notin\operatorname{supp}\chi\quad\Longrightarrow\quad D_n^0=C_n^0=0
\quad\Longrightarrow\quad b_{n+1}=u_{n+1}=0.
\]

In determining the mean at order \(n+1\), the linear oscillatory terms in \eqref{eq:match-coeff} average to zero. In every quadratic term involving \(\bar X_{n+1}\), the other factor comes from \(X_1\). By \eqref{eq:match-mean}, \eqref{eq:vector-inverse} and \eqref{eq:step-projections},
\[
\begin{aligned}
\|\langle X_{n+1}\rangle\|_{*;\ell+2}
&\leq\overline M_i\bigl(\|\langle b_{\mathrm v,n+1}^0\rangle\|_{*;\ell+2}
+\|\langle b_{\mathrm m,n+1}^0\rangle\|_{*;\ell}\bigr)\\
&\leq \overline M_i\bigl((1+M_{X,n})^2+\|\bar X_{n+1}\|_{*;\ell+2}\bigr).
\end{aligned}
\]
First estimate the mean in \(L^2\), then take two extra spatial derivatives and use \(H^2\subset L^\infty\) to obtain a uniform bound. At the final order the mean is set to zero. Using \eqref{eq:step-shrink} and \eqref{eq:step-higher}, we work backwards from the final order to determine how many extra derivatives to reserve at each stage. Shrinking the radii successively, we obtain
\[
M_{X,1}\leq\overline M_i,\qquad M_{X,n+1}\leq\overline M_i(1+M_{X,n})^2 .
\]
Since \(D\) is fixed, after finitely many steps both \(M_{X,D}\) and the reciprocals of the radii are still bounded by polynomials of the form \eqref{eq:step-cost}.
By \eqref{eq:match-zero}, the mean starts at order \(h^2\). Combining this with the exponential bound on \([0,t_p]\) from \eqref{eq:launch-weight} and \eqref{eq:launch-weighted} gives \eqref{eq:match-rows}.
\end{proof}

\begin{lemma}[Gradient representation of the lower-order terms]\label{lem:match-gradient}
Fix \(t\). If the vector-valued polynomial \(A\) satisfies
\[
A(h)=\sum_{n=0}^{2D}h^n A_n,\quad A_n\in C^\infty(\R/\mathbb Z;H^\infty(\R^2)),\quad
[h^n]\curl_h A=0\quad(-1\leq n<D),
\]
then there exist periodic functions \(\phi_0,\ldots,\phi_{D-1}\) and \(g_n\in G\) such that
\begin{equation}\label{eq:match-gradient}
A(h)=\sum_{n=0}^{D-1}\bigl[h^n g_n+\nabla_h(h^{n+1}\phi_n)\bigr]
+h^D\left(\sum_{n=D}^{2D}h^{n-D}A_n-\nabla_y\phi_{D-1}\right).
\end{equation}
\end{lemma}

\begin{proof}
Set \(\phi_{-1}=0\). After the first \(n\) terms have been subtracted, the lowest possible order of the remainder is \(n\). Denote its coefficient \(A_n-\nabla_y\phi_{n-1}\) by \(R_n\). Each term subtracted has zero \(\curl_h\). Taking the coefficient of order \(n-1\) in the curl of the remainder and the mean of the coefficient of order \(n\), we get
\[
JK\cdot\partial_\theta R_n=0,\qquad
\curl_y\langle R_n\rangle=0.
\]
Since \(\langle\phi_{n-1}\rangle=0\), we have \(g_n=\langle R_n\rangle=\langle A_n\rangle\in L^2\). At each nonzero frequency its Fourier transform is parallel to the frequency vector. Hence \(\Pi g_n=g_n\), that is, \(g_n\in G\).
The first identity gives \(JK\cdot\bar R_n=0\). Take
\[
\phi_n=\mathcal J_\theta\left(\frac{K\cdot R_n}{|K|^2}\right),
\qquad K\partial_\theta\phi_n=\bar R_n .
\]
Then
\[
h^ng_n+\nabla_h(h^{n+1}\phi_n)=h^nR_n+h^{n+1}\nabla_y\phi_n .
\]
Subtracting this expression cancels the term of order \(n\). Continuing through \(n=D-1\) yields \eqref{eq:match-gradient}.
\end{proof}

\begin{proposition}[Approximate solution after phase substitution]\label{prop:match-errors}
Let \(\widehat X\) be the map in \eqref{eq:match-trial} with coefficients given by Proposition~\ref{prop:match-recursion}. Then \(\widehat X(0,y)=y\). Write \(D_a=\det F_a\). For some common radius \(r_*\geq h\underline M_i\), there exist \(R_d,R_m\) and \(\nabla_y\Phi\in G\) such that
\begin{equation}\label{eq:match-errors}
\begin{aligned}
&D_a-1=\Div_y R_d,\qquad \rho_0 F_a^T\widehat X_{tt}=\nabla_y\Phi+R_m,\\
&\|R_d\|_{\mathcal X_{s,\ell+2}}+\|D_a-1\|_{\mathcal M_{s,\ell+2}}
+\|R_m\|_{\mathcal X_{s,\ell}}
+\|\curl_y(\rho_0 F_a^T\widehat X_{tt})\|_{\mathcal X_{s,\ell}}
\leq\overline M_i h^D .
\end{aligned}
\end{equation}
Moreover,
\begin{equation}\label{eq:match-principal}
\begin{aligned}
F_{\rm pr}&=F\bigl[I_2+\mu\Psi'(\theta_h)\,JK\otimes K\bigr],
\qquad \det F_{\rm pr}=1,\\
F_{\rm pr}^{-1}&=\bigl[I_2-\mu\Psi'(\theta_h)\,JK\otimes K\bigr]F^{-1},\\
\|F_a-F_{\rm pr}\|_{\mathcal M_{s,\ell+2}}
&+\|\widehat X-X\|_{\mathcal M_{s,\ell+2}}
+\|\widehat X-X\|_{\mathcal X_{s,\ell+2}}
\leq\overline M_i h .
\end{aligned}
\end{equation}
With the truncation order \(D\) fixed, the estimates also hold at any prescribed higher finite order of spatial differentiation. In particular, one may replace \(s\) by \(s+6\) in the norms.
\end{proposition}

\begin{proof}
The initial value follows from \eqref{eq:match-zero}. For a periodic function \(u\), the chain rule gives
\[
\nabla_y E_hu=E_h\nabla_hu,\qquad
h\nabla_y E_hu=E_h(h\nabla_yu+K\partial_\theta u)
\]
where the second identity is written for a scalar function. By \eqref{eq:match-flux},
\begin{equation}\label{eq:match-eval}
D_a-1=E_h(\Div_hb_{\mathrm v}),\qquad
\rho_0 F_a^T\widehat X_{tt}=E_h b_{\mathrm m},\qquad
\curl_y E_h b_{\mathrm m}=E_h(\curl_h b_{\mathrm m}).
\end{equation}

Since \(\curl_h(Jb_{\mathrm v})=\Div_h b_{\mathrm v}\), it follows from \eqref{eq:match-system} that \(b_{\mathrm m},Jb_{\mathrm v}\) both satisfy the hypotheses of Lemma~\ref{lem:match-gradient}.
For \(A=b_{\mathrm m},Jb_{\mathrm v}\), denote the last term in \eqref{eq:match-gradient} after phase substitution by
\[
R(A)=h^D E_h\left(\sum_{n=D}^{2D}h^{n-D}A_n-\nabla_y\phi_{D-1}\right).
\]
Then
\[
E_h A-R(A)=\sum_{n=0}^{D-1}
\bigl[h^n g_n+h^{n+1}\nabla_y(E_h\phi_n)\bigr]\in G.
\]
Here the \(\phi_n\) are obtained by finitely many spatial differentiations and periodic integrations, so \eqref{eq:match-rows} and \eqref{eq:step-eval} give \(E_h\phi_n\in H^1(\R^2)\).
Set
\[
R_m=R(b_{\mathrm m}),\qquad R_d=-JR(Jb_{\mathrm v}).
\]
Then \(E_h b_{\mathrm m}-R_m\in G\) can be written as \(\nabla_y\Phi\), while \(E_hb_{\mathrm v}-R_d\) is \(-J\) times an element of the closed gradient space and hence is divergence-free. Together with \eqref{eq:match-eval}, this gives the first line of \eqref{eq:match-errors}. In particular, by \eqref{eq:step-projections},
\[
D_a(0)=1\quad\Longrightarrow\quad\Div_y R_d(0)=0
\quad\Longrightarrow\quad\Pi R_d(0)=0.
\]

By \eqref{eq:step-nominal}, \eqref{eq:step-higher}, \eqref{eq:match-coeff} and \eqref{eq:match-rows}, every term to which \(E_h\) is applied in the two representations is bounded by \(\overline M_i\) in the required fixed-order norms. The volume term requires only \(\ell+2\) time derivatives. The momentum term already contains two time derivatives, so we may take a further \(\ell\). Applying \eqref{eq:step-eval} gives the required \(h^D\) bound.

For the divergence and curl, \eqref{eq:match-fast} and \eqref{eq:match-system} give directly
\[
\begin{aligned}
\Div_hb_{\mathrm v}&=\sum_{n=D}^{2D}h^n(\Div_yb_{\mathrm v,n}+K\cdot\partial_\theta b_{\mathrm v,n+1}),\\
\curl_h b_{\mathrm m}&=\sum_{n=D}^{2D}h^n(\curl_y b_{\mathrm m,n}+JK\cdot\partial_\theta b_{\mathrm m,n+1}).
\end{aligned}
\]
Each expression in parentheses adds just one spatial or phase derivative. Applying \eqref{eq:step-eval} and \eqref{eq:match-eval} gives the second line of \eqref{eq:match-errors}. Canceling the lower-order coefficients in the periodic variable before substituting the phase avoids any loss of powers of \(h\) upon differentiation.

Finally, differentiating \eqref{eq:match-trial} and using \eqref{eq:launch-row}, we obtain
\[
\begin{aligned}
F_a&=F+E_h(\partial_\theta X_1\otimes K)
 +\sum_{n=1}^D h^n E_h\nabla_y X_n
 +\sum_{n=2}^D h^{n-1}E_h(\partial_\theta X_n\otimes K),\\
E_h(\partial_\theta X_1\otimes K)&=\mu\Psi'(\theta_h)F(JK\otimes K).
\end{aligned}
\]
Since \(K\cdot JK=0\), we have \((JK\otimes K)^2=0\) and \(\det(I_2+cJK\otimes K)=1\).
Each term in the last two sums contains at least one factor of \(h\). Thus \eqref{eq:match-rows} and \eqref{eq:step-eval} yield \eqref{eq:match-principal}.
\end{proof}

\subsection{The area-preserving correction and the resulting action}\label{subsec:repair}

By \eqref{eq:match-errors}, \(D_a-1=\Div_y R_d\). To remove this error, we first compute the quadratic term in the determinant associated with a perturbation \(F_a v\) of \(\widehat X\).

\begin{lemma}[Quadratic term in the determinant]\label{lem:repair-T}
Fix an integer \(s'\geq s\) and suppose that the matrix field \(A\) satisfies \(\|A\|_{\mathcal M_{s',\ell+2}}\leq\overline M_i\). For vector fields \(v,z\in\mathcal X_{s',\ell+2}\), set \(u=Av\), \(\widetilde u=Az\), and define
\begin{equation}\label{eq:repair-flux}
\begin{aligned}
\mathcal T_A(v,z)
&=-\tfrac12\Pi\bigl(u_1J\nabla_y \widetilde u_2+\widetilde u_1J\nabla_y u_2\bigr),\\
\mathcal T_A(v)&=\mathcal T_A(v,v).
\end{aligned}
\end{equation}
Then \(\mathcal T_A(v)(t)\in G\) and
\begin{equation}\label{eq:repair-T}
\begin{aligned}
\mathcal T_A(v)&=\nabla_y\Delta_y^{-1}\det\nabla_y(Av),\\
\|\mathcal T_A(v,z)\|_{\mathcal X_{s',\ell+2}}
&\leq\overline M_i h^{-2}\|v\|_{\mathcal X_{s',\ell+2}}\|z\|_{\mathcal X_{s',\ell+2}} .
\end{aligned}
\end{equation}
At low frequencies the first expression is defined by \eqref{eq:repair-flux}.
\end{lemma}

\begin{proof}
The mixed partial derivatives cancel, giving
\[
-\Div_y(u_1J\nabla_y \widetilde u_2)
=\partial_{y_1}u_1\,\partial_{y_2}\widetilde u_2
-\partial_{y_2}u_1\,\partial_{y_1}\widetilde u_2 .
\]
Setting \(\widetilde u=u\) and using \(\Div_y\Pi=\Div_y\) gives the first identity. For the zeroth-order term, \eqref{eq:step-product} gives
\[
\begin{aligned}
\|u_1J\nabla_y \widetilde u_2\|_{\mathcal X_{0,\ell+2}}
&\lesssim\|u_1\|_{\mathcal M_{0,\ell+2}}\|\nabla_y \widetilde u_2\|_{\mathcal X_{0,\ell+2}}\\
&\lesssim h^{-2}\|u\|_{\mathcal X_{s',\ell+2}}\|\widetilde u\|_{\mathcal X_{s',\ell+2}}.
\end{aligned}
\]
The same bound holds with \(u,\widetilde u\) interchanged. Since \(\Pi\) is an orthogonal projection and commutes with differentiation, this bounds \(\mathcal T_A(v,z)\) in \(\mathcal X_{0,\ell+2}\). If \(U(t)\in G\), then \(|\zeta|\,|\widehat U|=|\zeta\cdot\widehat U|\). Applying Plancherel's identity and summing over the orders of differentiation, we obtain
\[
\|U\|_{\mathcal X_{s',\ell+2}}
\lesssim\|U\|_{\mathcal X_{0,\ell+2}}
+h\|\Div_yU\|_{\mathcal X_{s'-1,\ell+2}} .
\]
Take \(U=\mathcal T_A(v,z)\). The divergence formula and \eqref{eq:step-product} give
\[
\begin{aligned}
h\|\Div_y U\|_{\mathcal X_{s'-1,\ell+2}}
&\lesssim h\,h^{-1}\|\nabla_yu\|_{\mathcal X_{s'-1,\ell+2}}
                 \|\nabla_y \widetilde u\|_{\mathcal X_{s'-1,\ell+2}}\\
&\lesssim h^{-2}\|u\|_{\mathcal X_{s',\ell+2}}\|\widetilde u\|_{\mathcal X_{s',\ell+2}} .
\end{aligned}
\]
The multiplier bound for \(A\) now yields \eqref{eq:repair-T}.
\end{proof}

\begin{proposition}[Area-preserving correction]\label{prop:repair-volume}
For sufficiently small \(h\), there exists \(Z=\widehat X+F_a v\) with \(v(t)\in G\) such that
\begin{equation}\label{eq:repair-volume}
\begin{aligned}
Z(0,y)&=y,\qquad \det F_Z=1,\qquad F_Z=\nabla_y Z,\\
\|Z-\widehat X\|_{\mathcal X_{s+6,\ell+2}}&\leq\overline M_i h^D,\qquad
\|F_Z-F_a\|_{\mathcal M_{s+3,\ell+2}}\leq\overline M_i h^{D-2}.
\end{aligned}
\end{equation}
Each \(Z(t,\cdot)\) is a diffeomorphism of \(\R^2\).
\end{proposition}

\begin{proof}
Choose spatial order \(s+6\) in \eqref{eq:match-errors} and \eqref{eq:match-principal}. By \eqref{eq:step-product},
\begin{equation}\label{eq:repair-input}
\begin{aligned}
\|F_a\|_{\mathcal M_{s+6,\ell+2}}&\leq\overline M_i,\\
\|R_d\|_{\mathcal X_{s+6,\ell+2}}+
\|D_a-1\|_{\mathcal M_{s+6,\ell+2}}&\leq\overline M_i h^D .
\end{aligned}
\end{equation}
The cofactor calculation in \eqref{eq:cofactor} shows that each column of \(\operatorname{adj}F_a\) is divergence-free, without assuming \(D_a=1\). Expanding the determinant in two dimensions gives
\begin{equation}\label{eq:repair-det}
\begin{aligned}
\det\nabla_y(\widehat X+F_a v)
&=D_a+\operatorname{tr}\bigl((\operatorname{adj}F_a)\nabla_y(F_a v)\bigr)
+\det\nabla_y(F_a v)\\
&=D_a+\Div_y(D_a v)+\det\nabla_y(F_a v).
\end{aligned}
\end{equation}
Here we used \((\operatorname{adj}F_a)F_a=D_aI_2\). Thus it suffices to solve
\begin{equation}\label{eq:repair-fixed}
v=-\Pi R_d-\Pi\bigl((D_a-1)v\bigr)-\mathcal T_{F_a}(v).
\end{equation}
Indeed, taking the divergence of \eqref{eq:repair-fixed} and substituting into \eqref{eq:repair-det} gives \(\det F_Z=1\).

Write \(\|\cdot\|=\|\cdot\|_{\mathcal X_{s+6,\ell+2}}\) for the moment and take \(r_v=2\overline M_i h^D\) so that \(\|\Pi R_d\|\leq r_v/2\). By symmetry and bilinearity,
\[
\mathcal T_{F_a}(v)-\mathcal T_{F_a}(z)=\mathcal T_{F_a}(v+z,v-z).
\]
By \eqref{eq:repair-T} and \eqref{eq:repair-input}, on the ball \(\|v\|\leq r_v\) the Lipschitz constant of the right-hand side of \eqref{eq:repair-fixed} is at most
\[
\overline M_i h^D+2\overline M_i h^{-2}r_v\leq\tfrac12 .
\]
Since its value at zero has norm at most \(r_v/2\), the right-hand side maps the closed ball into itself and takes values in the closed space of gradients. It therefore has a unique small fixed point. Since \(\Pi R_d(0)=0\), iterating \eqref{eq:repair-fixed} from zero gives \(v(0)=0\). By \eqref{eq:step-product},
\[
\|F_a v\|\leq\overline M_i r_v,\qquad
\|\nabla_y(F_a v)\|_{\mathcal M_{s+3,\ell+2}}\leq C h^{-2}\|F_a v\|.
\]
One spatial derivative and the two-dimensional Sobolev embedding each contribute a factor of \(h^{-1}\). This proves \eqref{eq:repair-volume}.

By \eqref{eq:step-higher}, \eqref{eq:match-trial}, \eqref{eq:match-rows}, and \eqref{eq:repair-volume}, \(Z(t,y)-y\) is bounded. Hence as \(|y|\to\infty\), we have \(|Z(t,y)|\to\infty\). Since \(\det F_Z=1\), \(Z(t,\cdot)\) is a proper local diffeomorphism. Its image is both open and closed, and it is a covering map onto \(\R^2\). The domain is connected and the target simply connected, so the covering has only one sheet.
\end{proof}

\begin{proposition}[Standard pressure and momentum error]\label{prop:repair-defect}
For \(Z\), take the standard pressure \(\pi_Z\) in Lagrangian coordinates and write as before
\[
f_Z=F_Z^{-T}\nabla_y\pi_Z,\qquad H_Z=(\nabla_y f_Z)F_Z^{-1},
\qquad E_Z=Z_{tt}+a_0 f_Z .
\]
There is a common radius \(r\geq h\underline M_i\) such that
\begin{equation}\label{eq:repair-defect}
\|E_Z\|_{\mathcal X_{s+3,\ell}}\leq\overline M_i h^D,\qquad
\|\nabla_y E_Z\|_{\mathcal M_{s,\ell}}\leq\overline M_i h^{D-2},
\end{equation}
and
\begin{equation}\label{eq:repair-coeff}
\begin{aligned}
&\|Z-y\|_{\mathcal X_{s,\ell+2}}+\|Z_t\|_{\mathcal M_{s,\ell+1}}
+\|F_Z\|_{\mathcal M_{s,\ell+2}}+\|F_Z^{-1}\|_{\mathcal M_{s,\ell+2}}\\
&\qquad+\|f_Z\|_{\mathcal X_{s,\ell}}+\|H_Z\|_{\mathcal M_{s,\ell}}
\leq\overline M_i .
\end{aligned}
\end{equation}
Relative to the leading term in \eqref{eq:match-principal} and the pressure gradient of the input flow, we have
\begin{equation}\label{eq:repair-leading}
\|F_Z-F_{\rm pr}\|_{C^1_tL^\infty_y}+
\|f_Z-f\|_{C^1_tL^\infty_y}\leq\overline M_i h .
\end{equation}
\end{proposition}

\begin{proof}
\proofstep{Change in momentum under the area-preserving correction.}
By \eqref{eq:step-higher}, \eqref{eq:match-principal}, \eqref{eq:repair-input}, and \eqref{eq:repair-volume}, using \(F_Z^{-1}=\operatorname{adj}F_Z\), we have
\[
\|Z-y\|_{\mathcal X_{s+6,\ell+2}}+
\|Z_t\|_{\mathcal M_{s+3,\ell+1}}+
\|F_Z\|_{\mathcal M_{s+3,\ell+2}}+
\|F_Z^{-1}\|_{\mathcal M_{s+3,\ell+2}}\leq\overline M_i.
\]

Set \(W_a=Z-\widehat X\). By \eqref{eq:match-errors}, we may write
\[
\rho_0 F_a^T\widehat X_{tt}=\nabla_y\Phi+R_m,\qquad \nabla_y\Phi\in G .
\]
Apply the product rule to the new term:
\[
(\nabla_y W_a)^T\rho_0\widehat X_{tt}
=\nabla_y(\rho_0\widehat X_{tt}\cdot W_a)
-\bigl(\nabla_y(\rho_0\widehat X_{tt})\bigr)^T W_a.
\]
Set \(\Phi_Z=\Phi+\rho_0\widehat X_{tt}\cdot W_a\). The added function belongs to \(H^1\), so \(\nabla_y\Phi_Z\in G\). Thus
\begin{equation}\label{eq:repair-momentum}
\begin{aligned}
\rho_0 F_Z^TZ_{tt}&=\nabla_y\Phi_Z+R_Z,\\
R_Z&=R_m-\bigl(\nabla_y(\rho_0\widehat X_{tt})\bigr)^TW_a
+\rho_0F_Z^T W_{a,tt}.
\end{aligned}
\end{equation}
Note that
\[
\nabla_y(\rho_0\widehat X_{tt})
=\rho_0\,\partial_t^2 F_a+\widehat X_{tt}\otimes\nabla_y\rho_0 .
\]
By \eqref{eq:repair-input} and \eqref{eq:match-principal}, the \(\mathcal M_{s+3,\ell}\) norm of the right-hand side is at most \(\overline M_i\). Thus the remainder in \eqref{eq:repair-momentum} requires no spatial derivatives of \(W_a\). By \eqref{eq:match-errors} and \eqref{eq:repair-volume},
\begin{equation}\label{eq:repair-rem}
\|R_Z\|_{\mathcal X_{s+3,\ell}}
\leq\|R_m\|_{\mathcal X_{s+3,\ell}}
+\overline M_i\|W_a\|_{\mathcal X_{s+3,\ell+2}}
\leq\overline M_i h^D .
\end{equation}

\proofstep{Eliminating the gradient by means of the standard pressure.}
For any area-preserving flow map \(U\), write \(F_U=\nabla_yU\), \(A_U=F_{U,t}F_U^{-1}\). By \eqref{eq:cofactor},
\[
\begin{aligned}
0=\partial_t\operatorname{tr}A_U
&=\operatorname{tr}\bigl((\nabla_y U_{tt})F_U^{-1}\bigr)-\operatorname{tr}(A_U^2)\\
&=\Div_y(F_U^{-1}U_{tt})-\operatorname{tr}(A_U^2).
\end{aligned}
\]
Let \(f_U\) be determined by the standard pressure for \(U\). By \eqref{eq:C-pressure}, \eqref{eq:f-Q-gradient}, and \eqref{eq:C-pressure-trace},
\begin{equation}\label{eq:repair-div}
\Div_y\bigl(F_U^{-1}(U_{tt}+a_0 f_U)\bigr)=0 .
\end{equation}
Take \(U=Z\). Multiplying \eqref{eq:repair-momentum} by \(a_0 F_Z^{-T}\) and adding \(a_0 f_Z\) gives
\begin{equation}\label{eq:repair-pressure}
\begin{aligned}
E_Z&=a_0 F_Z^{-T}\bigl(\nabla_y(\Phi_Z+\pi_Z)+R_Z\bigr),\\
\Div_y\bigl(C_Z\nabla_y(\Phi_Z+\pi_Z)\bigr)&=-\Div_y(C_ZR_Z),
\qquad C_Z=a_0 F_Z^{-1}F_Z^{-T}.
\end{aligned}
\end{equation}
Both gradients belong to \(G\), so uniqueness in \eqref{eq:step-elliptic} gives
\[
\nabla_y(\Phi_Z+\pi_Z)=-\mathcal E_Z(C_ZR_Z).
\]
Increase the spatial order in Proposition~\ref{prop:step-pressure} to \(s+3\). Applying \eqref{eq:step-elliptic} and \eqref{eq:repair-rem} at the reduced common radius, we obtain
\[
\|E_Z\|_{\mathcal X_{s+3,\ell}}\leq\overline M_i\|R_Z\|_{\mathcal X_{s+3,\ell}}
\leq\overline M_i h^D.
\]
By \eqref{eq:step-product}, \(\|\nabla_y E_Z\|_{\mathcal M_{s,\ell}}
\lesssim h^{-2}\|E_Z\|_{\mathcal X_{s+3,\ell}}\), which proves \eqref{eq:repair-defect}.

\proofstep{Multiplier bounds for the pressure and low-order comparison.}
From \(f_Z=\rho_0(E_Z-Z_{tt})\) and
\[
\nabla_y f_Z=\rho_0(\nabla_y E_Z-\partial_t^2 F_Z)
+(E_Z-Z_{tt})\otimes\nabla_y\rho_0 ,
\]
we obtain \(\|f_Z\|_{\mathcal X_{s,\ell}}+\|\nabla_y f_Z\|_{\mathcal M_{s,\ell}}\leq\overline M_i\). Multiplication by \(F_Z^{-1}\) gives \eqref{eq:repair-coeff}.

Since \(X_{tt}=-a_0 f\), we have
\[
F_Z-F_{\rm pr}=F_a-F_{\rm pr}+\nabla_yW_a,\qquad
f_Z-f=\rho_0\bigl(E_Z-W_{a,tt}-(\widehat X-X)_{tt}\bigr).
\]
For the first identity use \eqref{eq:match-principal} and \eqref{eq:repair-volume}. For the second, \eqref{eq:repair-defect} and \eqref{eq:repair-volume} give
\[
\|E_Z\|_{C^1_tL^\infty_y}+\|W_{a,tt}\|_{C^1_tL^\infty_y}\leq\overline M_i h^{D-1}.
\]
Applying the multiplier bound in \eqref{eq:match-principal} directly to the last term gives \eqref{eq:repair-leading}.
\end{proof}

In the ball \(B_{r_s}(y_*)\) containing the support in \eqref{eq:launch-support}, set
\begin{equation}\label{eq:repair-phase}
\alpha(y)=|\gamma_i|\chi(y)\max\{\Psi'(\theta_h(y)),0\}.
\end{equation}
By \eqref{eq:step-scales} and \eqref{eq:launch-phase}, \(P_{i,\alpha(y)}\) lies in the family of phases in \eqref{eq:phase-path}. Use the following reference data:
\begin{equation}\label{eq:repair-ref}
\begin{aligned}
&(F_{\rm ref},f_{\rm ref},G_{\rm ref},k_{\rm ref})\\
&\quad=\begin{cases}
(P_{i,\alpha(y)},f^{(j)}(\cdot,y_*),\nabla_y a_0(y_*),a_1 k_j),
& y\in B_{r_s}(y_*),\\
(F(\cdot,y),f(\cdot,y),\nabla_y a_0(y),k),& y\notin B_{r_s}(y_*) .
\end{cases}
\end{aligned}
\end{equation}

With \(G_{\rm ref}\) in place of the initial gradient, use \eqref{eq:action-frame} and \eqref{eq:action-definition} to define \(w_{\rm ref},D_{\rm ref}\). For \(Z\), define \(w_Z,D_Z\) by the same formulas, taking the vorticity to be the difference of the off-diagonal entries of \(A_Z=F_{Z,t}F_Z^{-1}\), the \(21\) entry minus the \(12\) entry.

\begin{proposition}[Action after the area-preserving correction]\label{prop:repair-action}
Suppose that \(e_c,e_s,d_\theta\) are sufficiently small, with a common upper bound of the form \(\overline M_0^{-1}\). For \(\overline M_i h\) sufficiently small, we have at the center
\begin{equation}\label{eq:repair-center}
\begin{aligned}
&\|F_Z(\cdot,y_*)-P_{i,|\gamma_i|}\|_{C^1(I)}
+\|f_Z(\cdot,y_*)-f^{(j)}(\cdot,y_*)\|_{C^1(I)}\\
&\qquad\leq \overline M_0 e_c+\overline M_i h .
\end{aligned}
\end{equation}
For every initial position \(y\),
\begin{equation}\label{eq:repair-small}
\|w_Z-w_{\rm ref}\|_{L^\infty(I)}
+T^2\|w_ZD_Z-w_{\rm ref}D_{\rm ref}\|_{L^\infty(I)}
\leq\frac{k_{\rm ref}}8\inf_I w_{\rm ref}.
\end{equation}
Consequently, setting \(k_Z=\frac38\min\{k,a_1 k_j\}\), we have
\begin{equation}\label{eq:repair-action}
\mathcal I_Z(v;I)\geq k_Z\int_I w_Z|v_t|^2\dd t
\quad (v\in H_0^1(0,T)),\qquad k_Z^{-1}\leq\overline M_i.
\end{equation}
\end{proposition}

\begin{proof}
\proofstep{Comparison inside the ball.}
By \eqref{eq:step-center} and \eqref{eq:launch-support},
\begin{equation}\label{eq:repair-support}
\begin{aligned}
&\|F(\cdot,y)-P_{i-1}\|_{C^1(I)}
+\|f(\cdot,y)-f^{(j)}(\cdot,y_*)\|_{C(I)}\\
&\qquad+|\nabla_y a_0(y)-\nabla_y a_0(y_*)|
\leq C(e_c+e_s).
\end{aligned}
\end{equation}
By \eqref{eq:stage-12}, \eqref{eq:stage-20}, and \eqref{eq:stage-40},
\[
|\nabla_y a_0(y_*)|\geq\lambda^2/|H_1|\geq\lambda^2/(2B).
\]
Thus we may choose \(e_s\) sufficiently small that \(|\nabla_y a_0(y)|\geq\lambda^2/(4B)\) throughout the ball.

Set \(\psi=\Psi'(\theta_h(y))\). If \(\psi\geq0\), then \(\gamma_i\chi\psi=(-1)^{i+1}\alpha(y)\); if \(\psi<0\), then \(\alpha(y)=0\) and \(|\psi|\leq4d_\theta\). By \eqref{eq:step-nominal} and \eqref{eq:launch-compare},
\[
\|\mu\psi-(-1)^{i+1}\alpha(y)\mu_i\|_{C^1(I)}
\leq\overline M_0(e_c+e_s+d_\theta).
\]
By \eqref{eq:stage-45}, \eqref{eq:phase-path}, and \eqref{eq:match-principal},
\[
\begin{aligned}
F_{\rm pr}-P_{i,\alpha(y)}
&=(F-P_{i-1})(I_2+\mu\psi JK\otimes K)\\
&\quad+P_{i-1}\bigl(\mu\psi-(-1)^{i+1}\alpha(y)\mu_i\bigr)JK\otimes K.
\end{aligned}
\]
Taking the \(C^1(I)\) norm and using \eqref{eq:repair-leading}, we obtain
\begin{equation}\label{eq:repair-in}
\begin{aligned}
&\|F_Z-F_{\rm ref}\|_{C^1(I)}+\|f_Z-f_{\rm ref}\|_{C(I)}
+|\nabla_y a_0(y)-G_{\rm ref}|\\
&\qquad\leq\overline M_0(e_c+e_s+d_\theta)+\overline M_i h.
\end{aligned}
\end{equation}
At \(y_*\), we have \(\chi=\psi=1\). By \eqref{eq:step-center} and \eqref{eq:launch-compare},
\[
\|\mu(\cdot,y_*)-\gamma_i\mu_i\|_{C^1(I)}
+\|f(\cdot,y_*)-f^{(j)}(\cdot,y_*)\|_{C^1(I)}\leq\overline M_0 e_c .
\]
Substituting this bound above and using \eqref{eq:repair-leading} gives \eqref{eq:repair-center}.

By \eqref{eq:stage-15}, \eqref{eq:stage-39}, \eqref{eq:stage-40}, and \eqref{eq:step-nominal}, we may take \(M_P=\overline M_0\) in Lemma~\ref{lem:phase-matrix-transfer}. By \eqref{eq:phase-coeff-error} and \eqref{eq:repair-in}, the left-hand side of \eqref{eq:repair-small} is bounded by the first expression below, and we also have the indicated lower bound:
\[
\overline M_0(e_c+e_s+d_\theta)+\overline M_i h,
\qquad k_{\rm ref}\inf_I w_{\rm ref}\geq\underline M_0.
\]
Here we used \eqref{eq:phase-old-cost} and \(T\leq t_c+\tau\leq B+1\). Choosing first \(e_c,e_s,d_\theta\) and then \(h\) sufficiently small gives \eqref{eq:repair-small} inside the ball.

\proofstep{Comparison outside the ball.}
Here \(\mu=0\), so \(F_{\rm pr}=F\). By \eqref{eq:repair-leading},
\[
\|F_Z-F\|_{C^1(I)}+\|f_Z-f\|_{C(I)}\leq\overline M_i h .
\]
The two sets of data have the same initial gradient \(\nabla_y a_0(y)\). If it vanishes, take \(e=e_1\) in both cases. By \eqref{eq:step-higher} and \eqref{eq:repair-leading}, we may take \(M_P=\overline M_i\) in Lemma~\ref{lem:phase-matrix-transfer}. Then \eqref{eq:phase-coeff-error} gives
\[
\|w_Z-w\|_\infty+T^2\|w_ZD_Z-wD_X\|_\infty\leq\overline M_i h .
\]
Since \(k\inf_I w\geq\underline M_i\), this proves \eqref{eq:repair-small} outside the ball as well.

By \eqref{eq:phase-global} inside the ball and \eqref{eq:step-action} outside it, the reference action satisfies \eqref{eq:phase-compare} with \(a=k_{\rm ref}\) and \(H=0\). In view of \eqref{eq:repair-small}, Lemma~\ref{lem:phase-stable} gives \eqref{eq:repair-action}.
\end{proof}

By \eqref{eq:repair-defect} and \eqref{eq:repair-action}, we may take \(h\) sufficiently small that
\[
\overline M_i\|\nabla_y E_Z\|_\infty\leq\tfrac12 k_Z\underline M_i.
\]
The coefficient in \eqref{eq:vector-positive} is then at least \(\tfrac12 k_Z\underline M_i\). Since \eqref{eq:repair-action} gives \(k_Z^{-1}\leq\overline M_i\), increasing \(C\) in \eqref{eq:step-cost} yields the required positive lower bound.

In view of \eqref{eq:repair-coeff}, we can apply \eqref{eq:vector-inverse} to \(Z\). Reducing the common radius once more to some \(r\geq h\underline M_i\), we obtain
\begin{equation}\label{eq:repair-inverse}
\|L_Z^{-1}\boldsymbol b\|_{\mathcal X_{s,\ell+2}}\leq\overline M_i\|\boldsymbol b\|_{\mathcal X_{s,\ell}},
\qquad
\|\mathbb P F_Z^T\rho_0 E_Z\|_{\mathcal X_{s,\ell}}\leq\overline M_i h^D,
\end{equation}
where \(\boldsymbol b\) is a divergence-free vector field.

\subsection{Exact correction for the inhomogeneous incompressible Euler equations}\label{subsec:correct}

As before, take \(s=m+4,\ \ell=m,\ m\geq6,\ D\geq s+5\), and fix a common radius for \eqref{eq:step-elliptic}, \eqref{eq:step-divcurl}, and \eqref{eq:repair-inverse}. Below, \(\|\cdot\|_{k,l}\) denotes the \(\mathcal X_{k,l}\) norm and \(\mathrm d\) denotes differentiation with respect to the correction variable.

\begin{lemma}[Area-preserving correction with both endpoints fixed]\label{lem:correct-chart}
Let \(q\in\mathcal X_{s,\ell+2}\) satisfy \(\Div_y q=0\) and \(q(0)=q(T)=0\). If \(\|q\|_{s,\ell+2}\leq h^2/(16\overline M_i)\), then the system
\begin{equation}\label{eq:correct-chart}
\left\{\begin{aligned}
Y(q)&=Z+F_Z(q+v(q)),\\
v(q)&=-\mathcal T_{F_Z}(q+v(q)),\qquad v(q)(t)\in G
\end{aligned}\right.
\end{equation}
uniquely determines \(v(q)\) near zero. Each \(Y(q)(t,\cdot)\) is an area-preserving diffeomorphism, and
\[
Y(q)(0)=Z(0),\qquad Y(q)(T)=Z(T).
\]
The map \(q\mapsto Y(q)-Z\) is twice continuously differentiable in \(\mathcal X_{s,\ell+2}\), with
\begin{equation}\label{eq:correct-chart-bounds}
\begin{aligned}
\|v(q)\|_{s,\ell+2}&\leq2\overline M_i h^{-2}\|q\|_{s,\ell+2}^2,\qquad
\mathrm dY(0)[z]=F_Zz,\\
\|Y(q)-Z\|_{s,\ell+2}&\leq\overline M_i\|q\|_{s,\ell+2},\qquad
\|\mathrm dY(q)\|\leq\overline M_i,\quad
\|\mathrm d^2Y(q)\|\leq\overline M_i h^{-2}.
\end{aligned}
\end{equation}
\end{lemma}

\begin{proof}
Suppress the norm subscripts for now and write \(\mathcal T=\mathcal T_{F_Z}\), \(M_h=\overline M_i h^{-2}\). By \eqref{eq:repair-T}, the symmetric bilinear polarization of \(\mathcal T\) has norm at most \(M_h\). In the closed subspace defined by \(v(t)\in G\) and \(v(0)=v(T)=0\), if \(\|v\|,\|\widetilde v\|\leq2M_h\|q\|^2\), then
\[
\begin{aligned}
\|q+v\|&\leq(1+2M_h\|q\|)\|q\|\leq\tfrac98\|q\|,\\
\|\mathcal T(q+v)\|&\leq M_h(9/8)^2\|q\|^2\leq2M_h\|q\|^2,\\
\|\mathcal T(q+v)-\mathcal T(q+\widetilde v)\|
&\leq\tfrac94M_h\|q\|\|v-\widetilde v\|\leq\tfrac12\|v-\widetilde v\|.
\end{aligned}
\]
Since \(\mathcal T\) acts pointwise in time and \(\mathcal T(0)=0\), these bounds give a unique small fixed point vanishing at both endpoints. Write \(z=q+v\). Setting \(\widehat X=Z,\ D_a=1\) in \eqref{eq:repair-det} and using \eqref{eq:repair-T}, we obtain
\[
\det\nabla_yY=1+\Div_y z+\Div_y\mathcal T(z)
=1+\Div_y q=1.
\]
Since \(Y-y\) is bounded, the argument in the proof of \eqref{eq:repair-volume} shows that the flow map is a global diffeomorphism.

Since \(\|\mathrm d\mathcal T(z)\|\leq2M_h\|z\|<1/2\), the inverse of \(\mathrm{Id}+\mathrm d\mathcal T(z)\) on the above closed subspace has norm at most \(2\). By the implicit function theorem, \(v\) is twice continuously differentiable and
\[
\begin{aligned}
(\mathrm{Id}+\mathrm d\mathcal T(z))\mathrm dv
&=-\mathrm d\mathcal T(z),\\
(\mathrm{Id}+\mathrm d\mathcal T(z))\mathrm d^2v[u_1,u_2]
&=-\mathrm d^2\mathcal T(z)[u_1+\mathrm dv[u_1],u_2+\mathrm dv[u_2]].
\end{aligned}
\]
Thus \(\mathrm dv(0)=0,\ \|\mathrm dv\|\leq1,\ \|\mathrm d^2v\|\leq16M_h\). Substitution into \eqref{eq:correct-chart} and application of \eqref{eq:step-product} yield \eqref{eq:correct-chart-bounds}.
\end{proof}

\begin{lemma}[Pressure variations at a fixed radius]\label{lem:correct-pressure}
After increasing \(\overline M_i\) if necessary, on the ball \(\|q\|_{s,\ell+2}< h^4/\overline M_i\) the map \(q\mapsto f_{Y(q)}\) from the space of divergence-free fields vanishing at both endpoints in Lemma~\ref{lem:correct-chart} to \(\mathcal X_{s,\ell}\) is twice continuously differentiable, and
\begin{equation}\label{eq:correct-force}
\|f_Y\|_{s,\ell}+h^2\|\mathrm df_Y\|+h^4\|\mathrm d^2f_Y\|\leq\overline M_i .
\end{equation}
\end{lemma}

\begin{proof}
Write \(F_Y=\nabla_yY,\ C_Y=a_0F_Y^{-1}F_Y^{-T}\) and set
\[
G_Y=\nabla_y\pi_Y,\qquad b_h(v)=(2h\det\nabla_y v,0).
\]
For \(Y\) we use only the pressure equations \eqref{eq:f-Q-gradient} and \eqref{eq:C-pressure-trace}. Solving with the operator for \(Z\) in \eqref{eq:step-elliptic} gives
\begin{equation}\label{eq:correct-pressure-pair}
\left\{\begin{aligned}
G_Y&=\mathcal E_Z\bigl[S(Y_t)-(C_Y-C_Z)G_Y\bigr],\qquad
 f_Y=F_Y^{-T}G_Y,\\
\mathcal L_Y f_Y&=b_h(Y_t).
\end{aligned}\right.
\end{equation}

\proofstep{Estimates for the coefficients and right-hand sides.}
In two dimensions the adjugate is linear in the matrix entries, so \eqref{eq:correct-chart} gives
\[
F_Y^{-1}-F_Z^{-1}=\operatorname{adj}\nabla_y(Y-Z),\qquad
\|F_Y^{-1}-F_Z^{-1}\|_{s-1,\ell}\leq C h^{-1}\|Y-Z\|_{s,\ell}.
\]
By \eqref{eq:step-product} and \eqref{eq:repair-coeff},
\begin{equation}\label{eq:correct-coeff}
\begin{aligned}
&\|C_Y-C_Z\|_{\mathcal M_{0,\ell}}
+\|\mathcal L_Y-\mathcal L_Z\|_{\mathcal X_{s,\ell}\to\mathcal X_{s-1,\ell}}\\
&\qquad\leq\overline M_i h^{-2}\|Y-Z\|_{s,\ell}.
\end{aligned}
\end{equation}
For the first term we used the embedding of \(\mathcal X_{s-1,\ell}\) into \(\mathcal M_{0,\ell}\). In the second term the difference of the inverse matrices multiplies only \(h\nabla_y(a_0 z)\) or \(h\nabla_yz\).

We use subscripts \([1],[2],[12]\) for the first variations in two unit directions and the mixed second variation, respectively. Write \(Y_{t,[j]}=\partial_t Y_{[j]}\), and similarly for the mixed variation. By \eqref{eq:correct-chart-bounds},
\[
\|Y_t-Z_t\|_{s,\ell}\leq h^4,\qquad
\|Y_{t,[j]}\|_{s,\ell}\leq\overline M_i,\quad
\|Y_{t,[12]}\|_{s,\ell}\leq\overline M_i h^{-2}\quad(j=1,2).
\]
By \eqref{eq:step-product}, the symmetric bilinear polarizations of \(S,b_h\) satisfy
\[
\begin{aligned}
\|S(u,v)\|_{0,\ell}+\|b_h(u,v)\|_{s-1,\ell}
&\leq C h^{-2}\|u\|_{s,\ell}\|v\|_{s,\ell},\\
\|S(Z_t,v)\|_{0,\ell}+\|b_h(Z_t,v)\|_{s-1,\ell}
&\leq\overline M_i h^{-1}\|v\|_{s,\ell}.
\end{aligned}
\]
In the first estimate the two spatial derivatives in the determinant and the product estimate give \(h(h^{-1})^2 h^{-1}=h^{-2}\). In the second, \(Z_t,\nabla_yZ_t\) act directly as multipliers by \eqref{eq:repair-coeff}. Thus
\[
\begin{aligned}
S_{[1]}&=2S(Y_t,Y_{t,[1]}),\\
S_{[12]}&=2S(Y_t,Y_{t,[12]})+2S(Y_{t,[1]},Y_{t,[2]}),
\end{aligned}
\]
and the same variation formulas hold for \(b_h\). Substituting \(Y_t=Z_t+(Y_t-Z_t)\) and using the product estimates from \eqref{eq:correct-coeff} gives the following upper bounds:
\begin{equation}\label{eq:correct-costs}
\begin{array}{c|cc}
 & [j] & [12]\\ \hline
 F_Y^{-1},\ C_Y\ \text{in }\mathcal M_{0,\ell}
 &\overline M_i h^{-2}&\overline M_i h^{-4}\\
 \mathcal L_Y:\mathcal X_{s,\ell}\to\mathcal X_{s-1,\ell}
 &\overline M_i h^{-2}&\overline M_i h^{-4}\\
 S(Y_t)\ \text{in }\mathcal X_{0,\ell}
 &\overline M_i h^{-1}&\overline M_i h^{-3}\\
 b_h(Y_t)\ \text{in }\mathcal X_{s-1,\ell}
 &\overline M_i h^{-1}&\overline M_i h^{-3}
\end{array}
\end{equation}

\proofstep{Solution at low order and higher-order estimates.}
By \eqref{eq:step-elliptic}, \eqref{eq:correct-chart-bounds}, and \eqref{eq:correct-coeff}, we may choose \(\overline M_i\) in the radius of the ball large enough that
\[
\|\mathcal E_Z((C_Y-C_Z)\,\cdot\,)\|_{\mathcal X_{0,\ell}\to\mathcal X_{0,\ell}}\leq\tfrac12 .
\]
We may therefore solve the first equation in \eqref{eq:correct-pressure-pair} by a Neumann series. The identity \(\mathcal E_Z S(Z_t)=F_Z^T f_Z\) and the polarization estimates above give \(\|G_Y\|_{0,\ell}\leq\overline M_i\). Differentiating the first equation yields
\[
\begin{aligned}
G_{[1]}&=\mathcal E_Z\bigl[S_{[1]}-C_{[1]}G_Y-(C_Y-C_Z)G_{[1]}\bigr],\\
G_{[12]}&=\mathcal E_Z\bigl[S_{[12]}-C_{[12]}G_Y-C_{[1]}G_{[2]}
-C_{[2]}G_{[1]}\\
&\hspace{42mm}-(C_Y-C_Z)G_{[12]}\bigr].
\end{aligned}
\]
By \eqref{eq:correct-costs} and \(f_Y=F_Y^{-T}G_Y\), we obtain the bounds in \eqref{eq:correct-force} with the \(\mathcal X_{0,\ell}\) norm.

On the other hand, by \eqref{eq:step-divcurl} and \eqref{eq:correct-coeff}, absorbing \((\mathcal L_Z-\mathcal L_Y)z\) into the left-hand side gives
\begin{equation}\label{eq:correct-graph}
\|z\|_{s,\ell}\leq\overline M_i\bigl(\|z\|_{0,\ell}
+\|\mathcal L_Yz\|_{s-1,\ell}\bigr).
\end{equation}
This absorption is valid for each truncated Gevrey sum. By \eqref{eq:step-pressure}, \(b_h(Z_t)=\mathcal L_Z f_Z\). Hence
\[
\|b_h(Y_t)\|_{s-1,\ell}\leq\overline M_i+
\overline M_i h^{-1}\|Y_t-Z_t\|_{s,\ell}
+C h^{-2}\|Y_t-Z_t\|_{s,\ell}^2\leq\overline M_i.
\]
For fixed \(h>0\) the low-order solution has positive Gevrey radius, so we can apply the truncated version of \eqref{eq:correct-graph}. Letting the truncation order tend to infinity gives
\[
\|f_Y\|_{s,\ell}\leq\overline M_i\bigl(\|F_Y^{-T}G_Y\|_{0,\ell}+
\|b_h(Y_t)\|_{s-1,\ell}\bigr)\leq\overline M_i .
\]
\proofstep{Difference quotients and remainders in the higher-order norm.}
With \(Y=Y(q)\) as before, set
\[
\mathcal A(q)z=(z,\mathcal L_Y z),\qquad
b_f(q)=(F_Y^{-T}G_Y,b_h(Y_t))\in
\mathcal X_{0,\ell}\times\mathcal X_{s-1,\ell}.
\]
The low-order solution and the coefficient estimates show that \(\mathcal A,b_f\) are twice continuously differentiable. By \eqref{eq:correct-graph},
\[
\mathcal A(q)f_{Y(q)}=b_f(q),\qquad
\|z_n-z_m\|_{s,\ell}\leq\overline M_i\|\mathcal A(q)z_n-\mathcal A(q)z_m\|.
\]
Thus if the images converge, the original sequence is Cauchy. It follows that \(\mathcal A(q)\) has closed range and a bounded inverse on its range.
Fix \(h\). The constants implicit in \(O_h\) may depend on \(h\). Write
\[
\delta_d f_Y=f_{Y(q+d)}-f_{Y(q)},\qquad
\mathcal A(q)\delta_d f_Y=\delta_d b_f-\delta_d\mathcal A\,f_{Y(q+d)} .
\]
Define the other increments analogously. Unless otherwise indicated, all quantities are evaluated at \(q\). Let \(f_{[z]}\) denote the variation of \(q\mapsto f_{Y(q)}\) in the direction \(z\). By \eqref{eq:correct-graph}, \(\|\delta_d f_Y\|_{s,\ell}=O_h(\|d\|_{s,\ell+2})\). Replace \(d\) by \(\tau d\), divide by \(\tau\), and let \(\tau\to0\). Since the range is closed, there is a unique \(f_{[d]}\) satisfying
\[
\mathcal A f_{[d]}=b_{f,[d]}-\mathcal A_{[d]}f_Y.
\]
It is bounded and linear in \(d\), and
\[
\mathcal A(\delta_d f_Y-f_{[d]})
=(\delta_d b_f-b_{f,[d]})-(\delta_d\mathcal A-\mathcal A_{[d]})f_Y
-\delta_d\mathcal A\,\delta_d f_Y .
\]
The right-hand side is \(O_h(\|d\|_{s,\ell+2}^2)\), so \eqref{eq:correct-graph} proves differentiability.

For any unit direction \(z\), taking differences in the first variation equation gives
\[
\mathcal A\delta_d f_{[z]}
=\delta_d b_{f,[z]}-\delta_d\mathcal A\,f_{[z]}(q+d)
-\delta_d\mathcal A_{[z]}f_Y-\mathcal A_{[z]}(q+d)\delta_d f_Y .
\]
The first variation equation and \eqref{eq:correct-graph} first give \(\|\delta_d f_{[z]}\|_{s,\ell}=O_h(\|d\|_{s,\ell+2})\). Passing to the limit in the difference quotients as above, we obtain
\[
\mathcal A f_{[d,z]}=b_{f,[d,z]}-\mathcal A_{[d,z]}f_Y
-\mathcal A_{[d]}f_{[z]}-\mathcal A_{[z]}f_{[d]} .
\]
Subtracting the two identities and using Taylor's formula for \(\mathcal A,b_f\), the first-order remainder estimate, and \eqref{eq:correct-graph}, we obtain
\[
\sup_{\|z\|_{s,\ell+2}\leq1}\|\delta_d f_{[z]}-f_{[d,z]}\|_{s,\ell}
=o(\|d\|_{s,\ell+2}).
\]
Taking differences in the second variation equation, we see that the differences of the coefficients and right-hand sides tend to zero uniformly over unit directions. Thus the second derivative is continuous. Taking the second component of each variation equation gives
\[
\begin{aligned}
\mathcal L_Y f_{[1]}&=b_{h,[1]}-\mathcal L_{[1]}f_Y,\\
\mathcal L_Y f_{[12]}&=b_{h,[12]}-\mathcal L_{[12]}f_Y
-\mathcal L_{[1]}f_{[2]}-\mathcal L_{[2]}f_{[1]} .
\end{aligned}
\]
Combining the low-order variation bounds with \eqref{eq:correct-costs} and \eqref{eq:correct-graph}, we obtain successively
\(\|f_{[1]}\|_{s,\ell}\leq\overline M_i h^{-2}\) and
\(\|f_{[12]}\|_{s,\ell}\leq\overline M_i h^{-4}\), proving \eqref{eq:correct-force}.
\end{proof}

\begin{proposition}[Exact correction for a single shear]\label{prop:correct-exact}
Let \(Z\) be the area-preserving flow map constructed in Proposition~\ref{prop:repair-volume}, satisfying \eqref{eq:repair-defect}, \eqref{eq:repair-coeff}, and \eqref{eq:repair-action}. If \(\overline M_i h\) is sufficiently small, there exists an area-preserving flow map \(Y\) satisfying
\begin{equation}\label{eq:correct-exact}
\left\{\begin{aligned}
Y_{tt}+a_0f_Y&=0,\qquad \det F_Y=1,\\
Y(0,y)&=y,\qquad Y(T,y)=Z(T,y),\\
\|Y-Z\|_{s,\ell+2}&\leq\overline M_i h^D.
\end{aligned}\right.
\end{equation}
The corresponding Eulerian variables give a smooth finite-energy solution of \eqref{eq:euler} on \(I\).
\end{proposition}

\begin{proof}
\proofstep{The projected equation and its linearization.}
Take \(Y=Y(q)\) as in \eqref{eq:correct-chart} and set
\begin{equation}\label{eq:correct-projection}
\mathcal F(q)=\mathbb P\bigl[F_Z^T\rho_0(Y_{tt}+a_0 f_Y)\bigr].
\end{equation}
By \eqref{eq:repair-inverse}, \eqref{eq:correct-chart-bounds}, and \eqref{eq:correct-force},
\[
\|\mathcal F(0)\|_{s,\ell}\leq\overline M_i h^D,\qquad
\|\mathrm d^2\mathcal F(q)\|\leq\overline M_i h^{-4}.
\]
Differentiate at \(q=0\) in a divergence-free direction \(z\) vanishing at both endpoints. Denoting this variation by \(\delta\), we have \(\delta Y=F_Zz\). Varying \(F_Y^Tf_Y=\nabla_y\pi_Y\) and using \(\nabla_yf_Z=H_ZF_Z\) and \(H_Z^T=H_Z\), we obtain
\begin{equation}\label{eq:correct-variation}
\begin{aligned}
F_Z^T\delta f
&=\nabla_y\delta\pi-(\nabla_y\delta Y)^Tf_Z\\
&=\nabla_y(\delta\pi-f_Z\cdot\delta Y)+F_Z^TH_Z\delta Y.
\end{aligned}
\end{equation}
Here \(\nabla_y\delta\pi\in G\) because \(G\) is closed, and \(f_Z\cdot\delta Y\in H^1\), so the projection annihilates the gradient term. By \eqref{eq:vector-operator} and \eqref{eq:repair-inverse},
\[
\mathrm d\mathcal F(0)z
=\mathbb P\bigl[F_Z^T\bigl(\rho_0(F_Zz)_{tt}+H_ZF_Zz\bigr)\bigr]
=L_Zz,\qquad \|L_Z^{-1}\|\leq\overline M_i.
\]

\proofstep{Contraction mapping.}
Choose \(C_*\leq\overline M_i\) such that \(\|L_Z^{-1}\mathcal F(0)\|_{s,\ell+2}\leq C_*h^D\) and set
\[
r_q=2C_*h^D,\qquad \mathcal S(q)=q-L_Z^{-1}\mathcal F(q).
\]
Since \(D\geq s+5\), for \(\overline M_i h\) sufficiently small the closed ball of radius \(r_q\) lies in the domain of Lemma~\ref{lem:correct-pressure}. On this ball,
\[
\begin{aligned}
\|\mathrm d\mathcal S(q)\|
&\leq\|L_Z^{-1}\|\|\mathrm d\mathcal F(q)-\mathrm d\mathcal F(0)\|
\leq\overline M_i h^{-4}r_q\leq\tfrac12,\\
\|\mathcal S(q)\|_{s,\ell+2}
&\leq\|\mathcal S(0)\|_{s,\ell+2}+\tfrac12r_q\leq r_q .
\end{aligned}
\]
Thus there is a unique small fixed point. By \eqref{eq:correct-chart-bounds},
\[\mathcal F(q)=0,\qquad\|Y-Z\|_{s,\ell+2}\leq\overline M_i h^D.\]

\proofstep{Eliminating the gradient remainder.}
Write \(E_Y=Y_{tt}+a_0f_Y\). By \eqref{eq:correct-projection} and \eqref{eq:step-projections}, for each \(t\in I\) we have \(\rho_0F_Z^TE_Y=\nabla_y\varphi\in G\). Taking \(U=Y\) in \eqref{eq:repair-div} gives
\[
\Div_y(a_0F_Y^{-1}F_Z^{-T}\nabla_y\varphi)
=\Div_y(F_Y^{-1}E_Y)=0.
\]
By \eqref{eq:step-product} and the linearity of the adjugate in two dimensions,
\[
\|a_0F_Y^{-1}F_Z^{-T}-C_Z\|_\infty
\leq\overline M_i h^{-2}\|Y-Z\|_{s,\ell+2}
\leq\overline M_i h^{D-2}.
\]
Set \(c_Z=\inf_{I\times\R^2}\lambda_{\min}(C_Z)\geq\underline M_i\) and take the last term above to be at most \(c_Z/2\). By \eqref{eq:gradient-space}, we can approximate \(\nabla_y\varphi\) by gradients of smooth compactly supported functions. Testing with these gradients and passing to the limit gives
\[
0=\int_{\R^2}\nabla_y\varphi\cdot
a_0F_Y^{-1}F_Z^{-T}\nabla_y\varphi\dd y
\geq\tfrac12 c_Z\|\nabla_y\varphi\|_2^2 .
\]
Hence \(E_Y=0\), which together with Lemma~\ref{lem:correct-chart} proves \eqref{eq:correct-exact}.

\proofstep{Recovery of the Eulerian variables.}
At each time set
\[
u=Y_t\circ Y^{-1},\qquad
\rho=\rho_0\circ Y^{-1},\qquad
p_Y=\pi_Y\circ Y^{-1}.
\]
By area preservation and \eqref{eq:correct-exact},
\[
(\Div_xu)\circ Y=0,\qquad
(D_t\rho)\circ Y=0,\qquad
(D_tu)\circ Y=Y_{tt}=-a_0(\nabla_xp_Y)\circ Y .
\]
Thus \eqref{eq:euler} holds, and by Lemma~\ref{lem:pressure-lagrangian}, \(p_Y\) is the standard pressure. For fixed \(h>0\), the positive spatial radius gives spatial estimates of every finite order. As in the proof of \eqref{eq:step-higher}, alternating between
\[
Y_{tt}=-a_0f_Y,\qquad f_Y=F_Y^{-T}\mathcal E_Y S(Y_t)
\]
recovers time derivatives of every finite order at a smaller positive radius. With the normalization \(\pi_Y(t,0)=0\), the fields \(\rho,u,p_Y\) are smooth. Moreover, for \(n\geq0\),
\[
(\nabla_x^n u)\circ Y=\nabla_{F_Y}^{\,n}Y_t\in C(I;L^2_y),
\qquad \|v\circ Y^{-1}\|_{L^2_x}=\|v\|_{L^2_y}.
\]
This composition is strongly continuous in time, first for smooth compactly supported functions and then by density. Thus \(u\in C(I;H^\infty)\). The density retains its initial upper and lower bounds, and \(\int_{\R^2}\rho_0|Y_t|^2\dd y<\infty\). Energy conservation follows from \eqref{eq:energy-pullback}.
\end{proof}

\subsection{Error estimates for one shear and composition of the three shears}\label{subsec:correct-three}

Fix an integer \(m\geq6\) and take \(s=m+4,\ \ell=m,\ D\geq s+5\). First fix the \(i\)th shear. Denote the exact input and output flow maps by \(X,Y\), and the corresponding velocities by \(u_X,u_Y\). Write \(F_Y=\nabla_yY\) and retain the notation \(F=\nabla_yX,\ f=f_X\).

\begin{proposition}[One shear on the full interval]\label{prop:correct-move}
Take \(0<c_*\leq\min\{1/2,a_2/2\}\). Under the hypotheses of the preceding construction,
\begin{equation}\label{eq:correct-total}
\begin{aligned}
\|Y-\widehat X\|_{\mathcal X_{s,m+2}}&\leq\overline M_i h^D,\\
\|Y-X\|_{C^3(I;L^\infty)}
+\|f_Y-f\|_{C^1(I;L^\infty)}
+\|F_Y-F_{\rm pr}\|_{C^1(I;L^\infty)}&\leq\overline M_i h.
\end{aligned}
\end{equation}
Set \(P_i=P_{i,|\gamma_i|}\). At \(y_*\) we have
\begin{equation}\label{eq:correct-move-center}
\begin{aligned}
&\|F_Y(\cdot,y_*)-P_i\|_{C^1(I)}
+\|f_Y(\cdot,y_*)-f^{(j)}(\cdot,y_*)\|_{C^1(I)}\\
&\qquad\leq\overline M_0 e_c+\overline M_i h.
\end{aligned}
\end{equation}
For every initial position and every \(v\in H_0^1(0,T)\),
\begin{equation}\label{eq:correct-move-action}
\mathcal I_Y(v;I)\geq\frac38\min\{k,a_1 k_j\}
\int_I w_Y|v_t|^2\dd t.
\end{equation}
On the central plateau of the third shear, \eqref{eq:phase-transfer} also holds with \(\widetilde w=w_Y,\ \widetilde D=D_Y\).
\end{proposition}

\begin{proof}
By \eqref{eq:repair-volume} and \eqref{eq:correct-exact},
\[
\|Y-\widehat X\|_{\mathcal X_{s,m+2}}
\leq\|Y-Z\|_{\mathcal X_{s,m+2}}+\|Z-\widehat X\|_{\mathcal X_{s,m+2}}
\leq\overline M_i h^D.
\]
By the two-dimensional Sobolev embedding in \eqref{eq:step-product} and the identity \(\nabla_y=h^{-1}(h\nabla_y)\),
\[
\|Y-\widehat X\|_{C^3(I;L^\infty)}
+h\|F_Y-F_a\|_{C^1(I;L^\infty)}
\leq\overline M_i h^{D-1}.
\]
By \eqref{eq:match-principal},
\[
\|\widehat X-X\|_{C^3(I;L^\infty)}
+\|F_a-F_{\rm pr}\|_{C^1(I;L^\infty)}
\leq\overline M_i h .
\]
The two exact flows have the same initial density, so \eqref{eq:material-identities} gives
\[
f_Y-f=-\rho_0\partial_t^2(Y-X),\qquad
\|f_Y-f\|_{C^1(I;L^\infty)}
\leq\|\rho_0\|_\infty\sum_{a=2}^3
\|\partial_t^a(Y-X)\|_{C(I;L^\infty)}.
\]
This proves \eqref{eq:correct-total}. Together with \eqref{eq:step-center}, it gives at \(y_*\)
\[
\|f_Y(\cdot,y_*)-f^{(j)}(\cdot,y_*)\|_{C^1(I)}
\leq\overline M_i h+e_c .
\]
Moreover, by \eqref{eq:step-product} and \eqref{eq:correct-exact},
\[
\|F_Y-F_Z\|_{C^1(I;L^\infty)}
\leq C h^{-2}\|Y-Z\|_{\mathcal X_{s,m+2}}
\leq\overline M_i h^{D-2}.
\]
Combining this with the bound for \(F_Z\) in \eqref{eq:repair-center} yields \eqref{eq:correct-move-center}.

\proofstep{Transfer of the action bound.}
Fix \(y\). For \(Y,Z\) use the same initial gradient \(\nabla_y a_0(y)\), taking \(e=e_1\) in both cases if it vanishes. By \eqref{eq:correct-total} and \eqref{eq:repair-leading},
\[
\|f_Y-f_Z\|_{C(I)}\leq\|f_Y-f\|_{C(I)}+\|f_Z-f\|_{C(I)}
\leq\overline M_i h .
\]
By \eqref{eq:step-higher}, \eqref{eq:match-principal}, and \eqref{eq:repair-leading}, we may take \(M_P=\overline M_i\) in Lemma~\ref{lem:phase-matrix-transfer}. Then \eqref{eq:phase-coeff-error} gives
\[
\|w_Y-w_Z\|_\infty+T^2\|w_Y D_Y-w_Z D_Z\|_\infty\leq \overline M_i h.
\]
Take the reference coefficients in \eqref{eq:repair-ref}. By \eqref{eq:step-data}, \eqref{eq:phase-old-cost}, and \eqref{eq:step-nominal},
\[
\left(k_{\rm ref}\inf_I w_{\rm ref}\right)^{-1}\leq\overline M_i.
\]
Thus we can make \(\overline M_i h\) at most \(k_{\rm ref}\inf_I w_{\rm ref}/8\). Adding the error in \eqref{eq:repair-small} then gives \eqref{eq:phase-small}. Lemma~\ref{lem:phase-stable} yields \eqref{eq:correct-move-action}.
When \(i=3\), the reference matrix on the plateau in \eqref{eq:launch-plateau} is \(P_{3,1-2R^{-3/4}}\), so the remaining assertion follows directly from \eqref{eq:phase-transfer}.
\end{proof}

Write \(I_p=[0,t_p]\), with \(t_p\) defined in \eqref{eq:stage-92}. We equip each intersection space with the sum of the two norms.

\begin{lemma}[Early-time error estimates for one shear]\label{lem:correct-earlier}
Fix \(m,D\). For sufficiently large \(N\), uniformly in \(i,j\), there exists \(c>0\) such that
\begin{equation}\label{eq:correct-earlier}
\begin{aligned}
&\|Y-X\|_{C^m(I_p;H_y^m\cap W_y^{m,\infty})}
 +\|f_Y-f\|_{C^1(I_p;H_y^m\cap W_y^{m,\infty})}\\
&\quad+\|u_Y-u_X\|_{C(I_p;H_x^m)}
 \leq\overline M_i\left(h^2+h^{1-m}e^{-cN^{3/4}}+h^{D-m-1}\right).
\end{aligned}
\end{equation}
\end{lemma}

\begin{proof}
\proofstep{Lagrangian variables.}
By \eqref{eq:match-trial}, \(\widehat X-X=\langle X^h\rangle+E_h\bar X^h\). For \(0\leq a\leq m\), \eqref{eq:match-rows} gives
\[
\|\partial_t^a\langle X^h\rangle\|_{C(I_p;H_y^m\cap W_y^{m,\infty})}
\leq\overline M_i h^2 .
\]
Since \(\theta_h\) is independent of \(t\), applying both estimates in \eqref{eq:step-eval} to \(\partial_t^a\bar X^h\) and then using \eqref{eq:match-rows} gives
\[
\|\partial_t^a E_h\bar X^h\|_{C(I_p;H_h^m\cap W_h^{m,\infty})}
\leq\overline M_i h e^{-cN^{3/4}} .
\]
Passing to unscaled spatial derivatives costs at most a further factor of \(h^{-m}\).

By \eqref{eq:step-product} and \(s\geq m+2\), we have
\[
\|q\|_{H^m}\leq C h^{-m}\|q\|_{H_h^s},\qquad
\|q\|_{W^{m,\infty}}\leq C h^{-m-1}\|q\|_{H_h^s}.
\]
Hence \eqref{eq:correct-total} gives
\[
\|\partial_t^a(Y-\widehat X)\|_{C(I_p;H_y^m\cap W_y^{m,\infty})}
\leq \overline M_i h^{D-m-1}.
\]
Adding the three estimates bounds the first term in \eqref{eq:correct-earlier}. Since \(m\geq3\), the identity
\[
\partial_t^a(f_Y-f)=-\rho_0\partial_t^{a+2}(Y-X),\qquad a=0,1,
\]
and the bound for \(\rho_0\) in \eqref{eq:step-higher} give the estimate for the second term.

\proofstep{Eulerian variables.}
On \(I_p\), fix a time \(t\) and suppress the time variable. Since \(u_Y\circ Y=Y_t,\ u_X\circ X=X_t\), we have
\begin{equation}\label{eq:correct-pullback}
(u_Y-u_X)\circ Y
=(Y-X)_t-\int_0^1
(\nabla_xu_X)\bigl(X+\sigma(Y-X)\bigr)(Y-X)\dd\sigma .
\end{equation}
If \(Z_0=X\) or \(Y\), then \(\nabla_x Z_0^{-1}=(\operatorname{adj}\nabla_y Z_0)\circ Z_0^{-1}\). Repeated differentiation of \(Z_0\circ Z_0^{-1}=x\) gives, for \(n\geq2\),
\[
\nabla_x^n Z_0^{-1}
=-\nabla_x Z_0^{-1}
\sum_{\substack{\mathcal P\text{ a partition of }\{1,\ldots,n\}\\|\mathcal P|\geq2}}
\bigl((\nabla_y^{|\mathcal P|}Z_0)\circ Z_0^{-1}\bigr)
\bigl[\nabla_x^{|A|}Z_0^{-1}:A\in\mathcal P\bigr].
\]
On the right-hand side each \(|A|\leq n-1\). Using \eqref{eq:step-higher}, we argue by induction for \(X^{-1}\) and then use \(u_X=X_t\circ X^{-1}\) to obtain
\[
\|\nabla_y X\|_{W^{m,\infty}}+\|\nabla_x X^{-1}\|_{W^{m,\infty}}
+\|u_X\|_{W^{m+1,\infty}}\leq\overline M_i .
\]
Since \(p_i\leq1/2\), for sufficiently large \(N\),
\[
h^{1-m}e^{-cN^{3/4}}=\exp\bigl((m-1)N^{p_i}-cN^{3/4}\bigr)\leq1.
\]
The estimate for the first term proved above and \(D\geq m+9\) similarly give
\[
\|\nabla_yY\|_{W^{m-1,\infty}}+\|\nabla_xY^{-1}\|_{W^{m-1,\infty}}
\leq\overline M_i.
\]
Differentiate the integrand in \eqref{eq:correct-pullback} up to order \(m\). Estimating the differentiated last factor \(Y-X\) in \(L^2\) and all the other factors in \(L^\infty\), we obtain
\[
\|(u_Y-u_X)\circ Y\|_{H_y^m}
\leq\|(Y-X)_t\|_{H_y^m}+\overline M_i\|Y-X\|_{H_y^m}.
\]
Composing with \(Y^{-1}\) and changing variables using \(\det\nabla_yY=1\) gives
\[
\|u_Y-u_X\|_{H_x^m}\leq\overline M_i\|(u_Y-u_X)\circ Y\|_{H_y^m}.
\]
Absorbing the constants from the products into \eqref{eq:step-cost} proves the claim.
\end{proof}

Set \(X^{[0]}=X^{(j)}|_I\). For the \(i\)th shear take \(X=X^{[i-1]},\ h=h^{(i)}\) and denote the resulting \(Y\) by \(X^{[i]}\). Write \(u^{[i]},F^{[i]},f^{[i]},w^{[i]}\) for the corresponding quantities. Set \(k^{[0]}=k\), where \(k\) is the constant in \eqref{eq:step-action} before the first shear. For \(1\leq i\leq3\), set
\begin{equation}\label{eq:correct-move-data}
\begin{aligned}
k^{[i]}&=\frac38\min\{k^{[i-1]},a_1k_j\},\\
e_c^{[i]}&=\|F^{[i]}(\cdot,y_*)-P_i\|_{C^1(I)}
+\|f^{[i]}(\cdot,y_*)-f^{(j)}(\cdot,y_*)\|_{C^1(I)} .
\end{aligned}
\end{equation}
Thus \(e_c^{[0]}=0\), and the input error for each shear is \(e_c^{[i-1]}\).

\begin{lemma}[Radii and bounds for the three shears]\label{lem:correct-radius}
Once the \(i\)th shear is complete, we may take \(k=k^{[i]}\) in \eqref{eq:step-data} for its output and choose the radius \(r_{i+1}\) and bound \(B^{[i]}\) so that
\begin{equation}\label{eq:correct-radius}
h^{(i)}\underline M_i\leq r_{i+1}\leq r_i,\qquad
B^{[i-1]}\leq B^{[i]}\leq
\left(\frac{C B^{[i-1]}(1+N)}{h^{(i)}}\right)^C.
\end{equation}
Fix \(m,D\). Starting from \(B^{[0]}=B\), take the right-hand side of the bound for \(B^{[i]}\) in \eqref{eq:correct-radius} at each stage. This determines all the bounds before the first shear, and we have
\begin{equation}\label{eq:correct-cost-log}
\begin{aligned}
\log\overline M_1&\leq C N^{1/12},&
\log B^{[1]}+\log\overline M_2&\leq C N^{1/8},\\
\log B^{[2]}+\log\overline M_3&\leq C N^{1/4},&
\log B^{[3]}&\leq C N^{1/2}.
\end{aligned}
\end{equation}
\end{lemma}

\begin{proof}
By \eqref{eq:step-eval}, the radius after phase evaluation can be taken to be at least \(h\underline M_i\). In the area-preserving and exact corrections, the number of reductions of the radius by \eqref{eq:step-shrink} depends only on the fixed orders of differentiation. Each reduction costs a factor of at most \(\overline M_i\). Take the smaller of the resulting common radius and \(r_i\) as \(r_{i+1}\). Since \(r_i^{-1}\leq B^{[i-1]}\), increasing \(C\) in \eqref{eq:step-cost} if necessary ensures that \(r_{i+1}\geq h\underline M_i\).

By \eqref{eq:repair-coeff}, \eqref{eq:correct-exact}, and \(f_Y=-\rho_0Y_{tt}\),
\[
\|Y-y\|_{\mathcal X_{s,2}}+\|f_Y\|_{\mathcal X_{s,0}}\leq\overline M_i,\qquad
h\|F_Y-I_2\|_{\mathcal X_{6,0}}\leq C\|Y-y\|_{\mathcal X_{7,0}} .
\]
Applying \(\|q\|_{H^6}\leq h^{-6}\|q\|_{H_h^6}\) term by term in the Gevrey norm gives
\[
\|Y_t\|_{G^2_{r_{i+1}}(C_tH^6)}
+\|F_Y-I_2\|_{G^2_{r_{i+1}}(C_tH^6)}
+\|f_Y\|_{G^2_{r_{i+1}}(C_tH^6)}
\leq\overline M_i h^{-7}.
\]
The functions \(a_0,\rho_0\) are unchanged, and by \eqref{eq:phase-old-cost} and \eqref{eq:correct-move-data},
\[
(k^{[i]})^{-1}=\tfrac83\max\{(k^{[i-1]})^{-1},(a_1k_j)^{-1}\}
\leq C B^{[i-1]} .
\]
This proves \eqref{eq:correct-radius}. The remaining bounds at any fixed order follow again from \eqref{eq:step-higher}.

By \eqref{eq:step-cost} and \eqref{eq:correct-radius},
\[
\log\overline M_i\leq C(\log B^{[i-1]}+\log(2+N)),\qquad
\log B^{[i]}\leq C(\log B^{[i-1]}+\log(2+N)+N^{p_i}).
\]
Starting with \(\log B\leq N^{1/12}\) and substituting the three exponents in \eqref{eq:step-scales} successively gives \eqref{eq:correct-cost-log}.
\end{proof}

\begin{proposition}[Composition of the three shears]\label{prop:correct-three}
Suppose \(X^{[0]}\) satisfies Definition~\ref{def:step-data} and \(0<c_*\leq\min\{1/2,a_2/2\}\). Fix \(m,D\). For sufficiently large \(N\), all three shears can be carried out and
\begin{equation}\label{eq:correct-three-center}
\begin{aligned}
&\max_{1\leq i\leq3}
\left(e_c^{[i]}+\|f^{[i]}-f^{(j)}\|_{C^1(I;L^\infty)}\right)\\
&\qquad\leq2\overline M_0^2\sum_{i=1}^3\overline M_i h^{(i)}
\leq e^{-\frac34 N^{1/8}} .
\end{aligned}
\end{equation}
Set \(X^{(j+1)}=X^{[3]}\), with corresponding velocity and pressure gradient \(u^{(j+1)},f^{(j+1)}\). For every \(v\in H_0^1(0,T)\),
\begin{equation}\label{eq:correct-three-action}
\begin{aligned}
\mathcal I_{X^{[3]}}(v;I)
&\geq k^{[3]}\int_I w^{[3]}|v_t|^2\dd t
&& (y\in\R^2),\\
\mathcal I_{X^{[3]}}(v;I)
&\geq\frac{3a_1 k_j}8\int_I w^{[3]}|v_t|^2\dd t
&& (y=y_*)\\
&\quad+c_*\lambda_{j+1}^2\int_{T_{j+1}^-}^{T}w^{[3]}|v|^2\dd t .
\end{aligned}
\end{equation}
On the early-time interval \(I_p\), we have
\begin{equation}\label{eq:correct-three-early}
\begin{aligned}
&\|u^{(j+1)}-u^{(j)}\|_{C(I_p;H_x^m)}
+\|f^{(j+1)}-f^{(j)}\|_{C(I_p;H_y^m)}\\
&\quad+\|X^{(j+1)}-X^{(j)}\|_{C^m(I_p;H_y^m\cap W_y^{m,\infty})}
\leq C_m e^{-\frac34 N^{1/8}}.
\end{aligned}
\end{equation}
\end{proposition}

\begin{proof}
\proofstep{Choice of center and support.}
Prescribe the bounds for the successive shears by the right-hand side of \eqref{eq:correct-radius}. By \eqref{eq:correct-cost-log}, for every fixed \(b>0\),
\[
\log(\overline M_0^b\overline M_i)=o(N^{p_i}),\qquad
\overline M_0^b\overline M_i h^{(i)}
\leq e^{-\frac78 N^{p_i}}\quad(1\leq i\leq3).
\]
Thus for \(i=1,2,3\) we have \(\overline M_i h^{(i)}=o(1)\).

The error at the center is zero before the first shear. If the first \(i-1\) shears have been carried out, then by \eqref{eq:correct-move-center},
\[
e_c^{[i-1]}
\leq\sum_{q=1}^{i-1}\overline M_0^{\,i-1-q}\overline M_q h^{(q)} .
\]
Since the coefficient of the error at the center involves only \(\overline M_0\), we may make \(\overline M_0 e_c^{[i-1]}\) arbitrarily small. In accordance with \eqref{eq:repair-in}, choose \(e_s,d_\theta\) sufficiently small, of the form \(\overline M_0^{-1}\). For the first shear take \(r_0=1\). By \eqref{eq:step-higher} and \eqref{eq:launch-support},
\[
r_s^{-1}\leq4\left(r_0^{-1}+\frac{1+\|\nabla_y D_{\mathrm{in}}\|_\infty}{e_s}\right)
\leq\overline M_i .
\]
By \eqref{eq:launch-plateau}, we may take \(r_0\) for the next shear to be
\[
\min\left\{\frac{r_s}4,\frac{h^{(i)}d_\theta}{2(1+|K_i|)}\right\}
\geq h^{(i)}\underline M_i.
\]
Its reciprocal can also be included in the bound \(B^{[i]}\) in \eqref{eq:correct-radius}. Thus the support ball for the next shear lies in the common plateau of all the preceding shears.

By \eqref{eq:correct-move-action} and Lemma~\ref{lem:correct-radius}, the output satisfies \eqref{eq:step-data} and \eqref{eq:step-action} for the next shear. Thus all three shears can be carried out in succession. Summing the inequalities
\[
e_c^{[i]}\leq \overline M_0 e_c^{[i-1]}+\overline M_i h^{(i)},\qquad
\|f^{[i]}-f^{[i-1]}\|_{C^1(I;L^\infty)}\leq\overline M_i h^{(i)}
\]
gives \eqref{eq:correct-three-center}.

\proofstep{Action and early-time errors.}
Applying \eqref{eq:correct-move-action} throughout space and \eqref{eq:phase-transfer} at the center gives \eqref{eq:correct-three-action}. Thus we may take
\[
k=k^{[3]},\qquad k_{j+1}=\frac{3a_1}8k_j .
\]
The first action inequality also holds on any shorter interval: extend each test function vanishing at both endpoints by zero.

Since \(D-m-1\geq8\) and \(p_i\leq1/2\), \eqref{eq:correct-cost-log} gives
\[
\begin{aligned}
\overline M_i\bigl((h^{(i)})^2+(h^{(i)})^{D-m-1}\bigr)
&\leq 2e^{-\frac78 N^{p_i}},\\
\overline M_i(h^{(i)})^{1-m}e^{-cN^{3/4}}
&=\exp\bigl(\log\overline M_i+(m-1)N^{p_i}-cN^{3/4}\bigr)\\
&\leq e^{-cN^{3/4}/2}.
\end{aligned}
\]
Summing \eqref{eq:correct-earlier} gives \eqref{eq:correct-three-early}. By \eqref{eq:phase-times}, \(T_j^-<t_p\), so \eqref{eq:stage-7} follows. For \(3\leq m<6\), use the sixth-order estimate.
\end{proof}

\proofstep{Orders of differentiation and the bound for the next step.}
Take \(D=m+9\). Bound the constants in \eqref{eq:correct-cost-log}, those in all the fixed-order estimates, and \(m+10\) by a single constant \(C_m\). For \(m\geq6\) choose strictly increasing thresholds \(N(m)\) tending to infinity so that for \(N\geq N(m)\) the preceding estimates hold and
\begin{equation}\label{eq:correct-order}
C_m\leq N^{1/100},\qquad
\log B^{[3]}\leq C_m N^{1/2}\leq N^{51/100}.
\end{equation}
Since \(7/8>3/4\) in the proof, we can also take the coefficient on the right-hand side of \eqref{eq:correct-three-early} to be \(1\). If \(N_0\geq N(6)\), set
\[
m_j=\max\{m\geq6:N(m)\leq N_j\},\qquad D_j=m_j+9.
\]
If \eqref{eq:stage-141} holds at every step, then \(m_j\to\infty\). Thus for each fixed \(m\), the same sequence of solutions satisfies \eqref{eq:stage-7} from some step onward.

By \eqref{eq:stage-142} and \eqref{eq:correct-order},
\begin{equation}\label{eq:correct-next-budget}
N_{j+1}^{1/12}\asymp N_j^{32/3},\qquad
\log B^{[3]}\leq N_j^{51/100}=o(N_{j+1}^{1/12}).
\end{equation}
Hence for any fixed \(C\geq1\), if \(N_j\) is sufficiently large, then \(\log(C B^{[3]})\leq N_{j+1}^{1/12}\).

\section{One-step amplification and closure of the iteration}\label{sec:renewal}
\subsection{Vorticity amplification for the exact solution}\label{subsec:renew-gain}

Suppose that the solution at step \(j\) satisfies the assumptions for the first shear in Definition~\ref{def:step-data}. Take \(0<c_*\leq\min\{1/2,a_2/2\}\), where \(a_2\) is as in Theorem~\ref{thm:phase-action}. Choose the phase, time interval, and scales as in \eqref{eq:stage-138} and \eqref{eq:stage-140}. By \eqref{eq:stage-3} and \eqref{eq:stage-127},
\begin{equation}\label{eq:renew-time}
I=[0,T_{j+1}^+],\qquad t_{j+1}=t_c+\frac{3s_*}{2Q},\qquad
s(t_{j+1})=\frac32s_*.
\end{equation}

For \(N\) sufficiently large, take \(X^{(j+1)}=X^{[3]}\) as in Proposition~\ref{prop:correct-three}. We again fix the initial position \(y_*\). For step \(j\) we retain the notation of Section~\ref{sec:stage-shears}, and for step \(j+1\) we write
\[
F_+=F^{(j+1)}(\cdot,y_*),\qquad A_+=A^{(j+1)}(\cdot,y_*),\qquad
f_+=f^{(j+1)}(\cdot,y_*),\qquad g_+=g^{(j+1)}(\cdot,y_*).
\]
By \eqref{eq:correct-move-data} and \eqref{eq:correct-three-center},
\begin{equation}\label{eq:renew-input}
\|F_+-P_3\|_{C^1(I)}+\|f_+-f\|_{C^1(I)}
\leq e^{-\frac34N^{1/8}}.
\end{equation}
Since \eqref{eq:stage-15} gives \(|f|\geq3/4\), for \(N\) sufficiently large we have \(|f_+|\geq1/2\). Thus we may use \eqref{eq:stage-11} with \(f_+,A_+\) to define \(U_{j+1},G_{j+1}\).

\begin{lemma}[Errors along the central trajectory]\label{lem:renew-error}
In \eqref{eq:phase-fields}, take \(P=P_3\) and denote the corresponding fields by \(A_3,g_3\). On \(I\) we have
\begin{equation}\label{eq:renew-error}
\begin{aligned}
&\|U_{j+1}-U_j\|_{C^1(I)}+\|A_+-A_3\|_{C(I)}
 +\|U_{j+1}^Tg_+-U_j^Tg_3\|_{C(I)}\\
&\qquad\leq (CB(1+N))^C e^{-\frac34N^{1/8}}=o(B^{-1}).
\end{aligned}
\end{equation}
Here \(C\) is independent of the order of differentiation chosen at this step.
\end{lemma}

\begin{proof}
By \eqref{eq:stage-45}, \eqref{eq:stage-73}, and \eqref{eq:step-nominal},
\[
\|P_3\|_{C^1(I)}
\leq C\|P_2\|_{C^1(I)}\bigl(1+|K_3|^2\|\mu_3\|_{C^1(I)}\bigr)
\leq (CB(1+N))^C .
\]
We use only the first-order estimate in \eqref{eq:step-nominal}. By \eqref{eq:step-data} for the first shear and Sobolev embedding,
\[
|\nabla_ya_0(y_*)|\leq\|\nabla_ya_0\|_\infty\leq C\|a_0-1\|_{H^6}\leq CB.
\]
The inverse of a two-dimensional matrix of determinant \(1\) is its adjugate, whose entries are linear in the original entries. Hence
\[
\begin{aligned}
|F_+^{-1}-P_3^{-1}|&\leq C|F_+-P_3|,\\
A_+-A_3&=(F_+-P_3)_tF_+^{-1}+(P_3)_t(F_+^{-1}-P_3^{-1}),\\
g_+-g_3&=(F_+^{-T}-P_3^{-T})\nabla_ya_0(y_*).
\end{aligned}
\]
Using the identity
\[
\partial_t\frac{f}{|f|}
=\frac{f_t}{|f|}-\frac{(f\cdot f_t)f}{|f|^3}
\]
and its counterpart for \(f_+\), together with \eqref{eq:stage-15} and \eqref{eq:renew-input}, we obtain
\[
\|U_{j+1}-U_j\|_{C^1(I)}\leq C\|f_+-f\|_{C^1(I)},\qquad
\|\partial_tU_j\|_{C(I)}+\|\partial_tU_{j+1}\|_{C(I)}\leq C.
\]
Write \(U_{j+1}^Tg_+-U_j^Tg_3\) as
\(U_{j+1}^T(g_+-g_3)+(U_{j+1}-U_j)^Tg_3\) and apply the preceding estimates to obtain the desired bound. Finally, by \eqref{eq:stage-19}, for any fixed \(b>0\),
\begin{equation}\label{eq:renew-small}
\log\bigl[B(CB(1+N))^b\bigr]\leq C_b(N^{1/12}+\log(1+N))=o(N^{1/8}).
\end{equation}
This proves \eqref{eq:renew-error}.
\end{proof}

\begin{proposition}[One-step vorticity amplification]\label{prop:renew-gain}
For \(N\) sufficiently large and all \(t\in[T_{j+1}^-,T_{j+1}^+]\),
\begin{equation}\label{eq:renew-gain}
\omega^{(j+1)}\bigl(t,X^{(j+1)}(t,y_*)\bigr)
\geq \tfrac12\xi_3(t)\geq c\lambda s_*\geq N_j .
\end{equation}
\end{proposition}

\begin{proof}
By \eqref{eq:g-omega}, \eqref{eq:phase-fields}, and \eqref{eq:renew-error},
\[
\begin{aligned}
\left|\omega^{(j+1)}\bigl(t,X^{(j+1)}(t,y_*)\bigr)-\xi_3(t)\right|
&=\left|(A_+-A_3)_{21}-(A_+-A_3)_{12}\right|\\
&\leq2|A_+-A_3|=o(B^{-1}).
\end{aligned}
\]
By \eqref{eq:stage-139}, the right-hand side is at most \(\xi_3(t)/2\). Thus \eqref{eq:stage-143} holds throughout the new interval, proving \eqref{eq:renew-gain}.
\end{proof}

\subsection{Gradients of velocity and reciprocal density on the new interval}\label{subsec:renew-frame}

From \eqref{eq:stage-55}, \eqref{eq:stage-140}, and \eqref{eq:stage-142}, using \(s_*^5=R^2\), we obtain
\begin{equation}\label{eq:renew-units}
\begin{aligned}
\frac1{\tau_{j+1}}&=\frac Q{s_*},&
\frac1{\sigma_{j+1}\tau_{j+1}}&=\frac Q{s_*^2},\\
\frac1{N_{j+1}^2\tau_{j+1}}
&=\frac{Q^3}{d_3s_*^4}
=\frac{\lambda Q}{d_3}\lambda s_*,&
\frac{\lambda_{j+1}^2}{\sigma_{j+1}}&=d_3 .
\end{aligned}
\end{equation}

\begin{lemma}[Uniform bounds at the contact scale]\label{lem:renew-uniform}
Independently of \(C_g,j\), one can choose constants \(c,C>0\) such that for each fixed \(C_g\geq1\) and all sufficiently large \(N\),
\begin{equation}\label{eq:renew-uniform}
c\leq\frac{d_3}{\lambda Q}\leq C,\qquad
c\leq\frac{\xi_3}{\lambda s_*}\leq C
\quad(s_*\leq s\leq2s_*).
\end{equation}
\end{lemma}

\begin{proof}
We first examine the constants in \eqref{eq:stage-87}. By \eqref{eq:stage-15}, \eqref{eq:stage-31}, and \eqref{eq:stage-40}, for \(|t-t_c|\leq c_g\tau\),
\[
\tfrac12\leq|h_1|^2\leq2,\qquad
\tfrac12\lambda^2\leq |f|d_1(h_1)_1\leq18\lambda^2 .
\]
By \eqref{eq:stage-78}, for both \(k=\lambda\) and \(k=\varepsilon\lambda\) we have
\([t_c-2/k,t_c]\subset[t_c-c_g\tau,t_c]\).
Take \(k=\lambda\). Lemma~\ref{lem:stage-ratio} and the proof of Proposition~\ref{prop:stage-first-contact} show that the comparison constants in \eqref{eq:stage-81} and \eqref{eq:stage-82} are independent of \(C_g\).

For \(t_c-c_g\tau\leq t<t_c\), it follows from \eqref{eq:stage-32}, \eqref{eq:stage-64}, and \eqref{eq:stage-82} that
\[
\frac78\leq
\frac{(\kappa_2)_1}{\varepsilon-\mu_1}
=(h_1)_1+\frac{(h_2)_1}{\varepsilon-\mu_1}
\leq\frac98+C C_g N^{-7/4}\leq 2 .
\]
Together with \eqref{eq:stage-15}, \eqref{eq:stage-65}, and \eqref{eq:stage-82}, this shows that the comparison constants in \eqref{eq:stage-90} are also independent of \(C_g\). Now take \(k=\varepsilon\lambda\). Then
\[
t_c-2/k\leq t\leq t_c-1/k
\quad\Longrightarrow\quad \lambda(t_c-t)\geq\varepsilon^{-1}\geq1 .
\]
Thus \(|f|d_2(\kappa_2)_1\asymp k^2\) on this interval. Using \eqref{eq:stage-84} as in the proof of Proposition~\ref{prop:stage-second-contact}, we apply Lemma~\ref{lem:stage-ratio} to \eqref{eq:stage-66} and then use \eqref{eq:stage-71} to obtain
\[
\mu_2(t_c)\asymp\frac Q{\varepsilon\lambda},\qquad
d_3=d_1+\mu_2(t_c)d_2\asymp\lambda Q.
\]

For \(0\leq s\leq2s_*\), by \eqref{eq:stage-97}, \eqref{eq:stage-108}, \eqref{eq:stage-133}, and \eqref{eq:stage-135}, we may take \(1\leq\mu_3\leq4\) and \(1/2\leq(\kappa_3)_1\leq2\). Hence \eqref{eq:stage-136} gives
\[
c\lambda\leq\partial_s V_3
=\frac{d_3}Q |f|(\kappa_3)_1\mu_3\leq C\lambda,\qquad
c\lambda s\leq V_3-Q\leq C\lambda s.
\]
For \(s_*\leq s\leq2s_*\), by \eqref{eq:stage-74} and \eqref{eq:stage-138},
\[
\begin{aligned}
\frac{|\xi_3-\alpha(V_3-Q)|}{\lambda s_*}
&\leq\frac{|\xi_0|+V_1+|Q-V_2|+(1-\alpha)Q}{\lambda s_*}\\
&\leq \frac{2C_g}{Ns_*}
+C\left(\frac{\varepsilon}{s_*}+\frac{\varepsilon s_*}R\right)+2R^{-3/20}
=o(1).
\end{aligned}
\]
Here we used \eqref{eq:stage-16}, \eqref{eq:stage-128}, and \eqref{eq:stage-130}. Since \(\alpha\to1\) and the constants in the upper and lower bounds for \(V_3-Q\) are independent of \(C_g\), only the threshold for \(N\) in \eqref{eq:renew-uniform} need depend on \(C_g\).
\end{proof}

\begin{proposition}[Velocity gradient in the pressure frame]\label{prop:renew-generator}
For \(0\leq s\leq2s_*\),
\begin{equation}\label{eq:renew-positive}
(G_{j+1})_{21}\geq\frac{cQ}{1+s^2}.
\end{equation}
For \(s_*\leq s\leq2s_*\),
\begin{equation}\label{eq:renew-generator}
\begin{aligned}
(G_{j+1})_{21}&\asymp\frac Q{s_*^2},\qquad
-(G_{j+1})_{12}\asymp\lambda s_*,\\
|G_{j+1}|+|A_+|&\leq C\frac Q{s_*}.
\end{aligned}
\end{equation}
The comparison constants are independent of \(C_g,j\).
\end{proposition}

\begin{proof}
Set \(\bar G=U_j^T(A_3U_j-\partial_tU_j)\). By \eqref{eq:stage-11},
\[
\begin{aligned}
G_{j+1}-\bar G
={}&(U_{j+1}-U_j)^T(A_3U_j-\partial_t U_j)\\
&+U_{j+1}^T\bigl[(A_+-A_3)U_{j+1}
+A_3(U_{j+1}-U_j)-\partial_t(U_{j+1}-U_j)\bigr].
\end{aligned}
\]
The proof of Lemma~\ref{lem:renew-error} gives \(\|A_3\|_{C(I)}\leq(CB(1+N))^C\). Combining this with \eqref{eq:renew-error} and \eqref{eq:renew-small}, we obtain
\begin{equation}\label{eq:renew-generator-error}
\|G_{j+1}-\bar G\|_{C(I)}
\leq (CB(1+N))^C e^{-\frac34N^{1/8}}=o(B^{-1}).
\end{equation}

\proofstep{Lower left entry.}
By \eqref{eq:phase-increment} and \(\kappa_1=h_1\),
\begin{equation}\label{eq:renew-rank}
\bar G=G_j
+V_1\frac{Jh_1\otimes h_1}{|h_1|^2}
-V_2\frac{J\kappa_2\otimes\kappa_2}{|\kappa_2|^2}
+\alpha V_3\frac{J\kappa_3\otimes\kappa_3}{|\kappa_3|^2}.
\end{equation}
Since \((Jv\otimes v)_{21}=v_1^2\), for \(0\leq s\leq2s_*\) we obtain from \eqref{eq:stage-17} and \eqref{eq:stage-128} that
\[
\bar G_{21}\geq
\alpha V_3\frac{(\kappa_3)_1^2}{|\kappa_3|^2}
-V_2\frac{(\kappa_2)_1^2}{|\kappa_2|^2}.
\]
By \eqref{eq:stage-132}--\eqref{eq:stage-134}, since \(s_*/R\to0\) and \(\varepsilon s_*^2/R\to0\), we have uniformly for \(0\leq s\leq2s_*\)
\[
\frac{V_3}Q=1+o(1),\qquad
(\kappa_3)_1=1+o(1),\qquad
\frac{|\kappa_3|^2}{1+s^2}=1+o(1).
\]
Combining this with \eqref{eq:stage-129}, \eqref{eq:stage-130}, and \(\alpha\to1\) gives
\[
\alpha V_3\frac{(\kappa_3)_1^2}{|\kappa_3|^2}=\frac Q{1+s^2}(1+o(1)),
\qquad
\frac{1+s^2}{Q}V_2\frac{(\kappa_2)_1^2}{|\kappa_2|^2}
\lesssim\frac{\varepsilon^2s_*^4}{R^2}=o(1).
\]
Since \(Q/s_*^2=\lambda R^{1/5}\to\infty\), \eqref{eq:renew-generator-error} now gives \eqref{eq:renew-positive}. On the new interval,
\[
\bar G_{21}\leq\frac{C_g}{\sigma\tau}+V_1+C\frac Q{s_*^2},
\qquad
\frac{C_g/(\sigma\tau)+V_1}{Q/s_*^2}
\lesssim \left(\frac{C_g}{\sigma N}+\varepsilon\right)\frac{s_*^2}R=o(1).
\]
Thus \((G_{j+1})_{21}\asymp Q/s_*^2\).

\proofstep{Upper right entry.}
Since \(U_j^TJU_j=J\) and \(U_j^T\partial_tU_j\) is skew-symmetric,
\[
\bar G-\bar G^T
=U_j^T(A_3-A_3^T)U_j-2U_j^T\partial_tU_j
=\xi_3 J-2U_j^T\partial_tU_j .
\]
Hence
\[
-\bar G_{12}=\xi_3-\bar G_{21}-2(U_j^T\partial_tU_j)_{21},\qquad
\frac{Q/s_*^2}{\lambda s_*}=\frac R{s_*^3}=R^{-1/5}.
\]
By \eqref{eq:renew-uniform}, \eqref{eq:renew-generator-error}, and \(|\partial_tU_j|\leq C\), we obtain \(-(G_{j+1})_{12}\asymp\lambda s_*\).

\proofstep{Diagonal entries and velocity gradient.}
The two diagonal entries sum to zero. By \eqref{eq:renew-rank}, \eqref{eq:stage-129}, and \eqref{eq:stage-132}--\eqref{eq:stage-134},
\[
\begin{aligned}
|\bar G_{11}|
&\leq\frac{C_g}{\tau}+V_1
+V_2\frac{|(\kappa_2)_1(\kappa_2)_2|}{|\kappa_2|^2}
+\alpha V_3\frac{|(\kappa_3)_1(\kappa_3)_2|}{|\kappa_3|^2}\\
&\leq\frac{C_g}{\tau}+C\varepsilon\lambda
+C\varepsilon\lambda s_*+C\frac Q{s_*}.
\end{aligned}
\]
Moreover,
\[
\frac{C_g/\tau}{Q/s_*}=\frac{C_gs_*}{NR}=o(1),\qquad
\frac{\lambda s_*}{Q/s_*}=\frac{s_*^2}R=o(1).
\]
Thus \(|G_{j+1}|\leq C Q/s_*\). By \eqref{eq:stage-11},
\[
A_+=U_{j+1}G_{j+1}U_{j+1}^T+(\partial_tU_{j+1})U_{j+1}^T.
\]
Together with \(|\partial_tU_{j+1}|\leq C\), this gives \eqref{eq:renew-generator}. By the uniform estimates above and \eqref{eq:renew-uniform}, once \(C_g\) is fixed, taking \(N\) sufficiently large absorbs all error terms. The resulting comparison constants are independent of \(C_g\).
\end{proof}

\begin{proposition}[Gradient of the reciprocal density at the new contact time]\label{prop:renew-density}
At \(t=t_{j+1}\),
\begin{equation}\label{eq:renew-density}
\frac{(U_{j+1}^Tg_+)_1}{\lambda_{j+1}^2/\sigma_{j+1}}=\pi+o(1),\qquad
-\frac{(U_{j+1}^Tg_+)_2}{\lambda_{j+1}^2}=\frac{3\pi}{2}+o(1).
\end{equation}
\end{proposition}

\begin{proof}
For \(s_*\leq s\leq2s_*\), by \eqref{eq:stage-108}, \eqref{eq:stage-134}, \eqref{eq:stage-135}, and \eqref{eq:stage-138},
\[
\begin{aligned}
|\beta+\alpha\mu_3-\pi|
&\leq |\beta+\mu_3-\Theta(s)|+(1-\alpha)\mu_3+\int_s^\infty\frac{\dd u}{1+u^2}\\
&\lesssim\frac{1+\log(1+2s_*)}{R}+R^{-3/4}+\frac1{s_*}=o(1).
\end{aligned}
\]
Also, by \eqref{eq:stage-129} and \eqref{eq:stage-132},
\[
(\kappa_2)_1=o(1),\quad(\kappa_2)_2=1+o(1),\quad
(\kappa_3)_1=1+o(1),\quad(\kappa_3)_2=-s(1+o(1)).
\]
Substituting into \eqref{eq:stage-98} and using \eqref{eq:renew-error} gives
\begin{equation}\label{eq:renew-density-window}
\begin{aligned}
\frac{(U_{j+1}^Tg_+)_1}{d_3}
&=(\beta+\alpha\mu_3)(\kappa_3)_1-(\kappa_2)_1+o(1)=\pi+o(1),\\
-\frac{(U_{j+1}^Tg_+)_2}{d_3s}
&=-(\beta+\alpha\mu_3)\frac{(\kappa_3)_2}{s}
+\frac{(\kappa_2)_2}{s}+o(1)=\pi+o(1).
\end{aligned}
\end{equation}
At the new contact time in \eqref{eq:renew-time}, we have \(s=3s_*/2\). Now \(\lambda_{j+1}^2=d_3s_*\) and \eqref{eq:renew-units} give \eqref{eq:renew-density}.
\end{proof}

By \eqref{eq:renew-units}, \eqref{eq:renew-uniform}, and \eqref{eq:renew-generator}, the following bound holds on the new interval, uniformly in \(C_g,j\), with a constant \(C\):
\[
\tau_{j+1}(|A_+|+|G_{j+1}|)
-N_{j+1}^2\tau_{j+1}(G_{j+1})_{12}
+\sigma_{j+1}\tau_{j+1}(G_{j+1})_{21}\leq C.
\]
All three terms are nonnegative. Fix \(C_g>\max\{C,4\}\), then take \(N\) sufficiently large. Since \(1<3\pi/2<12\), it follows from \eqref{eq:renew-density} that step \(j+1\) satisfies \eqref{eq:stage-16}--\eqref{eq:stage-18}.

\subsection{Covector transport from the new contact time}\label{subsec:renew-transport}

By \eqref{eq:stage-12} and \eqref{eq:stage-13}, the two covectors at step \(j+1\) are
\begin{equation}\label{eq:renew-h}
h_{i,+}(t)=U_{j+1}(t)^TF_+(t)^{-T}F_+(t_{j+1})^TU_{j+1}(t_{j+1})e_i,
\qquad i=1,2.
\end{equation}
By \eqref{eq:stage-28}, they satisfy
\[
\left\{\begin{aligned}
\partial_t h_{i,+}&=-G_{j+1}^Th_{i,+},\\
h_{i,+}(t_{j+1})&=e_i .
\end{aligned}\right.
\]

\begin{lemma}[Lower bounds up to the previous contact time]\label{lem:renew-past}
For \(0\leq t\leq t_c\),
\begin{equation}\label{eq:renew-past}
(h_{1,+})_1(t)\geq cB^{-1},\qquad (h_{2,+})_1(t)\geq cB^{-1}.
\end{equation}
\end{lemma}

\begin{proof}
Temporarily write \(r=t_{j+1}\). Replacing \(F_+,U_{j+1}\) in \eqref{eq:renew-h} by \(P_3,U_j\), respectively, gives the vectors
\[
\bar h_i(t)=U_j(t)^TP_3(t)^{-T}P_3(r)^TU_j(r)e_i.
\]
By \eqref{eq:stage-70} and the two covector formulas obtained in the derivation of \eqref{eq:stage-98},
\begin{equation}\label{eq:renew-basis}
U_j^TP_3^{-T}(K_3,K_2)
=(\kappa_3,\kappa_2-\alpha\mu_3\kappa_3),\qquad
\det(\kappa_3,\kappa_2)=1 .
\end{equation}
Thus \((\bar h_1(t),\bar h_2(t))\) is the product of the matrix on the right evaluated at \(t\) and its inverse at \(r\). First factor the matrix on the right as
\[
(\kappa_3,\kappa_2-\alpha\mu_3\kappa_3)
=(\kappa_3,\kappa_2)
\begin{pmatrix}1&-\alpha\mu_3\\0&1\end{pmatrix}.
\]
Multiplication gives
\begin{equation}\label{eq:renew-product}
\begin{aligned}
(\bar h_1(t),\bar h_2(t))
={}&\bigl(\kappa_3(t),\kappa_2(t)+\alpha(\mu_3(r)-\mu_3(t))\kappa_3(t)\bigr)\\
&\quad\cdot
\begin{pmatrix}
(\kappa_2)_2(r)&-(\kappa_2)_1(r)\\
-(\kappa_3)_2(r)&(\kappa_3)_1(r)
\end{pmatrix}.
\end{aligned}
\end{equation}

In deriving \eqref{eq:stage-66} and \eqref{eq:stage-72}, we showed that for \(0\leq t\leq t_c\),
\((\kappa_2)_1(t)\geq0\) and \((\kappa_3)_1(t)\geq B^{-1}\).
By the monotonicity of \(\mu_3\) on \([0,t_c]\) and by \eqref{eq:stage-121} and \eqref{eq:stage-135},
\[
\mu_3(r)-\mu_3(t)\geq\mu_3(r)-\mu_3(t_c)
=\arctan(3s_*/2)+o(1)=\frac\pi2+o(1).
\]
Since \(\alpha\geq1/2\), both entries in the first row of the first matrix in \eqref{eq:renew-product} are at least \(c/B\). By \eqref{eq:stage-129}, \eqref{eq:stage-132}, and \eqref{eq:renew-time},
\[
(\kappa_2)_2(r),\ (\kappa_3)_1(r)\geq\tfrac12,\qquad
-(\kappa_2)_1(r)\geq0,\qquad -(\kappa_3)_2(r)>0 .
\]
Thus \((\bar h_i)_1\geq c/B\). Comparing the four matrix factors in \eqref{eq:renew-h} with those in \(\bar h_i\) one at a time, we obtain from \eqref{eq:renew-input}, \eqref{eq:renew-error}, and the bound for \(P_3\) in the proof of the latter that
\[
\begin{aligned}
|h_{i,+}-\bar h_i|
&\leq C(1+\|P_3\|_{C(I)})^2
\left(\|F_+-P_3\|_{C(I)}+\|U_{j+1}-U_j\|_{C(I)}\right)\\
&\leq(CB(1+N))^C e^{-\frac34N^{1/8}}=o(B^{-1}).
\end{aligned}
\]
The last step uses \eqref{eq:renew-small}. This proves \eqref{eq:renew-past}.
\end{proof}

\begin{proposition}[Signs between the two contact times]\label{prop:renew-near}
For \(t_c\leq t\leq t_{j+1}\),
\begin{equation}\label{eq:renew-near}
(h_{1,+})_1(t)\geq c,\qquad
(h_{2,+})_1(t)\geq c\frac Q{s_*^2}(t_{j+1}-t).
\end{equation}
In particular, \((h_{2,+})_1\) vanishes on this interval only at \(t_{j+1}\).
\end{proposition}

\begin{proof}
Transport the fixed covector \(K_3\) along the exact solution and write
\begin{equation}\label{eq:renew-k}
\kappa_{3,+}=U_{j+1}^TF_+^{-T}K_3,\qquad
\partial_t\kappa_{3,+}=-G_{j+1}^T\kappa_{3,+}.
\end{equation}
The second identity follows from \eqref{eq:stage-26}. By \eqref{eq:renew-basis}, \eqref{eq:step-nominal}, and Lemma~\ref{lem:renew-error},
\[
|\kappa_{3,+}-\kappa_3|
\leq |K_3|\bigl(|F_+^{-T}-P_3^{-T}|+|U_{j+1}-U_j||P_3^{-T}|\bigr)
=o(B^{-1}).
\]
By \eqref{eq:stage-132}, \eqref{eq:stage-133}, and \eqref{eq:renew-time}, again writing \(r=t_{j+1}\), we have
\begin{equation}\label{eq:renew-k-sign}
\tfrac14\leq(\kappa_{3,+})_1(t)\leq3\quad(t_c\leq t\leq r),
\qquad -(\kappa_{3,+})_2(r)\geq s_* .
\end{equation}

Take \(v=h_{i,+}\). By \eqref{eq:renew-h}, \eqref{eq:renew-k}, and \(\det(U_{j+1}^TF_+^{-T})=1\),
\[
\det(\kappa_{3,+}(t),v(t))=\det(\kappa_{3,+}(r),e_i).
\]
Differentiating the ratio of the first components of the two covectors gives
\[
\begin{aligned}
\frac{\mathrm d}{\mathrm dt}\frac{v_1}{(\kappa_{3,+})_1}
&=\frac{v_1'(\kappa_{3,+})_1-v_1(\kappa_{3,+})_1'}{(\kappa_{3,+})_1^2}\\
&=-(G_{j+1})_{21}
\frac{\det(\kappa_{3,+}(r),e_i)}{(\kappa_{3,+})_1^2}.
\end{aligned}
\]
Integrating from \(t\) to \(r\), we obtain
\begin{equation}\label{eq:renew-ratio}
\frac{v_1(t)}{(\kappa_{3,+})_1(t)}
=\frac{(e_i)_1}{(\kappa_{3,+})_1(r)}
+\det(\kappa_{3,+}(r),e_i)
\int_t^r\frac{(G_{j+1})_{21}(u)}{(\kappa_{3,+})_1(u)^2}\dd u .
\end{equation}
By \eqref{eq:renew-positive} and \eqref{eq:renew-k-sign}, the integrand is at least \(cQ/s_*^2\). For \(i=1\), the determinant is \(-(\kappa_{3,+})_2(r)>0\), so
\[
(h_{1,+})_1(t)\geq\frac{(\kappa_{3,+})_1(t)}{(\kappa_{3,+})_1(r)}\geq\frac1{12}.
\]
For \(i=2\), the first term on the right of \eqref{eq:renew-ratio} vanishes. Hence
\[
(h_{2,+})_1(t)
=(\kappa_{3,+})_1(t)(\kappa_{3,+})_1(r)
\int_t^r\frac{(G_{j+1})_{21}(u)}{(\kappa_{3,+})_1(u)^2}\dd u
\geq c\frac Q{s_*^2}(r-t).
\]
Since \(h_{2,+}(r)=e_2\), the conclusion follows.
\end{proof}

\subsection{Closure of the iteration and the limiting time}\label{subsec:renew-induction}

Write \(B_j\) for the bound \(B\) at step \(j\). At each step we require \eqref{eq:step-data} and \eqref{eq:step-action} to hold for \(X=X^{(j)}\) on all of \([0,T_j^+]\). By \eqref{eq:stage-8}, to obtain these estimates on \([0,T_{j+1}^+]\) it suffices to restrict the time interval in each norm and extend the test functions by zero.

\begin{lemma}[Margin in the pressure gradient bounds]\label{lem:renew-pressure}
In \eqref{eq:stage-15}, take
\begin{equation}\label{eq:renew-pressure}
\theta_j=\frac1{16}+2e^{-\frac34N_j^{1/8}}.
\end{equation}
For \(N_j\) sufficiently large, if step \(j\) satisfies this condition, then step \(j+1\) satisfies the same condition with margin \(\theta_{j+1}\).
\end{lemma}

\begin{proof}
By \eqref{eq:stage-141}, \(N_{j+1}\geq2N_j\). Using the estimate for the ratio of consecutive terms from the proof of Lemma~\ref{lem:stage-persistence}, we obtain
\[
e^{-\frac34N_{j+1}^{1/8}}\leq\tfrac12e^{-\frac34N_j^{1/8}},\qquad
\theta_j-\theta_{j+1}\geq e^{-\frac34N_j^{1/8}}.
\]
By \eqref{eq:stage-15} and \eqref{eq:renew-input}, for every \(t\in I\),
\[
\begin{aligned}
|f_+(t)|&\geq |f(t)|-(\theta_j-\theta_{j+1})\geq\tfrac34+\theta_{j+1},\\
|f_+(t)|&\leq |f(t)|+(\theta_j-\theta_{j+1})\leq\tfrac54-\theta_{j+1},\\
|\partial_tf_+(t)|&\leq |f_t(t)|+(\theta_j-\theta_{j+1})\leq\tfrac74-\theta_{j+1}.
\end{aligned}
\]
This proves the claim.
\end{proof}

\begin{proposition}[Propagation of the action and regularity estimates]\label{prop:renew-bounds}
Suppose that the orders of differentiation and expansion at this step are chosen according to the rule following \eqref{eq:correct-order}. On \([0,T_{j+1}^+]\), the parameters in \eqref{eq:phase-parent}, \eqref{eq:step-data}, and \eqref{eq:step-action} may be taken to be
\begin{equation}\label{eq:renew-data}
k_{j+1}=\frac{3a_1}8k_j,\qquad
(r_1,k)_{\text{next step}}=(r_4,k^{[3]})_{\text{current step}} .
\end{equation}
Independently of \(j\) and the order of differentiation, one can choose a constant \(C\geq1\) such that with
\begin{equation}\label{eq:renew-budget}
B_{j+1}=C B^{[3]}
\end{equation}
the bounds \eqref{eq:stage-19}, \eqref{eq:stage-20}, and \eqref{eq:phase-old-cost} also hold at the next step.
\end{proposition}

\begin{proof}
\proofstep{Action.}
By \eqref{eq:correct-three-action}, the action satisfies \eqref{eq:step-action} at every initial position and \eqref{eq:phase-parent} at the center, with the same \(c_*\). Repeated substitution in \eqref{eq:correct-move-data} gives
\[
k^{[3]}=\left(\frac38\right)^3\min\{k,a_1k_j\}\leq k_{j+1}.
\]
Here \(k\) on the right is the constant valid throughout space before the first shear of the current step.

\proofstep{Regularity and the central trajectory.}
By Lemma~\ref{lem:correct-radius}, with \(r_4,k^{[3]}\) the left-hand side of \eqref{eq:step-data} is at most \(B^{[3]}\). Hence \(k_{j+1}^{-1}\leq(k^{[3]})^{-1}\leq B^{[3]}\). By \(F^{(j+1)}_t=\nabla_y X^{(j+1)}_t\) and Sobolev embedding,
\[
\begin{aligned}
\|F_+\|_{C(I)}+\|\partial_t F_+\|_{C(I)}
&\leq C\left(1+\|F^{(j+1)}-I_2\|_{C(I;H^6)}
+\|X^{(j+1)}_t\|_{C(I;H^6)}\right)\\
&\leq C B^{[3]}.
\end{aligned}
\]
By \eqref{eq:step-data}, we also have \(\|\nabla_ya_0\|_\infty\leq C B^{[3]}\). Since \(\det F_+=1\), we have \(|F_+^{-T}|=|F_+|\). By Proposition~\ref{prop:renew-density}, \eqref{eq:stage-18} already holds at the new contact time. Combining this with \eqref{eq:stage-2} gives
\[
\lambda_{j+1}^2\leq |g_+(t_{j+1})|
\leq |F_+(t_{j+1})|\,\|\nabla_ya_0\|_\infty
\leq C(B^{[3]})^2.
\]
By \eqref{eq:stage-14} and \eqref{eq:stage-141}, \(\lambda_{j+1}=N_{j+1}/\tau_{j+1}\geq1\). By \eqref{eq:stage-8} and \eqref{eq:stage-19}, \(t_{j+1}<T_j^+=t_c+\tau_j/2\leq B_j+1\).

By \eqref{eq:renew-past} and \eqref{eq:renew-near},
\[
\inf_{0\leq t\leq t_{j+1}}(h_{1,+})_1(t)\geq c B_j^{-1},\qquad
\inf_{0\leq t\leq t_{j+1}}(h_{2,+})_1(t)=0 .
\]
Since \(B_j\leq B^{[3]}\), a sufficiently large fixed \(C\) in \eqref{eq:renew-budget} controls all these quantities. The higher-order estimates needed at the next step then follow from \eqref{eq:step-higher}. Finally, the estimates following \eqref{eq:correct-next-budget} give, for \(N_j\) sufficiently large,
\[
\log B_{j+1}=\log(C B^{[3]})\leq N_{j+1}^{1/12}.
\]
\end{proof}

\begin{theorem}[Closure of the iteration]\label{thm:renew-induction}
There exists a fixed \(L\) sufficiently large that, for every \(j\geq0\), there is a smooth finite-energy solution \((\rho^{(j)},u^{(j)},p^{(j)})\) on \([0,T_j^+]\) satisfying \eqref{eq:stage-1} and
\begin{equation}\label{eq:renew-density-all}
\rho^{(j)}(t,X^{(j)}(t,y))=\rho_0(y)=b_L(|y|^2)^{-1},\qquad
\frac45\leq\rho^{(j)}(t,x)\leq\frac43.
\end{equation}
At each step, \eqref{eq:stage-5} and \eqref{eq:stage-6} hold. There is a sequence of integers \(m_j\to\infty\) such that \eqref{eq:stage-7} holds for \(3\leq m\leq m_j\).
\end{theorem}

\begin{proof}
\proofstep{Constants and initial solution.}
Fix \(C_g\) as specified after \eqref{eq:renew-density}. In the proof of Theorem~\ref{thm:phase-action}, \(a_2\) can be determined from the lower bound in \eqref{eq:phase-pressure-out} for \(\alpha\geq3/4\), independently of \(c_*\). We may therefore first choose
\[
0<c_*\leq\min\{1/2,a_2/2\},
\]
and then fix \(a_1\) and the corresponding thresholds. Choose \(N(m)\) according to \eqref{eq:correct-order}, increasing the thresholds to ensure that all estimates in this section hold and that \(2e^{-3N(6)^{1/8}/4}\leq1/16\).

Take the annular steady solution \eqref{eq:ann-solution}. By \eqref{eq:stage-4}, \eqref{eq:ann-budget}, and \eqref{eq:ann-log-small}, we can fix \(L\) once and for all so that
\[
N_0=\tau_0\sqrt L\geq N(6),\qquad
B_0=C_{6,0}L^6,\qquad \log B_0\leq N_0^{1/12}.
\]
By \eqref{eq:renew-pressure}, \(\theta_0\leq1/8\). Proposition~\ref{prop:stage-initial} verifies the conditions of Definition~\ref{def:stage-center}. By \eqref{eq:ann-action-global} and \eqref{eq:ann-action-local}, we may take
\[
k=k_0=\frac12,\qquad r_1=\delta_0 .
\]
By \eqref{eq:ann-crest-frame} and \eqref{eq:ann-scale-budget}, we have \eqref{eq:phase-old-cost}. As shown after Definition~\ref{def:step-data}, \eqref{eq:step-data} holds on all of \([0,T_0^+]\).

\proofstep{Induction.}
Suppose that step \(j\) satisfies the conditions in Definitions~\ref{def:stage-center} and~\ref{def:phase-parent} and the conditions on the full interval stated at the start of this subsection, with \(\theta=\theta_j,\ N_j\geq N(6)\). Choose \(m_j,D_j\) according to the rule following \eqref{eq:correct-order}. Then \(m_j\geq6\) and \(N_j\geq N(m_j)\).
By \eqref{eq:stage-140}--\eqref{eq:stage-142} and \(R=N_j^{1280}\),
\[
T_{j+1}^-=t_j+\tau_{j+1},\quad 0<\tau_{j+1}<\tfrac14\tau_j,\quad
2N_j\leq N_{j+1}=\left(\frac{d_3}{\lambda Q}\right)^{1/2}N_j^{128}
\leq\sqrt{\sigma_{j+1}}.
\]
Hence \eqref{eq:stage-5} and \eqref{eq:stage-14} hold. Propositions~\ref{prop:correct-three} and~\ref{prop:correct-exact} give a smooth finite-energy solution, and \eqref{eq:stage-2} and \eqref{eq:ann-bounds} imply \eqref{eq:renew-density-all}.
Lemma~\ref{lem:renew-pressure} gives \eqref{eq:stage-15}. The remaining induction hypotheses follow from \eqref{eq:renew-generator}, \eqref{eq:renew-density}, and Proposition~\ref{prop:renew-bounds}.

\proofstep{Vorticity lower bound and early-time errors.}
Taking \(t=T_{j+1}^-\) in \eqref{eq:renew-gain} gives \eqref{eq:stage-6}. By \eqref{eq:stage-92}, \(t_p-T_j^-=(1/2-3\gamma/8)\tau_j>0\). By the choice of thresholds following \eqref{eq:correct-order}, the coefficient on the right-hand side of \eqref{eq:correct-three-early} for \(m=m_j\) may be taken to be \(1\). Restricting to \([0,T_j^-]\), we obtain
\begin{equation}\label{eq:renew-early}
\begin{aligned}
&\|u^{(j+1)}-u^{(j)}\|_{C([0,T_j^-];H_x^{m_j})}
+\|f^{(j+1)}-f^{(j)}\|_{C([0,T_j^-];H_y^{m_j})}\\
&\quad+\|X^{(j+1)}-X^{(j)}\|_{C^{m_j}([0,T_j^-];H_y^{m_j}\cap W_y^{m_j,\infty})}
\leq e^{-\frac34N_j^{1/8}} .
\end{aligned}
\end{equation}
Thus \eqref{eq:stage-7} holds for every \(3\leq m\leq m_j\). By \eqref{eq:stage-9}, for any fixed \(m\geq6\) and all sufficiently large \(j\), we have \(N_j\geq2^jN_0\geq N(m)\). By the definition of \(m_j\), we have \(m_j\geq m\), so \(m_j\to\infty\).
\end{proof}

\begin{corollary}[Limiting time of the iteration]\label{cor:renew-time}
There exists \(T_\infty\in(0,T_0)\) such that
\begin{equation}\label{eq:renew-limit}
T_j^-\uparrow T_\infty,\qquad T_j^+\downarrow T_\infty,\qquad
T_\infty=T_0^-+\frac{\tau_0}2+\frac32\sum_{j=1}^{\infty}\tau_j .
\end{equation}
For each fixed \(j\geq0\) and all \(k\geq j+1\),
\begin{equation}\label{eq:renew-persistence}
\|\omega^{(k)}(T_{j+1}^-)\|_{L^\infty}\geq\tfrac12 N_j .
\end{equation}
\end{corollary}

\begin{proof}
By \eqref{eq:stage-8} and \eqref{eq:stage-9}, both sequences of endpoints are strictly monotone and \(T_j^+-T_j^-=\tau_j\leq4^{-j}\tau_0\to0\). Thus they have a common limit \(T_\infty\), with
\[
0<T_0^-<T_\infty<T_0^+=T_0 .
\]
By \eqref{eq:stage-3} and \eqref{eq:stage-5},
\[
T_{j+1}^--T_j^-=\frac{\tau_j}2+\tau_{j+1}.
\]
Summing gives \eqref{eq:renew-limit}. Finally, by Theorem~\ref{thm:renew-induction} and Lemma~\ref{lem:stage-persistence},
\[
\|\omega^{(k)}(T_{j+1}^-)\|_{L^\infty}
\geq N_j-Ce^{-\frac34N_{j+1}^{1/8}}\geq\tfrac12 N_j ,
\]
where the last inequality holds provided \(L\) was chosen to make \(N_0\) sufficiently large.
\end{proof}

\section{The limiting solution and finite-time blow-up}\label{sec:limit}
\subsection{Convergence of the flow maps and their inverses}\label{subsec:limit-flow}

Consider the sequence of solutions constructed in Theorem~\ref{thm:renew-induction}, and let \(T_\infty\) be as in \eqref{eq:renew-limit}. Fix \(0<T<T_\infty\) and set \(I=[0,T]\). By \eqref{eq:renew-limit}, for all sufficiently large \(j\),
\[
0<T<T_j^-<T_\infty<T_j^+ .
\]

\begin{lemma}[Strong convergence on a fixed time interval]\label{lem:limit-flow}
There exist \(X,u,f\) such that for all nonnegative integers \(m,r\), as \(j\to\infty\),
\begin{equation}\label{eq:limit-strong}
\begin{aligned}
X^{(j)}-y&\longrightarrow X-y
&&\text{in } C^r(I;H_y^m\cap W_y^{m,\infty}),\\
f^{(j)}&\longrightarrow f
&&\text{in } C^r(I;H_y^m\cap W_y^{m,\infty}),\\
u^{(j)}&\longrightarrow u
&&\text{in } C(I;H_x^m).
\end{aligned}
\end{equation}
Writing \(F=\nabla_yX\), we have
\begin{equation}\label{eq:limit-material}
\left\{\begin{aligned}
&X_t=u\circ X,\qquad X_{tt}=-a_0 f,\\
&X(0,y)=y,\qquad \det F=1 .
\end{aligned}\right.
\end{equation}
\end{lemma}

\begin{proof}
Fix \(m,r\). Since \(m_j\to\infty\), we can take \(j\) so large that \(T\leq T_i^-\) and \(m_i\geq\max\{m,r+2\}\) for every \(i\geq j\). For \(k>j\), summing \eqref{eq:renew-early} from \(i=j\) to \(k-1\) and using the geometric series estimate in the proof of Lemma~\ref{lem:stage-persistence} gives
\begin{equation}\label{eq:limit-tail}
\begin{aligned}
&\|X^{(k)}-X^{(j)}\|_{C^{r+2}(I;H_y^m\cap W_y^{m,\infty})}
+\|u^{(k)}-u^{(j)}\|_{C(I;H_x^m)}\\
&\qquad\leq C_{m,r}\sum_{i=j}^{k-1}e^{-\frac34N_i^{1/8}}
\leq 2C_{m,r}e^{-\frac34N_j^{1/8}} .
\end{aligned}
\end{equation}
By \eqref{eq:step-higher} and Sobolev embedding, \(X^{(j)}-y\) belongs to the space in this estimate. Completeness gives the strong limits \(X-y,u\). The limits obtained for different orders and different time intervals agree on their common domains.

By \eqref{eq:renew-density-all}, all the solutions have the same initial density \(\rho_0\). By \eqref{eq:material-identities},
\[
f^{(j)}=-\rho_0 X_{tt}^{(j)},\qquad f:=-\rho_0 X_{tt}.
\]
Since \(\rho_0-1\in C_c^\infty\), the Leibniz rule gives
\[
\|f^{(j)}-f\|_{C^r(I;H_y^m\cap W_y^{m,\infty})}
\leq C_m\|X^{(j)}-X\|_{C^{r+2}(I;H_y^m\cap W_y^{m,\infty})}\longrightarrow0 .
\]
This proves \eqref{eq:limit-strong}.

From \eqref{eq:stage-2} and the uniform convergence \(\nabla_yX^{(j)}\to F\), we obtain \(X(0,y)=y\) and \(\det F=1\). For every \(t\in I\), \eqref{eq:flow-map} gives
\[
\begin{aligned}
\|X_t^{(j)}-u\circ X\|_\infty
&=\|u^{(j)}\circ X^{(j)}-u\circ X\|_\infty\\
&\leq\|u^{(j)}-u\|_\infty
+\|\nabla_xu\|_\infty\|X^{(j)}-X\|_\infty .
\end{aligned}
\]
Fix \(s>2\). By \eqref{eq:limit-strong} and \(H^{\lceil s\rceil}\hookrightarrow H^s\hookrightarrow W^{1,\infty}\), the right-hand side tends to zero uniformly in time. Thus \(X_t=u\circ X\), which proves \eqref{eq:limit-material}.
\end{proof}

By \eqref{eq:limit-strong}, \(X,f\) are smooth in \((t,y)\). Since \(\det F^{(j)}=\det F=1\), the cofactor formula \eqref{eq:cofactor} gives, for any nonnegative integers \(m,r\),
\begin{equation}\label{eq:limit-deformation}
\bigl(F^{(j)}-I_2,(F^{(j)})^{-1}-I_2\bigr)
\longrightarrow (F-I_2,F^{-1}-I_2)
\quad\text{in } C^r(I;H_y^m\cap W_y^{m,\infty}).
\end{equation}

\begin{proposition}[Invertibility of the limiting flow map]\label{prop:limit-inverse}
Each \(X(t,\cdot)\) is an area-preserving diffeomorphism of \(\R^2\). Write
\[
Y^{(j)}(t,\cdot)=X^{(j)}(t,\cdot)^{-1},\qquad
Y(t,\cdot)=X(t,\cdot)^{-1}.
\]
Then \(Y\) is smooth in \((t,x)\), and for \(q=2,\infty\),
\begin{equation}\label{eq:limit-inverse}
\sup_{t\in I}\|Y^{(j)}-Y\|_{L_x^q}
\leq C_T\sup_{t\in I}\|X^{(j)}-X\|_{L_y^q}\longrightarrow0 .
\end{equation}
\end{proposition}

\begin{proof}
By \eqref{eq:limit-strong} and Sobolev embedding, \(u\in C(I;W^{1,\infty})\). By \eqref{eq:limit-material}, \(X\) is the flow map of \(u\). For every \(t\in I\) and \(x\in\R^2\), the trajectory ending at \(x\) at time \(t\) extends uniquely back to time \(0\). Thus \(X(t,\cdot)\) is bijective. Applying Gronwall's inequality along backward trajectories gives
\begin{equation}\label{eq:limit-lower}
|y-z|\leq\exp\!\left(\int_0^t\|\nabla_xu(\tau)\|_\infty\dd\tau\right)
|X(t,y)-X(t,z)|\leq C_T|X(t,y)-X(t,z)|.
\end{equation}
Continuous dependence on the terminal time and position gives continuity of \(Y\). Since \(\det F=1\), the inverse function theorem with parameters implies that \(Y\) is smooth for \(0<t<T\). Differentiating \(X(t,Y(t,x))=x\) yields
\begin{equation}\label{eq:limit-inverse-derivatives}
\nabla_xY=F^{-1}\circ Y,\qquad
Y_t=-(F^{-1}X_t)\circ Y,\qquad \det\nabla_xY=1 .
\end{equation}
The right-hand sides extend continuously to \(t=0,T\). Repeated differentiation gives continuity of all derivatives up to the endpoints. Changing variables by \(x=X^{(j)}(t,y)\) and using \eqref{eq:limit-lower}, we obtain
\[
\|Y^{(j)}-Y\|_{L_x^q}
=\|Y\circ X-Y\circ X^{(j)}\|_{L_y^q}
\leq C_T\|X^{(j)}-X\|_{L_y^q}.
\]
Together with \eqref{eq:limit-strong}, this proves \eqref{eq:limit-inverse}.
\end{proof}

\subsection{The limiting equations and the standard pressure}\label{subsec:limit-euler}

By \eqref{eq:limit-material}, \(u=X_t\circ Y\). Define the reciprocal density, the density and the Eulerian vector field associated with \(f\) by
\begin{equation}\label{eq:limit-fields}
a=a_0\circ Y,\qquad \rho=\rho_0\circ Y,\qquad f_{\mathrm E}=f\circ Y .
\end{equation}
By Proposition~\ref{prop:limit-inverse}, these fields and \(u\) are smooth. Moreover, \eqref{eq:ann-bounds} gives
\[
a\rho=1,\qquad \frac34\leq a\leq\frac54,\qquad \frac45\leq\rho\leq\frac43.
\]

\begin{lemma}[The limiting pressure gradient]\label{lem:limit-composition}
For the field \(f_{\mathrm E}\) in \eqref{eq:limit-fields}, we have
\begin{equation}\label{eq:limit-euler-convergence}
F^Tf\in C(I;G),\qquad f_{\mathrm E}(t)\in G\quad(t\in I).
\end{equation}
\end{lemma}

\begin{proof}
By \eqref{eq:f-Q-gradient} and Lemma~\ref{lem:pressure-lagrangian}, for all sufficiently large \(j\) and every \(t\in I\),
\((F^{(j)})^Tf^{(j)}=\nabla_y\pi_{X^{(j)}}\in G\). By \eqref{eq:limit-strong} and \eqref{eq:limit-deformation},
\begin{equation}\label{eq:limit-compose-zero}
\begin{aligned}
&\|(F^{(j)})^Tf^{(j)}-F^Tf\|_{C(I;L_y^2)}\\
&\quad\leq\|F^{(j)}\|_{C(I;L_y^\infty)}\|f^{(j)}-f\|_{C(I;L_y^2)}
+\|F^{(j)}-F\|_{C(I;L_y^\infty)}\|f\|_{C(I;L_y^2)}
\longrightarrow0 .
\end{aligned}
\end{equation}
Since \(G\) is closed in \(L^2\), we have \(F^Tf\in C(I;G)\).

Fix \(t\in I\). By \eqref{eq:gradient-space}, choose \(\psi_n\in C_c^\infty(\R^2)\) such that \(\nabla_y\psi_n\to F^Tf\) in \(L_y^2\). Transforming gradients as in the proof of Lemma~\ref{lem:pressure-lagrangian} and using \eqref{eq:limit-inverse-derivatives} and \(\det F=1\), we obtain
\begin{equation}\label{eq:limit-compose-diff}
\begin{aligned}
\|\nabla_x(\psi_n\circ Y)-f_{\mathrm E}\|_{L_x^2}
&=\|F^{-T}(\nabla_y\psi_n-F^Tf)\|_{L_y^2}\\
&\leq\|F^{-1}\|_\infty\|\nabla_y\psi_n-F^Tf\|_{L_y^2}\longrightarrow0 .
\end{aligned}
\end{equation}
Since \(\psi_n\circ Y\in C_c^\infty(\R^2)\), it follows that \(f_{\mathrm E}(t)\in G\).
\end{proof}

\begin{proposition}[The limiting solution and its standard pressure]\label{prop:limit-euler}
There exists a unique standard pressure \(p\) normalized by \(p(t,0)=0\) such that
\begin{equation}\label{eq:limit-euler}
\left\{\begin{aligned}
&D_t\rho=0,\qquad \rho D_tu+\nabla_xp=0,\\
&\Div_xu=0,\qquad \nabla_xp=f\circ Y .
\end{aligned}\right.
\end{equation}
This gives a smooth finite-energy solution of \eqref{eq:euler} on \([0,T_\infty)\).
\end{proposition}

\begin{proof}
\proofstep{The pressure gradient.}
By \eqref{eq:limit-euler-convergence} and \eqref{eq:gradient-space}, \(\curl_x f_{\mathrm E}=0\) in the sense of distributions and hence pointwise, since \(f_{\mathrm E}\) is smooth. Set
\begin{equation}\label{eq:limit-gauge}
p(t,x)=\int_0^1 f_{\mathrm E}(t,\sigma x)\cdot x\dd\sigma .
\end{equation}
Then \(p\) is smooth and \(p(t,0)=0\). Using \(\partial_{x_i}(f_{\mathrm E})_k=\partial_{x_k}(f_{\mathrm E})_i\), we find for \(i=1,2\) that
\[
\begin{aligned}
\partial_{x_i}p(t,x)
&=\int_0^1\left((f_{\mathrm E})_i(t,\sigma x)+\sigma\sum_{k=1}^2 x_k\partial_{x_i}(f_{\mathrm E})_k(t,\sigma x)\right)\dd\sigma\\
&=\int_0^1\partial_\sigma\bigl(\sigma (f_{\mathrm E})_i(t,\sigma x)\bigr)\dd\sigma=(f_{\mathrm E})_i(t,x).
\end{aligned}
\]

\proofstep{The equations.}
By \eqref{eq:limit-material} and \eqref{eq:limit-fields}, differentiating at fixed \(y\) gives
\[
\begin{aligned}
(D_t\rho)\circ X&=\partial_t(\rho\circ X)=\partial_t\rho_0=0,\\
(\rho D_tu)\circ X&=\rho_0\partial_t(u\circ X)=\rho_0 X_{tt}
=-f=-(\nabla_xp)\circ X .
\end{aligned}
\]
Since \(F_t=(\nabla_xu\circ X)F\) and \(\det F=1\),
\[
(\Div_xu)\circ X=\operatorname{tr}(F_tF^{-1})
=\partial_t\log\det F=0 .
\]
As \(X(t,\R^2)=\R^2\), this proves \eqref{eq:limit-euler}. The pressure equation \eqref{eq:pressure-div} follows, and integration by parts gives \eqref{eq:pressure-closed}. Together with \eqref{eq:limit-euler-convergence}, this shows that \(p\) is a standard pressure. Lemma~\ref{lem:pressure-bound} gives uniqueness of its gradient, so the normalization \(p(t,0)=0\) determines the pressure uniquely.

\proofstep{Smoothness and finite energy.}
By \(Y(0,x)=x\), \eqref{eq:limit-strong} and \eqref{eq:limit-fields},
\[
\rho(0,x)=\rho_0(x),\qquad u(0,x)=X_t(0,x),\qquad u\in C(I;H^\infty).
\]
Since \(X,f,Y\) are smooth, the identity \(u=X_t\circ Y\) and formulas \eqref{eq:limit-fields} and \eqref{eq:limit-gauge} show that \(\rho,u,p\) are smooth in space and time. As \(\rho\leq 4/3\), \eqref{eq:energy-definition} gives
\[
E(t)\leq\tfrac23\|u(t)\|_{L^2}^2<\infty .
\]
The limits \(X,u,f\) for different \(T<T_\infty\) agree on overlapping intervals, and hence so do \(Y,\rho,p\). The conclusion follows from Definition~\ref{def:solution}.
\end{proof}

\subsection{Initial data and the energy identity}\label{subsec:limit-initial}

All the solutions have the same initial density. By \eqref{eq:ann-solution} and \eqref{eq:renew-density-all}, the initial data of the limiting solution are
\begin{equation}\label{eq:limit-data}
\rho_0(x)=\frac1{b_L(|x|^2)},\qquad
u_0(x)=X_t(0,x)=\lim_{j\to\infty}u^{(j)}(0,x).
\end{equation}

\begin{proposition}[Construction and decay of the initial velocity]\label{prop:limit-data}
The data \eqref{eq:limit-data} satisfy \eqref{eq:main-data}. The following expansion converges absolutely in every \(H^m(\R^2)\):
\begin{equation}\label{eq:limit-series}
u_0(x)=\Omega(|x|^2)Jx
+\sum_{j=0}^\infty\partial_t\bigl(X^{(j+1)}-X^{(j)}\bigr)(0,x).
\end{equation}
For every multi-index \(\alpha\),
\begin{equation}\label{eq:limit-decay}
\lim_{|x|\to\infty}\partial_x^\alpha u_0(x)=0 .
\end{equation}
\end{proposition}

\begin{proof}
By \eqref{eq:ann-bounds} and \eqref{eq:ann-support},
\[
\rho_0-1=\frac{1-a_0}{a_0}\in C_c^\infty(\R^2),\qquad
\frac45\leq\rho_0\leq\frac43 .
\]
By \eqref{eq:stage-2}, \(X^{(j)}(0,x)=x\) at every step. Hence
\[
\partial_t\bigl(X^{(j+1)}-X^{(j)}\bigr)(0,x)
=u^{(j+1)}(0,x)-u^{(j)}(0,x).
\]
Fix \(m\) and choose \(j_0\) such that \(m_j\geq m\) for \(j\geq j_0\). By \eqref{eq:renew-early} and the geometric series estimate in the proof of Lemma~\ref{lem:stage-persistence},
\[
\begin{aligned}
\sum_{j\geq j_0}\|\partial_t(X^{(j+1)}-X^{(j)})(0)\|_{H^m}
&\leq C_m\sum_{j\geq j_0}e^{-\frac34N_j^{1/8}}\\
&\leq 2C_m e^{-\frac34N_{j_0}^{1/8}}<\infty .
\end{aligned}
\]
The first \(j_0\) terms also belong to \(H^m\). Summing the differences of the initial velocities and using \eqref{eq:ann-solution} and \eqref{eq:limit-strong} gives \eqref{eq:limit-series}, with
\[
u_0\in H^\infty,\qquad
\Div_xu_0=\lim_{j\to\infty}\Div_xu^{(j)}(0)=0 .
\]

For each \(\alpha\), choose \(\varphi_n\in C_c^\infty(\R^2;\R^2)\) approximating \(\partial_x^\alpha u_0\) in \(H^2\). By Sobolev embedding,
\[
\limsup_{|x|\to\infty}|\partial_x^\alpha u_0(x)|
\leq\|\partial_x^\alpha u_0-\varphi_n\|_\infty
\leq C\|\partial_x^\alpha u_0-\varphi_n\|_{H^2}\longrightarrow0 .
\]
This proves \eqref{eq:limit-decay}.
\end{proof}

\begin{corollary}[Density bounds and energy conservation]\label{cor:limit-energy}
For every \(0\leq t<T_\infty\),
\begin{equation}\label{eq:limit-energy}
\begin{aligned}
&\frac45\leq\rho(t,x)\leq\frac43,\\
&E(t)=\frac12\int_{\R^2}\rho_0(y)|X_t(t,y)|^2\dd y
=\frac12\int_{\R^2}\rho_0(y)|u_0(y)|^2\dd y<\infty .
\end{aligned}
\end{equation}
\end{corollary}

\begin{proof}
By \eqref{eq:limit-fields}, \(\rho(t,X(t,y))=\rho_0(y)\), so the initial upper and lower bounds on the density persist. Proposition~\ref{prop:limit-euler} allows us to apply Lemma~\ref{lem:energy} to the limiting solution. Using \eqref{eq:limit-data} and \eqref{eq:energy-pullback} gives \eqref{eq:limit-energy}.
\end{proof}

\subsection{Uniqueness and finite-time blow-up}\label{subsec:limit-blowup}

\begin{lemma}[Uniqueness of the smooth finite-energy solution]\label{lem:limit-unique}
Let \((\rho_i,u_i,p_i)\), \(i=1,2\), be smooth finite-energy solutions with initial data \eqref{eq:limit-data}, the second being the solution given by Proposition~\ref{prop:limit-euler}. Then on their common interval of existence,
\[
\rho_1=\rho_2,\qquad u_1=u_2,\qquad \nabla_xp_1=\nabla_xp_2 .
\]
\end{lemma}

\begin{proof}
Fix a closed interval \([0,T]\) in the common interval of existence and write
\[
r=\rho_1-\rho_2,\qquad w=u_1-u_2,\qquad
D_i=\partial_t+u_i\cdot\nabla_x\quad(i=1,2).
\]
Since \(D_1=D_2+w\cdot\nabla_x\),
\[
\rho_1D_1u_2
=\rho_2D_2u_2+rD_2u_2+\rho_1(w\cdot\nabla_x)u_2 .
\]
Subtracting the two systems \eqref{eq:euler} gives
\begin{equation}\label{eq:limit-difference}
\left\{\begin{aligned}
&D_1r=-w\cdot\nabla_x\rho_2,\\
&\rho_1D_1w+\nabla_x(p_1-p_2)
=-\rho_1(w\cdot\nabla_x)u_2-rD_2u_2,\\
&\Div_xw=0,\qquad (r,w)|_{t=0}=(0,0).
\end{aligned}\right.
\end{equation}

\proofstep{Energy of the difference.}
Let \(X_i\) be the flow map of \(u_i\). Since \(\rho_i\circ X_i=\rho_0\) and \(\det\nabla_yX_i=1\),
\[
\|\rho_i(t)-1\|_2=\|\rho_0-1\|_2,\qquad \tfrac45\leq\rho_i\leq\tfrac43 .
\]
For the second solution, \eqref{eq:limit-inverse-derivatives}, \eqref{eq:limit-fields} and \eqref{eq:limit-euler} give
\[
\nabla_x\rho_2=(F^{-T}\nabla_y\rho_0)\circ Y,\qquad
D_2u_2=-(a_0 f)\circ Y .
\]
By \eqref{eq:limit-strong}, \eqref{eq:limit-deformation} and Sobolev embedding,
\[
\sup_{0\leq t\leq T}
\bigl(\|\nabla_x\rho_2\|_\infty+\|\nabla_xu_2\|_\infty+\|D_2u_2\|_\infty\bigr)
\leq C_T .
\]
Applying \eqref{eq:pressure-bound} to each solution yields
\[
\sup_{0\leq t\leq T}\|\nabla_xp_i\|_2
\leq \tfrac43\sup_{0\leq t\leq T}\bigl(\|u_i\|_\infty\|\nabla_xu_i\|_2\bigr)<\infty .
\]
It follows from \eqref{eq:limit-difference} that \(D_1r,D_1w\in L^\infty(0,T;L^2)\). Integrating along \(X_1\), we find for \(v=r,w\) that
\[
v(t,X_1(t,y))=\int_0^t(D_1v)(s,X_1(s,y))\dd s,\qquad
\|(D_1v)\circ X_1\|_2=\|D_1v\|_2 .
\]
Hence \(r\circ X_1,w\circ X_1\in W^{1,\infty}(0,T;L^2)\). Define
\begin{equation}\label{eq:limit-difference-energy}
\begin{aligned}
\mathcal E(t)
&=\int_{\R^2}\bigl(r^2+\rho_1|w|^2\bigr)(t,x)\dd x\\
&=\int_{\R^2}\bigl(|r\circ X_1|^2+\rho_0|w\circ X_1|^2\bigr)(t,y)\dd y .
\end{aligned}
\end{equation}
Differentiating the second expression and changing variables back to \(x\) gives, for almost every \(t\),
\[
\frac12\mathcal E'(t)=\int_{\R^2}\bigl(rD_1r+\rho_1 w\cdot D_1w\bigr)\dd x .
\]

\proofstep{The pressure term and uniqueness.}
Since \(w\in L^2\) and \(\Div_xw=0\), the standard pressure condition for both solutions and \eqref{eq:gradient-space} imply
\[
\int_{\R^2}w\cdot\nabla_x(p_1-p_2)\dd x=0 .
\]
Substituting \eqref{eq:limit-difference}, we obtain
\begin{equation}\label{eq:limit-gronwall}
\begin{aligned}
\frac12\mathcal E'(t)
&=-\int_{\R^2}rw\cdot(\nabla_x\rho_2+D_2u_2)\dd x
-\int_{\R^2}\rho_1w\cdot (w\cdot\nabla_x)u_2\dd x\\
&\leq C_T\|r\|_2\|w\|_2+\|\nabla_xu_2\|_\infty\int_{\R^2}\rho_1|w|^2\dd x
\leq C_T\mathcal E(t).
\end{aligned}
\end{equation}
Since \(\mathcal E(0)=0\), Gronwall's inequality gives \(\mathcal E(t)=0\), so \(r=w=0\). Equation \eqref{eq:limit-difference} then yields \(\nabla_xp_1=\nabla_xp_2\).
\end{proof}

\begin{proposition}[Vorticity lower bound for the limiting solution]\label{prop:limit-vorticity}
Let \(\omega=\curl u\). For every \(j\geq0\),
\begin{equation}\label{eq:limit-vorticity}
\|\omega(T_{j+1}^-)\|_{L^\infty}\geq\tfrac12 N_j .
\end{equation}
\end{proposition}

\begin{proof}
Fix \(j\) and choose \(T_{j+1}^-<T<T_\infty\) by \eqref{eq:renew-limit}. Fix \(s>2\). By \eqref{eq:limit-strong} and \(H^{\lceil s\rceil}\hookrightarrow H^s\hookrightarrow W^{1,\infty}\),
\[
\sup_{0\leq t\leq T}\|\omega^{(k)}(t)-\omega(t)\|_\infty
\leq C_s\|u^{(k)}-u\|_{C([0,T];H^s)}
\longrightarrow0\qquad(k\to\infty).
\]
Letting \(k\to\infty\) in \eqref{eq:renew-persistence} gives \eqref{eq:limit-vorticity}.
\end{proof}

\begin{proof}[Proof of Theorem~\ref{thm:main}]
Take the initial data \eqref{eq:limit-data}. By Proposition~\ref{prop:limit-data}, they satisfy \eqref{eq:main-data}. Proposition~\ref{prop:limit-euler} gives a smooth finite-energy solution on \([0,T_\infty)\), so \(T_*\geq T_\infty\). By \eqref{eq:renew-limit}, \eqref{eq:limit-vorticity} and \eqref{eq:stage-9},
\[
T_{j+1}^-\uparrow T_\infty,\qquad
\|\omega(T_{j+1}^-)\|_\infty\geq\tfrac12 N_j\geq2^{j-1}N_0\longrightarrow\infty .
\]
Consequently,
\begin{equation}\label{eq:limit-blowup}
\limsup_{t\uparrow T_\infty}\|\omega(t)\|_{L^\infty}=\infty .
\end{equation}
If \(T_*>T_\infty\), Lemma~\ref{lem:limit-unique} implies that a solution with the same initial data on a longer interval agrees with our solution on \([0,T_\infty)\). It thus extends the solution smoothly across \(T_\infty\), contradicting \eqref{eq:nonextension} and \eqref{eq:limit-blowup}. Hence
\[
0<T_*=T_\infty<T_0<\infty .
\]
Thus \eqref{eq:limit-blowup} is precisely \eqref{eq:main-blowup}. Uniqueness follows from Lemma~\ref{lem:limit-unique}, and the density bounds and energy identity in \eqref{eq:main-conservation} follow from \eqref{eq:limit-energy}.
\end{proof}

\medskip
\noindent\textbf{Acknowledgments.}
Zhaoyang Yin was partially supported by the National Natural Science
Foundation of China (Grant No.~12571261).

\medskip
\noindent\textbf{Conflict of interest.}
The authors declare that they have no conflict of interest.

\medskip
\noindent\textbf{Data availability statement.}
No datasets were generated or analyzed during this study.


\begingroup
\small
\begin{thebibliography}{99}
\phantomsection
\addcontentsline{toc}{section}{References}
\setlength{\itemsep}{3pt plus 1pt minus 1pt}
\bibitem{Lichtenstein}
L. Lichtenstein,
\emph{\"Uber einige Existenzprobleme der Hydrodynamik homogener,
unzusammendr\"uckbarer, reibungsloser Fl\"ussigkeiten und die
Helmholtzschen Wirbels\"atze},
Math. Z. \textbf{23} (1925), 89--154.
\bibitem{Gunther}
N. M. G\"unther, \emph{\"Uber ein Hauptproblem der Hydrodynamik},
Math. Z. \textbf{24} (1926), 448--499.
\bibitem{MB}
A. J. Majda and A. L. Bertozzi,
\emph{Vorticity and Incompressible Flow},
Cambridge Texts in Applied Mathematics, Cambridge University Press, Cambridge, 2002.
\bibitem{Wolibner}
W. Wolibner,
\emph{Un th\'eor\`eme sur l'existence du mouvement plan d'un fluide parfait,
homog\`ene, incompressible, pendant un temps infiniment long},
Math. Z. \textbf{37} (1933), 698--726.
\bibitem{Yudovich}
V. I. Yudovich,
\emph{Non-stationary flow of an ideal incompressible liquid},
USSR Comput. Math. Math. Phys. \textbf{3} (1963), no. 6, 1407--1456.
\bibitem{BKM}
J. T. Beale, T. Kato and A. Majda,
\emph{Remarks on the breakdown of smooth solutions for the 3-D Euler equations},
Comm. Math. Phys. \textbf{94} (1984), 61--66.
\bibitem{KS}
A. Kiselev and V. \v Sver\'ak,
\emph{Small scale creation for solutions of the incompressible two-dimensional Euler equation},
Ann. of Math. (2) \textbf{180} (2014), 1205--1220.
\bibitem{BL}
J. Bourgain and D. Li,
\emph{Strong ill-posedness of the incompressible Euler equation in borderline Sobolev spaces},
Invent. Math. \textbf{201} (2015), 97--157.
\bibitem{GLY}
Z. Guo, J. Li and Z. Yin,
\emph{Local well-posedness of the incompressible Euler equations in
\(B^1_{\infty,1}\) and the inviscid limit of the Navier--Stokes equations},
J. Funct. Anal. \textbf{276} (2019), 2821--2830.
\bibitem{CET}
P. Constantin, W. E and E. S. Titi,
\emph{Onsager's conjecture on the energy conservation for solutions of Euler's equation},
Comm. Math. Phys. \textbf{165} (1994), 207--209.
\bibitem{Isett}
P. Isett, \emph{A proof of Onsager's conjecture},
Ann. of Math. (2) \textbf{188} (2018), 871--963.
\bibitem{BDLSV}
T. Buckmaster, C. De Lellis, L. Sz\'ekelyhidi, Jr., and V. Vicol,
\emph{Onsager's conjecture for admissible weak solutions},
Comm. Pure Appl. Math. \textbf{72} (2019), 229--274.
\bibitem{CMZ}
D. C\'ordoba, L. Mart\'inez-Zoroa and F. Zheng,
\emph{Finite time singularities to the 3D incompressible Euler equations
for solutions in \(C^\infty(\R^3\setminus\{0\})\cap C^{1,\alpha}\cap L^2\)},
Ann. PDE \textbf{11} (2025), Paper No.~19; arXiv:2308.12197 (2023).
\bibitem{CM}
D. C\'ordoba and L. Mart\'inez-Zoroa,
\emph{Blow-up for the incompressible 3D-Euler equations with uniform
\(C^{1,1/2-\varepsilon}\cap L^2\) force},
Duke Math. J., to appear; arXiv:2309.08495 (2023).
\bibitem{OpenAI}
OpenAI,
\emph{Finite time blowup for the Euler equation},
preprint, September 2026.
\bibitem{ABC}
L. Alp\"oge, T. Buckmaster and M. P. Coiculescu,
\emph{Finite-time singularity formation for the three-dimensional Euler equations},
arXiv:2611.26772 (2026).
\bibitem{UY}
M. R. Ukhovskii and V. I. Yudovich,
\emph{Axially symmetric flows of ideal and viscous fluids filling the whole space},
J. Appl. Math. Mech. \textbf{32} (1968), 52--62.
\bibitem{Elgindi}
T. M. Elgindi,
\emph{Finite-time singularity formation for \(C^{1,\alpha}\) solutions to
the incompressible Euler equations on \(\R^3\)},
Ann. of Math. (2) \textbf{194} (2021), 647--727; arXiv:1904.04795 (2019).
\bibitem{CHboundary}
J. Chen and T. Y. Hou,
\emph{Finite time blowup of 2D Boussinesq and 3D Euler equations with
\(C^{1,\alpha}\) velocity and boundary},
Comm. Math. Phys. \textbf{383} (2021), 1559--1667; arXiv:1910.00173 (2019).
Correction: Comm. Math. Phys. \textbf{399} (2023), 573--575.
\bibitem{EGM}
T. M. Elgindi, T.-E. Ghoul and N. Masmoudi,
\emph{On the stability of self-similar blow-up for \(C^{1,\alpha}\) solutions
to the incompressible Euler equations on \(\R^3\)},
Camb. J. Math. \textbf{9} (2021), 1035--1075; arXiv:1910.14071 (2019).
\bibitem{CH1}
J. Chen and T. Y. Hou,
\emph{Stable nearly self-similar blowup of the 2D Boussinesq and 3D Euler
equations with smooth data I: Analysis},
arXiv:2210.07191 (2022).
\bibitem{CH2}
J. Chen and T. Y. Hou,
\emph{Stable nearly self-similar blowup of the 2D Boussinesq and 3D Euler
equations with smooth data II: Rigorous numerics},
Multiscale Model. Simul. \textbf{23} (2025), 25--130; arXiv:2305.05660 (2023).
\bibitem{EP}
T. M. Elgindi and F. Pasqualotto,
\emph{From instability to singularity formation in incompressible fluids},
arXiv:2310.19780 (2023).
\bibitem{DJLL}
W. Deng, S. Jiang, M. Li and Z. Luo,
\emph{Non-implosion mechanism of 3D incompressible Euler equations},
arXiv:2509.13226 (2025).
\bibitem{Shkoller}
S. Shkoller,
\emph{Incompressible Euler blowup below the \(C^{1,1/3}\) threshold},
arXiv:2603.10945v3 (2026).
\bibitem{SWZglobal}
F. Shao, D. Wei and Z. Zhang,
\emph{Global regularity of axisymmetric Euler equations without swirl in higher dimensions},
Acta Math. Sin. (Engl. Ser.) \textbf{42} (2026), 663--679.
\bibitem{Chen}
J. Chen,
\emph{Asymptotically self-similar blowup for 3D incompressible Euler with
\(C^{1,1/3-}\) velocity II: 3D profiles, blowup, and limiting behavior},
arXiv:2605.15130 (2026).
\bibitem{SWZZ}
F. Shao, D. Wei, P. Zhang and Z. Zhang,
\emph{Self-similar blow-up solutions of \(d\)-dimensional incompressible Euler
equations with \(C^{1,(1-2/d)-}\) velocity},
arXiv:2605.19716v2 (2026).
\bibitem{AB}
L. Alp\"oge and T. Buckmaster,
\emph{Blowup for the Euler equations with smooth forcing},
preprint, September 2026.
\bibitem{BC}
J. Bang and A. Cheskidov,
\emph{Sharp finite-time blow-up for unforced axisymmetric Euler without swirl
via multiscale data}, arXiv:2611.18151 (2026).
\bibitem{SWZ}
F. Shao, D. Wei and Z. Zhang,
\emph{Finite-time blow-up for axisymmetric Euler equations with swirl},
arXiv:2612.10322 (2026).
\bibitem{BCH}
J. Bang, A. Cheskidov and H. Hou,
\emph{Interior blow-up of smooth axisymmetric Euler flows in a cylinder},
arXiv:2612.15260 (2026).
\bibitem{ChaeLee}
D. Chae and J. Lee,
\emph{Local existence and blow-up criterion of the inhomogeneous Euler
equations}, J. Math. Fluid Mech. \textbf{5} (2003), 144--165.
\bibitem{Danchin}
R. Danchin,
\emph{The inviscid limit for density-dependent incompressible fluids},
Ann. Fac. Sci. Toulouse Math. (6) \textbf{15} (2006), no. 4, 637--688;
doi:10.5802/afst.1133.
\bibitem{DanchinLP}
R. Danchin,
\emph{On the well-posedness of the incompressible density-dependent Euler
equations in the \(L^p\) framework},
J. Differential Equations \textbf{248} (2010), 2130--2170.
\bibitem{DF}
R. Danchin and F. Fanelli,
\emph{The well-posedness issue for the density-dependent Euler equations
in endpoint Besov spaces},
J. Math. Pures Appl. (9) \textbf{96} (2011), 253--278.
\bibitem{FF}
F. Fanelli and E. Feireisl,
\emph{Some remarks on steady solutions to the Euler system in \(\R^d\)},
Appl. Math. Lett. \textbf{116} (2021), 107031.
\bibitem{CWZZ}
Q. Chen, D. Wei, P. Zhang and Z. Zhang,
\emph{Nonlinear inviscid damping for 2-D inhomogeneous incompressible Euler
equations}, J. Eur. Math. Soc., published online (2025);
doi:10.4171/JEMS/1608.
\bibitem{Zhao}
W. Zhao,
\emph{Inviscid damping of monotone shear flows for 2D inhomogeneous Euler
equation with non-constant density in a finite channel},
Ann. PDE \textbf{11} (2025), Paper No.~8.
\bibitem{Fanelli}
F. Fanelli,
\emph{Geometric blow-up criteria for the non-homogeneous incompressible
Euler equations in 2-D},
J. Eur. Math. Soc., to appear; arXiv:2502.10024 (2025).
\bibitem{BLMN}
H. Bae, M. Lopes Filho, A. Mazzucato and H. Nussenzveig Lopes,
\emph{Long-time existence for the 2D ideal Boussinesq and the 2D
density-dependent Euler equations}, arXiv:2507.18244 (2025).
\bibitem{CLM}
D. C\'ordoba, A. La\'in-Sanclemente and L. Mart\'inez-Zoroa,
\emph{Vorticity blow-up for the 2D incompressible non-homogeneous Euler
equations with uniform \(C^{1,\sqrt{4/3}-1-\varepsilon}\) force},
arXiv:2605.29866 (2026).
\bibitem{Suleiman}
I. Suleiman,
\emph{A well-posedness theory for the 2D inhomogeneous incompressible Euler
equations and a class of global-in-time solutions},
arXiv:2610.30096 (2026).
\bibitem{Lions}
P.-L. Lions,
\emph{Mathematical Topics in Fluid Mechanics. Vol.~1. Incompressible Models},
Oxford Lecture Series in Mathematics and its Applications, vol.~3,
Clarendon Press, Oxford, 1996.
\end{thebibliography}
\endgroup
\end{document}